\documentclass[12pt,reqno]{amsart}

\usepackage[dvipsnames, svgnames]{xcolor}
\usepackage{amsmath, amssymb,graphicx,amsthm,latexsym, amsfonts, enumitem, mathtools, tensor, MnSymbol}
\usepackage{hyperref}
\usepackage[all, color]{xy}
\usepackage{color}
\usepackage{amssymb, wasysym}
\usepackage{xcolor,cancel}
\usepackage{float}

\usepackage{nicematrix} 

\usepackage{float}
\usepackage{caption}
\usepackage{subcaption}

\newcommand{\knotlinewidth}{1pt}
\usepackage{tikz}
\usetikzlibrary{arrows,decorations.pathmorphing,decorations.pathreplacing,positioning,shapes.geometric,shapes.misc,decorations.markings,decorations.fractals,calc,patterns,braids,math,arrows.meta, decorations.markings}
\usetikzlibrary{calc}
\usetikzlibrary{intersections}
\usepackage{tikz-cd}

\tikzset{overcross/.style={double, line width=2, white, double=black, double distance=\knotlinewidth}}

\newcommand{\id}{\text{id}}

\newcommand{\aff}{\text{aff}}

\theoremstyle{plain}
\newtheorem{theorem}{Theorem}[section]
\newtheorem*{theorem*}{Theorem}

\theoremstyle{definition}
\newtheorem{defn}[theorem]{Definition}

\newtheorem{remark}[theorem]{Remark}

\newtheorem{lemma}[theorem]{Lemma}

\newtheorem{corollary}[theorem]{Corollary}

\newtheorem{setup}[theorem]{Setup}
\newtheorem{proposition}[theorem]{Proposition}

\date{}

\subjclass[2020]{%
Primary 20F36, 20F55; Secondary 05E10, 13F60, 57M05
}
\thanks{
This work was supported by the Engineering and Physical Sciences Research Council [grant number EP/W007509/1]. The first author acknowledges financial support from the Alexander von Humboldt Foundation through a Humboldt Research Fellowship.}

\begin{document}
\setlength{\parindent}{0pt}
\setlength{\parskip}{7pt}
\author{Francesca Fedele}
\address{Ruhr-Universität Bochum, Fakultät für Mathematik, Universitätsstrasse 150, D-44801 Bochum,
Germany}
\email{francesca.fedele@rub.de}
\author{Bethany Rose Marsh}
\address{School of Mathematics, University of Leeds, Leeds LS2 9JT, U.K.}
\email{B.R.Marsh@leeds.ac.uk}
\title[Geometric presentations of some complex reflection and braid groups]{Geometric presentations of some complex reflection groups and their braid groups}
\begin{abstract}
    Let $d,n\geq 2$ be integers. We introduce families of presentations for the complex reflection group $G(d,1,n)$, the generic complex reflection groups $G(\infty,1,n)$ and $G(\infty,\infty,n)$, and their associated braid groups, respectively $B(d,1,n)=B(\infty,1,n)$ and $B(\infty,\infty,n)$. We give interpretations of the generators as reflections and braids, respectively.
\end{abstract}
\maketitle
\tableofcontents 
\section{Introduction}

Let $d,n\geq 2$ be integers. Our aim is to give families of presentations for the complex reflection group $G(d,1,n)$, the generic complex reflection groups $G(\infty,1,n)$ and $G(\infty,\infty,n)$, and their associated braid groups, respectively $B(d,1,n)=B(\infty,1,n)$ and $B(\infty,\infty,n)$.

For $G(d,1,n)$, we give a presentation for each triangulation of an orbifold given by a disk with a cone point of degree $d$ in its interior. For $B(d,1,n)=B(\infty,1,n)$ and $G(\infty,1,n)$, we give a presentation for each triangulation of a disk with a puncture. For $G(\infty,\infty,n)$ and $B(\infty,\infty,n)$, we give a presentation for each tagged triangulation (in the sense of~\cite[Sect.\ 7]{FST08}) of a disk with a puncture.

In each case, we show how to interpret the generators of the new presentations of the braid groups as elements of the braid group of the corresponding space, and interpret the generators of the new presentations of the (generic) reflection groups as pseudo-reflections (generalised reflections in the case of $G(\infty,1,n)$).

Note that $G(\infty,\infty,n)$ and $B(\infty,\infty,n)$ are the generic versions of $G(d,d,n)$ and $B(d,d,n)$.
The authors studied the latter groups in~\cite{fedelemarsh}, giving families of presentations from tagged triangulations of a disk with a cone point of degree $d$ in its interior and interpreting the generators as pseudo reflections and braids, respectively.

As in~\cite{fedelemarsh}, the methods used to construct our new presentations use the theory of cluster algebras. These methods already have been used in several works to give presentations of reflection and braid groups, starting from~\cite{BM}, which gave presentations of finite Weyl groups and \cite{GM}, which gave presentations of Weyl groups of simply-laced type and presentations of the corresponding braid groups, as well as geometric interpretations of the generators.
Braid groups associated to Weyl groups of non-simply-laced type were considered in~\cite{haley2017artin}, and~\cite[Thm.\ 3.5]{HAN2024105935} considered types $H$ and $I$. The affine case was considered in~\cite{FT16}. See also~\cite{FLST21},~\cite{KQ20} and~\cite{Qiu19}.

We note that, in \cite{MR4973707}, the authors study Coxeter groups arising from punctured triangulated surfaces with at least four features (where a feature is a puncture or boundary component). As pointed out in~\cite[Sect.~6.4.1]{MR4973707}, the only cases not covered in this paper are the once-punctured surfaces and once-punctured orbifolds (where cone points do not count as punctures). The presentations of the complex reflection group $G(\infty,1,n)$ studied here arise from the geometry of one of these missing cases.

Note also that $G(2,1,n)$ is the reflection group of type $B_n$ and different presentations for this case are given in~\cite[Thm.\ A]{BM}. These are interpreted in terms of a disk with an orbifold point and $n+1$ points on the boundary (which we do here for $G(d,1,n)$ in general) in~\cite[Table 4]{FT16}.

In Section~\ref{sec:reflectiongroups}, we recall the definitions of the reflection groups $G(d,1,n)$, $G(d,d,n)$, $G(\infty,1,n)$ and $G(\infty,\infty,n)$ and the various types of reflections we consider. (Note that $B(d,1,n)$ is defined at the start of Section~\ref{sec:Gd1n}. We recall Shi's definition of $B(\infty,\infty,n)$ in Definition~\ref{def:Binfty} and give a definition of $B(\infty,1,n)$ in Definition~\ref{def:Binfty1n}).
In Section~\ref{sec:Gd1n}, we give presentations of the groups $G(d,1,n)$ and $B(d,1,n)$ and interpret the generators correspondingly as reflections and braids.
In Section~\ref{sec:Ginftyinftyn}, we give presentations of $G(\infty,\infty,n)$ and $B(\infty,\infty,n)$. In Section~\ref{sec:Ginftyinftynreflections}, we interpret the generators in the presentation of $G(\infty,\infty,n)$ as reflections (noting that $B(\infty,1,n)$ is isomorphic to $B(d,1,n)$ for any $d\geq 2$ so does not need to be considered separately). 
In Section~\ref{sec:Ginfty1n}, we give presentations of $G(\infty,1,n)$ and interpret the generators as generalised reflections. In Section~\ref{sec:affine}, we give an alternative proof of a result of J.-Y. Shi~\cite[Thm.\ 2.3]{shi02} stating that $G(\infty,\infty,n)$ is isomorphic to the affine Weyl group of type $A_{n-1}$, and further show that $G(\infty,1,n)$ is isomorphic to the extended Weyl group of $GL_n(\mathbb{C})$.
Finally, In Section~\ref{sec:relns}, we highlight some connections between the groups discussed in the rest of the paper, as well as recalling the special cases when they coincide with real reflection and braid groups.

\section{The reflection groups \texorpdfstring{$G(d,1,n)$}{G(d,1,n)}, \texorpdfstring{$G(d,d,n)$}{G(d,d,n)}, \texorpdfstring{$G(\infty,1,n)$}{G(infinity,1,n)} and \texorpdfstring{$G(\infty,\infty,n)$}{G(infinity,infinity,n)}}
\label{sec:reflectiongroups}
In this section, we recall the definitions of the reflection groups $G(d,1,n)$, $G(d,d,n)$, $G(\infty,1,n)$ and $G(\infty,\infty,n)$ and various types of reflections.

Let $S_n$ denote the symmetric group of degree $n$. For $\sigma\in S_n$ and $a_1,a_2,\ldots ,a_n\in \mathbb{C}$, let $[a_1,a_2,\ldots ,a_n|\sigma]$ denote the $n\times n$ monomial matrix $A$ with $A_{i,\sigma(i)}=a_i$ for $i=1,2,\ldots ,n$.
Let $x\in\mathbb{C}\setminus \{0\}$.
We consider the following groups of matrices in $GL_n(\mathbb{C})$:
\begin{align*}
    G(x,n)&=
    \{ [x^{k_1},\ldots ,x^{k_n}\vert\sigma]\,:\,k_i\in\mathbb{Z},\ \sigma\in S_n\}; \\
G'(x,n)&=\{ [x^{k_1},\ldots ,x^{k_n} \vert \sigma]\,:\,k_i\in\mathbb{Z},\ \sum_{i=1}^n k_i=0,\ \sigma\in S_n\}, 
\end{align*}
using the same notation as~\cite{shi2005}.
If $x$ is a primitive $d$th root of unity, then $G(x,n)$ is the complex reflection group $G(d,1,n)$ and $G'(x,n)=G(d,d,n)$ (see e.g.~\cite[Sect.\ 1.3]{shi2005}).
If $x$ is not a root of unity, we write $G(\infty,1,n)=G(x,n)$ and $G(\infty,\infty,n)=G'(x,n)$.
The groups $G(\infty,1,n)$ and $G(\infty,\infty,n)$ were introduced in~\cite[1.4]{shi02} but with $x$ as an indeterminate. We prefer these isomorphic versions since the groups then act naturally on $\mathbb{C}^n$.

\begin{lemma}
\label{lem:Zquotientreflection}
We have that $G(\infty,1,n)=G(\infty,\infty,n) \rtimes \mathbb{Z}$.
\end{lemma}
\begin{proof}
We consider the subgroup
$$H=\{[x^k,1,1,\ldots ,1|\id]\,:\,k\in\mathbb{Z}\}$$
of $G(\infty,1,n)$, which is isomorphic to $\mathbb{Z}$.
Note that the intersection $H\cap G(\infty,\infty,n)$ consists only of the identity matrix. Furthermore, if $k_1,k_2,\ldots ,k_n$ are integers, $r=\sum_{i=1}^n k_i$ and $\sigma\in \Sigma_n$, then
$$[x^{k_1},\ldots ,x^{k_n}|\sigma]=[x^{r},1,1,\ldots ,1|\id]\cdot [x^{k_1-r},x^{k_2},\ldots ,x^{k_n}|\sigma],$$
and the result follows.
\end{proof}

\begin{def}
    \label{def:reflections}
Recall that a non-identity invertible linear endomorphism of $\mathbb{C}^n$ is said to be a \textit{pseudo-reflection} if it fixes a hyperplane pointwise and has finite order. Here we shall refer to such maps as reflections.
\end{def}

We recall the following (see~\cite[Sect.\ 3]{GP15}), giving some details for completeness.

\begin{lemma} \cite[Sect.\ 3]{GP15}
\label{lem:eigenvalues}
Let $g=[x^{k_1},\ldots ,x^{k_n}\vert\sigma]\in G(x,n)$, where $k_1,k_2,\ldots ,k_n\in\mathbb{Z}$ and $\sigma\in S_n$. Then
\begin{enumerate}
    \item[(a)] If $\sigma$ is an $n$-cycle, then the eigenvalues of $g$ are given by the $n$th complex roots of $x^{k_1+k_2+\cdots +k_n}$ (each with multiplicity $1$).
    \item[(b)] If $\sigma$ is a cycle, then $1$ is an eigenvalue of $g$ if and only if $k_1+k_2+\cdots +k_n=0$. In this case it has multiplicity $1$.
    \item[(c)] In general, the multiplicity of $1$ as an eigenvalue of $g$ is equal to the number of cycles in $g$ with the property that the product of the non-zero entries in the corresponding submatrix of $g$ is equal to $1$.
\end{enumerate}
\end{lemma}
\begin{proof}
For (a), without loss of generality, we may assume that $\sigma=(1\,2\,\cdots \,n)$. It can be checked that $(v_1,v_2,\ldots ,v_n)^T$ is an eigenvector of $g$ with eigenvalue $\lambda\in\mathbb{C}$ if and only if there is a complex number $c$ with $v_i=\lambda^{i-1}x^{-k_1-\cdots -k_{i-1}}c$ for $i=1,2,\ldots ,n$ and
$\lambda^n=x^{k_1+k_2+\cdots +k_n}$. This gives (a).
Part (b) follows from part (a), and part (c) follows from part (b).
\end{proof}

For $1\leq i<j\leq n$ and $k\in\mathbb{Z}$ with $x^k\not=1$, let
$$s(i,j;k)=[1,\ldots ,1,x^{-k},1,\ldots ,1,x^k,1,\ldots ,1 | (i j)]\in G(x,n)$$
where $x^{-k}$ appears in the $i$th position and $x^k$ appears in the $j$th position. We also set
$s(j,i;k)=s(i,j;-k)$ for $1\leq i<j\leq n$ (c.f.\ reflections of Type I in~\cite[1.5]{shi2005}).
For $1\leq i\leq n$, with $x^k\not=1$, write $s(i;k)=[(1,1,\ldots ,1,x^k,1,1,\ldots ,1)|e]\in G(x,n)$, where $e$ is the identity in $S_n$ and $x^k$ appears in the $i$th position (c.f.\ reflections of Type II in~\cite[1.5]{shi2005}).
Note that the elements $s(i,j;k)$ lie in $G'(x,n)$, while the elements $s(i;k)$ do not lie in $G'(x,n)$.

Note that $s(i,j;k)$ has order $2$, while $s(i;k)$ has order $d/gcd(d,k)$ if $x$ is a primitive $d$th root of unity and infinite order otherwise.
Shi~\cite[Sect.\ 1.5]{shi2005} describes the reflections in the complex reflection groups $G(d,1,n)$ and $G(d,d,n)$.

\begin{lemma}
\cite[Sect.\ 1.5]{shi2005}
\begin{itemize}
    \item[(1)] 
The reflections in $G(d,d,n)$ are given by the elements $s(i,j;k)$ for $1\leq i<j\leq n$ and $1\leq k \leq d-1$.
\item[(2)] The reflections in $G(d,1,n)$ are given by the elements $s(i,j;k)$ for $1\leq i<j\leq n$ and $1\leq k \leq d-1$ and the elements $s(i;k)$ for $1\leq i\leq n$ and
$1\leq k\leq d-1$.
\end{itemize}
\end{lemma}

\begin{defn}
We shall say that a non-identity invertible linear endomorphism of $\mathbb{C}^n$ is a \textit{generalised reflection} if it fixes a hyperplane (but may have infinite order). Thus, every reflection is a generalised reflection.
\end{defn}

As a consequence of Lemma~\ref{lem:eigenvalues}, if we include generalised reflections, we have a similar description in the infinite cases:

\begin{corollary}
\begin{enumerate}
\item The reflections and generalised reflections in $G(\infty,\infty,n)$ coincide and are given by the $s(i,j;k)$ for $1\leq i<j\leq n$ and $k\in\mathbb{Z}$, $k\not=0$.
\item The reflections in $G(\infty,1,n)$ are the
$s(i,j;k)$ for $1\leq i<j\leq n$ for $k\in\mathbb{Z}$, $k\not=0$. The generalised reflections in $G(\infty,1,n)$ are the reflections, together with the $s(i;k)$ for $1\leq i\leq n$ for $k\in\mathbb{Z}$, $k\not=0$.
\end{enumerate}
\end{corollary}

\section{Presentations of \texorpdfstring{$G(d,1,n)$}{G(d,1,n)} and \texorpdfstring{$B(d,1,n)$}{B(d,1,n)} and interpretation of generators}
\label{sec:Gd1n}
In this section, we assume that $d$ and $n$ are positive integers larger than or equal to $2$ and give presentations of the reflection group $G(d,1,n)$ and the complex braid group $B(d,1,n)$.

Recall that $B(d,1,n)$ is isomorphic to $\mathcal{A}(B_n)$, the Artin braid group of type $B_n$; see \cite[Theorem~3.6 and pp.156]{BMR98}. Moreover, Allcock proved in \cite[Section~4]{allcock02} that $\mathcal{A}(B_n)\cong Z_n(\mathbb{C}^*)$. Note that, as Allcock points out, this result was already implicit in~\cite{Brieskorn1971-1972}.

\subsection{Quivers from triangulated surfaces and groups from quivers}
\label{section:quiverGd1n}
We fix the surface $(X,M)$ we will be working with in this section: $X$ is the disk $S$ with an interior marked point $p$,  denoted by $\begin{tikzpicture}[scale=1,
conepoint/.style={gray, circle, draw=gray!100, fill=white!100, thick, inner sep=1.5pt}]
\node[conepoint]  at (0,-0.2) {\scriptsize $\bullet$};
\end{tikzpicture}$ in figures, and $M$ is a set of $n+1$ marked points on its boundary. We associate a decorated quiver $Q_T$ to each triangulation of $(X,M)$ and a way of associating a group $G_{Q_T}$ to any such quiver.
Note that the surface is the same as the one we used in \cite[Section~3]{fedelemarsh} to give presentations of $B(d,d,n-1)$. However, here the interior marked point is not interpreted as a conepoint of degree $d$ and triangulations are not tagged and they do not admit self-folded triangles.

In the following, \emph{arcs} are as in the sense of Definition 2.2 of~\cite{FST08}, except that arcs for which the two ends coincide are not allowed.

\begin{figure}[ht]\scalebox{1}{
    \centering
 \begin{tikzpicture}[scale=2,
  quiverarrow/.style={black, -latex},
  mutationarc/.style={dashed, red, very thick},
  arc/.style={dashed, black},
  point/.style={gray},
  vertex/.style={black},
  conepoint/.style={gray, circle, draw=gray!100, fill=white!100, thick, inner sep=1.5pt},
  db/.style={thick, double, double distance=1.3pt, shorten <=-6pt}
  ]
 \begin{scope}
  \node[point] (p0) at (0,0) {$\bullet$};
  \node[point] (p1) at (0.5,0.866) {$\bullet$};
  \node[point] (p2) at (1,0) {$\bullet$};
  \draw[arc](p0) -- (p1);
  \draw[arc](p1) -- (p2);
  \draw[arc](p2) -- (p0); 
\end{scope}
\begin{scope}[xshift=3cm]
  \node[point] (p0) at (0,0) {$\bullet$};
  \node[conepoint] (p1) at (0,0.7) {$\bullet$};
  \node[point] (p2) at (0,1.4) {$\bullet$};
 \draw[arc] (p0) -- (p1);
   \draw[arc,shorten <=-2pt, shorten >=-2pt] (p0) .. controls +(0:1) and +(360:1) .. (p2);
  \draw[arc, shorten <=-2pt, shorten >=-2pt] (p0) .. controls +(180:1) and +(180:1) .. (p2);
\end{scope}
 \end{tikzpicture}}
\caption{Puzzle pieces for a disk with a single interior marked point.}
\label{fig:puzzlepieces}
\end{figure}
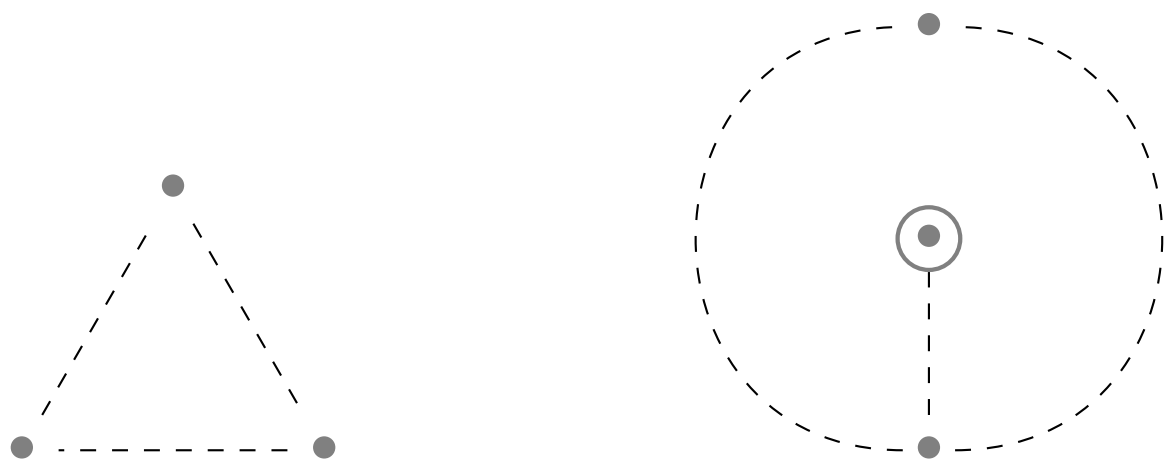

\begin{defn}\label{defn_triangulation}
    A \emph{triangulation} $T$ of $(X,M)$ is a maximal collection of distinct arcs, considered up to isotopy, with endpoints in $M\cup \{p\}$ and such that there is exactly one arc with $p$ as an endpoint. 

    In other words, $T$ can be constructed by gluing puzzle pieces of the kind shown in Figure~\ref{fig:puzzlepieces} by matching their boundary arcs in pairs, always from different puzzle pieces. Each puzzle piece is given an orientation. This induces orientations on its boundary edges, and each matching pair of boundary arcs must have opposite orientation; see~\cite[Remark~4.2]{FST08} and~\cite[Sect.\ 7.2]{armstrong83}.
\end{defn}

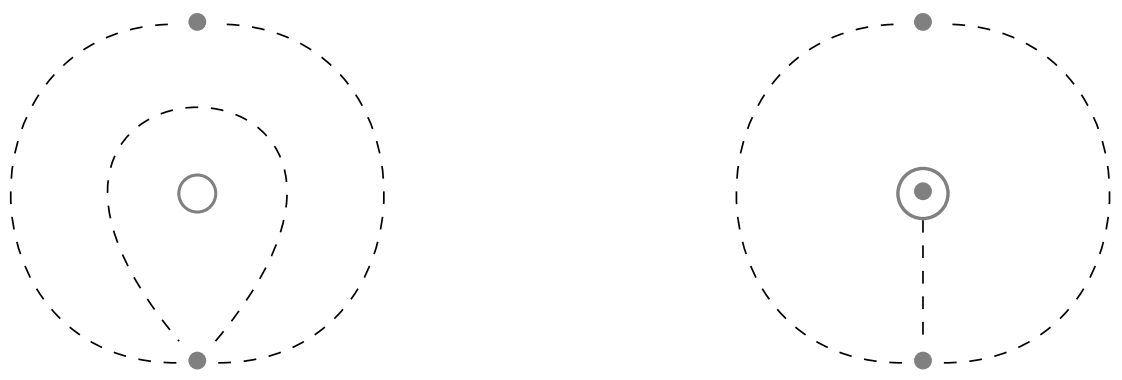
\begin{figure}[ht]\scalebox{0.8}{
    \centering
 \begin{tikzpicture}[scale=2,
  quiverarrow/.style={black, -latex},
  mutationarc/.style={dashed, red, very thick},
  arc/.style={dashed, black},
  point/.style={gray},
  vertex/.style={black},
  conepoint/.style={gray, circle, draw=gray!100, fill=white!100, thick, inner sep=1.5pt},
  db/.style={thick, double, double distance=1.3pt, shorten <=-6pt}
  ]
 \begin{scope}
\node[point] (p0) at (0,0) {$\bullet$};
  \node[point] (p1) at (0,0.7) {$\bigcircle$};
  \node[point] (p2) at (0,1.4) {$\bullet$};
 \draw[arc, shorten <=-2pt, shorten >=-2pt] (p0) .. controls +(50:1.8) and +(130:1.8) .. (p0);
   \draw[arc,shorten <=-2pt, shorten >=-2pt] (p0) .. controls +(0:1) and +(360:1) .. (p2);
  \draw[arc, shorten <=-2pt, shorten >=-2pt] (p0) .. controls +(180:1) and +(180:1) .. (p2);
\end{scope}
\begin{scope}[xshift=3cm]
  \node[point] (p0) at (0,0) {$\bullet$};
  \node[conepoint] (p1) at (0,0.7) {$\bullet$};
  \node[point] (p2) at (0,1.4) {$\bullet$};
 \draw[arc] (p0) -- (p1);
   \draw[arc,shorten <=-2pt, shorten >=-2pt] (p0) .. controls +(0:1) and +(360:1) .. (p2);
  \draw[arc, shorten <=-2pt, shorten >=-2pt] (p0) .. controls +(180:1) and +(180:1) .. (p2);
\end{scope}
 \end{tikzpicture}}
\caption{On the left a digon with a hole (interpreting the puncture as a boundary component with no marked points) and on the right our convention.}
\label{fig:puncture_hole}
\end{figure}

\begin{remark}\label{rem:holeFST}
    Note that the above definition coincides with the definition of \emph{generalised ideal triangulation} from~\cite[Definition~9.8]{FST08}, when we re-interpret the puncture in $X$ as a boundary component with no marked points, that is a \emph{hole}, see Figure~\ref{fig:puncture_hole}.
    Note that, as pointed out in \cite{FST08}, in this case some of the complementary regions are not triangles; the same is true here as can be seen in Figure~\ref{fig:puncture_hole}.
\end{remark}

We associate a quiver to any triangulation of $(X,M)$ in the following way.

\begin{figure}[ht]\scalebox{1}{
    \centering
 \begin{tikzpicture}[scale=2,
  quiverarrow/.style={black, -latex},
  mutationarc/.style={dashed, red, very thick},
  arc/.style={dashed, black},
  point/.style={gray},
  vertex/.style={black},
  conepoint/.style={gray, circle, draw=gray!100, fill=white!100, thick, inner sep=1.5pt},
  db/.style={thick, double, double distance=1.3pt, shorten <=-6pt},
  circledvertex/.style={circle, draw=black!100, fill=white!100, thick, inner sep=1.5pt}
  ]
 \begin{scope}
  \node[point] (p0) at (0,0) {$\bullet$};
  \node[point] (p1) at (0.5,0.866) {$\bullet$};
  \node[point] (p2) at (1,0) {$\bullet$};
  \draw[arc](p0) -- (p1);
  \draw[arc](p1) -- (p2);
  \draw[arc](p2) -- (p0);
  \node[vertex] (v0) at (0.25,0.433) {$\bullet$};
  \node[vertex] (v1) at (0.75,0.433) {$\bullet$};
  \node[vertex] (v2) at (0.5,0) {$\bullet$};
  \draw[quiverarrow](v0) -- (v2);
  \draw[quiverarrow](v2) -- (v1);
  \draw[quiverarrow](v1) -- (v0);
\end{scope}
\begin{scope}[xshift=3cm]
  \node[point] (p0) at (0,0) {$\bullet$};
  \node[conepoint] (p1) at (0,0.7) {$\bullet$};
  \node[point] (p2) at (0,1.4) {$\bullet$};
 \draw[arc] (p0) -- (p1);
   \draw[arc,shorten <=-2pt, shorten >=-2pt] (p0) .. controls +(0:1) and +(360:1) .. (p2);
  \draw[arc, shorten <=-2pt, shorten >=-2pt] (p0) .. controls +(180:1) and +(180:1) .. (p2);
  \node[vertex] (v0) at (-0.75,0.9) {$\bullet$};
  \node[vertex] (v1) at (0.75,0.9) {$\bullet$};
  \node[circledvertex] (v2) at (0,0.3) {$\bullet$};
  \draw[quiverarrow, shorten <=2pt, shorten >=1pt](v0) -- (v2);
  \draw[quiverarrow, shorten <=2pt, shorten >=1pt](v2) -- (v1);
  \draw[quiverarrow](v1) -- (v0);
\end{scope}
 \end{tikzpicture}}
\caption{Local behaviour of $Q_T$ in the puzzle pieces. If any of the external arcs are boundary, we omit the vertex and adjacent arrows.}
\label{fig:puzzlepieces_quiver}
\end{figure}
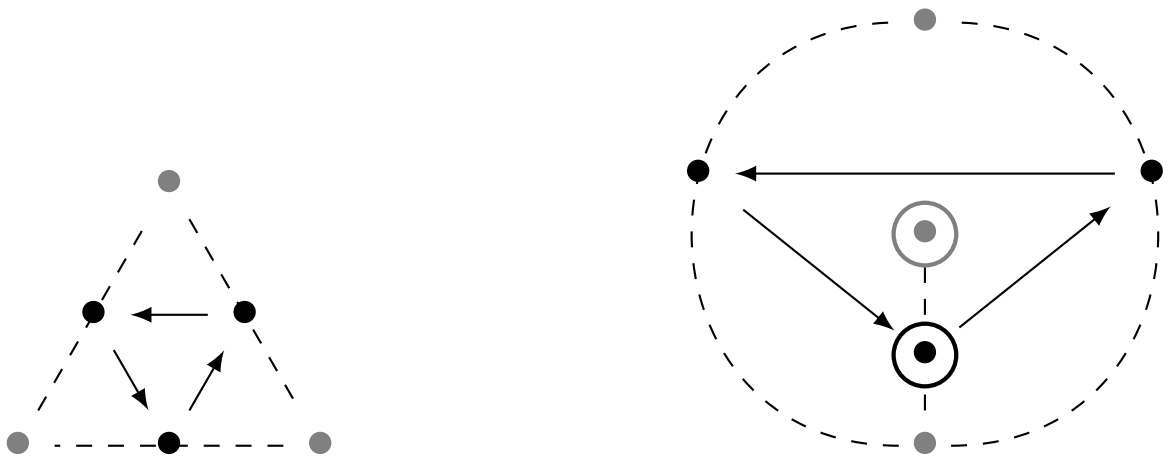

\begin{defn}\label{defn_quiver_QT}
    Let $T$ be a triangulation of $(X,M)$. We associate a quiver $Q_T$ to $T$ as follows:
    \begin{itemize}
    \item to each arc $\gamma_i$ in $T$, we associate a vertex $i$ in $Q_T$, where the vertex associated to the unique arc with endpoint $p$ is denoted by
    \begin{tikzpicture}[scale=1.5,
  circledvertex/.style={circle, draw=black!100, fill=white!100, thick, inner sep=1.5pt}]
  \node[circledvertex] (p1) at (0,0) {$\bullet$};
  \end{tikzpicture} in pictures;
  \item if two arcs $\gamma_i$ and $\gamma_j$ in $T$ have a common endpoint, we associate an arrow $i\to j$ in $Q_T$ if the angle between $\gamma_i$ and $\gamma_j$ in $X$ is clockwise from $\gamma_i$ and $\gamma_j$. In the case when $\gamma_i$ and $\gamma_j$ share both endpoints, the rule applies to the common endpoint with no arc to the puncture.
  \end{itemize}
  See Figure~\ref{fig:puzzlepieces_quiver} for an illustration of the local behaviours of $Q_T$ in the two puzzle pieces. Note that some of the external arcs may be boundary arcs, in which case the vertex and adjacent arrows are omitted.
\end{defn}

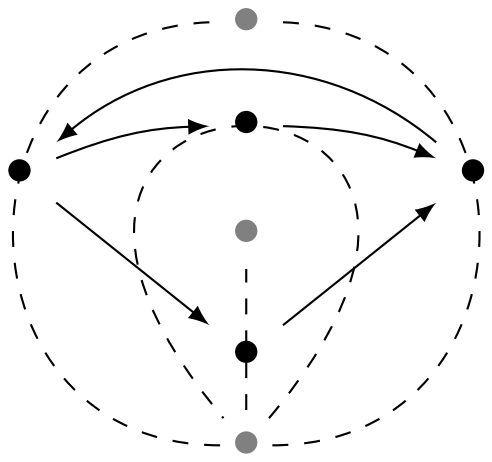
\begin{figure}[ht]
   \centering
\scalebox{1}{
  \begin{tikzpicture}[scale=2,
  quiverarrow/.style={black, -latex},
  mutationarc/.style={dashed, red, very thick},
  arc/.style={dashed, black},
  point/.style={gray},
  vertex/.style={black},
  conepoint/.style={gray, circle, draw=gray!100, fill=white!100, thick, inner sep=1.5pt},
  db/.style={thick, double, double distance=1.3pt, shorten <=-6pt},
  circledvertex/.style={circle, draw=black!100, fill=white!100, thick, inner sep=1.5pt}
  ]
\begin{scope}[xshift=3cm]
  \node[point] (p0) at (0,0) {$\bullet$};
  \node[point] (p1) at (0,0.7) {$\bullet$};
  \node[point] (p2) at (0,1.4) {$\bullet$};
\draw[arc] (p0) -- (p1);
\draw[arc, shorten <=-2pt, shorten >=-2pt] (p0) .. controls +(50:1.8) and +(130:1.8) .. (p0);
   \draw[arc,shorten <=-2pt, shorten >=-2pt] (p0) .. controls +(0:1) and +(360:1) .. (p2);
  \draw[arc, shorten <=-2pt, shorten >=-2pt] (p0) .. controls +(180:1) and +(180:1) .. (p2);
  \node[vertex] (v0) at (-0.75,0.9) {$\bullet$};
  \node[vertex] (v1) at (0.75,0.9) {$\bullet$};
  \node[vertex] (v2) at (0,1.06) {$\bullet$};
  \node[vertex] (v3) at (0,0.3) {$\bullet$}; 
  \draw[quiverarrow, shorten <=0pt, shorten >=0pt](v0) to[bend left=10] (v2);
  \draw[quiverarrow, shorten <=0pt, shorten >=0pt](v2) to[bend left=10] (v1);
  \draw[quiverarrow, shorten <=0pt, shorten >=0pt](v0) -- (v3);
  \draw[quiverarrow, shorten <=0pt, shorten >=0pt](v3) -- (v1);  \draw[quiverarrow](v1) to[bend right=40] (v0);
\end{scope}
 \end{tikzpicture}}
\caption{The quiver associated by~\cite[Defn.\ 4.1]{FST08} to a puzzle piece corresponding to the puzzle piece on the right in Figure~\ref{fig:puzzlepieces_quiver}}
\label{fig:FSTpuzzlepiece_quiver}
\end{figure}

\begin{remark}
Note that the puzzle piece on the right of Figure~\ref{fig:puzzlepieces_quiver} is a self-folded quadrilateral, rather than a self-folded triangle. 
However, if it is locally unfolded in the sense of~\cite[Defn.\ 11.3]{FELIKSON20122953}, we obtain the tagged triangulation (in the sense of~\cite[Sect. 7]{FST08}) of the punctured disk shown in Figure~\ref{fig:FSTpuzzlepiece_quiver}.
The quiver in Definition~\ref{defn_quiver_QT} associated to this triangulation is very close to that defined in~\cite[Defn.\ 4.1]{FST08}. 
\end{remark}

\begin{defn}\label{defn_GQ_ass_group}
  Let $Q$ be a quiver as in Definition~\ref{defn_quiver_QT} and $G_Q$ be the group with generators $S_Q=\{s_i\}_{i\in Q_0}$ subject to the following relations (where $i,j$ and $k$ are distinct vertices of $Q$):
  \begin{enumerate}[label=(R\arabic*)]
      \item\label{item_comm_reln} $s_is_j=s_js_i$ if $i$ and $j$ are vertices with no arrows between them,
      \item\label{item_braid_reln} $s_is_js_i=s_js_is_j$ if there is an arrow between $i$ and $j$ (in either direction) and neither $i$ nor $j$ is the marked vertex \begin{tikzpicture}[scale=1.5,
  circledvertex/.style={circle, draw=black!100, fill=white!100, thick, inner sep=1.5pt}]
  \node[circledvertex] (p1) at (0,0) {$\bullet$};
  \end{tikzpicture},
  \item\label{item_arrow_to_marked}
  $s_is_js_is_j=s_js_is_js_i$ if there is an arrow between $i$ and $j$ (in either direction) and one of $i$ and $j$ is the marked vertex \begin{tikzpicture}[scale=1.5,
  circledvertex/.style={circle, draw=black!100, fill=white!100, thick, inner sep=1.5pt}]
  \node[circledvertex] (p1) at (0,0) {$\bullet$};
  \end{tikzpicture},
      \item\label{item_cycle_reln}  $s_is_js_ks_i=s_js_ks_is_j=s_ks_is_js_k$ if $Q$ contains an oriented $3$-cycle and none of $i,j,k$ is the marked vertex \begin{tikzpicture}[scale=1.5,
  circledvertex/.style={circle, draw=black!100, fill=white!100, thick, inner sep=1.5pt}]
  \node[circledvertex] (p1) at (0,0) {$\bullet$};
  \end{tikzpicture},
  \item\label{item_marked_cycle}
  $s_is_js_ks_i=s_js_ks_is_j$
  if $Q$ contains an oriented $3$-cycle of the form
  $$
  \begin{tikzpicture}[scale=1,
  quiverarrow/.style={black,-latex,shorten <=-4pt, shorten >=-4pt},
  circledvertex/.style={circle, draw=black!100, fill=white!100, thick, inner sep=1.5pt},
  vertex/.style={black}
  ]
\node (j2) at (0,0) {$\bullet$};
\node [above] at (j2) {\tiny {$j$}}; 
\node (i2) at (1.2,0) {$\bullet$};
\node [above] at (i2) {\tiny {$i$}};
\node[circledvertex] (k2) at (0.6,-0.8) {$\bullet$};
\node[below right] at (k2) {\tiny {$k$}};
\draw [quiverarrow, shorten <=-2pt, shorten >=1pt] (j2) -- (k2);
\draw [quiverarrow, shorten <=1pt, shorten >=-2pt] (k2) -- (i2);
\draw [quiverarrow, shorten <=-2pt, shorten >=-2pt] (i2) -- (j2);
 \end{tikzpicture}
 $$
  \end{enumerate}
\end{defn}

\begin{remark}
    The relations in Definition~\ref{defn_GQ_ass_group} agree with the relations introduced in \cite[Defn. 4.5]{haley2017artin}.
    In fact, reinterpreting edges incident to our marked vertex as edges of weight $2$ and taking the opposite quiver in \cite{haley2017artin}, we have:
    \begin{itemize}
        \item (R1), (R2) and (R3) coincide with (T2) from \cite[Defn. 4.5]{haley2017artin} for $m_{ij}=2,3$ and $4$ respectively;
        \item in the situation of (R4) and assuming relations (R1)-(R3), we have 
    \begin{align}\label{4T2}
        s_is_js_ks_i=s_js_ks_is_j &\iff s_i^{-1}s_k^{-1}s_j^{-1}s_i^{-1}=s_j^{-1}s_i^{-1}s_k^{-1}s_j^{-1} \notag \\
        &\iff s_k \underline{s_i s_j s_i^{-1}}s_k^{-1}s_j^{-1}s_i^{-1}s_j = id \\
        &\iff s_k s_j^{-1} s_i s_j s_k^{-1}s_j^{-1}s_i^{-1}s_j = id,\notag
    \end{align}
    and similarly
    \begin{align*}
        s_js_ks_is_j=s_ks_is_js_k \iff s_is_k^{-1}s_js_ks_i^{-1}s_k^{-1}s_j^{-1}s_k=id,
    \end{align*}
    that is, assuming (R1) to (R3) (or, equivalently, (T2)), (R4) is equivalent to (T3)(2) from \cite[Defn. 4.5]{haley2017artin};
    \item in the situation of (R5) and assuming relations (R1)-(R3), by (\ref{4T2}) we have that (R5) is equivalent to one of the (T3)(1) equations from \cite[Defn. 4.5]{haley2017artin} for the $3$-cycle. Moreover, by \cite[Lemma 5.3]{haley2017artin}, the remaining (T3)(1) relation is redundant.
    \end{itemize}
\end{remark}

\begin{figure}[ht]\scalebox{1}{
    \centering
 \begin{tikzpicture}[scale=1,
  quiverarrow/.style={black, -latex},
  mutationarc/.style={dashed, red, very thick},
  arc/.style={dashed, black},
  point/.style={gray},
  vertex/.style={black},
  conepoint/.style={gray, circle, draw=gray!100, fill=white!100, thick, inner sep=1.5pt},
   circledvertex/.style={circle, draw=black!100, fill=white!100, thick, inner sep=1.5pt}
  ]
 \begin{scope}
\draw[dashed](0,0) circle (2.5cm);
\draw[very thick, white] ([shift=(45:2.5cm)]0,0) arc (45:-30:2.5cm);
\draw[thick, loosely dotted] ([shift=(45:2.5cm)]0,0) arc (45:-30:2.5cm);
\node[point] (p0) at (170:2.5cm) {$\bullet$};
\node[point] (p1) at (140:2.5cm) {$\bullet$};
\node[point] (p2) at (110:2.5cm) {$\bullet$};
\node[point] (p3) at (80:2.5cm) {$\bullet$};
\node[point] (p4) at (50:2.5cm) {$\bullet$};
\node[point] (p5) at (-40:2.5cm) {$\bullet$};
\node[point] (p6) at (-70:2.5cm) {$\bullet$};
\node[point] (p7) at (-100:2.5cm) {$\bullet$};
\draw[arc](p0)--(p2);
\draw[arc](p0)--(p3);
\draw[arc](p0)--(p4);
\node[conepoint] (c) at (-130:1.5cm) {$\bullet$};
\draw[arc](p7)--(c);  
  \draw[dashed] (p0) arc
	[start angle=90,
		end angle=-45,
		x radius=3cm,
		y radius =1.7cm
	] ;
 \draw[dashed] (p0) arc
	[start angle=110,
		end angle=-30,
		x radius=2.8cm,
		y radius =1.9cm
	] ;
  \draw[dashed] (p0) arc
	[start angle=120,
		end angle=-10,
		x radius=3cm,
		y radius =1.8cm
	] ;
 \node[point] at (-100:2.5cm) {$\bullet$};
 \node[point] at (170:2.5cm) {$\bullet$};
 \node[vertex, label=
{[label distance=-5pt]90:{\tiny $n$}}] (w1) at  ($(p0)! 0.5!(p2)$) {$\bullet$};
 \node[vertex, label=
{[label distance=-5pt]90:{\tiny $n-1$}}] (w2) at  ($(p0)! 0.6!(p3)$) {$\bullet$};
 \node[vertex, label=
{[label distance=-5pt]90:{\tiny $n-2$}}] (w3) at  ($(p0)! 0.7!(p4)$) {$\bullet$};
 \node[vertex, label=
{[label distance=-5pt]90:{\tiny $4$}}] (w4) at  (15:1cm) {$\bullet$};
 \node[vertex, label=
{[label distance=-5pt]10:{\tiny $3$}}] (w5) at  (-32:1.3cm) {$\bullet$};
 \node[vertex, label=
{[label distance=-7pt]110:{\tiny $2$}}] (w6) at  (-73:1.7cm) {$\bullet$};
 \node[circledvertex, label=
{[label distance=-1pt]180:{\tiny $1$}}] (w7) at  (-110:2cm) {$\bullet$};
 \draw[quiverarrow] (w1)--(w2);
 \draw[quiverarrow] (w2)--(w3);
 \draw[quiverarrow, dotted, thick] (w3)--(w4);
 \draw[quiverarrow] (w4)--(w5);
 \draw[quiverarrow] (w5)--(w6);
 \draw[quiverarrow, shorten <=2pt, shorten >=1pt] (w7)--(w6);
 \end{scope}
 \begin{scope}[xshift=5cm]
 \node[circledvertex, label=
{[label distance=-1pt]90:{\tiny $1$}}] (w7) at  (0,0) {$\bullet$};
 \node[vertex, label=
{[label distance=-5pt]90:{\tiny $2$}}] (w6) at  (1.5,0) {$\bullet$};
 \node[vertex, label=
{[label distance=-5pt]90:{\tiny $3$}}] (w5) at  (2.5,0) {$\bullet$};
 \node[vertex, label=
{[label distance=-5pt]90:{\tiny $4$}}] (w4) at  (3.5,0) {$\bullet$};
 \node[vertex, label=
{[label distance=-5pt]90:{\tiny $n-2$}}] (w3) at  (5,0) {$\bullet$};
 \node[vertex, label=
{[label distance=-5pt]90:{\tiny $n-1$}}] (w2) at  (6,0) {$\bullet$};
 \node[vertex, label=
{[label distance=-5pt]90:{\tiny $n$}}] (w1) at  (7,0) {$\bullet$};
\draw[quiverarrow] (w1)--(w2);
 \draw[quiverarrow] (w2)--(w3);
 \draw[quiverarrow, dotted, thick] (w3)--(w4);
 \draw[quiverarrow] (w4)--(w5);
 \draw[quiverarrow] (w5)--(w6);
 \draw[quiverarrow, shorten <=2pt, shorten >=1pt] (w7)--(w6);
 \end{scope}
 \end{tikzpicture}}
 \caption{A triangulation $T_0$ of a punctured disk with $n+1$ points on its boundary, together with the corresponding quiver $Q_{T_0}$; see Remark~\ref{rem:initial_triangulation_Bn}}
\label{fig:presentation_Bn}
\end{figure}
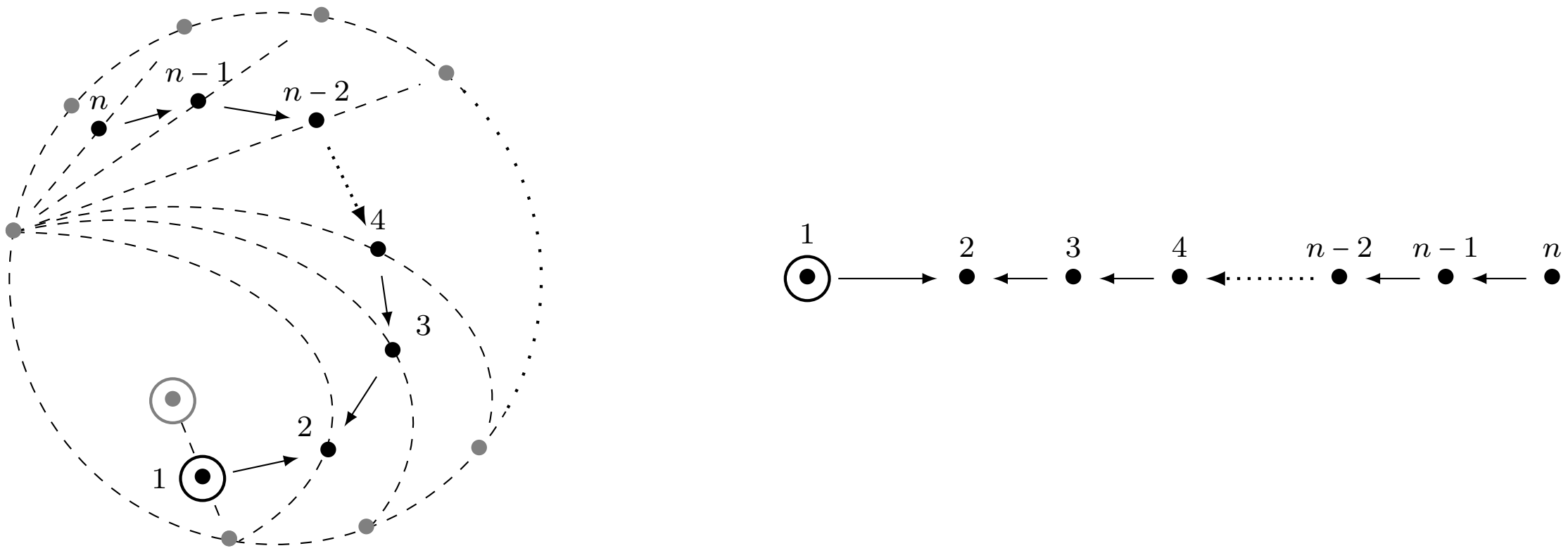

\begin{remark}\label{rem:initial_triangulation_Bn}
In Figure~\ref{fig:presentation_Bn}, we give a triangulation $T_0$ of a disk with $n+1$ marked points on its boundary, together with the corresponding quiver $Q_{T_0}$, following the rules in Definition~\ref{defn_quiver_QT}. This quiver is drawn separately on the right.
The associated group $G_Q$ with generators and relations as in  Definition~\ref{defn_GQ_ass_group} is exactly the classical (Artin) presentation of the group $\mathcal{A}(B_n)\cong B(d,1,n)$ for $d\geq 2$; see ~\cite[Table 5]{BMR98} and~\cite{allcock02}.
    
Note that in the above references the notation is slightly different. Graphs are unoriented and instead of marking a vertex, there is a double edge between vertices $1$ and $2$. That is, with the standard notation $s:=s_1$, $t_i:=s_i$ for $2\leq i\leq n$, the Artin presentation is pictured as the graph
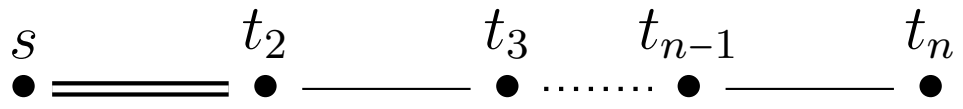
\begin{align*}
\begin{tikzpicture}[scale=0.8,
    vertex/.style={black},
  db/.style={thick, double, double distance=1.3pt, shorten <=-6pt}
  ]
\node[vertex, label=
{[label distance=-5pt]90:{$s$}}] (w8) at  (-0.5,0) {$\bullet$};
 \node[vertex, label=
{[label distance=-5pt]90:{$t_2$}}] (w6) at  (1.5,0) {$\bullet$};
 \node[vertex, label=
{[label distance=-5pt]90:{$t_3$}}] (w5) at  (3.5,0) {$\bullet$};
 \node[vertex, label=
{[label distance=-5pt]90:{$t_{n-1}$}}] (w4) at  (5,0) {$\bullet$};
 \node[vertex, label=
{[label distance=-5pt]90:{$t_n$}}] (w3) at  (7,0) {$\bullet$};
 \draw[dotted, thick] (w5)--(w4);
 \draw (w4)--(w3);
 \draw (w5)--(w6);
 \draw[db] (0,0)--(w6);
       \end{tikzpicture}
\end{align*}
with relations $st_2st_2=t_2st_2s$, $st_i=t_is$ for $3\leq i\leq n$, $t_it_{i+1}t_i=t_{i+1}t_it_{i+1}$ for $2\leq i\leq n-1$ and $t_it_j=t_jt_i$ if $\mid i-j\mid >1$ for $2\leq i,j\leq n$.
    
\end{remark}

\subsection{Mutation of quivers and triangulations.}
Given a triangulation $T$ of the disk $(X,M)$, we now see that there is a unique triangulation which coincides with $T$ except for an arc, i.e. the flip of $T$ at the given arc.
We give a way of mutating the quivers constructed as in the previous section that agrees with flipping the triangulation.

\begin{defn}
    A \textit{flip} of a triangulation $T$ at an arc $\gamma\in T$ is a new triangulation $T'$, where $\gamma$ is replaced by a different arc $\gamma'$ and the remaining arcs coincide with the remaining arcs of $T$.
\end{defn}

\begin{figure}
\begin{tikzpicture}[scale=1.2,
  quiverarrow/.style={black,-latex,shorten <=-4pt, shorten >=-4pt},
  mutationarc/.style={dashed, red, very thick, shorten <=-4pt, shorten >=-4pt},
  mutationarccone/.style={dashed, red, very thick, shorten >=-4pt},
  arc/.style={dashed, black, shorten <=-4pt, shorten >=-4pt},
  arccone/.style={dashed, black, shorten >=-4pt},
  line/.style={black, thick, shorten <=-8pt, shorten >=-8pt},
  point/.style={gray},
  vertex/.style={black},
  conepoint/.style={gray, circle, draw=gray!100, fill=white!100, thick, inner sep=1.5pt},
  db/.style={thick, double, double distance=1.3pt, shorten <=-6pt}
  ]
   \begin{scope}
   \node[point] (p1) at (0,0) {$\bullet$};
   \node[point] (p2) at (1.5,0) {$\bullet$};
   \node[point] (p3) at (0,1.5) {$\bullet$};
   \node[point] (p4) at (1.5,1.5) {$\bullet$};
  \draw[arccone] (p1)--(p2);
  \draw[arccone] (p1)--(p3);
  \draw[arccone] (p2)--(p4);
  \draw[arccone] (p3)--(p4);
  \draw[mutationarccone] (p1)--(p4);
  \draw[gray] (0,0) node{$\bullet$};
  \draw[gray] (1.5,0) node{$\bullet$};
  \draw[gray] (0,1.5) node{$\bullet$};
  \draw[gray] (1.5,1.5) node{$\bullet$};
\draw [<->] (1.7,0.75) to (2.2,0.75);
 \end{scope}
  \begin{scope}[xshift=2.5cm]
 \node[point] (p1) at (0,0) {$\bullet$};
   \node[point] (p2) at (1.5,0) {$\bullet$};
   \node[point] (p3) at (0,1.5) {$\bullet$};
   \node[point] (p4) at (1.5,1.5) {$\bullet$};
  \draw[arccone] (p1)--(p2);
  \draw[arccone] (p1)--(p3);
  \draw[arccone] (p2)--(p4);
  \draw[arccone] (p3)--(p4);
  \draw[mutationarccone] (p2)--(p3);
  \draw[gray] (0,0) node{$\bullet$};
  \draw[gray] (1.5,0) node{$\bullet$};
  \draw[gray] (0,1.5) node{$\bullet$};
  \draw[gray] (1.5,1.5) node{$\bullet$};
 \end{scope}
\begin{scope}[xshift=5.5cm]
  \node[point] (p0) at (0,0) {$\bullet$};
  \node[conepoint] (p1) at (0,0.7) {$\bullet$};
  \node[point] (p2) at (0,1.4) {$\bullet$};
 \draw[mutationarccone] (p0) -- (p1);
   \draw[arc,shorten <=-2pt, shorten >=-2pt] (p0) .. controls +(0:1) and +(360:1) .. (p2);
  \draw[arc, shorten <=-2pt, shorten >=-2pt] (p0) .. controls +(180:1) and +(180:1) .. (p2);
  \node[conepoint] at (0,0.7) {$\bullet$};
  \draw [<->] (1,0.75) to (1.5,0.75);
\end{scope}
\begin{scope}[xshift=8cm]
  \node[point] (p0) at (0,0) {$\bullet$};
  \node[conepoint] (p1) at (0,0.7) {$\bullet$};
  \node[point] (p2) at (0,1.4) {$\bullet$};
 \draw[mutationarccone] (p1) -- (p2);
   \draw[arc,shorten <=-2pt, shorten >=-2pt] (p0) .. controls +(0:1) and +(360:1) .. (p2);
  \draw[arc, shorten <=-2pt, shorten >=-2pt] (p0) .. controls +(180:1) and +(180:1) .. (p2);
\end{scope}
\begin{scope}[xshift=9.5cm]
   \node[point] (p1) at (0,0) {$\bullet$};
   \node[point] (p2) at (1.5,0) {$\bullet$};
   \node[point] (p3) at (0.75,1.5) {$\bullet$};
   \node[conepoint] (p4) at (0.73,0.5) {$\bullet$};
  \draw[arccone] (p1)--(p2);
  \draw[arccone] (p1)--(p3);
  \draw[arccone] (p2)--(p3);
  \draw[arccone] (p1) -- (p4);
   \draw[mutationarccone] (1.45,0.1) arc
	[start angle=35,
		end angle=145,
		x radius=0.85cm,
		y radius =1.5cm
	] ;
    \node[conepoint] at (0.73,0.5) {$\bullet$};
  \draw[gray] (0,0) node{$\bullet$};
  \draw[gray] (1.5,0) node{$\bullet$};
  \draw[gray] (0.75,1.5) node{$\bullet$};
\draw [<->] (1.5,0.75) to (2,0.75);
 \end{scope}
  \begin{scope}[xshift=11.5cm]
   \node[point] (p1) at (0,0) {$\bullet$};
   \node[point] (p2) at (1.5,0) {$\bullet$};
   \node[point] (p3) at (0.75,1.5) {$\bullet$};
   \node[conepoint] (p4) at (0.73,0.5) {$\bullet$};
  \draw[arccone] (p1)--(p2);
  \draw[arccone] (p1)--(p3);
  \draw[arccone] (p2)--(p3);
  \draw[arccone] (p1) -- (p4);
   \draw[mutationarccone] (p1) arc
	[start angle=-90,
		end angle=-28,
		x radius=1.1cm,
		y radius =0.75cm
	] ;
    \draw[mutationarccone] (p3)--(0.98, 0.57) ;
    \node[conepoint] at (0.73,0.5) {$\bullet$};
  \draw[gray] (0,0) node{$\bullet$};
  \draw[gray] (1.5,0) node{$\bullet$};
  \draw[gray] (0.75,1.5) node{$\bullet$};
 \end{scope}
  \end{tikzpicture}
  \caption{Flip of an arc: type $A$ situation on the left, flip of the arc at the conepoint in the middle, and flip of an arc near the conepoint on the right. }
    \label{fig:fig_flips}
  \end{figure}
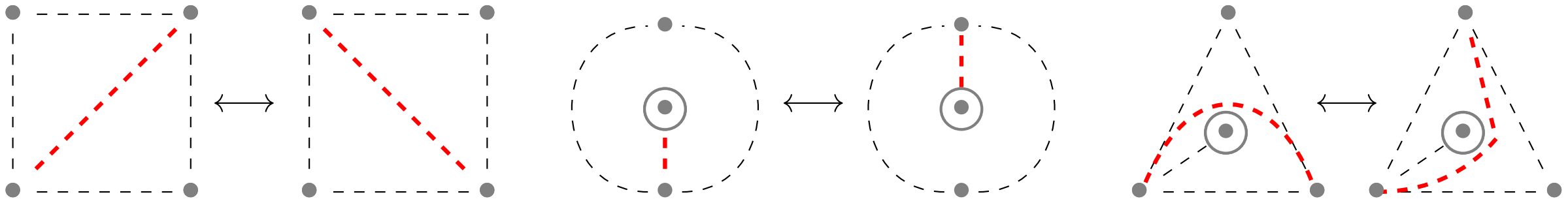

\begin{remark}\label{rem:generalised_flips}
    Note that every arc can be flipped in a unique way and there are three kind of flips, see Figure~\ref{fig:fig_flips} for the possible local behaviours.
    Moreover, interpreting the cone point in $X$ as a hole, as in Remark~\ref{rem:holeFST}, it is easy to see that our flips coincide with the generalised flips defined in~\cite[Section~9.4]{FST08}.
\end{remark}

\begin{defn}
    Let $\mathbf{E}^{\circ}(X,M)$ denote the graph with vertices corresponding to triangulations of $(X,M)$ and edges to flips.
\end{defn}

The following is obtained by combining Remark~\ref{rem:generalised_flips} and~\cite[Proposition~9.9]{FST08}.

\begin{lemma}\label{lemma_connected_mutgraph}
    The graph $\mathbf{E}^{\circ}(X,M)$ is connected. In particular, any two triangulations of $(X,M)$ are connected by a finite sequence of flips.
\end{lemma}

We now define the mutation of a quiver at a given vertex.
\begin{defn}\label{defn_mutation_quiver}
    Let $Q$ be a quiver as in Definition~\ref{defn_quiver_QT} and $k$ be a vertex in $Q$. We define \textit{the mutation of $Q$ at $k$}, denoted by $\mu_k(Q)$, as the following quiver on the same vertex set.
    \begin{enumerate}
        \item For each path of the form $i\to k \to j$ in $Q$, add an arrow $i\to j$.
        \item Reverse the orientation of all arrows at $k$.
        \item Delete $2$-cycles.
        \item If $k=\begin{tikzpicture}[scale=1.5,
  circledvertex/.style={circle, draw=black!100, fill=white!100, thick, inner sep=1.5pt}]
  \node[circledvertex] (p1) at (0,0) {$\bullet$};
  \end{tikzpicture}$ and $i\to k \to j$ in $Q$, add an arrow $i\to j$.
    \end{enumerate}
\end{defn}
Note that in the above, the fourth step is there to re-insert an arrow previously deleted in the third step. 

\begin{remark}
    Re-interpret arrows starting or ending at the marked vertex $\begin{tikzpicture}[scale=1.5,
  circledvertex/.style={circle, draw=black!100, fill=white!100, thick, inner sep=1.5pt}]
  \node[circledvertex] (p1) at (0,0) {$\bullet$};
  \end{tikzpicture}$ as arrows of weight $2$. Then it is easy to see that the mutation described in Definition~\ref{defn_mutation_quiver} coincides with Fomin-Zelevinsky mutation; see~\cite[Lemma~8.5]{FZ}.
\end{remark}

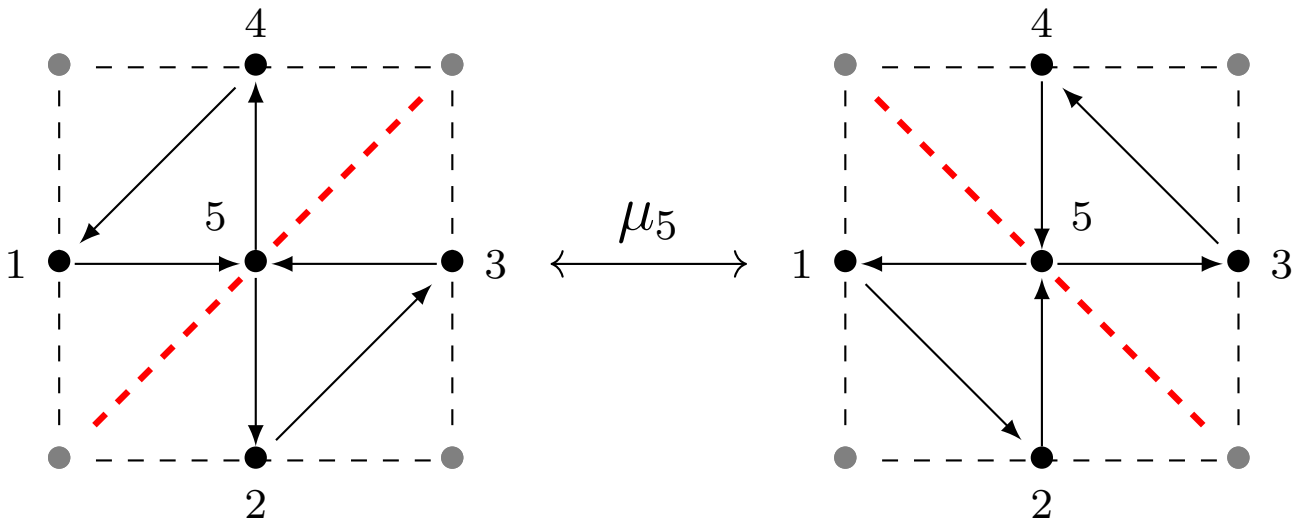
\begin{figure}
\begin{tikzpicture}[scale=1.3,
  quiverarrow/.style={black,-latex,shorten <=-4pt, shorten >=-4pt},
  mutationarc/.style={dashed, red, very thick, shorten <=-4pt, shorten >=-4pt},
  mutationarccone/.style={dashed, red, very thick, shorten >=-4pt},
  arc/.style={dashed, black, shorten <=-4pt, shorten >=-4pt},
  arccone/.style={dashed, black, shorten >=-4pt},
  point/.style={gray},
  vertex/.style={black},
  conepoint/.style={gray, circle, draw=gray!100, fill=white!100, thick, inner sep=1.5pt},
  db/.style={thick, double, double distance=1.3pt, shorten <=-6pt}
  ]
   \begin{scope}
   \node[point] (p1) at (0,0) {$\bullet$};
   \node[point] (p2) at (2,0) {$\bullet$};
   \node[point] (p3) at (0,2) {$\bullet$};
   \node[point] (p4) at (2,2) {$\bullet$};
  \draw[arccone] (p1)--(p2);
  \draw[arccone] (p1)--(p3);
  \draw[arccone] (p2)--(p4);
  \draw[arccone] (p3)--(p4);
  \draw[mutationarccone] (p1)--(p4);
  \draw[gray] (0,0) node{$\bullet$};
  \draw[gray] (2,0) node{$\bullet$};
  \draw[gray] (0,2) node{$\bullet$};
  \draw[gray] (2,2) node{$\bullet$};
  \node[vertex, label=
{[label distance=-5pt]180:{\tiny $1$}}] (v1) at (0,1) {$\bullet$};
\node[vertex, label=
{[label distance=-5pt]-90:{\tiny $2$}}] (v2) at (1,0) {$\bullet$};
\node[vertex, label=
{[label distance=-5pt]0:{\tiny $3$}}] (v3) at (2,1) {$\bullet$};
\node[vertex, label=
{[label distance=-5pt]90:{\tiny $4$}}] (v4) at (1,2) {$\bullet$};
\node[vertex, label=
{[label distance=-5pt]120:{\tiny $5$}}] (v5) at (1,1) {$\bullet$};
  \draw[quiverarrow] (v1)--(v5);
  \draw[quiverarrow] (v5)--(v4);
  \draw[quiverarrow] (v4)--(v1);
  \draw[quiverarrow] (v3)--(v5);
  \draw[quiverarrow] (v5)--(v2);
  \draw[quiverarrow] (v2)--(v3);
\draw [<->] (2.5,1) to node[above] {$\mu_5$} (3.5,1);
 \end{scope}
  \begin{scope}[xshift=4cm]
  \node[point] (p1) at (0,0) {$\bullet$};
   \node[point] (p2) at (2,0) {$\bullet$};
   \node[point] (p3) at (0,2) {$\bullet$};
   \node[point] (p4) at (2,2) {$\bullet$};
  \draw[arccone] (p1)--(p2);
  \draw[arccone] (p1)--(p3);
  \draw[arccone] (p2)--(p4);
  \draw[arccone] (p3)--(p4);
  \draw[mutationarccone] (p2)--(p3);
  \draw[gray] (0,0) node{$\bullet$};
  \draw[gray] (2,0) node{$\bullet$};
  \draw[gray] (0,2) node{$\bullet$};
  \draw[gray] (2,2) node{$\bullet$};
  \node[vertex, label=
{[label distance=-5pt]180:{\tiny $1$}}] (v1) at (0,1) {$\bullet$};
\node[vertex, label=
{[label distance=-5pt]-90:{\tiny $2$}}] (v2) at (1,0) {$\bullet$};
\node[vertex, label=
{[label distance=-5pt]0:{\tiny $3$}}] (v3) at (2,1) {$\bullet$};
\node[vertex, label=
{[label distance=-5pt]90:{\tiny $4$}}] (v4) at (1,2) {$\bullet$};
\node[vertex, label=
{[label distance=-5pt]60:{\tiny $5$}}] (v5) at (1,1) {$\bullet$};
  \draw[quiverarrow] (v5)--(v1);
  \draw[quiverarrow] (v4)--(v5);
  \draw[quiverarrow] (v1)--(v2);
  \draw[quiverarrow] (v5)--(v3);
  \draw[quiverarrow] (v2)--(v5);
  \draw[quiverarrow] (v3)--(v4);
 \end{scope}
  \end{tikzpicture}
  \caption{A mutation far from the puncture (type $A$ case).}
    \label{fig:typeAmutation}
  \end{figure}

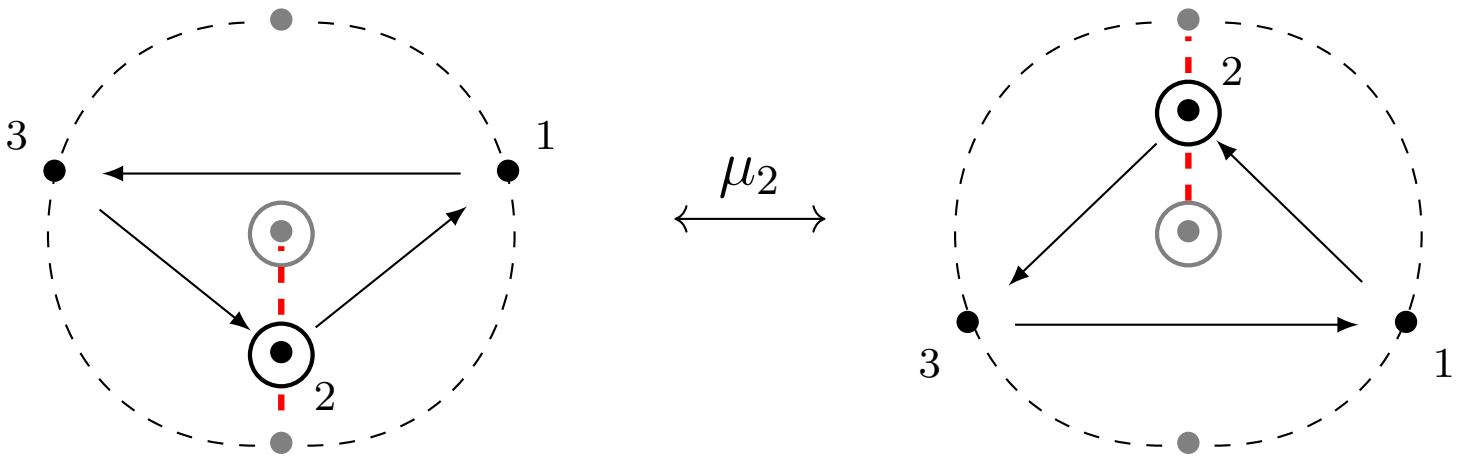
\begin{figure}
\begin{tikzpicture}[scale=2,
  quiverarrow/.style={black,-latex,shorten <=-4pt, shorten >=-4pt},
  mutationarc/.style={dashed, red, very thick, shorten <=-4pt, shorten >=-4pt},
  mutationarccone/.style={dashed, red, very thick, shorten >=-4pt},
  arc/.style={dashed, black, shorten <=-4pt, shorten >=-4pt},
  arccone/.style={dashed, black, shorten >=-4pt},
  line/.style={black, thick, shorten <=-8pt, shorten >=-8pt},
  point/.style={gray},
  vertex/.style={black},
  conepoint/.style={gray, circle, draw=gray!100, fill=white!100, thick, inner sep=1.5pt},
  db/.style={thick, double, double distance=1.3pt, shorten <=-6pt},
  circledvertex/.style={circle, draw=black!100, fill=white!100, thick, inner sep=1.5pt}
  ]
    \begin{scope}
  \node[point] (p0) at (0,0) {$\bullet$};
  \node[conepoint] (p1) at (0,0.7) {$\bullet$};
  \node[point] (p2) at (0,1.4) {$\bullet$};
 \draw[mutationarccone] (p0) -- (p1);
   \draw[arc,shorten <=-2pt, shorten >=-2pt] (p0) .. controls +(0:1) and +(360:1) .. (p2);
  \draw[arc, shorten <=-2pt, shorten >=-2pt] (p0) .. controls +(180:1) and +(180:1) .. (p2);
  \node[vertex, label=
{[label distance=-7pt]150:{\tiny $3$}}] (v0) at (-0.75,0.9) {$\bullet$};
  \node[vertex, label=
{[label distance=-7pt]30:{\tiny $1$}}] (v1) at (0.75,0.9) {$\bullet$};
  \node[circledvertex, label=
{[label distance=-4pt]-30:{\tiny $2$}}] (v2) at (0,0.3) {$\bullet$};
  \draw[quiverarrow, shorten <=2pt, shorten >=1pt](v0) -- (v2);
  \draw[quiverarrow, shorten <=2pt, shorten >=1pt](v2) -- (v1);
  \draw[quiverarrow, shorten <=2pt, shorten >=2pt](v1) -- (v0);
  \draw [<->] (1.3,0.75) to node[above] {$\mu_2$} (1.8,0.75);
\end{scope}
\begin{scope}[xshift=3cm]
  \node[point] (p0) at (0,0) {$\bullet$};
  \node[conepoint] (p1) at (0,0.7) {$\bullet$};
  \node[point] (p2) at (0,1.4) {$\bullet$};
 \draw[mutationarccone] (p1) -- (p2);
   \draw[arc,shorten <=-2pt, shorten >=-2pt] (p0) .. controls +(0:1) and +(360:1) .. (p2);
  \draw[arc, shorten <=-2pt, shorten >=-2pt] (p0) .. controls +(180:1) and +(180:1) .. (p2);
    \node[vertex, label=
{[label distance=-7pt]-150:{\tiny $3$}}] (v0) at (-0.73,0.4) {$\bullet$};
  \node[vertex, label=
{[label distance=-7pt]-30:{\tiny $1$}}] (v1) at (0.72,0.4) {$\bullet$};
  \node[circledvertex, label=
{[label distance=-4pt]30:{\tiny $2$}}] (v2) at (0,1.1) {$\bullet$};
  \draw[quiverarrow, shorten <=2pt, shorten >=1pt](v2) -- (v0);
  \draw[quiverarrow, shorten <=2pt, shorten >=1pt](v1) -- (v2);
  \draw[quiverarrow, shorten <=2pt, shorten >=2pt](v0) -- (v1);
\end{scope}
\end{tikzpicture}
    \caption{A mutation of the arc at the puncture.}
    \label{fig:mutation_at_puncture}
\end{figure}

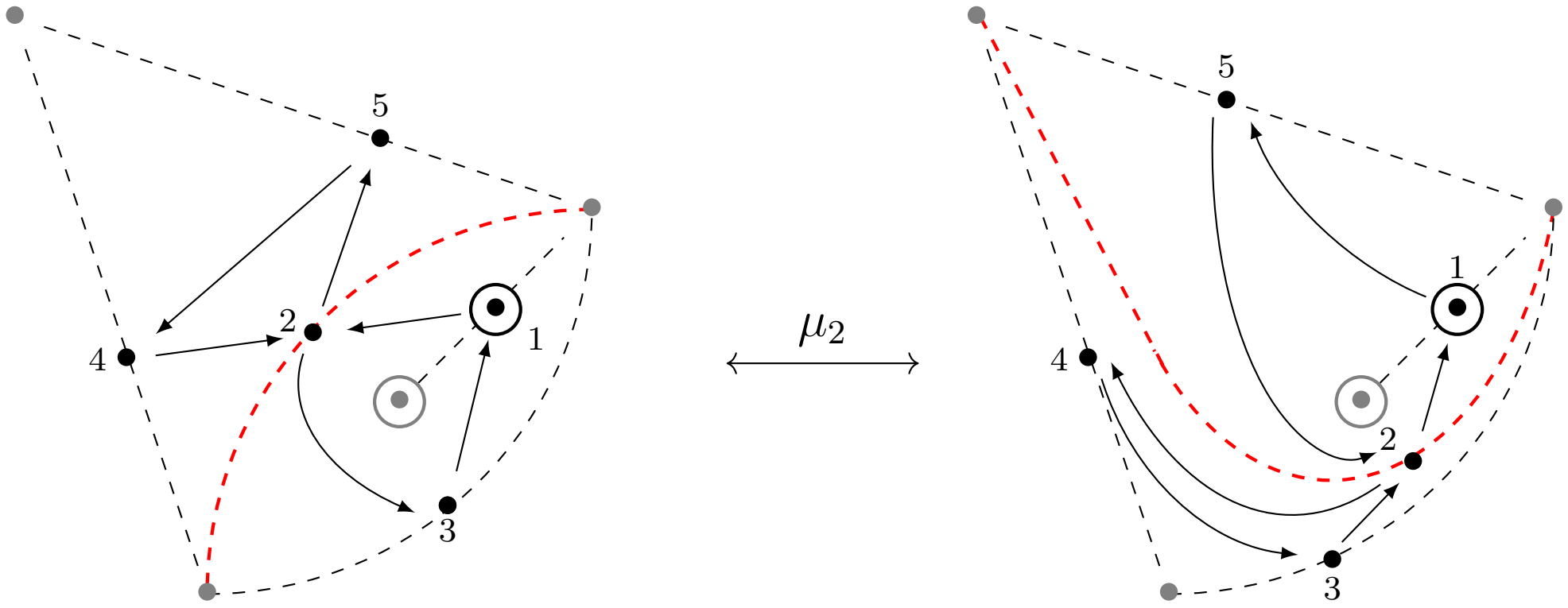
\begin{figure}[ht]\scalebox{1}{
    \centering
 \begin{tikzpicture}[scale=1.6,
  quiverarrow/.style={black, -latex},
  mutationarc/.style={dashed, red, very thick},
  arc/.style={dashed, black},
  point/.style={gray},
  vertex/.style={black},
  conepoint/.style={gray, circle, draw=gray!100, fill=white!100, thick, inner sep=1.5pt},
  db/.style={thick, double, double distance=1.3pt, shorten <=-6pt},
  circledvertex/.style={circle, draw=black!100, fill=white!100, thick, inner sep=1.5pt}
  ]
 \begin{scope}
 \draw[dashed, red, thick] (2,2) arc
	[start angle=90,
		end angle=180,
		x radius=2cm,
		y radius =2cm
	] ;
    \draw[dashed] (0,0) arc
	[start angle=-90,
		end angle=0,
		x radius=2cm,
		y radius =2cm
	] ;

  \node[point] (p0) at (0,0) {$\bullet$};
  \node[point] (p1) at (-1,3) {$\bullet$};
  \node[point] (p2) at (2,2) {$\bullet$};
   \node[conepoint] (p3) at (1,1) {$\bullet$};
  \draw[arc] (p0)--(p1);
  \draw[arc] (p1)--(p2);
  \draw[arc] (p3)--(p2);
  
  \node[vertex, label=
{[label distance=-20pt]0:{\tiny $4$}}] (v5) at (-0.42,1.22) {$\bullet$};
\node[vertex, label=
{[label distance=-5pt]90:{\tiny $5$}}] (v3) at (0.9,2.36) {$\bullet$};
\node[vertex, label=
{[label distance=-10pt]95:{\tiny $2$}}] (v4) at (0.55,1.35) {$\bullet$};
\node[vertex, label=
{[label distance=-8pt]-90:{\tiny $3$}}] (v1) at (1.25,0.45) {$\bullet$};
\node[circledvertex, label=
{[label distance=-3pt]-5:{\tiny $1$}}] (v2) at (1.5,1.48) {$\bullet$};
  \draw[quiverarrow] (v3)--(v5);
  \draw[quiverarrow] (v4)--(v3);
  \draw[quiverarrow] (v5)--(v4);
  \draw[quiverarrow, shorten <=2pt, shorten >=1pt] (v2)--(v4);
  \draw[quiverarrow, shorten <=2pt, shorten >=1pt] (v1)--(v2);
  \draw[quiverarrow] (0.5,1.25) arc
	[start angle=170,
		end angle=230,
		x radius=1.7cm,
		y radius =0.88cm
	] ;
 \node[vertex] at (v1) {$\bullet$};
\draw [<->] (2.7,1.2) to node[above] {$\mu_2$} (3.7,1.2);
 \end{scope}
  \begin{scope}[xshift=5cm]
  \draw[dashed,red,thick](-0.98,3)--(-0.01,1.15);
  \draw[dashed, red, thick] (2,2) arc
	[start angle=-15,
		end angle=-140,
		x radius=1.2cm,
		y radius =1.9cm
	] ;
     \draw[dashed] (0,0) arc
	[start angle=-90,
		end angle=0,
		x radius=2cm,
		y radius =2cm
	] ;

  \node[point] (p0) at (0,0) {$\bullet$};
  \node[point] (p1) at (-1,3) {$\bullet$};
  \node[point] (p2) at (2,2) {$\bullet$};
   \node[conepoint] (p3) at (1,1) {$\bullet$};
  \draw[arc] (p0)--(p1);
  \draw[arc] (p1)--(p2);
  \draw[arc] (p3)--(p2);
  
  \node[vertex, label=
{[label distance=-20pt]0:{\tiny $4$}}] (v5) at (-0.42,1.22) {$\bullet$};
\node[vertex, label=
{[label distance=-5pt]90:{\tiny $5$}}] (v3) at (0.3,2.56) {$\bullet$};
\node[vertex, label=
{[label distance=-8pt]110:{\tiny $2$}}] (v4) at (1.27,0.68) {$\bullet$};
\node[vertex, label=
{[label distance=-7pt]-90:{\tiny $3$}}] (v1) at (0.85,0.17) {$\bullet$};
\node[circledvertex, label=
{[label distance=-3pt]90:{\tiny $1$}}] (v2) at (1.5,1.48) {$\bullet$};
  \draw[quiverarrow, shorten <=1pt, shorten >=2pt] (v4)--(v2);
  \draw[quiverarrow] (0.9,0.27)--(1.2,0.58);
   \draw[quiverarrow, shorten <=8pt, shorten >=1pt] (v2) arc
	[start angle=-120,
		end angle=-166,
		x radius=2.3cm,
		y radius =1.6cm
	] ;
 \draw[quiverarrow] (-0.35,1.12) arc
	[start angle=200,
		end angle=265,
		x radius=1.2cm,
		y radius =1.4cm
	] ;
 \draw[quiverarrow] (0.23,2.48) arc
	[start angle=174,
		end angle=280,
		x radius=0.73cm,
		y radius =1.6cm
	] ;
 \draw[quiverarrow] (1.1,0.57) arc
	[start angle=-70,
		end angle=-136,
		x radius=1.32cm,
		y radius =2.6cm
	] ;
 \end{scope}
 \end{tikzpicture}}
\caption{A mutation near the cone point.}
\label{fig:mutation_nearcone}
\end{figure}

\begin{lemma}
\label{lemma_flip_mutation}
Let $T$ and $T'$ be triangulations of $(X,M)$ such that $T'$ is obtained from $T$ by flipping the arc $\alpha$. Let $Q_T$ and $Q_{T'}$ be the corresponding quivers as in Definition~\ref{defn_quiver_QT}. Then 
\begin{itemize}
\item[(a)] The flip of $\alpha$ is given locally by one of the mutations in Figures~\ref{fig:typeAmutation}, \ref{fig:mutation_at_puncture} or~\ref{fig:mutation_nearcone} (from left to right or right to left), where some of the external arcs may be boundary arcs, in which case the vertex and adjacent arrows are omitted.
\item[(b)] The quiver $Q_{T'}$ can be obtained from the quiver $Q_T$ by applying the mutation rule in Definition~\ref{defn_mutation_quiver}.
\end{itemize}
\end{lemma}

\begin{proof}
    Part (a) follows from the fact that the triangulations (and their associated quivers) can be built by gluing puzzle pieces of the forms shown in Figure~\ref{fig:puzzlepieces} by matching their boundary arcs (respecting the orientation).
    Part (b) follows from part (a), computing the quiver in each case before and after mutation.
\end{proof}

\subsection{Mutation of groups}
\label{sec:mutationofgroupsBd1n}
In this section we will show that the group associated in Definition~\ref{defn_GQ_ass_group} to a quiver as in Definition~\ref{defn_quiver_QT} is invariant under the mutation introduced in Definition~\ref{defn_mutation_quiver}.

\begin{theorem}
\label{thm:mutation_invariance}
    Let $Q$ be a quiver as in Definition~\ref{defn_quiver_QT}, $G_Q$ its associated group as in Definition~\ref{defn_GQ_ass_group} with generators $s_i$, and $k$ a vertex of $Q$. Let $\mu_k(Q)$ be the mutation of $Q$ at $k$ as in Definition~\ref{defn_mutation_quiver}, and let $t_i$ be the generators of $G_{\mu_k(Q)}$. Then there is a group isomorphism $\varphi^Q_k:G_{Q}\cong G_{\mu_k(Q)}$ given by
$\varphi^Q_k(s_i)=t_kt_it_k^{-1}$
if 
$i\rightarrow k$ in $Q$; and $\varphi(s_i)=t_i$ otherwise.
\end{theorem}

We have already seen that the triangulation from Figure~\ref{fig:presentation_Bn} satisfies $G_Q\cong \mathcal{A}(B_n)\cong B(d,1,n)$ for $d\geq 2$, so this will allow us to conclude that every triangulation gives a presentation of the group $\mathcal{A}(B_n)$.

\begin{lemma}
\label{lemma_mutation_at_puncture}
Let $Q$ be the quiver on the left of Figure~\ref{fig:mutation_at_puncture} and let $Q'$ be the quiver on the right.
Let $G_Q$ be the group defined in Definition~\ref{defn_GQ_ass_group}, with generators $s_i$, and let $G_{Q'}$ be the group defined in Definition~\ref{defn_GQ_ass_group}, with generators $t_i$.
Then there is a group homomorphism
$
\varphi^Q_2: G_Q\to G_{Q'}
$
given by 
\begin{align*}
\varphi^Q_2(s_1)=S_1=t_1, \varphi^Q_2(s_2)=S_2=t_2 \text{ and } \varphi^Q_2(s_3)=S_3=t_2t_3t_2^{-1}.
\end{align*}
\end{lemma} 

\begin{proof}
    We need to check that the defining relations of $G_Q$ hold for the elements $S_i$. It is clear that $t_1t_2t_1t_2=t_2t_1t_2t_1$ implies $S_1S_2S_1S_2=S_2S_1S_2S_1$.
    Using the relation $t_2t_3 t_2t_3=t_3 t_2t_3t_2$ in $G_{Q'}$, we have that
    \begin{align*}
        S_3S_2S_3S_2
        =t_2t_3t_2^{-1} t_2 t_2t_3t_2^{-1} t_2
        =t_2t_3 t_2t_3
        =t_3 t_2t_3t_2
        =S_2^{-1}S_3S_2 S_2S_2^{-1}S_3S_2 S_2
        =S_2^{-1}S_3S_2 S_3S_2 S_2.
    \end{align*}
    Multiplying both sides by $S_2$ on the left and $S_2^{-1}$ on the right, we obtain $ S_3S_2S_3S_2=  S_2S_3S_2S_3$.

    We have that
    \begin{align*}
        S_3S_2S_1S_3
        &=t_2t_3t_2^{-1} t_2t_1 t_2t_3t_2^{-1}
        =t_2\underline{t_3t_1 t_2t_3}t_2^{-1}
        =\underline{t_2 t_1t_2} t_3t_1 t_2^{-1}
        =t_1t_2t_1t_2\underline{t_1^{-1}t_3t_1} t_2^{-1}\\
        &=t_1t_2\underline{t_1t_2t_3t_1}t_3^{-1} t_2^{-1}
        =t_1t_2t_3t_1t_2t_3t_3^{-1} t_2^{-1}
        =t_1t_2t_3t_2^{-1}t_2t_1
        =S_1S_3S_2S_1,
    \end{align*}
    where we used the cycle relation, the braid relation and the $4$-term relations between $t_1$ and $t_2$ in $G_{Q'}$. 
    Finally, we have that 
    \begin{align*}
        S_1S_3S_1&= \underline{t_1 t_2}t_3\underline{t_2^{-1} t_1}
        =t_2 t_1 t_2t_1 t_2^{-1}\underline{t_1^{-1}t_3t_1 t_2}t_1 t_2^{-1}t_1^{-1}t_2^{-1}
        =t_2 t_1 t_2\underline{t_1 \cancel{t_2^{-1}t_2}t_3t_1} t_3^{-1}t_1 t_2^{-1}t_1^{-1}t_2^{-1}\\
        &=t_2 \underline{t_1 t_2 t_3t_1}\cancel{t_3 t_3^{-1}}t_1 t_2^{-1}t_1^{-1}t_2^{-1}
        =t_2 t_3 \underline{t_1 t_2} t_3t_1 t_2^{-1}t_1^{-1}t_2^{-1}
        =t_2 t_3 t_2^{-1}t_1 t_2t_1t_2\underline{t_1^{-1} t_3t_1} t_2^{-1}t_1^{-1}t_2^{-1}\\
        &=t_2 t_3 t_2^{-1}t_1 t_2\underline{t_1t_2t_3t_1}t_3^{-1} t_2^{-1}t_1^{-1}t_2^{-1}
        =t_2 t_3 t_2^{-1}t_1 t_2t_3\cancel{t_1t_2t_3t_3^{-1} t_2^{-1}t_1^{-1}}t_2^{-1}
        =S_3S_1S_3,
    \end{align*}
    where we used the cycle relation, the braid relation and the $4$-term relations between $t_1$ and $t_2$ in $G_{Q'}$. Hence all the defining relations of $G_{Q}$ hold as required.
\end{proof}

\begin{remark}\label{rem_dual_mutation_at_puncture}
    Note that, up to rotation and relabeling the vertices, the pictures on the left and on the right of Figure~\ref{fig:mutation_at_puncture} are the same. Hence, Lemma~\ref{lemma_mutation_at_puncture} proves that there is also a group homomorphism $\varphi_2^{Q'}: G_{Q'}\to G_Q$, given by
    \begin{align*}
        \varphi_2^{Q'}(t_1)=T_1=s_2s_1s_2^{-1}, \varphi_2^{Q'}(t_2)=T_2=s_2 \text{ and } \varphi_2^{Q'}(t_3)=T_3=s_3.
    \end{align*}
\end{remark}

\begin{lemma}
\label{lemma_mutation_nearcone}
Let $Q$ be the quiver on the left of Figure~\ref{fig:mutation_nearcone} and let $Q'$ be the quiver on the right.
Let $G_Q$ be the group defined in Definition~\ref{defn_GQ_ass_group}, with generators $s_i$, and let $G_{Q'}$ be the group defined in Definition~\ref{defn_GQ_ass_group}, with generators $t_i$.
Then there is a group homomorphism $\varphi^Q_2: G_Q\to G_{Q'}$
given by 
\begin{align*}
 \varphi^Q_2(s_1)=S_1=t_2t_1t_2^{-1}, \,\, 
\varphi^Q_2(s_4)=S_4=t_2t_4t_2^{-1}\text{ and } \varphi^Q_2(s_i)=S_i=t_i \text{ for } i=2,3,5.
\end{align*}
\end{lemma} 

\begin{proof}
     We need to check that the defining relations of $G_Q$ hold for the elements $S_i$.
     
     The relations $S_2S_5S_2=S_5S_2S_5$, $S_2S_4S_2=S_4S_2S_4$, $S_5S_4S_5=S_4S_5S_4$  and $S_2S_5S_4S_2=S_5S_4S_2S_5=S_4S_2S_5S_4$ follow by \cite[Prop.~2.9]{GM} (see also \cite[Prop.3.13]{fedelemarsh}).
     Moreover, the relations $S_2S_3S_2=S_3S_2S_3$ and $S_3S_5=S_5S_3$ immediately follow from the corresponding braid and commutation relations in $G_{Q'}$. 

     Using the $4$-term relation between $t_1$ and $t_2$, we have that
     \begin{align*}
         S_1S_2S_1S_2=t_2t_1\cancel{t_2^{-1}t_2} t_2t_1\underline{t_2^{-1}t_2}
         =t_2\underline{t_1t_2t_1t_2}t_2^{-1}
         =t_2t_2t_1t_2t_1t_2^{-1}
         =t_2t_2t_1t_2^{-1}t_2t_2t_1t_2^{-1}
         =S_2S_1S_2S_1.
     \end{align*}

     Using the commutation relation between $t_1$ and $t_4$, we have that
     \begin{align*}
     S_4S_1=t_2\underline{t_4\cancel{t_2^{-1}t_2}t_1}t_2^{-1}
         =t_2t_1t_4t_2^{-1}
         =t_2t_1t_2^{-1}t_2t_4t_2^{-1}=S_1S_4.
     \end{align*}

     Using $t_5t_2t_1t_5=t_2t_1t_5t_2$ and the braid relation between $t_2$ and $t_5$, we have that
     \begin{align*}
         S_5S_1=\underline{t_5t_2t_1}t_2^{-1}
         =t_2t_1t_5\underline{t_2t_5^{-1}t_2^{-1}}
         =t_2t_1\cancel{t_5t_5^{-1}}t_2^{-1}t_5
         =S_1S_5.
     \end{align*}

    Using the cycle relation between $t_4, t_2, t_3$, and the braid relation between $t_2$ and $t_3$, we have that
    \begin{align*}
        S_3S_4=\underline{t_3t_2t_4}t_2^{-1}
        =t_2t_4t_3\underline{t_2t_3^{-1}t_2^{-1}}
        =t_2t_4\cancel{t_3t_3^{-1}}t_2^{-1}t_3
        =S_4S_3.
    \end{align*}

    Using the braid relation between $t_2$ and $t_3$, the commutation relation between $t_1$ and $t_3$ and the $4$-term relation between $t_1$ and $t_2$, we have that
    \begin{align*}
        S_1S_3S_1S_3&=t_2t_1\underline{t_2^{-1} t_3 t_2}t_1t_2^{-1}t_3
        =t_2\underline{t_1 t_3} t_2\underline{t_3^{-1}t_1}t_2^{-1}t_3
        =t_2t_3 t_1 t_2t_1\underline{t_3^{-1}t_2^{-1}t_3}
        =t_2t_3 \underline{t_1 t_2t_1t_2}t_3^{-1}t_2^{-1}\\
        &=\underline{t_2t_3 t_2}t_1 t_2t_1t_3^{-1}t_2^{-1}
        =t_3t_2\underline{t_3t_1} t_2\underline{t_1t_3^{-1}}t_2^{-1}
        =t_3t_2t_1\underline{t_3 t_2t_3^{-1}}t_1t_2^{-1}
        =t_3t_2t_1t_2^{-1}t_3 t_2t_1t_2^{-1}\\
        &=S_3S_1S_3S_1.
    \end{align*}

    Finally, using the braid relation between $t_2$ and $t_3$ and the commutation relation between $t_1$ and $t_3$, we have that
    \begin{align*}
        S_2S_3S_1S_2=
        \underline{t_2t_3t_2}t_1\cancel{t_2^{-1}t_2}
        =t_3t_2\underline{t_3t_1}
        =t_3t_2t_1t_3
        =t_3t_2t_1t_2^{-1}t_2t_3=
        S_3S_1S_2S_3.
    \end{align*}
    Hence all the defining relations of $G_{Q}$ hold as required.
\end{proof}

\begin{lemma}
    \label{lemma_mutation_nearcone_direction2}
Let $Q$ be the quiver on the right of Figure~\ref{fig:mutation_nearcone} and let $Q'$ be the quiver on the left.
Let $G_Q$ be the group defined in Definition~\ref{defn_GQ_ass_group}, with generators $s_i$, and let $G_{Q'}$ be the group defined in Definition~\ref{defn_GQ_ass_group}, with generators $t_i$.
Then there is a group homomorphism $\varphi^Q_2: G_Q\to G_{Q'}$
given by 
\begin{align*}
 \varphi^Q_2(s_3)=S_3=t_2t_3t_2^{-1}, \,\, 
\varphi^Q_2(s_5)=S_5=t_2t_5t_2^{-1}\text{ and } \varphi^Q_2(s_i)=S_i=t_i \text{ for } i=1,2,4.
\end{align*}
\end{lemma}

\begin{proof}
    We need to check that the defining relations of $G_Q$ hold for the elements $S_i$.

     The relations $S_2S_3S_2=S_3S_2S_3$, $S_2S_4S_2=S_4S_2S_4$, $S_4S_3S_4=S_3S_4S_3$ and $S_2S_4S_3S_2=S_4S_3S_2S_4=S_3S_2S_4S_3$ follow by \cite[Prop.~2.9]{GM} (see also \cite[Prop.3.13]{fedelemarsh}).
     Moreover, the relations $S_1S_4=S_4S_1$ and $S_1S_2S_1S_2=S_2S_1S_2S_1$ immediately follow from the corresponding relations in $G_{Q'}$. 

    Using the cycle relation between $t_1,t_2,t_3$ and the braid relation between $t_2$ and $t_3$, we have that
    \begin{align*}
        S_1S_3
        =\underline{t_1t_2t_3}t_2^{-1}
        =\underline{t_3^{-1}t_2t_3}t_1\cancel{t_2t_2^{-1}}
        =t_2t_3t_2^{-1}t_1
        =S_3S_1.
    \end{align*}

    Using the braid relation between $t_2$ and $t_5$
    \begin{align*}
        S_5S_2S_5
        =t_2\underline{t_5\cancel{t_2^{-1} t_2} t_2t_5}t_2^{-1}
        =t_2t_2t_5\underline{t_2t_2^{-1}}
        =t_2t_2t_5t_2^{-1}t_2
        =S_2S_5S_2.
    \end{align*}

    Using the commutation relation between $t_3$ and $t_5$, we have that
    \begin{align*}
        S_3S_5
        =t_2\underline{t_3\cancel{t_2^{-1} t_2}t_5}t_2^{-1}
        =t_2t_5t_3t_2^{-1}
        =t_2t_5t_2^{-1} t_2t_3t_2^{-1}
        =S_5S_3.
    \end{align*}

    Using the cycle relation between $t_4,t_2,t_5$ and the braid relation between $t_2$ and $t_4$, we have that
    \begin{align*}
        S_4S_5=\underline{t_4t_2 t_5}t_2^{-1}
        =t_2t_5t_4\underline{t_2t_4^{-1}t_2^{-1}}
        =t_2t_5\cancel{t_4t_4^{-1}}t_2^{-1}t_4
        =S_5S_4.
    \end{align*}

    Using the commutation relation between $t_1$ and $t_5$ and the braid relation between $t_2$ and $t_5$, we have that
    \begin{align*}
        S_5S_2S_1S_5
        =t_2\underline{t_5\cancel{t_2^{-1} t_2} t_1 }t_2t_5t_2^{-1}
        =t_2t_1 \underline{t_5t_2t_5} t_2^{-1}
        =t_2t_1 t_2t_5\underline{t_2 t_2^{-1}}
        =t_2t_1 t_2t_5t_2^{-1}t_2 
        =S_2S_1S_5S_2.
    \end{align*}

    Finally, using the braid relation between $t_2$ and $t_5$, the commutation relation between $t_1$ and $t_5$, the $4$-term relation between $t_1$ and $t_2$, we have that
    \begin{align*}
        S_5S_1S_5S_1 &
        =\underline{t_2t_5t_2^{-1}} t_1 t_2t_5t_2^{-1} t_1
        =t_5^{-1}t_2\underline{t_5 t_1} \underline{t_2t_5t_2^{-1}} t_1
        =t_5^{-1}t_2t_1 \cancel{t_5 t_5^{-1}}t_2\underline{t_5 t_1}
        =t_5^{-1}\underline{t_2t_1 t_2t_1} t_5\\
        &=\underline{t_5^{-1}t_1}t_2t_1 t_2 t_5
        =t_1\underline{t_5^{-1}t_2}t_1 t_2 t_5
        =t_1t_2t_5t_2^{-1}\underline{t_5^{-1}t_1} t_2 t_5
        =t_1t_2t_5t_2^{-1}t_1\underline{t_5^{-1} t_2 t_5}\\
        &=t_1t_2t_5t_2^{-1}t_1t_2 t_5t_2^{-1}
        =S_1S_5S_1S_5.
    \end{align*}
    Hence all the defining relations of $G_{Q}$ hold as required.
\end{proof}

\begin{proof}[Proof of Theorem~\ref{thm:mutation_invariance}]
    Let $T$ be a triangulation of $(X,M)$, and $Q_T$ the associated quiver as in Definition~\ref{defn_quiver_QT}. Let $G_{Q_T}$ be the associated group as in Definition~\ref{defn_GQ_ass_group}, with generators $s_i$.
    Let $\alpha$ be an arc in $T$ and $k$ the corresponding vertex of $Q$. Let $T'$ be the triangulation obtained by flipping $T$ at $\alpha$, so that $Q_{T'}=\mu_k(Q)$ is the mutation of $Q$ at $k$ as in Definition~\ref{defn_mutation_quiver}, by Lemma~\ref{lemma_flip_mutation}(b). By Lemma~\ref{lemma_flip_mutation}(a), the flip of $\alpha$ is given locally by one of the mutations in Figures~\ref{fig:typeAmutation},~\ref{fig:mutation_at_puncture}, \ref{fig:mutation_nearcone}.

    It follows from~\cite[Lemma~3.14]{fedelemarsh}, Lemma~\ref{lemma_mutation_at_puncture}, Remark~\ref{rem_dual_mutation_at_puncture} and Lemmas~\ref{lemma_mutation_nearcone} and~\ref{lemma_mutation_nearcone_direction2}, that there are group homomorphisms $\varphi_k^Q:G_Q\rightarrow G_{Q'}$ and $\varphi_k^{Q'}:G_{Q'}\rightarrow G_Q$.

    Arcs appearing on the boundary in each figure could be on the actual boundary of $X$. Each defining relation in $G_Q$ to be checked involves a certain collection of unmutated vertices, plus possibly the mutated vertex. 
    From the proofs of the above cited results, one can see that the proof that this relation holds uses relations involving only the same collection of vertices. If we consider the same situation where one of the vertices corresponds to an arc on the boundary, the corresponding relation does not appear and therefore does not need to be shown. Hence the corresponding results hold in the situation where some or all of the dashed diagonals on the boundary of the figure are on the boundary of the disk.
    
    Moreover, it is easy to check in each case that $\varphi^{Q'}_k\varphi^Q_k(s_i)=s_k^{-1}s_is_k$ for all $i$, so $\varphi^{Q'}_k\varphi^Q_k$ is an isomorphism. Similarly, the composition $\varphi^Q_k\varphi^{Q'}_k$ is also an isomorphism and hence so is $\varphi^Q_k$.
\end{proof}

    \begin{theorem}\label{thm:Bd1npresentation}
Let $T$ be any triangulation of $(X,M)$, and $Q_T$ the associated quiver. Then $G_{Q_T}$ is isomorphic to the braid group $B(d,1,n)\cong \mathcal{A}(B_n)$, and thus gives a presentation for $B(d,1,n)$.
\end{theorem}
\begin{proof}
There is a triangulation of $(X,M)$ for which the corresponding group $G_Q$ is the Artin presentation of $B(d,1,n)$, see Remark~\ref{rem:initial_triangulation_Bn} and Figure~\ref{fig:presentation_Bn}.
The result follows from combining this with Theorem~\ref{thm:mutation_invariance} and the fact that there is a sequence of flips connecting any two triangulations of $(X,M)$ by Lemma~\ref{lemma_connected_mutgraph}.
\end{proof}

\subsection{Geometric interpretation of the new presentations}
Let $(X,M)$ be as in the previous sections, that is $X$ is the disk $S$ with an interior marked point and $M$ is a set of $n+1$ marked points on its boundary.
Let $T$ be a triangulation of $(X,M)$ as defined in Definition~\ref{defn_triangulation}. In Definition~\ref{defn_quiver_QT}, we have seen how to associate a quiver $Q_T$ to $T$. We now associate another graph to $T$, similarly to~\cite[Defn~3.1]{GM} and~\cite[Defn~4.1]{fedelemarsh}.

\begin{defn}\label{defn_dual_graph_untagged}
    Let $T$ be a triangulation of $(X,M)$. We define the \textit{braid graph} $D_T$ of $T$ to be the graph with
    \begin{itemize}
        \item a vertex in each connected component of the complement of $T$;
        \item whenever two connected components share an edge of $T$, there is a corresponding edge in $D_T$ between the two corresponding vertices and the vertex corresponding to the puzzle piece on the right of Figure~\ref{fig:puzzlepieces} has a loop (corresponding to the edge incident to the conepoint).
    \end{itemize}

   If we regard $T$ as a graph embedded in the plane, then $D_T$ is the geometric dual in the plane with the vertex corresponding to the external face removed. Since the geometric dual is well-defined up to isotopy, this is a well-defined graph.

    \end{defn}

The interior of $X$ is isomorphic as a manifold to $\mathbb{C}^*$, so we identify the two manifolds from now on.

Given a set of $n$ vertices $V$ in $S^\circ$, that is $S$ with the marked point removed, we have the \textit{braid group} $Z_n(S^{\circ})$.
Each element of $Z_n(S^{\circ})$ is a permutation $g$ of $V$, with a tuple $\gamma=(\gamma_v)_{v\in V}$ of paths $\gamma_v:[0,1]\rightarrow S^\circ$ with $\gamma_v(0)=v$ and $\gamma_v(1)=g(v)$ for each $v\in V$ with the property that, for each $t\in[0,1]$, the points $\gamma_v(t)$ for $v\in V$ are distinct for all $v\in V$. See, for example, \cite[\S1]{allcock02} and \cite[\S3]{GM} for further details. Each path $\pi$ in $S^\circ$ with endpoints in $V$ determines a braid $\sigma_\pi$ in  $Z_n(S^{\circ})$ (see, for example~\cite[Defn~3.3]{GM}).

Each arc $\alpha_i$ in a fixed triangulation $T$ corresponds to a vertex $i$ in the quiver $Q_T$ and to an edge $\pi_i$ in the braid graph $D_T$. As in~\cite{GM}, we set $\sigma_i:=\sigma_{\pi_i}$ and define $B_T$ to be the subgroup of $Z_n(S^{\circ})$ generated by the braids $\sigma_i$, for $i$ a vertex of $Q_T$.
Following~\cite[Defn.\ 3.3]{GM} and~\cite[Sect.\ 4]{fedelemarsh}, our convention is to take $\sigma_i$ to be a braid defined by a arc in the surface oriented clockwise. On the contrary, Allcock's convention in~\cite{allcock02} is to take braids defined by anticlockwise arcs; see Figure~\ref{fig:braids_l_hi}.

\begin{proposition}\label{prop_initial_triang}
    Let $T_0$ be the triangulation of $(X,M)$ shown in Figure~\ref{fig:presentation_Bn}. Then there is an isomorphism from $B_{T_0}$ to $G_{Q_{T_0}}$ taking the braid $\sigma_i$ to the generator $s_i$ of $G_{Q_{T_0}}$. Furthermore, $B_{T_0}\cong Z_n(\mathbb{C}^*)\cong B(d,1,n)$ for any $d\geq 2$.
\end{proposition}

\begin{proof}
    Note that, via an isomorphism of the kind in \cite[Remark~3.2]{GM}, the element $\sigma_1$ coincides with $l^{-1}$ and the element $\sigma_i$ coincides with $h_i^{-1}$ for $2\leq i\leq n$, for the braids $l, h_i$ in $Z_n(\mathbb{C}^*)$ illustrated in Figure~\ref{fig:braids_l_hi}.
    
    By~\cite[Sec.~4]{allcock02}, the braids $l,\, h_2,\,\dots,\, h_n$ are the standard (Artin) generators of $Z_n(\mathbb{C}^*)$. Hence, $B_{T_0}$ coincides with $Z_n(\mathbb{C}^*)$.
    
    Since reversing the defining relations of $B(d,1,n)$ gives the same relations, there is an isomorphism from $B(d,1,n)=\langle s, t_2,\dots,t_n \rangle$, as described in Remark~\ref{rem:initial_triangulation_Bn} to $B_{T_0}$ taking $s$ to $l^{-1}=\sigma_1$ and $t_i$ to $h_i^{-1}=\sigma_i$ for $2\leq i\leq n$. By Remark~\ref{rem:initial_triangulation_Bn}, there is an isomorphism $G_{Q_{T_0}}\cong B(d,1,n)$ taking $s_1$ to $s$ and $s_i$ to $t_i$ for $2\leq i\leq n$. The composition of these two isomorphisms gives the required isomorphism.

\begin{figure}[ht]
\begin{tikzpicture}[scale=0.75]
\begin{scope}
    \node at (2,6.4) {\tiny$1$};
    \node at (1,2.6) {$\infty$};
    \node at (3,6.4) {\tiny$2$};
    \node at (5,6.4) {\tiny$n$};
    \node at (0,4.5) {$l=$};
    \node[font=\huge] at (4,4.5){$\cdots$};
    \draw[overcross, looseness=1.3](0.5,4.5)to[out=90,in=-90](2,6);
    \draw[line width=0.25cm, white] (1,3)--(1,6);
    \draw[overcross, thick, black] (1,3)--(1,6);
   \draw[overcross, looseness=1.3](2,3)to[out=90,in=-90](0.5,4.5);
    \draw[overcross] (3,3)--(3,6);
    \draw[overcross] (5,3)--(5,6);
\end{scope}
\begin{scope}[xshift=6.5cm]
     \node at (2,6.4) {\tiny$1$};
    \node at (1,2.6) {$\infty$};
    \node at (3,6.4) {\tiny$2$};
    \node at (4,6.4) {\tiny$3$};
    \node at (6,6.4) {\tiny$n$};
    \node at (0,4.5) {$h_2=$};
    \node[font=\huge] at (5,4.5){$\cdots$};
    \draw[overcross, thick, black] (1,3)--(1,6);
    \draw[overcross] (3,4)--(3,3);
    \draw[overcross, looseness=1.3](3,6)to[out=-90,in=90](2,4);
    \draw[overcross, looseness=1.3](3,4)to[out=90,in=-90](2,6);
    \draw[overcross] (2,4)--(2,3);
    \draw[overcross] (4,3)--(4,6);
    \draw[overcross] (6,3)--(6,6);
    \node at (7,4.5){$\cdots$};
\end{scope}
\begin{scope}[xshift=16cm]
    \node at (1,6.4) {\tiny$1$};
    \node at (0,2.6) {$\infty$};
    \node at (3.8,6.4) {\tiny{$\quad n-1$}};
    \node at (5.2,6.4) {\tiny{$n$}};
    \node at (3,6.4) {\tiny{$n-2\quad$}};
    \node at (-1,4.5) {$h_{n}=$};
    \node[font=\huge] at (2,4.5){$\cdots$};
    \draw[overcross, thick, black] (0,3)--(0,6);
    \draw[overcross] (5,4)--(5,3);
    \draw[overcross, looseness=1.3](5,6)to[out=-90,in=90](4,4);
    \draw[overcross, looseness=1.3](5,4)to[out=90,in=-90](4,6);
    \draw[overcross] (4,4)--(4,3);
    \draw[overcross] (1,3)--(1,6);
    \draw[overcross] (3,3)--(3,6);
\end{scope}
\end{tikzpicture}
\caption{The braids $l, \, h_2,\, \dots,\, h_{n}$ from~\cite[Sec.~4]{allcock02}. The thicker line (pole of infinite order) represents the puncture.}
 \label{fig:braids_l_hi}
\end{figure}
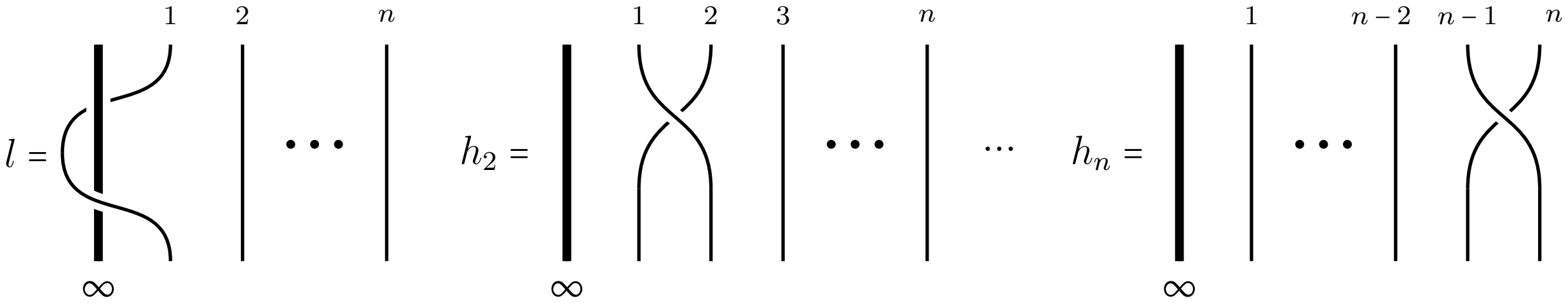
\end{proof}

Before introducing the final result of this section, we recall a result from \cite[Théorème, part(iv)]{Sergiescu1993} (see also \cite[Lemma~4.3]{fedelemarsh}) and the definition of a \textit{good embedding} at a vertex, adapted from~\cite[Defn~4.4]{fedelemarsh}.

\begin{lemma}\label{lemma_sergiescu}
    Let $A,\,B,\, C$ be three distinct points in $\mathcal{O}^\circ_d$ and suppose there is a topological disk in $\mathcal{O}^\circ_d$ with $A,\,B,\, C$ lying in order clockwise around its boundary. Let $AB$ denote the arc on its boundary between $A$ and $B$, and define $BC$ and $CA$ similarly. Then $\sigma_{AB}\sigma_{BC}=\sigma_{BC}\sigma_{CA}$.
\end{lemma}

\begin{defn}
Let $T$ be a triangulation of $(X,M)$.
Suppose that neither $i$ nor $k$ is the marked vertex of $Q_T$ and that there is an arrow $i\rightarrow k$ in $Q_T$.
Then there are vertices $X_i$, $Y_i$ and $Z_i$ and edges $X_iY_i$ and $Y_iZ_i$ in $D_T$ such that $\sigma_i=\sigma_{X_iY_i}$ and $\sigma_k=\sigma_{Y_iZ_i}$.
We say that an embedding of $D_T$ into $(X,M)$ is \textit{good} at $k$ if, for every such $i$, the vertices $X_i,Y_i$ and $Z_i$ are in clockwise order.
\end{defn}

\begin{theorem}\label{thm_braid_interpretation_Bn}
    Let $T$ be a triangulation of $(X,M)$. Then there is an isomorphism from $B_T$ to $G_{Q_{T}}$ taking the braid $\sigma_i$ to the generator $s_i$ of $G_{Q_{T}}$. Furthermore, $B_{T}\cong Z_n(\mathbb{C}^*)\cong B(d,1,n)$ for any $d\geq 2$.
\end{theorem}

\begin{proof}
    By Proposition~\ref{prop_initial_triang}, the result holds for the triangulation $T=T_0$. Since by Lemma~\ref{lemma_connected_mutgraph} any triangulation can be obtained by flipping $T_0$ a finite number of times, it is enough to show that if the theorem holds for a triangulation $T$, then it also holds for the flip of $T$ at any of its arcs.

    Assume that the result holds for a triangulation $T$, that is there is an isomorphism $\psi_T: B_T\rightarrow G_{Q_{T}}:\sigma_i\mapsto s_i$. Let the triangulation $T'$ be obtained by flipping $T$ at the arc $\alpha_k$ and the generators of $B_{T'}$ and $G_{Q_{T'}}$ be denoted by $\tau_i$ and $t_i$ respectively. We label the paths in $\mathbb{C}^*$ as the corresponding braids in $B_{T}$ and $B_{T'}$, to avoid heavy notation.

    Define  $\widetilde{\tau_i}=\sigma_k^{-1}\sigma_i\sigma_k\in B_T$ if $i\rightarrow k$ in $Q_T$ and $\widetilde{\tau_i}=\sigma_i\in B_T$ otherwise. Note that $B_T$ is generated by the $\widetilde{\tau_i}$, for $i$ running through the vertices of $Q_T$.
    The possible types of flips that can occur are given locally by one of the mutations in Figures~\ref{fig:typeAmutation}, \ref{fig:mutation_at_puncture} and~\ref{fig:mutation_nearcone}.

    In the situation of Figure~\ref{fig:typeAmutation} (in both directions) it was already argued in~\cite[proof of Thm.~4.6 and Fig.~22]{fedelemarsh} that there is an isomorphism $B_{T'}\rightarrow G_{Q_T'}$ sending $\tau_i$ to $t_i$.

    Consider the flip in Figure~\ref{fig:mutation_at_puncture} with $T$ on the left. The left hand side of Figure~\ref{fig:mutation_at_puncture_braid} shows an embedding of $D_T$.
    The middle figure shows the paths corresponding to the braids $\widetilde{\tau_i}$, where by definition the only conjugated element is $\sigma_3$. The composition $\widetilde{\tau_3}=\sigma_2^{-1}\sigma_3\sigma_2$ is the (clockwise) braid corresponding to the edge $AC$ in the second picture, see the left of Figure~\ref{fig:composition_braids}.
    Rotating the vertex $C$ clockwise about the cone point, we get the diagram on the right of Figure~\ref{fig:mutation_at_puncture_braid}, where we used the isomorphism  $\iota: B_{T'}\rightarrow B_T$ given by $\tau_i\mapsto\widetilde{\tau_i}$ from \cite[Remark~3.2]{GM}. Composing this with the isomorphism $\varphi_2\circ\psi_T$, where $\varphi_2$ is the isomorphism from Theorem~\ref{thm:mutation_invariance}, we obtain the isomorphism $\varphi_2\circ\psi_T\circ \iota: B_{T'}\rightarrow G_{Q_T'}$ given by
    \begin{align*}
        \varphi_2\circ\psi_T\circ \iota (\tau_i)=
        \begin{cases}
            \varphi_2\circ\psi_T(\sigma_i)=\varphi_2(s_i)=t_i &\text{ if } i=1,2,\\
            \varphi_2\circ\psi_T(\sigma^{-1}_2\sigma_i\sigma_2)=\varphi_2(s^{-1}_2s_is_2)=t_2^{-1}t_2t_it_2^{-1}t_2=t_i &\text{ if } i=3,
        \end{cases}
    \end{align*}
    as required.  A symmetric argument works if we start with the triangulation on the right, with the shown embedding, and flip it to the triangulation on the left of Figure~\ref{fig:mutation_at_puncture_braid}.

    Consider the flip in Figure~\ref{fig:mutation_nearcone} with $T$ on the left. 
    The left hand side of the top part of Figure~\ref{fig:mutation_nearcone_braid} shows an embedding of $D_T$ which is good at $2$. Applying Lemma~\ref{lemma_sergiescu}, the top middle figure shows the path corresponding to the braid $\widetilde{\tau_4}$. Moreover, $\widetilde{\tau_1}=\sigma_2^{-1}\sigma_1\sigma_2$ corresponds to the (clockwise) braid associated to the loop at $A$ in the top middle picture, see the right of Figure~\ref{fig:composition_braids}.
    Rotating the vertices $A$ and $C$ clockwise, we get the diagram on the top right of Figure~\ref{fig:mutation_nearcone_braid}, where we used the isomorphism  $B_{T'}\rightarrow B_T$ given by $\tau_i\mapsto\widetilde{\tau_i}$ from \cite[Remark~3.2]{GM}. Composing this with the isomorphism $\varphi_2\circ\psi_T$, where $\varphi_2$ is the isomorphism from Theorem~\ref{thm:mutation_invariance}, we obtain an isomorphism $B_{T'}\rightarrow G_{Q_T'}$ sending $\tau_i$ to $t_i$ as required. 

    \begin{figure}[ht]
\begin{tikzpicture}[scale=0.6]
    \begin{scope}
    \node at (0,6.4) {\tiny$C$};
    \node at (-1,6.4) {\tiny$A$};
    \node at (2,6.4) {\tiny$B$};
    \node at (-2,4.5) {$\sigma_2=$};
     \draw[overcross, looseness=1.3](1.5,4.5)to[out=90,in=-90](0,6);
     \draw[line width=0.25cm, white] (1,3)--(1,6);
     \draw[overcross, thick, black] (1,3)--(1,6);
    \draw[overcross, looseness=1.3](0,3)to[out=90,in=-90](1.5,4.5);
    \draw[overcross] (2,3)--(2,6);
    \draw[overcross] (-1,3)--(-1,6);
    \end{scope}
    \begin{scope}[yshift=-3cm]
    \node at (-2,4.5) {$\sigma_3=$};
     \draw[overcross, looseness=1.3](0,3)to[out=90,in=-90](-1,6);
     \draw[overcross, thick, black] (1,3)--(1,6);
    \draw[overcross, looseness=1.3](-1,3)to[out=90,in=-90](0,6);
    \draw[overcross] (2,3)--(2,6);
    \end{scope}
    \begin{scope}[yshift=-6cm]
    \node at (1,2.6) {$\infty$};
    \node at (-2,4.5) {$\sigma_2^{-1}=$};
     \draw[overcross, looseness=1.3](0,3)to[out=90,in=-90](1.5,4.5);
    \draw[line width=0.25cm, white] (1,3)--(1,4.5);
    \draw[overcross, thick, black] (1,3)--(1,6);
   \draw[overcross, looseness=1.3](1.5,4.5)to[out=90,in=-90](0,6);
    \draw[overcross] (2,3)--(2,6);
    \draw[overcross] (-1,3)--(-1,6);
    \end{scope}
    \begin{scope}[xshift=9cm]
        \begin{scope}
     \node at (0,6.4) {\tiny$C$};
    \node at (-1,6.4) {\tiny$A$};
    \node at (-2,4.5) {$\sigma_2=$};
     \draw[overcross, looseness=1.3](0,3)to[out=90,in=-90](-1,6);
     \draw[overcross, thick, black] (1,3)--(1,6);
    \draw[overcross, looseness=1.3](-1,3)to[out=90,in=-90](0,6);
    \end{scope}
    \begin{scope}[yshift=-3cm]
    \node at (-2,4.5) {$\sigma_1=$};
     \draw[overcross, looseness=1.3](1.5,4.5)to[out=90,in=-90](0,6);
     \draw[line width=0.25cm, white] (1,3)--(1,6);
     \draw[overcross, thick, black] (1,3)--(1,6);
    \draw[overcross, looseness=1.3](0,3)to[out=90,in=-90](1.5,4.5);
    \draw[overcross] (-1,3)--(-1,6);
    \end{scope}
    \begin{scope}[yshift=-6cm]
    \node at (1,2.6) {$\infty$};
    \node at (-2,4.5) {$\sigma_2^{-1}=$};
    \draw[overcross, looseness=1.3](-1,3)to[out=90,in=-90](0,6);
     \draw[overcross, thick, black] (1,3)--(1,6);
     \draw[overcross, looseness=1.3](0,3)to[out=90,in=-90](-1,6);
    \end{scope}
    \end{scope}
    \end{tikzpicture}
\caption{The braid $\widetilde{\tau_3}=\sigma_2^{-1}\sigma_3\sigma_2$ from Figure~\ref{fig:mutation_at_puncture_braid} on the left and the braid $\widetilde{\tau_1}=\sigma_2^{-1}\sigma_1\sigma_2$ from Figure~\ref{fig:mutation_nearcone_braid} on the right. In both cases, the view point is from the bottom left of the original figures. On the right picture, the points where the braid acts trivially are omitted.}
 \label{fig:composition_braids}
\end{figure}
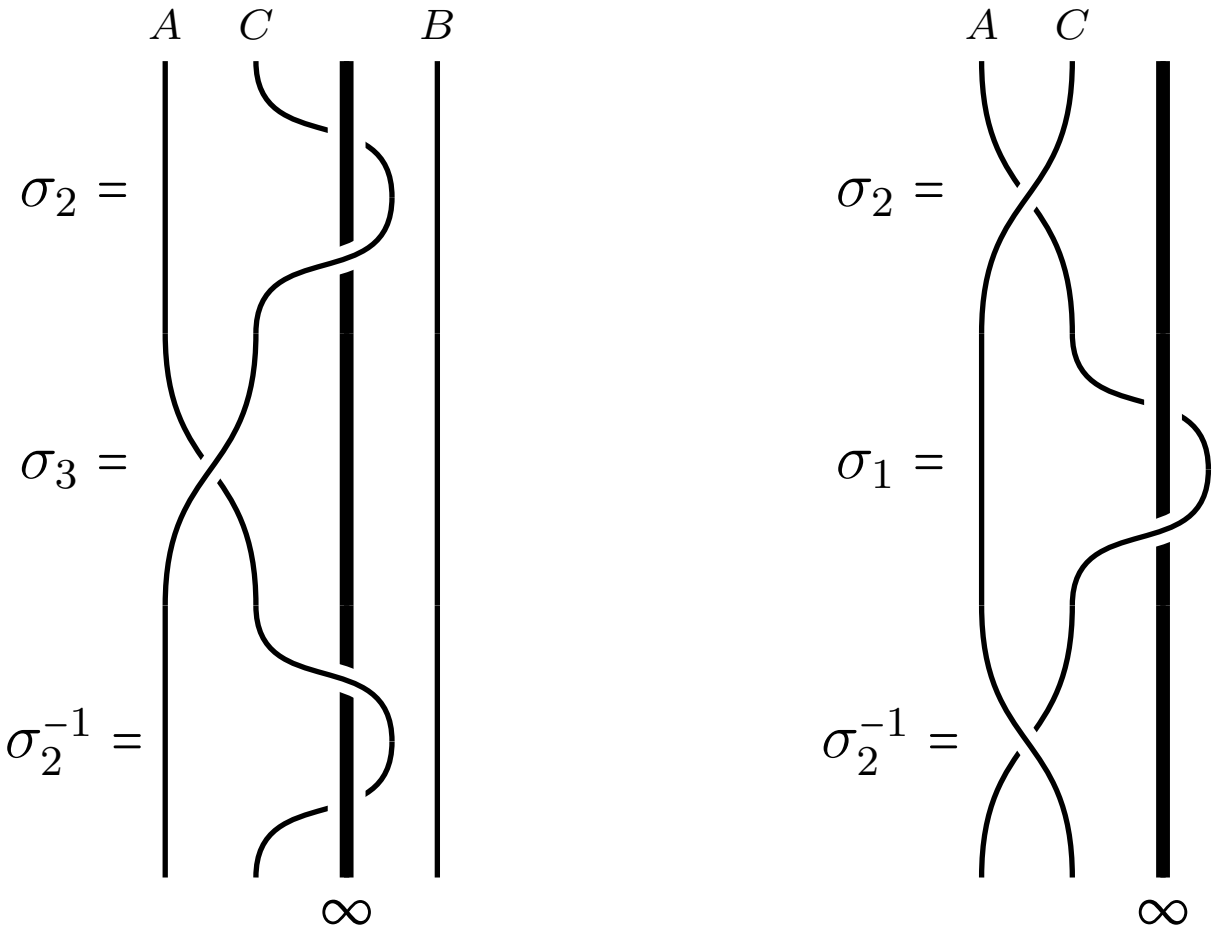

    Finally, consider the flip in Figure~\ref{fig:mutation_nearcone} with $T$ on the right. 
    The right hand side of the bottom part of Figure~\ref{fig:mutation_nearcone_braid} shows an embedding of $D_T$ which is good at $2$. Applying Lemma~\ref{lemma_sergiescu}, the bottom middle figure shows the path corresponding to the braids $\widetilde{\mu_3}$ and $\widetilde{\mu_5}$. Rotating the vertices $A$ and $C$ clockwise, we get the diagram on the bottom left of Figure~\ref{fig:mutation_nearcone_braid}, where we used the isomorphism  $B_{T'}\rightarrow B_T$ given by $\tau_i\mapsto\widetilde{\tau_i}$ from \cite[Remark~3.2]{GM}. Composing this with the isomorphism $\varphi_2\circ\psi_T$, where $\varphi_2$ is the isomorphism from Theorem~\ref{thm:mutation_invariance}, we obtain an isomorphism $B_{T'}\rightarrow G_{Q_T'}$ sending $\mu_i$ to $t_i$ as required. 
    
    The above covers all the possible mutations, and the theorem follows.
    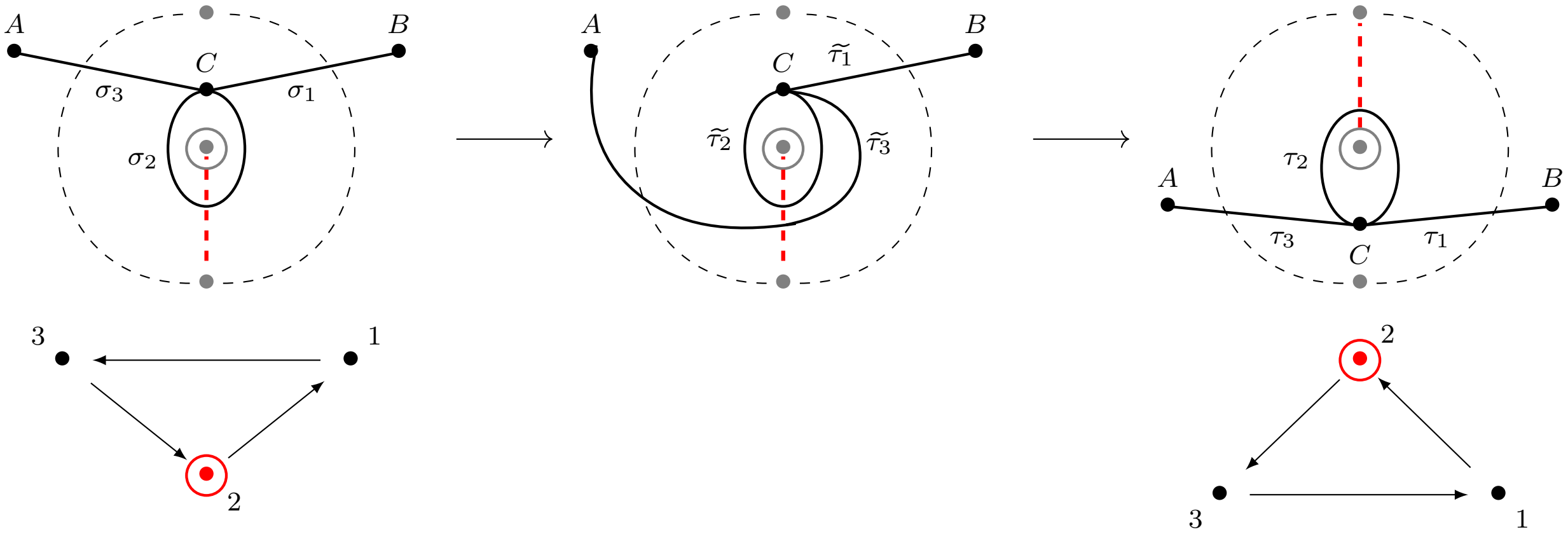
\begin{figure}
\begin{tikzpicture}[scale=2,
  quiverarrow/.style={black,-latex,shorten <=-4pt, shorten >=-4pt},
  mutationarc/.style={dashed, red, very thick, shorten <=-4pt, shorten >=-4pt},
  mutationarccone/.style={dashed, red, very thick, shorten >=-4pt},
  arc/.style={dashed, black, shorten <=-4pt, shorten >=-4pt},
  arccone/.style={dashed, black, shorten >=-4pt},
  line/.style={black, thick, shorten <=-8pt, shorten >=-8pt},
  point/.style={gray},
  vertex/.style={black},
  conepoint/.style={gray, circle, draw=gray!100, fill=white!100, thick, inner sep=1.5pt},
  db/.style={thick, double, double distance=1.3pt, shorten <=-6pt},
  circledvertex/.style={circle, draw=red!100, fill=white!100, thick, inner sep=1.5pt}
  ]
    \begin{scope}
  \node[point] (p0) at (0,0) {$\bullet$};
  \node[conepoint] (p1) at (0,0.7) {$\bullet$};
  \node[point] (p2) at (0,1.4) {$\bullet$};
 \draw[mutationarccone] (p0) -- (p1);
   \draw[arc,shorten <=-2pt, shorten >=-2pt] (p0) .. controls +(0:1) and +(360:1) .. (p2);
  \draw[arc, shorten <=-2pt, shorten >=-2pt] (p0) .. controls +(180:1) and +(180:1) .. (p2);
\node[vertex, label=
{[label distance=-5pt]90:{\tiny $A$}}] (A) at (-1,1.2) {$\bullet$};
\node[vertex, label=
{[label distance=-5pt]90:{\tiny $B$}}] (B) at (1,1.2) {$\bullet$};
\node[vertex, label=
{[label distance=-5pt]90:{\tiny $C$}}] (C) at (0,1) {$\bullet$};
\draw[line] (A)--(C);
\draw[line] (B)--(C);
\draw[line] (0,0.7) ellipse (0.2cm and 0.3cm);
\node[below] at  ($(A)! 0.5!(C)$) {\tiny $\sigma_3$};
\node[below] at  (-0.33,0.75) {\tiny $\sigma_2$};
\node[below] at  ($(C)! 0.5!(B)$) {\tiny $\sigma_1$};
  \begin{scope}[yshift=-1.3cm]
  \node[vertex, label=
{[label distance=-7pt]150:{\tiny $3$}}] (v0) at (-0.75,0.9) {$\bullet$};
  \node[vertex, label=
{[label distance=-7pt]30:{\tiny $1$}}] (v1) at (0.75,0.9) {$\bullet$};
  \node[circledvertex, label=
{[label distance=-4pt]-30:{\tiny $2$}}] (v2) at (0,0.3) {\color{red}{$\bullet$}};
  \draw[quiverarrow, shorten <=2pt, shorten >=1pt](v0) -- (v2);
  \draw[quiverarrow, shorten <=2pt, shorten >=1pt](v2) -- (v1);
  \draw[quiverarrow, shorten <=2pt, shorten >=2pt](v1) -- (v0);
  \end{scope}
  \draw [->] (1.3,0.75) to (1.8,0.75);
\end{scope}
  \begin{scope}[xshift=3cm]
  \node[point] (p0) at (0,0) {$\bullet$};
  \node[conepoint] (p1) at (0,0.7) {$\bullet$};
  \node[point] (p2) at (0,1.4) {$\bullet$};
 \draw[mutationarccone] (p0) -- (p1);
   \draw[arc,shorten <=-2pt, shorten >=-2pt] (p0) .. controls +(0:1) and +(360:1) .. (p2);
  \draw[arc, shorten <=-2pt, shorten >=-2pt] (p0) .. controls +(180:1) and +(180:1) .. (p2);
  \draw [->] (1.3,0.75) to  (1.8,0.75);
\node[vertex, label=
{[label distance=-5pt]90:{\tiny $A$}}] (A) at (-1,1.2) {$\bullet$};
\node[vertex, label=
{[label distance=-5pt]90:{\tiny $B$}}] (B) at (1,1.2) {$\bullet$};
\node[vertex, label=
{[label distance=-5pt]90:{\tiny $C$}}] (C) at (0,1) {$\bullet$};
\draw[line] (B)--(C);
\draw[line] (0,0.7) ellipse (0.2cm and 0.3cm);
\draw[line] (-1,1.1) arc
	[start angle=170,
		end angle=280,
		x radius=0.8cm,
		y radius =0.7cm
	] ;
\draw[line] (0.1,1) arc
	[start angle=90,
		end angle=-80,
		x radius=0.3cm,
		y radius =0.337cm
	] ;
\node at  (0.5,0.73) {\tiny $\widetilde{\tau_3}$};
\node at  (-0.33,0.75) {\tiny $\widetilde{\tau_2}$};
\node[above] at  ($(C)! 0.3!(B)$) {\tiny $\widetilde{\tau_1}$};
\end{scope}
\begin{scope}[xshift=6cm]
  \node[point] (p0) at (0,0) {$\bullet$};
  \node[conepoint] (p1) at (0,0.7) {$\bullet$};
  \node[point] (p2) at (0,1.4) {$\bullet$};
 \draw[mutationarccone] (p1) -- (p2);
   \draw[arc,shorten <=-2pt, shorten >=-2pt] (p0) .. controls +(0:1) and +(360:1) .. (p2);
  \draw[arc, shorten <=-2pt, shorten >=-2pt] (p0) .. controls +(180:1) and +(180:1) .. (p2);
\node[vertex, label=
{[label distance=-5pt]90:{\tiny $A$}}] (A) at (-1,0.4) {$\bullet$};
\node[vertex, label=
{[label distance=-5pt]90:{\tiny $B$}}] (B) at (1,0.4) {$\bullet$};
\node[vertex, label=
{[label distance=-5pt]-90:{\tiny $C$}}] (C) at (0,0.3) {$\bullet$};
\draw[line] (A)--(C);
\draw[line] (B)--(C);
\draw[line] (0,0.6) ellipse (0.2cm and 0.3cm);
\node[below] at  ($(A)! 0.6!(C)$) {\tiny $\tau_3$};
\node[below] at  (-0.33,0.75) {\tiny $\tau_2$};
\node[below] at  ($(C)! 0.4!(B)$) {\tiny $\tau_1$};
  \begin{scope}[yshift=-1.5cm]
    \node[vertex, label=
{[label distance=-7pt]-150:{\tiny $3$}}] (v0) at (-0.73,0.4) {$\bullet$};
  \node[vertex, label=
{[label distance=-7pt]-30:{\tiny $1$}}] (v1) at (0.72,0.4) {$\bullet$};
  \node[circledvertex, label=
{[label distance=-4pt]30:{\tiny $2$}}] (v2) at (0,1.1) {\color{red}{$\bullet$}};
  \draw[quiverarrow, shorten <=2pt, shorten >=1pt](v2) -- (v0);
  \draw[quiverarrow, shorten <=2pt, shorten >=1pt](v1) -- (v2);
  \draw[quiverarrow, shorten <=2pt, shorten >=2pt](v0) -- (v1);
  \end{scope}
\end{scope}
\end{tikzpicture}
    \caption{A mutation of the arc at the puncture. }
    \label{fig:mutation_at_puncture_braid}
\end{figure}


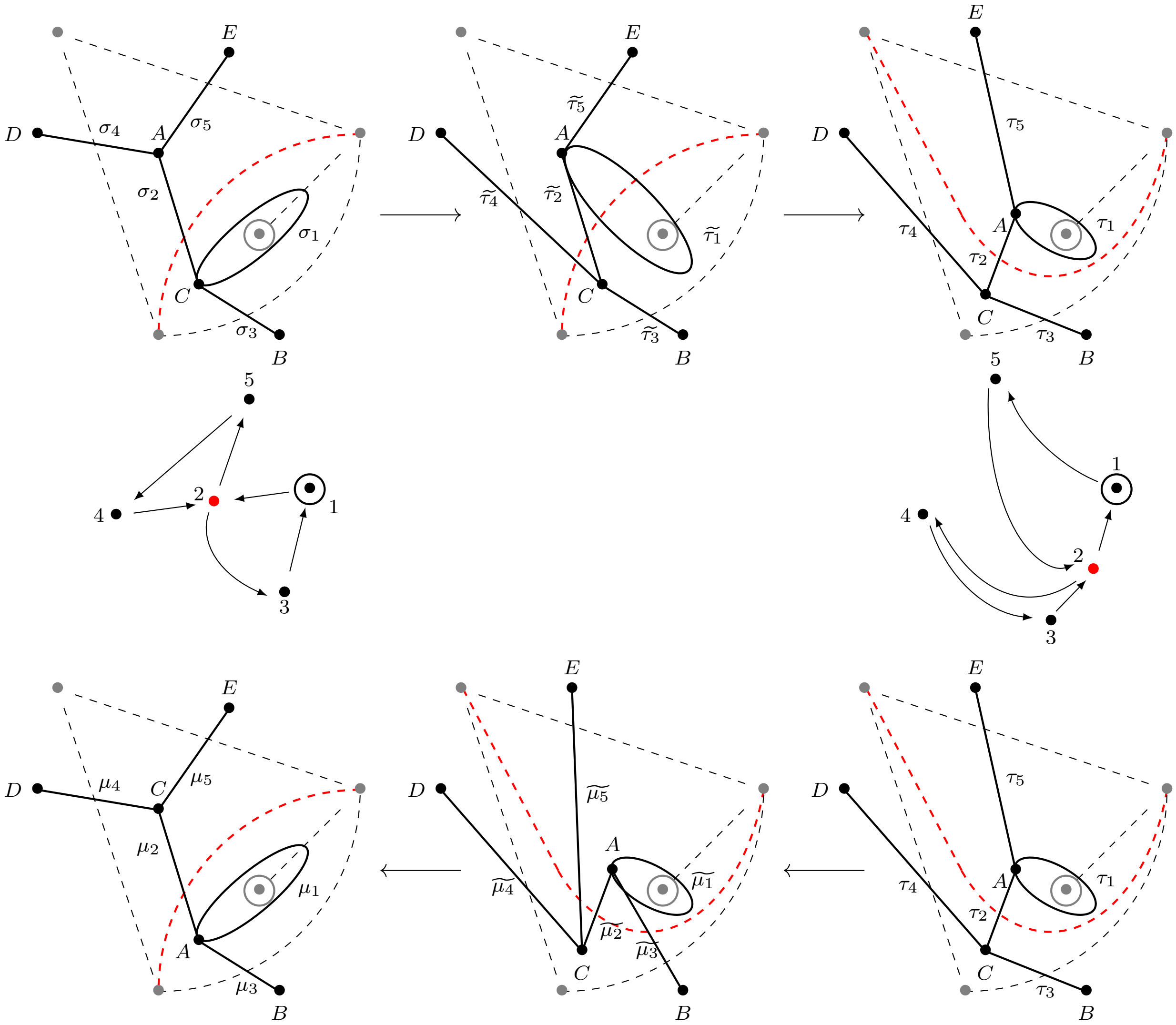
\begin{figure}[ht]\scalebox{1}{
    \centering
 \begin{tikzpicture}[scale=1.4,
  quiverarrow/.style={black, -latex},
  mutationarc/.style={dashed, red, very thick},
  arc/.style={dashed, black},
  point/.style={gray},
  vertex/.style={black},
  line/.style={black, thick, shorten <=-8pt, shorten >=-8pt},
  conepoint/.style={gray, circle, draw=gray!100, fill=white!100, thick, inner sep=1.5pt},
  db/.style={thick, double, double distance=1.3pt, shorten <=-6pt},
  circledvertex/.style={circle, draw=black!100, fill=white!100, thick, inner sep=1.5pt}
  ]
 \begin{scope}
 \draw[dashed, red, thick] (2,2) arc
	[start angle=90,
		end angle=180,
		x radius=2cm,
		y radius =2cm
	] ;
    \draw[dashed] (0,0) arc
	[start angle=-90,
		end angle=0,
		x radius=2cm,
		y radius =2cm
	] ;

  \node[point] (p0) at (0,0) {$\bullet$};
  \node[point] (p1) at (-1,3) {$\bullet$};
  \node[point] (p2) at (2,2) {$\bullet$};
   \node[conepoint] (p3) at (1,1) {$\bullet$};
  \draw[arc] (p0)--(p1);
  \draw[arc] (p1)--(p2);
  \draw[arc] (p3)--(p2);
\node[vertex, label=
{[label distance=-5pt]90:{\tiny $A$}}] (A) at (0,1.8) {$\bullet$};
\node[vertex, label=
{[label distance=-5pt]-90:{\tiny $B$}}] (B) at (1.2,0) {$\bullet$};
\node[vertex, label=
{[label distance=-10pt]-110:{\tiny $C$}}] (C) at (0.4,0.5) {$\bullet$};
\node[vertex, label=
{[label distance=-5pt]-180:{\tiny $D$}}] (D) at (-1.2,2) {$\bullet$};
\node[vertex, label=
{[label distance=-5pt]90:{\tiny $E$}}] (E) at (0.7,2.8) {$\bullet$};
\draw[line] (A)--(C);
\draw[line] (B)--(C);
\draw[line, rotate=-50] (-0.15,1.34) ellipse (0.2cm and 0.7cm);
\draw[line] (A)--(D);
\draw[line] (A)--(E);
\node[left] at  ($(A)! 0.3!(C)$) {\tiny $\sigma_2$};
\node at  (1.5,1) {\tiny $\sigma_1$};
\node[below] at  ($(C)! 0.6!(B)$) {\tiny $\sigma_3$};
\node[above] at  ($(D)! 0.6!(A)$) {\tiny $\sigma_4$};
\node[right] at  ($(A)! 0.3!(E)$) {\tiny $\sigma_5$};
  \begin{scope}[yshift=-3cm]
  \node[vertex, label=
{[label distance=-20pt]0:{\tiny $4$}}] (v5) at (-0.42,1.22) {$\bullet$};
\node[vertex, label=
{[label distance=-5pt]90:{\tiny $5$}}] (v3) at (0.9,2.36) {$\bullet$};
\node[vertex, label=
{[label distance=-10pt]95:{\tiny $2$}}] (v4) at (0.55,1.35) {\color{red}{$\bullet$}};
\node[vertex, label=
{[label distance=-8pt]-90:{\tiny $3$}}] (v1) at (1.25,0.45) {$\bullet$};
\node[circledvertex, label=
{[label distance=-3pt]-5:{\tiny $1$}}] (v2) at (1.5,1.48) {$\bullet$};
  \draw[quiverarrow] (v3)--(v5);
  \draw[quiverarrow] (v4)--(v3);
  \draw[quiverarrow] (v5)--(v4);
  \draw[quiverarrow, shorten <=2pt, shorten >=1pt] (v2)--(v4);
  \draw[quiverarrow, shorten <=2pt, shorten >=1pt] (v1)--(v2);
  \draw[quiverarrow] (0.5,1.25) arc
	[start angle=170,
		end angle=230,
		x radius=1.7cm,
		y radius =0.88cm
	] ;
  \end{scope}
 \node[vertex] at (v1) {$\bullet$};
\draw [->] (2.2,1.2) to (3,1.2);
\end{scope}
\begin{scope}[xshift=4cm]
 \draw[dashed, red, thick] (2,2) arc
	[start angle=90,
		end angle=180,
		x radius=2cm,
		y radius =2cm
	] ;
    \draw[dashed] (0,0) arc
	[start angle=-90,
		end angle=0,
		x radius=2cm,
		y radius =2cm
	] ;

  \node[point] (p0) at (0,0) {$\bullet$};
  \node[point] (p1) at (-1,3) {$\bullet$};
  \node[point] (p2) at (2,2) {$\bullet$};
   \node[conepoint] (p3) at (1,1) {$\bullet$};
  \draw[arc] (p0)--(p1);
  \draw[arc] (p1)--(p2);
  \draw[arc] (p3)--(p2);
\node[vertex, label=
{[label distance=-5pt]90:{\tiny $A$}}] (A) at (0,1.8) {$\bullet$};
\node[vertex, label=
{[label distance=-5pt]-90:{\tiny $B$}}] (B) at (1.2,0) {$\bullet$};
\node[vertex, label=
{[label distance=-10pt]-110:{\tiny $C$}}] (C) at (0.4,0.5) {$\bullet$};
\node[vertex, label=
{[label distance=-5pt]-180:{\tiny $D$}}] (D) at (-1.2,2) {$\bullet$};
\node[vertex, label=
{[label distance=-5pt]90:{\tiny $E$}}] (E) at (0.7,2.8) {$\bullet$};
\draw[line] (A)--(C);
\draw[line] (B)--(C);
\draw[line, rotate=45] (1.35,0.42) ellipse (0.27cm and 0.85cm);
\draw[line] (C)--(D);
\draw[line] (A)--(E);
\node[left] at  ($(A)! 0.3!(C)$) {\tiny $\widetilde{\tau_2}$};
\node at  (1.5,1) {\tiny $\widetilde{\tau_1}$};
\node[below] at  ($(C)! 0.6!(B)$) {\tiny $\widetilde{\tau_3}$};
\node[below] at  ($(D)! 0.3!(C)$) {\tiny $\widetilde{\tau_4}$};
\node[left] at  ($(A)! 0.5!(E)$) {\tiny $\widetilde{\tau_5}$};
\draw [->] (2.2,1.2) to (3,1.2);
 \end{scope}
  \begin{scope}[xshift=8cm]
  \draw[dashed,red,thick](-0.98,3)--(-0.01,1.15);
  \draw[dashed, red, thick] (2,2) arc
	[start angle=-15,
		end angle=-140,
		x radius=1.2cm,
		y radius =1.9cm
	] ;
     \draw[dashed] (0,0) arc
	[start angle=-90,
		end angle=0,
		x radius=2cm,
		y radius =2cm
	] ;

  \node[point] (p0) at (0,0) {$\bullet$};
  \node[point] (p1) at (-1,3) {$\bullet$};
  \node[point] (p2) at (2,2) {$\bullet$};
   \node[conepoint] (p3) at (1,1) {$\bullet$};
  \draw[arc] (p0)--(p1);
  \draw[arc] (p1)--(p2);
  \draw[arc] (p3)--(p2);
\node[vertex, label=
{[label distance=-5pt]-90:{\tiny $C$}}] (C) at (0.2,0.4) {$\bullet$};
\node[vertex, label=
{[label distance=-5pt]-90:{\tiny $B$}}] (B) at (1.2,0) {$\bullet$};
\node[vertex, label=
{[label distance=-10pt]-110:{\tiny $A$}}] (A) at (0.5,1.2) {$\bullet$};
\node[vertex, label=
{[label distance=-5pt]-180:{\tiny $D$}}] (D) at (-1.2,2) {$\bullet$};
\node[vertex, label=
{[label distance=-5pt]90:{\tiny $E$}}] (E) at (0.1,3) {$\bullet$};
\draw[line] (A)--(C);
\draw[line] (B)--(C);
\draw[line, rotate=60] (1.35,-0.25) ellipse (0.2cm and 0.45cm);
\draw[line] (C)--(D);
\draw[line] (A)--(E);
\node[left] at  ($(A)! 0.55!(C)$) {\tiny $\tau_2$};
\node at  (1.4,1.1) {\tiny $\tau_1$};
\node[below] at  ($(C)! 0.6!(B)$) {\tiny $\tau_3$};
\node[left] at  ($(D)! 0.6!(C)$) {\tiny $\tau_4$};
\node[right] at  ($(A)! 0.5!(E)$) {\tiny $\tau_5$};
\begin{scope}[yshift=-3cm]
  \node[vertex, label=
{[label distance=-20pt]0:{\tiny $4$}}] (v5) at (-0.42,1.22) {$\bullet$};
\node[vertex, label=
{[label distance=-5pt]90:{\tiny $5$}}] (v3) at (0.3,2.56) {$\bullet$};
\node[vertex, label=
{[label distance=-8pt]110:{\tiny $2$}}] (v4) at (1.27,0.68) {\color{red}{$\bullet$}};
\node[vertex, label=
{[label distance=-7pt]-90:{\tiny $3$}}] (v1) at (0.85,0.17) {$\bullet$};
\node[circledvertex, label=
{[label distance=-3pt]90:{\tiny $1$}}] (v2) at (1.5,1.48) {$\bullet$};
  \draw[quiverarrow, shorten <=1pt, shorten >=2pt] (v4)--(v2);
  \draw[quiverarrow] (0.9,0.27)--(1.2,0.58);
   \draw[quiverarrow, shorten <=8pt, shorten >=1pt] (v2) arc
	[start angle=-120,
		end angle=-166,
		x radius=2.3cm,
		y radius =1.6cm
	] ;
 \draw[quiverarrow] (-0.35,1.12) arc
	[start angle=200,
		end angle=265,
		x radius=1.2cm,
		y radius =1.4cm
	] ;
 \draw[quiverarrow] (0.23,2.48) arc
	[start angle=174,
		end angle=280,
		x radius=0.73cm,
		y radius =1.6cm
	] ;
 \draw[quiverarrow] (1.1,0.57) arc
	[start angle=-70,
		end angle=-136,
		x radius=1.32cm,
		y radius =2.6cm
	] ;
    \end{scope}
 \end{scope}
 \begin{scope}[yshift=-6.5cm]
   \draw[dashed, red, thick] (2,2) arc
	[start angle=90,
		end angle=180,
		x radius=2cm,
		y radius =2cm
	] ;
    \draw[dashed] (0,0) arc
	[start angle=-90,
		end angle=0,
		x radius=2cm,
		y radius =2cm
	] ;

  \node[point] (p0) at (0,0) {$\bullet$};
  \node[point] (p1) at (-1,3) {$\bullet$};
  \node[point] (p2) at (2,2) {$\bullet$};
   \node[conepoint] (p3) at (1,1) {$\bullet$};
  \draw[arc] (p0)--(p1);
  \draw[arc] (p1)--(p2);
  \draw[arc] (p3)--(p2);
\node[vertex, label=
{[label distance=-5pt]90:{\tiny $C$}}] (A) at (0,1.8) {$\bullet$};
\node[vertex, label=
{[label distance=-5pt]-90:{\tiny $B$}}] (B) at (1.2,0) {$\bullet$};
\node[vertex, label=
{[label distance=-10pt]-110:{\tiny $A$}}] (C) at (0.4,0.5) {$\bullet$};
\node[vertex, label=
{[label distance=-5pt]-180:{\tiny $D$}}] (D) at (-1.2,2) {$\bullet$};
\node[vertex, label=
{[label distance=-5pt]90:{\tiny $E$}}] (E) at (0.7,2.8) {$\bullet$};
\draw[line] (A)--(C);
\draw[line] (B)--(C);
\draw[line, rotate=-50] (-0.15,1.34) ellipse (0.2cm and 0.7cm);
\draw[line] (A)--(D);
\draw[line] (A)--(E);
\node[left] at  ($(A)! 0.3!(C)$) {\tiny $\mu_2$};
\node at  (1.5,1) {\tiny $\mu_1$};
\node[below] at  ($(C)! 0.6!(B)$) {\tiny $\mu_3$};
\node[above] at  ($(D)! 0.6!(A)$) {\tiny $\mu_4$};
\node[right] at  ($(A)! 0.3!(E)$) {\tiny $\mu_5$};
\draw [<-] (2.2,1.2) to (3,1.2);
\begin{scope}[xshift=4cm]
 \draw[dashed,red,thick](-0.98,3)--(-0.01,1.15);
  \draw[dashed, red, thick] (2,2) arc
	[start angle=-15,
		end angle=-140,
		x radius=1.2cm,
		y radius =1.9cm
	] ;
     \draw[dashed] (0,0) arc
	[start angle=-90,
		end angle=0,
		x radius=2cm,
		y radius =2cm
	] ;

  \node[point] (p0) at (0,0) {$\bullet$};
  \node[point] (p1) at (-1,3) {$\bullet$};
  \node[point] (p2) at (2,2) {$\bullet$};
   \node[conepoint] (p3) at (1,1) {$\bullet$};
  \draw[arc] (p0)--(p1);
  \draw[arc] (p1)--(p2);
  \draw[arc] (p3)--(p2);
\node[vertex, label=
{[label distance=-5pt]-90:{\tiny $C$}}] (C) at (0.2,0.4) {$\bullet$};
\node[vertex, label=
{[label distance=-5pt]-90:{\tiny $B$}}] (B) at (1.2,0) {$\bullet$};
\node[vertex, label=
{[label distance=-3pt]90:{\tiny $A$}}] (A) at (0.5,1.2) {$\bullet$};
\node[vertex, label=
{[label distance=-5pt]-180:{\tiny $D$}}] (D) at (-1.2,2) {$\bullet$};
\node[vertex, label=
{[label distance=-5pt]90:{\tiny $E$}}] (E) at (0.1,3) {$\bullet$};
\draw[line] (A)--(C);
\draw[line] (B)--(A);
\draw[line, rotate=60] (1.35,-0.25) ellipse (0.2cm and 0.45cm);
\draw[line] (C)--(D);
\draw[line] (C)--(E);
\node[right] at  ($(A)! 0.75!(C)$) {\tiny $\widetilde{\mu_2}$};
\node at  (1.4,1.1) {\tiny $\widetilde{\mu_1}$};
\node[below] at  ($(A)! 0.5!(B)$) {\tiny $\widetilde{\mu_3}$};
\node[left] at  ($(D)! 0.6!(C)$) {\tiny $\widetilde{\mu_4}$};
\node[right] at  ($(C)! 0.6!(E)$) {\tiny $\widetilde{\mu_5}$};
\draw [<-] (2.2,1.2) to (3,1.2);
 \end{scope}
  \begin{scope}[xshift=8cm]
  \draw[dashed,red,thick](-0.98,3)--(-0.01,1.15);
  \draw[dashed, red, thick] (2,2) arc
	[start angle=-15,
		end angle=-140,
		x radius=1.2cm,
		y radius =1.9cm
	] ;
     \draw[dashed] (0,0) arc
	[start angle=-90,
		end angle=0,
		x radius=2cm,
		y radius =2cm
	] ;

  \node[point] (p0) at (0,0) {$\bullet$};
  \node[point] (p1) at (-1,3) {$\bullet$};
  \node[point] (p2) at (2,2) {$\bullet$};
   \node[conepoint] (p3) at (1,1) {$\bullet$};
  \draw[arc] (p0)--(p1);
  \draw[arc] (p1)--(p2);
  \draw[arc] (p3)--(p2);
\node[vertex, label=
{[label distance=-5pt]-90:{\tiny $C$}}] (C) at (0.2,0.4) {$\bullet$};
\node[vertex, label=
{[label distance=-5pt]-90:{\tiny $B$}}] (B) at (1.2,0) {$\bullet$};
\node[vertex, label=
{[label distance=-10pt]-110:{\tiny $A$}}] (A) at (0.5,1.2) {$\bullet$};
\node[vertex, label=
{[label distance=-5pt]-180:{\tiny $D$}}] (D) at (-1.2,2) {$\bullet$};
\node[vertex, label=
{[label distance=-5pt]90:{\tiny $E$}}] (E) at (0.1,3) {$\bullet$};
\draw[line] (A)--(C);
\draw[line] (B)--(C);
\draw[line, rotate=60] (1.35,-0.25) ellipse (0.2cm and 0.45cm);
\draw[line] (C)--(D);
\draw[line] (A)--(E);
\node[left] at  ($(A)! 0.55!(C)$) {\tiny $\tau_2$};
\node at  (1.4,1.1) {\tiny $\tau_1$};
\node[below] at  ($(C)! 0.6!(B)$) {\tiny $\tau_3$};
\node[left] at  ($(D)! 0.6!(C)$) {\tiny $\tau_4$};
\node[right] at  ($(A)! 0.5!(E)$) {\tiny $\tau_5$};
    \end{scope}
    \end{scope}
 \end{tikzpicture}}
\caption{A mutation near the cone point.}
\label{fig:mutation_nearcone_braid}
\end{figure}
\end{proof}

\subsection{Presentations of \texorpdfstring{$G(d,1,n)$}{G(d,1,n)}}

\begin{defn}
\label{def:GprimeQT}
Let $T$ be a triangulation of $(X,M)$, and $Q_T$ the associated quiver. Let $G'_{Q_T}$ be the group defined in the same way as $G_{Q_T}$ (see Definition~\ref{defn_GQ_ass_group}) with the additional relations that $s_i^d=e$ for $i$ the marked vertex in $Q_T$ and $s_j^2=e$ for all remaining vertices $j$ in $Q_T$.
\end{defn}

In this section, we prove the following result.

\begin{theorem}
\label{thm:Gd1npresentation}
Let $T$ be a triangulation of $(X,M)$. Then $G'_{Q_T}$ is isomorphic to $G(d,1,n)$, thus giving a presentation of $G(d,1,n)$.   
\end{theorem}

\begin{proof}
    The fact that this is true for the triangulation in Figure~\ref{fig:presentation_Bn} follows from Theorem~\ref{thm:Bd1npresentation} and the presentation of $G(d,1,n)$ given in~\cite{ariki} (see~\cite[Prop.\ 3.2 and Table~1]{BMR98}).
    Note that technically the braid diagram giving the presentation of $B(d,1,n)$ in~\cite[Table 5]{BMR98} is the opposite of the diagram giving the presentation of $G(d,1,n)$ in~\cite[Table 1]{BMR98} (see~\cite[Thm.\ 2.27]{BMR98}), but in this case the opposite relations coincide with the original ones.
    
    Consider now an arbitrary triangulation $T$, we see that adding the new finite order relations on the generators, Theorem~\ref{thm:mutation_invariance} still goes through. One can easily check that the relations from the presentations of Theorem~\ref{thm:mutation_invariance} go through when adding the extra relations.
    Moreover, if there is an arrow $i\to k$ in $Q_T$ then, using the finite order relation of $t_i$ in $G'_{\mu_k(Q_{T})}$, we have that
    \begin{align*}
    (t_kt_it_k^{-1})^2=t_kt_i^2t_k^{-1}=t_kt_k^{-1}=e &\text{ if $i$ is not the marked vertex in $Q_T$,}
    \\
        (t_kt_it_k^{-1})^d
        =t_kt_i^dt_k^{-1}
        =t_kt_k^{-1}=e &\text{ if $i$ is the marked vertex in $Q_T$,}
    \end{align*}
    proving that the morphism defined in Theorem~\ref{thm:mutation_invariance} is a well-defined group homomorphism $G'_{Q_T}\to G'_{Q_{\mu_k(Q_{T})}}$ and an isomorphism. 

    The result follows from iteratively applying the above isomorphism and using the connectedness of the mutation graph, see Lemma~\ref{lemma_connected_mutgraph}.
\end{proof}

Using a result from~\cite{shi2005}, we will show how the generators of these presentations can be regarded as explicit reflections in $G(d,1,n)$. Note that, although Shi assumes that $d>2$ and $n>2$, the results in~\cite[\S2,\S3]{shi2005} still hold for $d=2$ or $n=2$ (replacing `reflection of order $m$' with `reflection of Type II of order $m$' throughout, e.g. in~\cite[Lems.\ 2.1, 2.9, Thm. 2.8]{shi2005}).

Moreover, recall that for $d=2$ we have that $G(2,1,n)\cong W(B_n)$, while for $n=1$ we have that $G(d,1,1)\cong\mathbb{Z}_d$.

We recall the result of Shi~\cite[Sec.~1.6]{shi2005} that we need. For this we need the following definition of a graph from the paper (slightly modified in our discussion).

\begin{defn} \label{def:reflectiongraph}
Let $R$ be a set of reflections in $G(d,1,n)$, containing exactly one reflection of type II, say $s(i;k_i)$, where $1\leq i\leq n$ and $k_i\in\mathbb{Z}$ coprime to $d$.
Then $\overline{\Gamma}_R^r$ is the edge-labelled directed (multi-)graph with vertex set $\{1,2,\ldots ,n\}$.
A reflection of type I $s(a,b;c)$ in $R$ gives an oriented edge in $\overline{\Gamma}_R^r$ with start vertex $a$, end vertex $b$ and labelled $c$. We adopt the convention that such a directed edge is equivalent to a directed edge from $b$ to $a$ labelled $-c$.
The reflection of type II $s(i;k_i)$ in $R$ gives an oriented loop in $\overline{\Gamma}_R^r$ at vertex $i$, labelled $k_i$.

The above convention ensures that $\overline{\Gamma}^r_R$ is well-defined, noting that $s(a,b;c)=s(b,a;-c)$.
We define $\Gamma_R^r$ to be the underlying unoriented graph of $\overline{\Gamma}_R^r$ with the labels removed: note that this graph is also well-defined.
\end{defn}

Note that in~\cite{shi2005}, instead of adding a loop at vertex $i$, this vertex is marked and called the root of $\overline{\Gamma}_R^r$ and $\Gamma_R^r$.

\begin{theorem}[{\cite[Thm.\ 2.8]{shi2005}}]\label{thm_shi_generatingGd1n}
   Let $R$ be a subset of $G(d,1,n)$ consisting of $n-1$ reflections of type I and one reflection of type II of order $d$ such that the graph  $\Gamma_R^r$ is a tree with a single loop at one of its vertices. Then $R$ generates the group $G(d,1,n)$.
\end{theorem}

\begin{lemma}\label{lemma_braidgraph_rootedtree}
    Let $T$ be a triangulation of $(X,M)$, and $D_T$ be the corresponding braid graph (see Definition~\ref{defn_dual_graph_untagged}). Then $D_T$ is a tree with a single loop at one of its vertices.
\end{lemma}

\begin{proof}
 The subgraph of the braid graph on the component of $T$ incident with the conepoint will be a vertex with a loop at it. By Definition~\ref{defn_triangulation} and Figure~\ref{fig:puzzlepieces}, the rest of $T$ can be obtained by adding a triangulated polygon to each of the two boundary edges of $T$ in the above component (where we allow a degenerate case consisting of an edge only, i.e. where no polygon is attached).
 
 It follows that $D_T$ can be obtained from a vertex with a loop at it by adjoining two trees (possibly empty) to it. In particular, $D_T$ is a tree with a single loop at one of its vertices.
\end{proof}

For the rest of this section, we will work in the following setup.

\begin{setup}\label{setup_reflections_Gd1n}
Let $T$ be a triangulation of $(X,M)$, and let $D_T$ be the corresponding braid graph (see Definition~\ref{defn_dual_graph_untagged}). Fix a numbering $1,2,\dots, n$ of the $n$ vertices of $D_T$. Let $\overline{D}_T$ be a directed graph with underlying unoriented graph $D_T$.

We then associate a reflection $s(e)=s(a,b;c(e))$ to each non-loop edge $e$ of $D_T$, where the corresponding directed edge in $\overline{D}_T$ has initial vertex $a$ and end vertex $b$ and $c(e)$ is an integer. We also associate a reflection $s(l)=s(i;c(l))$ to the unique loop $l$ in $\overline{D}_T$ at vertex $i$, and $c(l)$ is an integer coprime to $d$.

We define $R'_T$ to be the set of all reflections $s(e)$ for $e$ a non-loop edge of $D_T$ and $R_T:=R'_T\cup \{ s(l)\}$. Note that, by construction, $\Gamma^r_{R_T}$ can be identified with $D_T$.
\end{setup}

\begin{proposition}\label{prop:reflections_gen_relns_Gd1n}
Let $T$ be a triangulation of $(X,M)$. Then the set $R_T$ of reflections satisfies the defining relations of $G'_{Q_T}$, where each $s(e)$ is identified with the generator $s_i$ associated to the vertex $i$ of $Q_T$ corresponding to the edge $e$ of $D_T$. In particular, $s(l)$ is identified with the marked vertex of $Q_T$.
\end{proposition}

\begin{proof}
Note first that each $s(e)\in R'_T$ squares to the identity and $s(l)^d$ is equal to the identity by definition.

By~\cite[Sec.~3.1(3) and (5)]{shi2005}, for any $s(e),s(f)\in R_T$, $s(e)s(f)=s(f)s(e)$ if $e$ and $f$ do not have an endpoint in common.
By~\cite[Sec.~3.1(4)]{shi2005}, for any $s(e),s(f)\in R'_T$, $s(e)s(f)s(e)=s(f)s(e)s(f)$ if $e$ and $f$ have an endpoint in common.
By~\cite[Sec.~3.1(4)]{shi2005}, for any $s(e)\in R'_T$, $s(e)s(l)s(e)s(l)=s(l)s(e)s(l)s(e)$ if $e$ and $l$ have an endpoint in common (and recall $l$ is the loop).

 Consider the situation of the left drawing in Figure~\ref{fig:puzzlepiecesbraids}, where $s,\, t$ and $u$ are the associated reflections. Then, by \cite[Sec.~4.3(8)]{shi2005}, we have $sutu=utus$. Using the braid relations and the fact that $t$ squares to the identity, we have that
    $$
    sutu=utus \iff stut=tuts \iff stutts=tutsts \iff stus=tuttst \iff stus=tust.
    $$
    Similarly, one can see that the third equality in the cycle relation is true and $stus=tust=ustu$, i.e. the relations from Definition~\ref{defn_GQ_ass_group}\ref{item_cycle_reln} are satisfied.

    Finally, consider the situation on the right in Figure~\ref{fig:puzzlepiecesbraids}, where $p,q,r$ are the associated reflections. By~\cite[Sec.~4.3(7)]{shi2005}, we have $prqr=rqrp$. Combining this with the braid relation $qrq=rqr$ and the fact that $r$ squares to the identity, we have that

    $$
    \underline{rqrp}q=pr\underline{qrq}=pr^2qr=pqr.
    $$

    Multiplying both sides by $r$ on the left, and noting that $r$ has order $2$, we conclude that $qrpq=rpqr$, i.e. the relation from Definition~\ref{defn_GQ_ass_group}\ref{item_marked_cycle} is satisfied.
    This completes the proof of the result.

\begin{figure}[ht]
\scalebox{1.2}{
    \centering
 \begin{tikzpicture}[scale=2,
  quiverarrow/.style={black,-latex,shorten <=-4pt, shorten >=-4pt},
  mutationarc/.style={dashed, red, very thick},
  arc/.style={dashed, black},
  bluearc/.style={thick, blue,shorten <=-4pt, shorten >=-4pt},
   mutationarccone/.style={dashed, red, very thick, shorten >=-4pt},
  point/.style={gray},
  vertex/.style={black},
  conepoint/.style={gray, circle, draw=gray!100, fill=white!100, thick, inner sep=1.5pt},
  db/.style={thick, double, double distance=1.3pt, shorten <=-6pt},
  line/.style={black, thick, shorten <=-8pt, shorten >=-8pt},
 circledvertex/.style={circle, draw=black!100, fill=white!100, thick, inner sep=1.5pt}
  ]
 \begin{scope}
  \node[point] (p0) at (0,0) {$\bullet$};
  \node[point] (p1) at (0.5,0.866) {$\bullet$};
  \node[point] (p2) at (1,0) {$\bullet$};
  \node[vertex,blue] (b0) at (0.5,0.28) {$\bullet$};
  \node[vertex,blue] (b1) at (1,0.6) {$\bullet$};
  \node[vertex,blue] (b2) at (0,0.6) {$\bullet$};
  \node[vertex,blue] (b3) at (0.5,-0.25) {$\bullet$};
  \draw[bluearc](b0) -- (b1);
  \draw[bluearc](b0) -- (b2);
  \draw[bluearc](b0) -- (b3);
  \draw[arc](p0) -- (p1);
  \draw[arc](p1) -- (p2);
  \draw[arc](p2) -- (p0); 
  \node[vertex] (v0) at (0.25,0.433) {$\bullet$};
  \node[vertex] (v1) at (0.75,0.433) {$\bullet$};
  \node[vertex] (v2) at (0.5,0) {$\bullet$};
  \draw[quiverarrow](v0) -- (v2);
  \draw[quiverarrow](v2) -- (v1);
  \draw[quiverarrow](v1) -- (v0);
  \node[above] at  ($(b0)! 0.5!(b1)$) {\tiny $s$};
  \node[above] at  ($(b0)! 0.5!(b2)$) {\tiny $t$};
  \node[below right] at  ($(b0)! 0.5!(b3)$) {\tiny $u$};
\end{scope}
\begin{scope}[xshift=3cm, yshift=-0.2cm, scale=0.8]
  \node[point] (p0) at (0,0) {$\bullet$};
  \node[conepoint] (p1) at (0,0.7) {$\bullet$};
  \node[point] (p2) at (0,1.4) {$\bullet$};
 \draw[arc] (p0) -- (p1);
   \draw[arc,shorten <=-2pt, shorten >=-2pt] (p0) .. controls +(0:1) and +(360:1) .. (p2);
  \draw[arc, shorten <=-2pt, shorten >=-2pt] (p0) .. controls +(180:1) and +(180:1) .. (p2);
\node[vertex, blue, label=
{[label distance=-5pt]90:{}}] (A) at (-1.1,0.9) {$\bullet$};
\node[vertex, blue, label=
{[label distance=-5pt]90:{}}] (B) at (1.1,0.9) {$\bullet$};
\node[vertex, blue, label=
{[label distance=-5pt]90:{}}] (C) at (0,1) {$\bullet$};
\draw[bluearc] (A)--(C);
\draw[bluearc] (B)--(C);
\draw[bluearc] (0,0.7) ellipse (0.2cm and 0.3cm);
  \begin{scope}
  \node[vertex, label=
{[label distance=-7pt]120:{\tiny $r$}}] (v0) at (-0.75,0.9) {$\bullet$};
  \node[vertex, label=
{[label distance=-7pt]60:{\tiny $q$}}] (v1) at (0.75,0.9) {$\bullet$};
  \node[circledvertex, label=
{[label distance=-4pt]-30:{\tiny $p$}}] (v2) at (0,0.3) {$\bullet$};
  \draw[quiverarrow,  shorten >=1pt](v0) -- (v2);
  \draw[quiverarrow, shorten <=2pt](v2) -- (v1);
  \draw[quiverarrow] (0.6,1.1) arc
	[start angle=10,
		end angle=170,
		x radius=0.6cm,
		y radius =0.2cm
	] ;
  \end{scope}
\end{scope}
\end{tikzpicture}}
\caption{Two possible local behaviours appearing in $T$. The dashed arcs are arcs in $T$ (the arcs shown on the boundary are also allowed to be boundary segments). The solid edges are edges in $D_T$ and edges in $Q_T$ are oriented.}
\label{fig:puzzlepiecesbraids}
\end{figure}
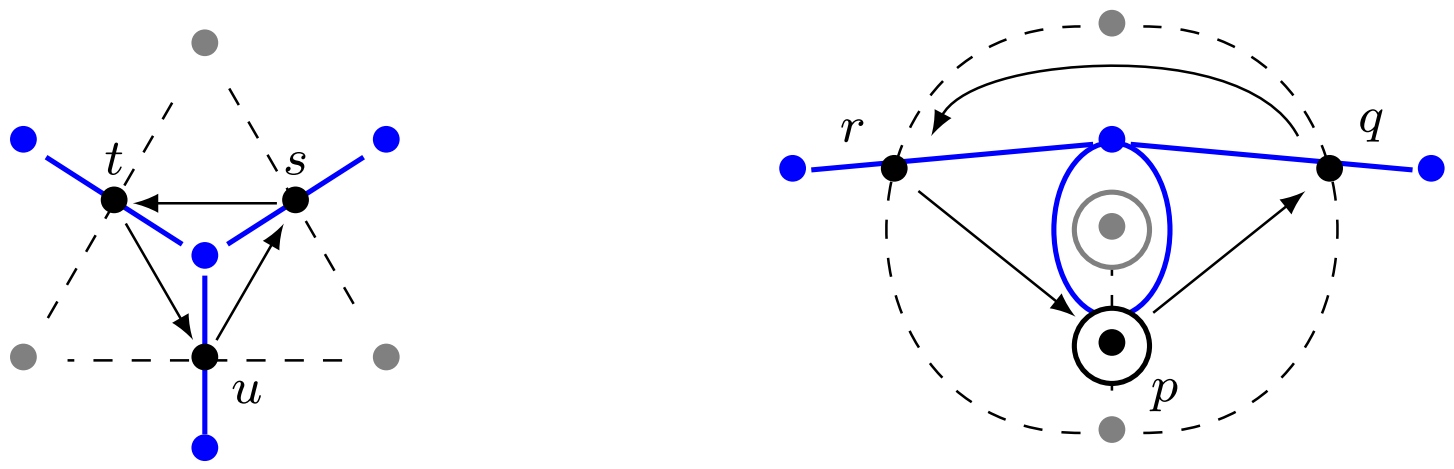
\end{proof}

\begin{theorem}\label{thm_reflection_interpretationGd1n}
    In the situation of Setup~\ref{setup_reflections_Gd1n}, there is an isomorphism of groups $\nu: G'_{Q_T}\rightarrow G(d,1,n)$ sending the generator of $G'_{Q_T}$ associated to vertex $v$ in $Q_T$ to the reflection associated to the edge in $D_T$ that is the dual of $v$.
\end{theorem}

\begin{proof}
    Let $R_T$ be the set of reflections associated to the edges in $D_T$, as in Setup~\ref{setup_reflections_Gd1n}. 
    By Proposition~\ref{prop:reflections_gen_relns_Gd1n}, these reflections satisfy the defining relations of $G'_{Q_T}$, so there is a group homomorphism $\nu:G'_{Q_T}\rightarrow G(d,1,n)$ sending the generator of $G'_{Q_T}$ associated to vertex $v$ in $Q_T$ to the reflection associated to the edge in $D_T$ that is the dual of $v$.
    By Lemma~\ref{lemma_braidgraph_rootedtree}, $D_T$ is a tree with a single loop at one of its vertices.
    By assumption in the setup, the reflection $s(l)=s(i;c(l))$ associated to the loop is such that $c(l)$ is coprime to $d$ and hence $s(l)$ is a reflection of type II order $d$.
    Hence, by Theorem~\ref{thm_shi_generatingGd1n}, $R_T$ generates $G(d,1,n)$ and so $\nu$ is surjective.
    By Theorem~\ref{thm:Gd1npresentation}, $|G'_{Q_T}|=|G(d,1,n)|$, so $\nu$ is also injective, concluding the proof.
\end{proof}

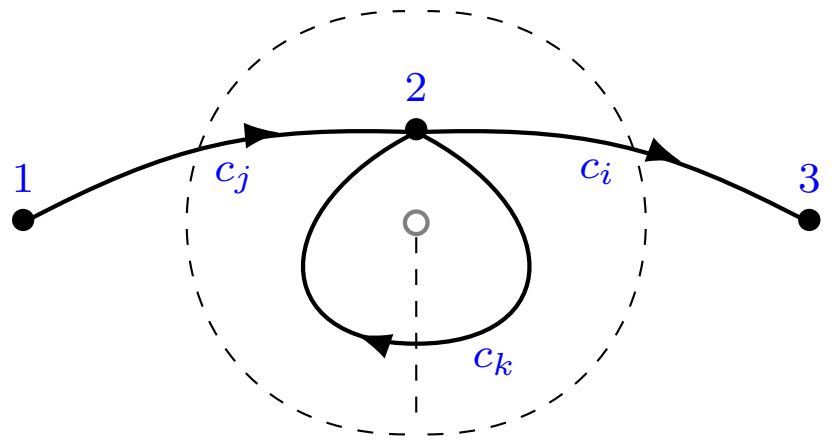
\begin{figure}[ht]
\centering
\scalebox{1}{
\begin{tikzpicture}[blue, scale=2,
  quiverarrow/.style={black, -latex},
  mutationarc/.style={dashed, red, very thick},
  arc/.style={dashed, black},
  point/.style={gray},
  line/.style={black, thick, shorten <=-8pt, shorten >=-8pt},
  vertex/.style={black},
  conepoint/.style={gray, circle, draw=gray!100, fill=white!100, thick, inner sep=1.5pt},
  db/.style={thick, double, double distance=1.3pt, shorten <=-6pt},
  circledvertex/.style={circle, draw=black!100, fill=white!100, thick, inner sep=1.5pt}
  ]
\begin{scope}[xshift=3cm]
\node[vertex, label=
{[label distance=-5pt]90:{\tiny $2$}}] (v2) at (0,1) {$\bullet$};
\node[vertex, label=
{[label distance=-5pt]90:{\tiny $1$}}] (v1) at (-1.3,0.7) {$\bullet$};
\node[vertex, label=
{[label distance=-5pt]90:{\tiny $3$}}] (v3) at (1.3,0.7) {$\bullet$};
\draw[line,
postaction={decorate, decoration={markings,mark=at position 0.7 with {\arrow{Latex}}}}] (v1) to[bend left=15] (v2);
\draw[line,postaction={decorate, decoration={markings,mark=at position 0.7 with {\arrow{Latex}}}}] (v2) to[bend left=15] (v3);
\coordinate (tip) at (0,0.3) {};
\draw[line,postaction={decorate, decoration={markings,mark=at position 0.6 with {\arrow{Latex}}}}]
(v2)
.. controls +(0.5,-0.25) and +(0.5,0) ..
(tip)
.. controls +(-0.5,0) and +(-0.5,-0.25) ..
(v2);
 \node[point] (p0) at (0,0) {};
 \node[conepoint] (p1) at (0,0.7) {};
 \node[point] (p2) at (0,1.4) {};
 \draw[arc] (p0) -- (p1);
   \draw[arc,shorten <=-2pt, shorten >=-2pt] (p0) .. controls +(0:1) and +(360:1) .. (p2);
  \draw[arc, shorten <=-2pt, shorten >=-2pt] (p0) .. controls +(180:1) and +(180:1) .. (p2);
\node[vertex, label=
{[label distance=-5pt]90:{\tiny $c_i$}}] (ci) at  (0.6,0.77) {};
\node[vertex, label=
{[label distance=-5pt]90:{\tiny $c_j$}}] (cj) at  (-0.6,0.74) {};
\node[vertex, label=
{[label distance=-5pt]90:{\tiny $c_k$}}] (ck) at  (0.26,0.14) {};{};
\end{scope}
 \end{tikzpicture}}
\caption{Braid graph in the situation of Definition~\ref{defn_GQ_ass_group}\ref{item_marked_cycle}.}
\label{fig:braidgraph3cycle}
\end{figure}

We make the following observation.
\begin{corollary}
\label{cor:missingcycle}
Let $T$ be a triangulation of $(S,M)$, with quiver $Q_T$ and let $G'_{Q_T}$ be the group defined as in Definition~\ref{def:GprimeQT}. Then, in the situation of Definition~\ref{defn_GQ_ass_group}(\ref{item_marked_cycle}),
we have $s_ks_is_js_k\not=s_is_js_ks_i$ and $s_ks_is_js_k\not=s_js_ks_is_j$.
\end{corollary}
\begin{proof}
An oriented $3$-cycle arising in $Q_T$ as in Definition~\ref{defn_GQ_ass_group}(\ref{item_marked_cycle}) arises from a puzzle piece as in Figure~\ref{fig:puzzlepieces_quiver}.
In Figure~\ref{fig:braidgraph3cycle} we draw the corresponding part of the braid graph, $D_T$, where we have chosen a numbering of the vertices.
Note that $\nu(s_i)=s(2,3;c_i)$, $\nu(s_j)=r(1,2;c_j)$, and
$\nu(s_k)=s(2;c_k)$, where $\nu$ is the isomorphism from Theorem~\ref{thm:Gd1npresentation}. We can then compute the following:
\begin{align*}
\nu(s_is_js_ks_i) &=s(2,3;c_i)s(1,2;c_j)s(2;c_k)s(2,3;c_i)=
{\begin{pmatrix} 0 & 0 & x^{c_k-c_i-c_j} \\ 0 & 1 & 0 \\
x^{c_i+c_j} & 0 & 0 \end{pmatrix}} \\
\nu(s_js_ks_is_j) &=s(1,2;c_j)s(2;c_k)s(2,3;c_i)s(1,2;c_j)=
{\begin{pmatrix} 0 & 0 & x^{c_k-c_i-c_j} \\ 0 & 1 & 0 \\
x^{c_i+c_j} & 0 & 0 \end{pmatrix}} \\
\nu(s_ks_is_js_k) &=s(2;c_k)s(2,3;c_i)s(1,2;c_j)s(2;c_k)=
{\begin{pmatrix} 0 & x^{c_k-c_j} & 0 \\ 0 & 0 & x^{c_k-c_i} \\
x^{c_i+c_j} & 0 & 0 \end{pmatrix}}, \\
\end{align*}
giving the result.
\end{proof}

\begin{remark}
Note that Corollary~\ref{cor:missingcycle} implies that the same result holds for $G_{Q_T}$, since $G'_{Q_T}$ is obtained from $G_{Q_T}$ by adding relations.
\end{remark}

\section{Presentations of \texorpdfstring{$G(\infty,\infty,n)$}{G(infinity,infinity,n)} and \texorpdfstring{$B(\infty,\infty,n)$}{B(infinity,infinity,n)}}
\label{sec:Ginftyinftyn}
In this section, we give presentations of $G(\infty,\infty,n)$ and $B(\infty,\infty,n)$.

A presentation of $G(\infty,\infty,n)$ was given by Shi as follows:

\begin{theorem} \cite[\S3.4]{shi02}
\label{thm:Ginfty}
The group $G(\infty,\infty,n)$ can be presented as the group with generators $t_0,t_1,s_3,s_4,\ldots ,s_n$ subject to the relations:
\begin{itemize}
\item[(a)] $s_is_j=s_js_i$ for $3\leq i,j\leq n$, $|i-j|>1$;
\item[(b)] $s_is_js_i=s_js_is_j$ for $3\leq i,j\leq n$, $|i-j|=1$;
    \item[(c)] $s_3t_is_3=t_is_3t_i,\ i=0,1$;
    \item[(d)] $s_jt_i=t_is_j$, $i=0,1$, $4\leq j\leq n$;
    \item[(e)] $s_3t_1t_0s_3t_1t_0=t_1t_0s_3t_1t_0s_3$;
    \item[(f)] $t_0^2=t_1^2=e$ and $s_i^2=e$, $i=3,\ldots ,n$.
\end{itemize}
\end{theorem}

In this picture, $s_j$ corresponds to the $n\times n$ permutation matrix associated to the permutation $(j\,j+1)$ and $t_i$ corresponds to the matrix:

$$
\begin{pNiceArray}{cc|ccc}
  0 & x^{-i} & \Block{2-3}<\large>{\mathbf{0}} & &  \\
  x^i & 0 & & & \\
  \hline
 \Block{2-2}<\large>{\mathbf{0}} && \Block{2-3}<\large>{I_{n-2}} & & \\
&&&&
\end{pNiceArray},
$$
where $I_{n-2}$ denotes the $(n-2)\times (n-2)$ identity matrix. 

\begin{defn}~\cite[\S3.6]{shi02}
\label{def:Binfty}
The braid group $B(\infty,\infty,n)$ associated to $G(\infty,\infty,n)$ is defined with the same generators as in Theorem~\ref{thm:Ginfty} but with relations (a) to (e) only.
\end{defn}

We consider a disk $S$ with an interior puncture
and a set $M$ of $n\geq 2$ marked points on its boundary. We regard the puncture as a marked point and consider tagged triangulations of $(S,M)$.
We will associate a decorated quiver $Q_T$ to each tagged triangulation $T$ of $(S,M)$ in the sense of~\cite[Sect.\ 7]{FST08}, adapting~\cite[\S3.1]{fedelemarsh} to this case.

Let $T$ be a tagged triangulation of $(S,M)$, as in~\cite[Sect.\ 7]{FST08}. Let $B_T$ be the skew-symmetric matrix associated to $T$ in~\cite[Rk.\ 4.2]{FST08}, and let $\widetilde{Q}_T$ be the corresponding quiver.

\begin{defn}\label{defn_quiver_on_disc}
We associate a quiver $Q_T$ to $T$ by modifying $\widetilde{Q}_T$ as follows.

If $T$ contains precisely two arcs incident with the puncture then we draw a double edge pointing towards the puncture from each vertex labelling an arc in the triangulation $T$ bounding a region in the complement that has the puncture on its boundary. We also add an unoriented edge, labelled $\infty$, between these two vertices.

If the triangulation has at least $3$ arcs adjacent to the cone point, there will be an oriented cycle between the corresponding vertices in $\widetilde{Q}_T$.
We put the label
$\begin{tikzpicture}[scale=1,
conepoint/.style={gray, circle, draw=gray!100, fill=white!100, thick, inner sep=1.5pt}]
\node[conepoint]  at (0,-0.2) {\scriptsize $\bullet$};
\end{tikzpicture}$
in the middle of such a cycle. Note that there is at most one such labelled cycle.
\end{defn}

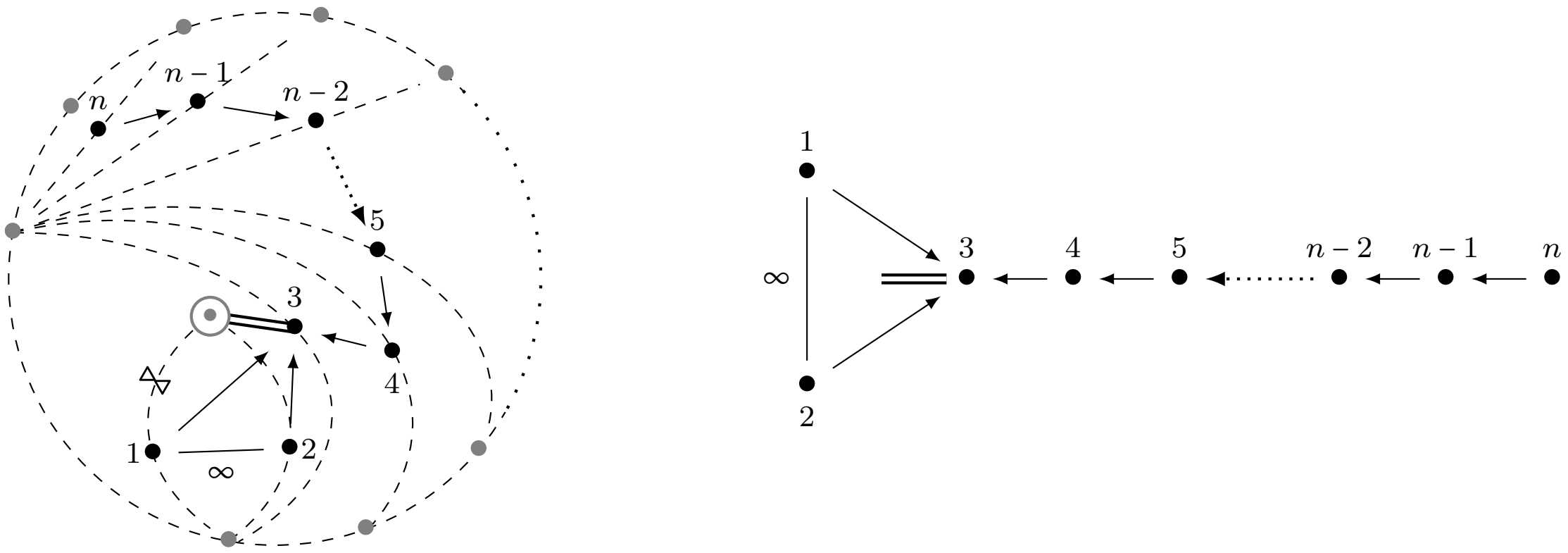
\begin{figure}[ht]\scalebox{1}{
    \centering
 \begin{tikzpicture}[scale=1,
  quiverarrow/.style={black, -latex},
  iquiverarrow/.style={black, -latex, <-},
  mutationarc/.style={dashed, red, very thick},
  arc/.style={dashed, black},
  point/.style={gray},
  vertex/.style={black},
  conepoint/.style={gray, circle, draw=gray!100, fill=white!100, thick, inner sep=1.5pt},
  db/.style={thick, double, double distance=1.3pt, shorten <=-6pt}
  ]
 \begin{scope}
\draw[dashed](0,0) circle (2.5cm);
\draw[very thick, white] ([shift=(45:2.5cm)]0,0) arc (45:-30:2.5cm);
\draw[thick, loosely dotted] ([shift=(45:2.5cm)]0,0) arc (45:-30:2.5cm);
\node[point] (p0) at (170:2.5cm) {$\bullet$};
\node[point] (p1) at (140:2.5cm) {$\bullet$};
\node[point] (p2) at (110:2.5cm) {$\bullet$};
\node[point] (p3) at (80:2.5cm) {$\bullet$};
\node[point] (p4) at (50:2.5cm) {$\bullet$};
\node[point] (p5) at (-40:2.5cm) {$\bullet$};
\node[point] (p6) at (-70:2.5cm) {$\bullet$};
\node[point] (p7) at (-100:2.5cm) {$\bullet$};
\draw[arc](p0)--(p2);
\draw[arc](p0)--(p3);
\draw[arc](p0)--(p4);
 \draw[dashed] (p7) arc
	[start angle=-40,
		end angle=40,
		x radius=2.5cm,
		y radius =1.55cm
	] ;
 \draw[dashed] (-150:0.7cm) arc
	[start angle=140,
		end angle=220,
		x radius=2.5cm,
		y radius =1.55cm
	] ;
  \draw[thick, double, double distance=1.3pt] (-68:0.5cm)--(210:0.7cm);
  \node[conepoint] (c) at (-150:0.7cm) {\scriptsize $\bullet$};
  \draw[dashed] (p0) arc
	[start angle=90,
		end angle=-45,
		x radius=3cm,
		y radius =1.7cm
	] ;
 \draw[dashed] (p0) arc
	[start angle=110,
		end angle=-30,
		x radius=2.8cm,
		y radius =1.9cm
	] ;
  \draw[dashed] (p0) arc
	[start angle=120,
		end angle=-10,
		x radius=3cm,
		y radius =1.8cm
	] ;
 \node[point] at (-100:2.5cm) {$\bullet$};
 \node[point] at (170:2.5cm) {$\bullet$};
 \node[vertex, label=
{[label distance=-5pt]90:{\tiny $n$}}] (w1) at  ($(p0)! 0.5!(p2)$) {$\bullet$};
 \node[vertex, label=
{[label distance=-5pt]90:{\tiny $n-1$}}] (w2) at  ($(p0)! 0.6!(p3)$) {$\bullet$};
 \node[vertex, label=
{[label distance=-5pt]90:{\tiny $n-2$}}] (w3) at  ($(p0)! 0.7!(p4)$) {$\bullet$};
 \node[vertex, label=
{[label distance=-5pt]90:{\tiny $5$}}] (w4) at  (15:1cm) {$\bullet$};
 \node[vertex, label=
{[label distance=-5pt]-90:{\tiny $4$}}] (w5) at  (-32:1.3cm) {$\bullet$};
 \node[vertex, label=
{[label distance=-5pt]90:{\tiny $3$}}] (w6) at  (-68:0.5cm) {$\bullet$};
 \node[vertex, label=
{[label distance=-8pt]0:{\tiny $2$}}] (w7) at  (-85:1.6cm) {$\bullet$};
 \node[vertex, label=
{[label distance=-8pt]180:{\tiny $1$}}] (w8) at  (-125:2cm) {$\bullet$};
 \draw[quiverarrow] (w1)--(w2);
 \draw[quiverarrow] (w2)--(w3);
 \draw[quiverarrow, dotted, thick] (w3)--(w4);
 \draw[quiverarrow] (w4)--(w5);
 \draw[quiverarrow] (w5)--(w6);
 \draw[quiverarrow] (w7)--(w6);
 \draw[quiverarrow] (w8)--(w6);
 \draw[-] (w8)--(w7);
 \node[below] at  ($(w8)! 0.5!(w7)$) {\tiny $\infty$};
  \node[rotate=-90] at (-1.2,-0.9) {\rotatebox{-60}{$\smalltriangleright$}};
  \node[rotate=-90] at (-1.06,-0.99) {\rotatebox{-60}{$\smalltriangleleft$}};
 \end{scope}
 \begin{scope}[xshift=5cm]
\node[vertex, label=
{[label distance=-5pt]90:{\tiny $1$}}] (w8) at  (0,1) {$\bullet$};
 \node[vertex, label=
{[label distance=-5pt]-90:{\tiny $2$}}] (w7) at  (0,-1) {$\bullet$};
 \node[vertex, label=
{[label distance=-5pt]90:{\tiny $3$}}] (w6) at  (1.5,0) {$\bullet$};
 \node[vertex, label=
{[label distance=-5pt]90:{\tiny $4$}}] (w5) at  (2.5,0) {$\bullet$};
 \node[vertex, label=
{[label distance=-5pt]90:{\tiny $5$}}] (w4) at  (3.5,0) {$\bullet$};
 \node[vertex, label=
{[label distance=-5pt]90:{\tiny $n-2$}}] (w3) at  (5,0) {$\bullet$};
 \node[vertex, label=
{[label distance=-5pt]90:{\tiny $n-1$}}] (w2) at  (6,0) {$\bullet$};
 \node[vertex, label=
{[label distance=-5pt]90:{\tiny $n$}}] (w1) at  (7,0) {$\bullet$};
\draw[quiverarrow] (w1)--(w2);
 \draw[quiverarrow] (w2)--(w3);
 \draw[quiverarrow, dotted, thick] (w3)--(w4);
 \draw[quiverarrow] (w4)--(w5);
 \draw[quiverarrow] (w5)--(w6);
 \draw[quiverarrow] (w7)--(w6);
 \draw[quiverarrow] (w8)--(w6);
 \draw[-] (w8)--(w7);
 \draw[db] (1.1,0)--(0.7,0);
 \node[left] at  ($(w8)! 0.5!(w7)$) {\tiny $\infty$};
 \end{scope}
 \end{tikzpicture}}
 \caption{Tagged triangulation $\widetilde{T_0}$ of a punctured disk giving rise to the presentation of $B(\infty,\infty,n)$ given by Shi~\cite[(3.6.4)]{shi02}.}
\label{fig:triangulationshiGinftyinftyn}
\end{figure}

\begin{defn}\label{defn_GQ_associated_group}
  Let $Q$ be a quiver as in Definition~\ref{defn_quiver_on_disc} and $G_Q$ be the group with generators $S_Q=\{s_i\}_{i\in Q_0}$ subject to the following relations:
  \begin{enumerate}
      \item\label{item_commutation} $s_is_j=s_js_i$ if $i$ and $j$ are vertices with no arrows between them,
      \item\label{item_braid} $s_is_js_i=s_js_is_j$ if there is an arrow between $i$ and $j$ (in either direction).
      \item\label{item_cycle}  $s_is_js_ks_i=s_js_ks_is_j=s_ks_is_js_k$ if $Q$ contains an oriented $3$-cycle with no label $\begin{tikzpicture}[scale=1,
conepoint/.style={gray, circle, draw=gray!100, fill=white!100, thick, inner sep=1.5pt}]
\node[conepoint]  at (0,-0.2) {\scriptsize $\bullet$};
\end{tikzpicture}$ in the middle of the form
$$
      
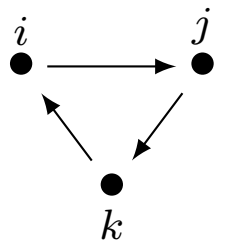
\begin{tikzpicture}[scale=1,
  quiverarrow/.style={black,-latex,shorten <=-4pt, shorten >=-4pt},
  mutationarc/.style={dashed, red, very thick, shorten <=-4pt, shorten >=-4pt},
  mutationarccone/.style={dashed, red, very thick, shorten >=-4pt},
  arc/.style={dashed, black, shorten <=-4pt, shorten >=-4pt},
  arccone/.style={dashed, black, shorten >=-4pt},
  point/.style={gray},
  vertex/.style={black},
  conepoint/.style={gray, circle, draw=gray!100, fill=white!100, thick, inner sep=1.5pt},
  db/.style={thick, double, double distance=1.3pt, shorten <=-6pt}
  ]
\node (j2) at (0,0) {$\bullet$};
\node [above] at (j2) {\tiny {$i$}}; 
\node (i2) at (1.2,0) {$\bullet$};
\node [above] at (i2) {\tiny {$j$}};
\node (k2) at (0.6,-0.8) {$\bullet$};
\node[below] at (k2) {\tiny {$k$}};
\draw [quiverarrow, shorten <=-2pt, shorten >=-2pt] (k2) -- (j2);
\draw [quiverarrow, shorten <=-2pt, shorten >=-2pt] (i2) -- (k2);
\draw [quiverarrow, shorten <=-2pt, shorten >=-2pt] (j2) -- (i2);
 \end{tikzpicture}
$$
\item\label{item_doubleedge} $s_ks_is_js_ks_is_j=s_is_js_ks_is_js_k$ if the vertices $i,j,k$ appear in either of the following configurations in $Q$
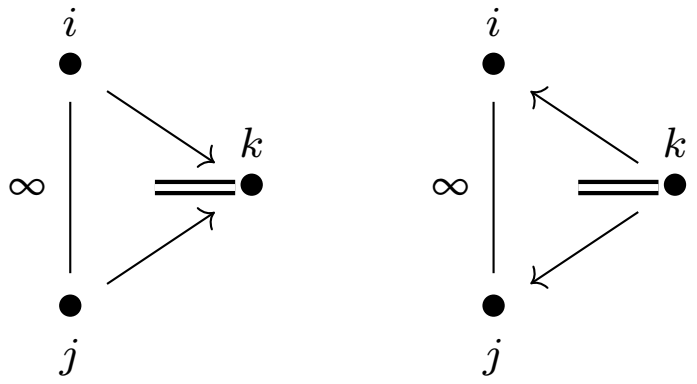
$$
 \begin{tikzpicture}[scale=0.8,
  quiverarrow/.style={black,-latex,shorten <=-4pt, shorten >=-4pt},
  mutationarc/.style={dashed, red, very thick, shorten <=-4pt, shorten >=-4pt},
  mutationarccone/.style={dashed, red, very thick, shorten >=-4pt},
  arc/.style={dashed, black, shorten <=-4pt, shorten >=-4pt},
  arccone/.style={dashed, black, shorten >=-4pt},
  point/.style={gray},
  vertex/.style={black},
  conepoint/.style={gray, circle, draw=gray!100, fill=white!100, thick, inner sep=1.5pt},
  db/.style={thick, double, double distance=1.3pt, shorten <=-6pt}
  ]
\begin{scope}
\node[vertex, label=
{[label distance=-5pt]90:{\tiny $i$}}] (w8) at  (0,1) {$\bullet$};
 \node[vertex, label=
{[label distance=-5pt]-90:{\tiny $j$}}] (w7) at  (0,-1) {$\bullet$};
 \node[vertex, label=
{[label distance=-5pt]90:{\tiny $k$}}] (w6) at  (1.5,0) {$\bullet$};
 \draw[->] (w7)--(w6);
 \draw[->] (w8)--(w6);
 \draw[-] (w8)--(w7);
 \draw[db] (1.1,0)--(0.7,0);
 \node[left] at  ($(w8)! 0.5!(w7)$) {\tiny $\infty$};
 \end{scope}
\begin{scope}[xshift=3.5cm]
\node[vertex, label=
{[label distance=-5pt]90:{\tiny $i$}}] (w8) at  (0,1) {$\bullet$};
 \node[vertex, label=
{[label distance=-5pt]-90:{\tiny $j$}}] (w7) at  (0,-1) {$\bullet$};
 \node[vertex, label=
{[label distance=-5pt]90:{\tiny $k$}}] (w6) at  (1.5,0) {$\bullet$};
 \draw[<-] (w7)--(w6);
 \draw[<-] (w8)--(w6);
 \draw[-] (w8)--(w7);
 \draw[db] (1.1,0)--(0.7,0);
 \node[left] at  ($(w8)! 0.5!(w7)$) {\tiny $\infty$};
 \end{scope}
\end{tikzpicture}
$$
Note that $s_i$ appears before $s_j$ in the relation because $i$ appears to the right of the double edge.
\item\label{item_broken4cycle} $s_is_js_ks_ls_is_j=s_ls_is_js_ks_ls_i$ and $s_js_ks_ls_is_js_k=s_ks_ls_is_js_ks_l$ if the vertices $i,j,k,l$ appear as follows in $Q$
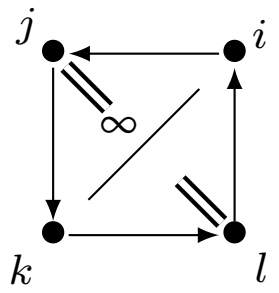
$$
      \begin{tikzpicture}[scale=1.2,
  quiverarrow/.style={black,-latex,shorten <=-4pt, shorten >=-4pt},
  mutationarc/.style={dashed, red, very thick, shorten <=-4pt, shorten >=-4pt},
  mutationarccone/.style={dashed, red, very thick, shorten >=-4pt},
  arc/.style={dashed, black, shorten <=-4pt, shorten >=-4pt},
  arccone/.style={dashed, black, shorten >=-4pt},
  point/.style={gray},
  vertex/.style={black},
  conepoint/.style={gray, circle, draw=gray!100, fill=white!100, thick, inner sep=1.5pt},
  db/.style={thick, double, double distance=1.3pt, shorten <=-6pt}
  ]
 \node[vertex, label=
{[label distance=-10pt]225:{\tiny $k$}}] (vk) at (0,0) {$\bullet$};
 \node[vertex, label={[label distance=-10pt]115:{\tiny $j$}}] (vj) at (0,1) {$\bullet$};
 \node[vertex, label=
{[label distance=-10pt]75:{\tiny $i$}}] (vi) at (1,1) {$\bullet$};
 \node[vertex, label=
{[label distance=-8pt]290:{\tiny $l$}}] (vl) at (1,0) {$\bullet$};
 \draw[quiverarrow] (vi) -- (vj);
 \draw[quiverarrow] (vj) -- (vk);
 \draw[quiverarrow] (vk) -- (vl);
 \draw[quiverarrow] (vl) -- (vi);
 \draw[-] (vi) -- (vk);
 \node[left] at  ($(vi)! 0.4!(vk)$) {\tiny $\infty$};
 \draw[db] (vj)--(0.3,0.7);
  \draw[db] (vl)--(0.7,0.3);
 \end{tikzpicture}
$$
  \end{enumerate}
\end{defn}

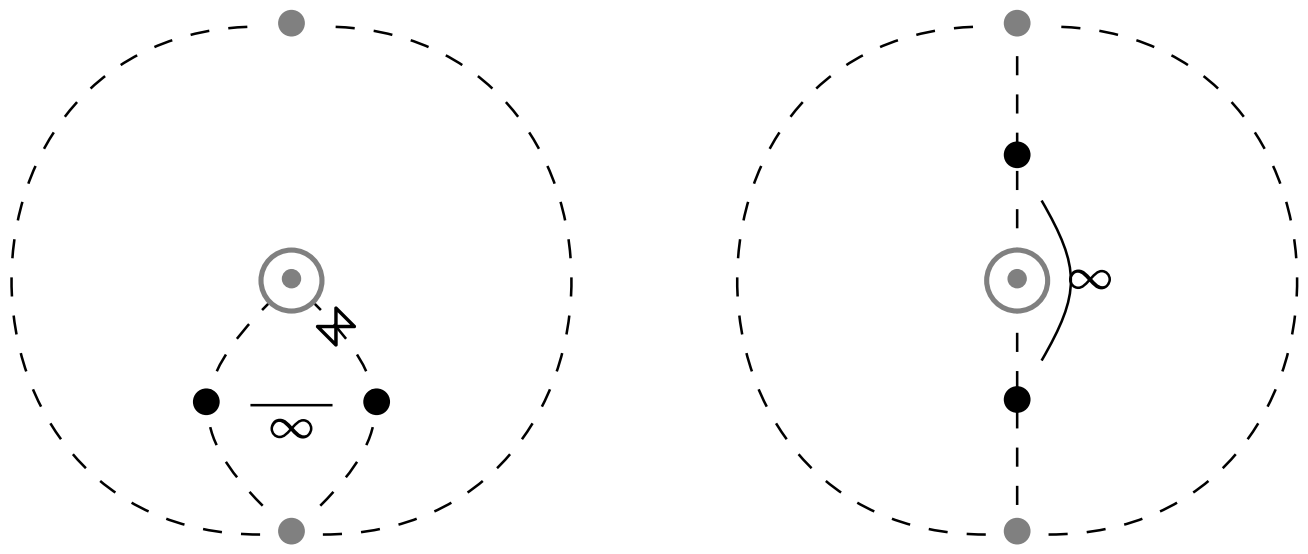
\begin{figure}[ht]
\scalebox{1.2}{
    \centering
 \begin{tikzpicture}[scale=2,
  quiverarrow/.style={black,-latex,shorten <=-4pt, shorten >=-4pt},
  mutationarc/.style={dashed, red, very thick},
  arc/.style={dashed, black},
  point/.style={gray},
  vertex/.style={black},
  conepoint/.style={gray, circle, draw=gray!100, fill=white!100, thick, inner sep=1.5pt},
  db/.style={thick, double, double distance=1.3pt, shorten <=-6pt}
  ]
\begin{scope}[xshift=2cm]
  \node[point] (p0) at (0,0) {$\bullet$};
  \node[conepoint] (p1) at (0,0.7) {\tiny $\bullet$};
  \node[point] (p2) at (0,1.4) {$\bullet$};
  \draw[arc, shorten <=-3pt, shorten >=0pt] (p0) .. controls +(135:0.4) and +(225:0.4) ..
  coordinate[midway](m1) (p1);
 \draw[arc,shorten <=-3pt, shorten >=0pt] (p0) .. controls +(45:0.4) and +(315:0.4) .. coordinate[midway](m2) coordinate[pos=0.9](n1) (p1);
\draw[arc, shorten <=-2pt, shorten >=-2pt] (p0) .. controls +(180:1) and +(180:1) .. coordinate[midway](m3) (p2);
\draw[arc,shorten <=-2pt, shorten >=-2pt] (p0) .. controls +(0:1) and +(360:1) .. coordinate[midway](m4) (p2);
\node[vertex,rotate=45](t1) at (n1) {$\bowtie$};
\node[vertex](w1) at (m1) {$\bullet$};
\node[vertex](w2) at (m2) {$\bullet$};
\draw (w1) to node[midway,below=-2pt]{\tiny $\infty$} (w2);
\end{scope}
\begin{scope}[xshift=4cm]
  \node[point] (p0) at (0,0) {$\bullet$};
  \node[conepoint] (p1) at (0,0.7) {\tiny $\bullet$};
  \node[point] (p2) at (0,1.4) {$\bullet$};
  \draw[arc, shorten <=-2pt, shorten >=0pt] (p0) --  coordinate[midway](m1) (p1);
 \draw[arc,shorten <=-2pt, shorten >=0pt] (p2) --coordinate[midway](m2) (p1);
\draw[arc, shorten <=-2pt, shorten >=-2pt] (p0) .. controls +(180:1) and +(180:1) .. coordinate[midway](m3) (p2);
\draw[arc,shorten <=-2pt, shorten >=-2pt] (p0) .. controls +(0:1) and +(360:1) .. coordinate[midway](m4) (p2);
\node[vertex](x1) at (m1) {$\bullet$};
\node[vertex](x2) at (m2) {$\bullet$};
\draw (x1) .. controls +(60:0.35) and +(-60:0.35) .. coordinate[midway,right=3pt](m12)(x2);
\node at (m12){\tiny $\infty$};
\end{scope}
\end{tikzpicture}}
\caption{Tagged triangulations in the case $n=2$.}
\label{fig:n2case}
\end{figure}

\begin{remark}
\label{rem:n2case}
Note that when $n=2$, the only possible tagged triangulations are the two figures in Figure~\ref{fig:n2case}, with the outer edges part of the boundary, or the same figures with tags flipped. In each case, the corresponding quiver is a pair of vertices connected by an unoriented edge labelled $\infty$, and the corresponding group is free on the generators $s_1$ and $s_2$.
\end{remark}

\begin{remark}\label{rem:initial_triangulation}
See Figure~\ref{fig:triangulationshiGinftyinftyn} for an example of Definition~\ref{defn_quiver_on_disc}: we give a tagged triangulation $\widetilde{T_0}$ of a punctured disk with $n$ marked points on its boundary and show the corresponding quiver, $Q_{\widetilde{T_0}}$, following the rules of Definition~\ref{defn_quiver_on_disc}.
The associated group $G_{Q_{\widetilde{T_0}}}$ with generators and relations as in Definition~\ref{defn_GQ_associated_group} is exactly the presentation of the group $B(\infty,\infty,n)$ given by Shi (see Definition~\ref{def:Binfty}).
\end{remark}

We next consider mutation of quivers and triangulations.
By~\cite[\S7]{FST08}, given a tagged triangulation $T$ of the disk $S$, and a choice of tagged or untagged arc, there is a unique tagged triangulation which coincides with $T$ except for this arc, i.e. the flip of $T$ at the given arc.

\begin{lemma}
\label{lem:flipmutationGinftyinftyn}
Let $T$ and $T'$ be tagged triangulations of $S$ such that $T'$ is obtained from $T$ by flipping the arc $\alpha$ as in~\cite[\S7]{FST08}. Let $Q_T$ and $Q_{T'}$ be the corresponding quivers as in Definition~\ref{defn_quiver_on_disc}. Then 
the quiver $Q_{T'}$ can be obtained from the quiver $Q_T$ by applying the mutation rule in~\cite[Definition 3.9]{fedelemarsh}, modified by replacing the conepoint with the puncture whenever it is mentioned.
\end{lemma}

\begin{theorem}
\label{thm:Binftypresentation}
Let $T$ be any tagged triangulation of $(S,M)$, and $Q_T$ the associated quiver. Then $G_{Q_T}$ is isomorphic to the braid group $B(\infty,\infty,n)$, and thus gives a presentation for $B(\infty,\infty,n)$.
\end{theorem}
\begin{proof}
Note that, in all the mutations in~\cite[\S3]{fedelemarsh} used in the proof of~\cite[Thm.\ 3.36]{fedelemarsh}, the relations for the mutated quiver not involving the parameter $d$ follow from the original relations not involving $d$. Hence, the proof goes through as in~\cite[\S3]{fedelemarsh} using Remark~\ref{rem:initial_triangulation} and mutation in the same way.
\end{proof}

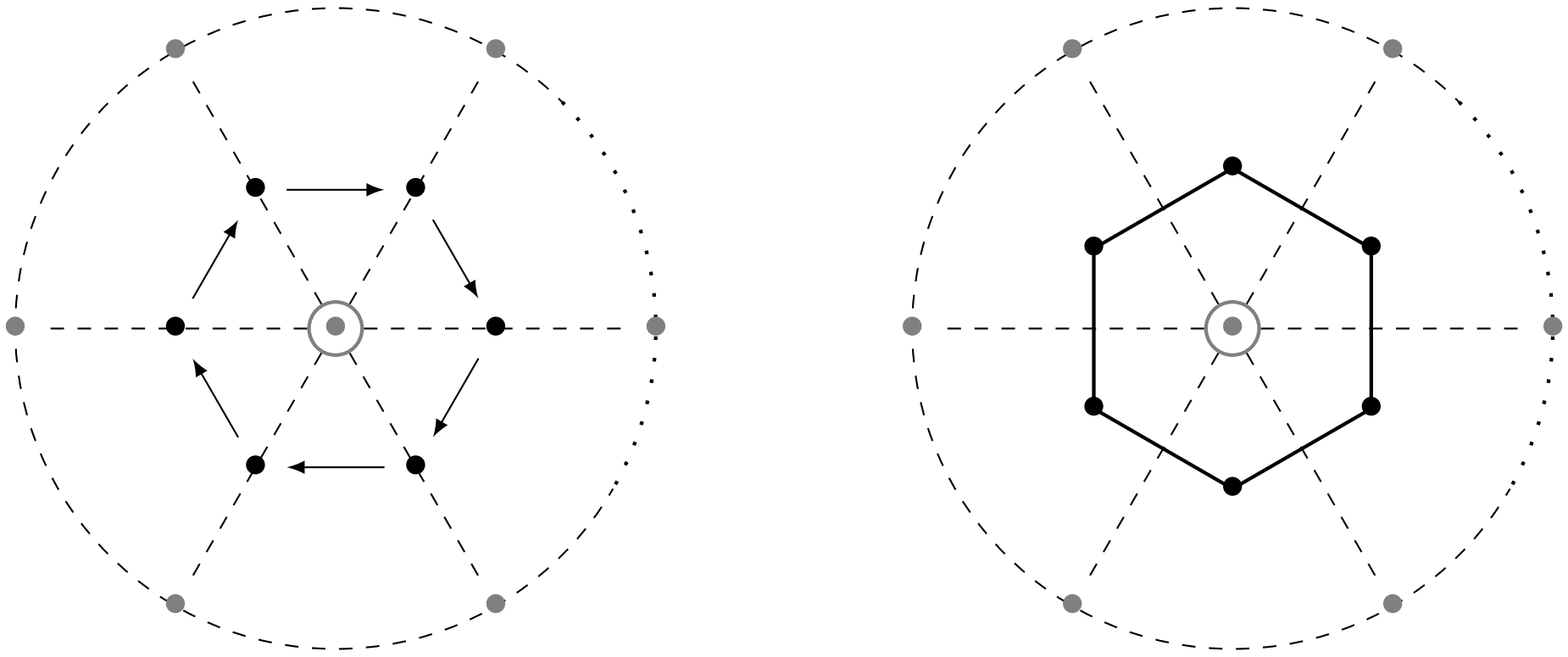
\begin{figure}[ht]\scalebox{1}{
    \centering
 \begin{tikzpicture}[scale=1,
  quiverarrow/.style={black, -latex},
  iquiverarrow/.style={black, -latex, <-},
  mutationarc/.style={dashed, red, very thick},
  arc/.style={dashed, black},
  point/.style={gray},
  vertex/.style={black},
  conepoint/.style={gray, circle, draw=gray!100, fill=white!100, thick, inner sep=1.5pt},
  db/.style={thick, double, double distance=1.3pt, shorten <=-6pt},
  line/.style={black, thick, shorten <=-8pt, shorten >=-8pt},
  ]
\begin{scope}
\draw[dashed](0,0) circle (2.5cm);
\draw[very thick, white] ([shift=(45:2.5cm)]0,0) arc (45:-30:2.5cm);
\draw[thick, loosely dotted] ([shift=(45:2.5cm)]0,0) arc (45:-30:2.5cm);
\node[conepoint] (p0) at (0,0) {$\bullet$};
\node[point] (p1) at (0:2.5cm) {$\bullet$};
\node[point] (p2) at (60:2.5cm) {$\bullet$};
\node[point] (p3) at (120:2.5cm) {$\bullet$};
\node[point] (p4) at (180:2.5cm) {$\bullet$};
\node[point] (p5) at (240:2.5cm) {$\bullet$};
\node[point] (p6) at (300:2.5cm) {$\bullet$};
\node[vertex] (q1) at (0:1.25cm) {$\bullet$};
\node[vertex] (q2) at (60:1.25cm) {$\bullet$};
\node[vertex] (q3) at (120:1.25cm) {$\bullet$};
\node[vertex] (q4) at (180:1.25cm) {$\bullet$};
\node[vertex] (q5) at (240:1.25cm) {$\bullet$};
\node[vertex] (q6) at (300:1.25cm) {$\bullet$};
\draw[arc](p0)--(p1);
\draw[arc](p0)--(p2);
\draw[arc](p0)--(p3);
\draw[arc](p0)--(p4);
\draw[arc](p0)--(p5);
\draw[arc](p0)--(p6);
\draw[quiverarrow] (q6)--(q5);
\draw[quiverarrow] (q5)--(q4);
\draw[quiverarrow] (q4)--(q3);
\draw[quiverarrow] (q3)--(q2);
\draw[quiverarrow] (q2)--(q1);
\draw[quiverarrow] (q1)--(q6);
\end{scope}
\begin{scope}[xshift=7cm]
\draw[dashed](0,0) circle (2.5cm);
\draw[very thick, white] ([shift=(45:2.5cm)]0,0) arc (45:-30:2.5cm);
\draw[thick, loosely dotted] ([shift=(45:2.5cm)]0,0) arc (45:-30:2.5cm);
\node[conepoint] (p0) at (0,0) {$\bullet$};
\node[point] (p1) at (0:2.5cm) {$\bullet$};
\node[point] (p2) at (60:2.5cm) {$\bullet$};
\node[point] (p3) at (120:2.5cm) {$\bullet$};
\node[point] (p4) at (180:2.5cm) {$\bullet$};
\node[point] (p5) at (240:2.5cm) {$\bullet$};
\node[point] (p6) at (300:2.5cm) {$\bullet$};
\draw[arc](p0)--(p1);
\draw[arc](p0)--(p2);
\draw[arc](p0)--(p3);
\draw[arc](p0)--(p4);
\draw[arc](p0)--(p5);
\draw[arc](p0)--(p6);
\node[vertex] (b1) at (30:1.25cm) {$\bullet$};
\node[vertex] (b2) at (90:1.25cm) {$\bullet$};
\node[vertex] (b3) at (150:1.25cm) {$\bullet$};
\node[vertex] (b4) at (210:1.25cm) {$\bullet$};
\node[vertex] (b5) at (270:1.25cm) {$\bullet$};
\node[vertex] (b6) at (330:1.25cm) {$\bullet$};
\draw[line] (b1)--(b2);
\draw[line] (b2)--(b3);
\draw[line] (b3)--(b4);
\draw[line] (b4)--(b5);
\draw[line] (b5)--(b6);
\draw[line] (b6)--(b1);
\end{scope}
 \end{tikzpicture}}
 \caption{Tagged triangulation of a punctured disk giving rise to a presentation of $B(\infty,\infty,n)$
 as the Artin braid group of type $\widetilde{A}_{n-1}$ (case $n=6$); see Corollary~\ref{cor:artin}.}
\label{fig:cycletriangulation}
\end{figure}

The following result is already known, but we give an alternative proof:

\begin{corollary} \cite[Cor.\ 4.4]{corranleelee}
\label{cor:artin}
The group $B(\infty,\infty,n)$ is isomorphic to the Artin braid group of type $\widetilde{A}_{n-1}$, with Artin generators corresponding to the generators in Definition~\ref{defn_GQ_associated_group}.
\end{corollary}
\begin{proof}
Let $\widetilde{T}_1$ be the tagged triangulation of $(S,M)$ consisting of all of the (untagged) arcs joining the puncture to the $n$ points on the boundary of $S$.
Then $Q_{\widetilde{T}_1}$ is an $n$-cycle with the puncture label in its centre; see Figure~\ref{fig:cycletriangulation} for the case $n=6$. Using Definition~\ref{defn_GQ_associated_group}, we see that $G_{Q_{\widetilde{T}_1}}$ is isomorphic to the Artin braid group of
type $\widetilde{A}_{n-1}$. The isomorphism can be chosen so that the generators of $G_{Q_{\widetilde{T}_1}}$ corresponding to the vertices of $Q_{\widetilde{T}_1}$ map to the Artin generators. The result follows. 
\end{proof}

We note in passing that presentations of the Coxeter group of type $\widetilde{A}_{n-1}$ (rather than the braid group) appear in~\cite[Thm.\ 4.7]{FT16}.

Let $T$ be a tagged triangulation of $(S,M)$. We define the \textit{braid graph} $D_T$ of $T$ to be the geometric dual of $T$ regarded as a graph embedded in the disk as in~\cite[Defn.\ 4.1]{fedelemarsh}.
The interior of $S$ (with puncture removed) is isomorphic as a manifold to $\mathbb{C}^*$ so we identify the two manifolds in the sequel.

Given a set of $n$ vertices $V$ in $S^{\circ}$, that is $S$ with the puncture removed, we have the
\textit{braid group} $Z_n(S^{\circ})$.
Each element of $Z_n(S^{\circ})$ is a permutation $g$ of $V$, with a tuple $\gamma=(\gamma_v)_{v\in V}$ of paths $\gamma_v:[0,1]\rightarrow S^\circ$ with $\gamma_v(0)=v$ and $\gamma_v(1)=g(v)$ for each $v\in V$ with the property that, for each $t\in[0,1]$, the points $\gamma_v(t)$ for $v\in V$ are distinct for all $v\in V$. See, for example, \cite[\S1]{allcock02} and \cite[\S3]{GM} for further details. Each path $\pi$ in $\mathcal{O}^\circ_d$ with endpoints in $V$ determines a braid $\sigma_\pi$ in  $Z_n(S^{\circ})$ (see, for example~\cite[Defn~3.3]{GM}).

Let $T$ be a tagged triangulation of $(S,M)$. Then each (tagged) arc $\alpha_i$ in $T$ corresponds to a vertex $i$ in the quiver $Q_T$ and to an edge $\pi_i$ in the braid graph $D_T$. As in~\cite{GM}, we set $\sigma_i:=\sigma_{\pi_i}$ and define $B_T$ to be the subgroup of $Z_n(S^{\circ})$ generated by the braids $\sigma_i$, for $i$ a vertex of $Q_T$.

\begin{theorem} \cite[\S4]{allcock02},\cite{tomdieck98}
The Artin braid group of type $\widetilde{A}_{n-1}$ can be embedded into $Z_n(S^{\circ})$ as a normal subgroup with quotient $\mathbb{Z}$, with the standard Artin generators corresponding to the standard braid generators. 
\end{theorem}

\begin{corollary}
\label{cor:initial}
    There is an embedding of $B(\infty,\infty,n)$ into $Z_n(\mathbb{C}^*)$ as a normal subgroup with quotient isomorphic to $\mathbb{Z}$. The generators $s_i$ in the presentation $G_{Q_{T_0}}$ for $B(\infty,\infty,n)$ map to the corresponding braids $\sigma_i$ as shown on the right hand side of  Figure~\ref{fig:cycletriangulation}.
\end{corollary}

\begin{theorem}\label{thm_braid_interpretation}
    Let $T$ be a tagged triangulation of $(S,M)$. Then there is an isomorphism between $B_T$ and $G_{Q_{T}}$ taking the braid $\sigma_i$ to the generator $s_i$ of $G_{Q_{T}}$. Furthermore, $B_{T}$ is a normal subgroup of $Z_n(\mathcal{O}_d)$ with quotient isomorphic to $\mathbb{Z}$.
\end{theorem}
\begin{proof}
The proof goes through as in the proof of~\cite[Thm.\ 4.6]{fedelemarsh}, using Corollary~\ref{cor:initial} for the initial triangulation.
\end{proof}

\begin{defn} \label{def:presentedreflectionGinftyinftyn}
Let $T$ be a tagged triangulation of $(S,M)$, and $Q_T$ the associated quiver. Let $G'_{Q_T}$ be the group defined in the same way as $G_{Q_T}$ (see Definition~\ref{defn_GQ_associated_group}) with the additional relations $s_i^2=e$ for all $i$.
\end{defn}

We have:

\begin{theorem}
\label{thm:Ginftyinftynpresentation}
Let $T$ be a tagged triangulation of $(S,M)$. Then $G'_{Q_T}$ is isomorphic to $G(\infty,\infty,n)$, thus giving a presentation of $G(\infty,\infty,n)$.
\end{theorem}
\begin{proof}
The fact that this is true for $\widetilde{T_0}$ follows from the presentations of $G(\infty,\infty,n)$ and $B(\infty,\infty,n)$ given in~\cite[\S3.4(2)]{shi02} and~\cite[(3.6.4)]{shi02}, respectively. The fact that it is true for an arbitrary tagged triangulation of $(S,M)$ follows from the connectedness of the mutation graph of tagged triangulations of $(S,M)$~\cite[7.10]{FST08} and iterated application of~\cite[Thm.\ 3.11]{fedelemarsh}, noting that the proof of this goes through with the relations involving the parameter $d$ removed and adding relations stating that the generators have square equal to the identity (see also~\cite[Thm. 5.1]{fedelemarsh}).
\end{proof}

\section{Interpretation of the generators in the presentation of \texorpdfstring{$G(\infty,\infty,n)$}{G(infinity,infinity,n)} as reflections}
\label{sec:Ginftyinftynreflections}
In this section, we show how the generators in the presentation of $G(\infty,\infty,n)$ given in Theorem~\ref{thm:Ginftyinftynpresentation} can be interpreted as reflections.

We make the following definition, analogous to~\cite[\S1.6]{shi2005}:

\begin{defn} \label{def:reflectiongraphGinftyinftyn}
Let $R$ be a set of reflections in $G(\infty,\infty,n)$.
Then $\overline{\Gamma}_R$ is the edge-labelled directed (multi-)graph with vertex set $\{1,2,\ldots ,n\}$.
We take $R$ as the set of directed edges. An element $r=s(a,b;c)$ in $R$ has start vertex $a$, end vertex $b$ and is labelled $c(r)=c$. Such a directed edge is regarded as equivalent to a directed edge from $b$ to $a$ labelled $-c$ (note that $s(a,b;c)=s(b,a;-c)$).
We define $\Gamma_R$ to be the underlying unoriented graph of $\overline{\Gamma}_R$ with the labels removed.
\end{defn}

We also make the following definition, analogous to~\cite[\S2.11]{shi2005}. If $v_1,v_2,\ldots ,v_r$ are vertices in $\Gamma_R$ such that there is an edge between $v_i$ and $v_{i+1}$ for $1\leq i\leq r-1$ and an edge between $v_r$ and $v_1$, we define:
$$\delta(v_1,\ldots ,v_r)=\left| \sum_{v_i\rightarrow v_{i+1}\text{ in $\overline{\Gamma}_R$}} c(v_i\rightarrow v_{i+1})
-
\sum_{v_{i+1}\rightarrow v_i\text{ in $\overline{\Gamma}_R$}} c(v_{i+1}\rightarrow v_i)
\right|.$$
If $\Gamma_R$ is connected and contains precisely one cycle, we
set
$$\delta(R)=\delta(v_1,v_2,\ldots v_r),$$ 
where $v_1,v_2,\ldots ,v_r$ are the vertices of the cycle taken in some order sequentially around the cycle. Note that $\delta(R)$ does not depend on the choice of starting vertex or direction for the cycle. We have the following:
                            
\begin{theorem}
\label{thm_shi_generatingGinftyinftyn}
    Let $R$ be a set of reflections in $G(\infty,\infty,n)$ such that $\Gamma_R$ is connected and contains precisely one cycle. Then $R$ generates $G(\infty,\infty,n)$ if and only if $\delta(R)=1$.
\end{theorem}
\begin{proof}
The proof goes through in the same way as the proof of~\cite[Thm.\ 2.19]{shi2005}.
\end{proof}

We recall the following result~\cite[Lem. 5.4]{fedelemarsh}.

\begin{lemma}\label{lemma_braidgraph_onecycleGinftyinftyn}
Let $T$ be a tagged triangulation of $(S,M)$, and let $D_T$ be the corresponding braid graph. Then $D_T$ contains a unique cycle. In fact, it can be obtained from a cycle by adjoining a binary tree (possibly consisting of a single vertex) to each of its vertices.
\end{lemma}

\begin{lemma} \label{lem:reflectionproductGinftyinftyn}
    Let $a,b$ and $c$ be distinct elements of $\{1,2,\ldots ,n\}$, and let $p,q\in\mathbb{Z}$. Then
\begin{equation}
    \label{e:reflectionproductGinftyinftyn}
s(a,b;p)s(b,c;q)s(a,b;p)=s(a,c;p+q).
\end{equation}
\end{lemma}
\begin{proof}
Denote the standard basis of $\mathbb{C}^n$ by $v_1,v_2,\ldots ,v_n$. Note that the left- and right-hand sides~\eqref{e:reflectionproductGinftyinftyn} fix $v_i$ if $i\not=a,b$ or $c$. We also have that $s(a,b;p)$ sends $v_a$ to $x^pv_b$ and $v_b$ to $x^{-p}v_a$ and $v_i$ to $v_i$ for $i\not=a,b$. Similarly, $s(b,c;q)$ sends $v_b$ to $x^qv_c$ and $v_c$ to $x^qv_b$ and $v_i$ to $v_i$ for $i\not=b,c$. The left-hand side of~\eqref{e:reflectionproductGinftyinftyn} has the following effect:

\begin{center}
\begin{tikzcd}
    v_a \ar[r,mapsto,"{s(a,b;p)}"] & x^p v_b \ar[r,mapsto,"{s(b,c;q)}"] & x^{p+q} v_c \ar[r,mapsto,"{s(a,b;p)}"] & x^{p+q}v_c \\
    v_b \ar[r,mapsto,"{s(a,b;p)}"] & x^{-p} v_a \ar[r,mapsto,"{s(b,c;q)}"] & x^{-p} v_a \ar[r,mapsto,"{s(a,b;p)}"] & v_b \\
v_c \ar[r,mapsto,"{s(a,b;p)}"] & v_c \ar[r,mapsto,"{s(b,c;q)}"] & x^{-q} v_b \ar[r,mapsto,"{s(a,b;p)}"] & x^{-p-q}v_a,
\end{tikzcd}
\end{center}
which coincides with the action of $s(a,c;p+q)$ as required.
\end{proof}

For the rest of this section, we will work in the following setup.

\begin{setup}\label{setup_reflectionsGinftyinftyn}
Let $T$ be a tagged triangulation of $(X,M)$, and let $D_T$ be the corresponding braid graph. Fix a numbering $1,2,\dots, n$ of the $n$ vertices of $D_T$. Let $\overline{D}_T$ be a directed graph with underlying unoriented graph $D_T$.

We then associate a reflection $s(e)=s(a,b;c(e))$ to each edge $e$ of $D_T$, where the corresponding directed edge in $\overline{D}_T$ has initial vertex $a$ and end vertex $b$ and $c(e)$ is an integer, and set $R_T(\mathbf{c})$ to be the set of such reflections. We do this in such a way that $\delta(R_T(\mathbf{c}))=1$.
Note that, by construction, $\Gamma_{R_T(\mathbf{c})}$ can be identified with $D_T$.
\end{setup}

\begin{proposition}\label{prop:reflections_gen_relnsGinftyinftyn}
Let $T$ be a tagged triangulation of $(S,M)$. Then the set $R_T$ of reflections satisfies the defining relations of $G'_{Q_T}$, where each $s(e)$ is identified with the generator $s_i$ associated to the vertex $i$ of $Q_T$ corresponding to the edge $e$ of $D_T$.
\end{proposition}
\begin{proof}
    The proof is as for the proof of~\cite[Thm.\ 5.6]{fedelemarsh}, noting that we do not have to check the relations which depend on the parameter $d$ considered there.
\end{proof}

\begin{lemma}
\label{lem:braidreflection2Ginftyinftyn}
Let $a$ and $b$ be distinct elements of $\{1,2,\ldots ,n\}$ and $c_1,c_2\in\mathbb{Z}$. Then we have
$$
s(a,b;c_1)s(b,a;c_2)s(a,b;c_1)=s(a,b;2c_1+c_2).
$$
\end{lemma}
\begin{proof}
Let $\mathbf{e}_1,\ldots ,\mathbf{e}_n$ denote the standard basis of $\mathbb{C}^n$. Note that both sides of the above fix $\mathbf{e_k}$ if $k\not\in\{a,b\}$.
We can then compute:
$$
\begin{tikzcd}[column sep=10ex]
    \mathbf{e}_{a} \arrow[r,mapsto,"{s(a,b;c_1)}"]
&   x^{c_1}\mathbf{e}_b \arrow[r,mapsto,"{s(b,a;c_2)}"]
&   x^{c_1+c_2}\mathbf{e}_a \arrow[r,mapsto,"{s(a,b;c_1)}"]
&   x^{2c_1+c_2}\mathbf{e}_b\\
    \mathbf{e}_{b} \arrow[r,mapsto,"{s(a,b;c_1)}"]
&   x^{-c_1}\mathbf{e}_a \arrow[r,mapsto,"{s(b,a;c_2)}"]
&   x^{-c_1-c_2}\mathbf{e}_b \arrow[r,mapsto,"{s(a,b;c_1)}"]
&  x^{-2c_1-c_2} \mathbf{e}_{a},
\end{tikzcd}
$$
giving the desired result.
\end{proof}

\subsection{The initial triangulation case}
\label{sect:initialcaseGinftyinftyn}
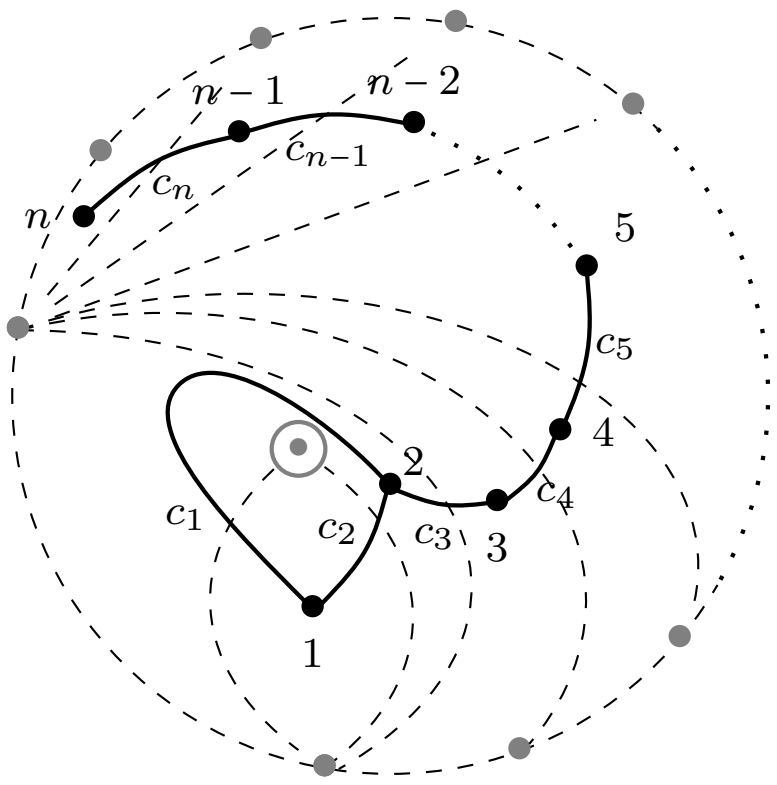
\begin{figure}[ht]\scalebox{1}{
    \centering
 \begin{tikzpicture}[scale=1,
  quiverarrow/.style={black, -latex},
  iquiverarrow/.style={black, -latex, <-},
  mutationarc/.style={dashed, red, very thick},
  arc/.style={dashed, black},
  point/.style={gray},
  line/.style={black, thick, shorten <=-8pt, shorten >=-8pt},
  vertex/.style={black},
  conepoint/.style={gray, circle, draw=gray!100, fill=white!100, thick, inner sep=1.5pt},
  db/.style={thick, double, double distance=1.3pt, shorten <=-6pt}
  ]
 \begin{scope}
\draw[dashed](0,0) circle (2.5cm);
\draw[very thick, white] ([shift=(45:2.5cm)]0,0) arc (45:-30:2.5cm);
\draw[thick, loosely dotted] ([shift=(45:2.5cm)]0,0) arc (45:-30:2.5cm);
\node[point] (p0) at (170:2.5cm) {$\bullet$};
\node[point] (p1) at (140:2.5cm) {$\bullet$};
\node[point] (p2) at (110:2.5cm) {$\bullet$};
\node[point] (p3) at (80:2.5cm) {$\bullet$};
\node[point] (p4) at (50:2.5cm) {$\bullet$};
\node[point] (p5) at (-40:2.5cm) {$\bullet$};
\node[point] (p6) at (-70:2.5cm) {$\bullet$};
\node[point] (p7) at (-100:2.5cm) {$\bullet$};
\draw[arc](p0)--(p2);
\draw[arc](p0)--(p3);
\draw[arc](p0)--(p4);
 \draw[dashed] (p7) arc
	[start angle=-40,
		end angle=40,
		x radius=2.5cm,
		y radius =1.55cm
	] ;
 \draw[dashed] (-150:0.7cm) arc
	[start angle=140,
		end angle=220,
		x radius=2.5cm,
		y radius =1.55cm
	] ;
  \node[conepoint] (c) at (-150:0.7cm) {\scriptsize $\bullet$};
  \draw[dashed] (p0) arc
	[start angle=90,
		end angle=-45,
		x radius=3cm,
		y radius =1.7cm
	] ;
 \draw[dashed] (p0) arc
	[start angle=110,
		end angle=-30,
		x radius=2.8cm,
		y radius =1.9cm
	] ;
  \draw[dashed] (p0) arc
	[start angle=120,
		end angle=-10,
		x radius=3cm,
		y radius =1.8cm
	] ;
 \node[point] at (-100:2.5cm) {$\bullet$};
 \node[point] at (170:2.5cm) {$\bullet$};
\node[vertex, label=
{[label distance=-5pt]270:{\tiny $1$}}] (v1) at (250:1.5cm) {$\bullet$};
\node[vertex, label=
{[label distance=-12pt]45:{\tiny $2$}}] (v2) at (270:0.6cm) {$\bullet$};
\node[vertex, label=
{[label distance=-5pt]270:{\tiny $3$}}] (v3) at (315:1cm) {$\bullet$};
\node[vertex, label=
{[label distance=-5pt]0:{\tiny $4$}}] (v4) at (348:1.15cm) {$\bullet$};
\node[vertex, label=
{[label distance=-8pt]45:{\tiny $5$}}] (v5) at (33:1.55cm) {$\bullet$};
\node[vertex, label=
{[label distance=-5pt]90:{\tiny $n-2$}}] (vn2) at (85:1.8cm) {$\bullet$};
\node[vertex, label=
{[label distance=-5pt]90:{\tiny $n-1$}}] (vn1) at (120:2cm) {$\bullet$};
\node[vertex, label=
{[label distance=-5pt]180:{\tiny $n$}}] (vn) at (150:2.34cm) {$\bullet$};
\draw[line] (v2) to[bend left=15] (v1);
\draw[line] (v2) to[bend right=15] (v3);
\draw[line] (v3) to[bend right=15] (v4);
\draw[line] (v4) to[bend right=15] (v5);
\draw[line] (vn2) to[bend right=15] (vn1);
\draw[line] (vn1) to[bend right=15] (vn);
\draw[line, thick, loosely dotted] (v5) to[bend right=15] (vn2);
\coordinate (tip) at (177:1.4cm);
\draw[line]
(v2)
.. controls +(-3mm,3.5mm) and +(3mm,3mm) ..
(tip)
.. controls +(-3mm,-3mm) and +(-5mm,5mm) ..
(v1);
\node[vertex, label=
{[label distance=-5pt]180:{\tiny $c_n$}}] (cn) at  (130:1.8cm) {};
\node[vertex, label=
{[label distance=-5pt]180:{\tiny $c_{n-1}$}}] (cn1) at  (90:1.6cm) {};
\node[vertex, label=
{[label distance=-5pt]90:{\tiny $c_5$}}] (c5) at  (5:1.5cm) {};
\node[vertex, label=
{[label distance=-5pt]10:{\tiny $c_4$}}] (c4) at  (-46:1.22cm)
{};
\node[vertex, label=
{[label distance=-7pt]110:{\tiny $c_3$}}] (c3) at  (-63:1.2cm) {};
\node[vertex, label=
{[label distance=-1pt]180:{\tiny $c_1$}}] (c1) at  (-140:1.25cm) {}; 
\node[vertex, label=
{[label distance=-1pt]180:{\tiny $c_2$}}] (c2) at  (-87:0.9cm) {};
\end{scope}
 \end{tikzpicture}}
 \caption{Braid graph of the tagged triangulation $\widetilde{T_0}$ of a punctured disk from Figure~\ref{fig:triangulationshiGinftyinftyn}.}
\label{fig:braidgraphGinftyinftyn}
\end{figure}

\begin{lemma} \label{lem:grouphomGinftyinftyn}
In the situation of Setup~\ref{setup_reflectionsGinftyinftyn}, there is a well-defined group homorphism $\nu: G'_{Q_{\widetilde{T_0}}}\rightarrow G(\infty,\infty,n)$ sending the generator $s_i$ of $G'_{Q_{\widetilde{T_0}}}$ associated to vertex $i$ of $Q_T$ to the reflection $r_i$ associated to the edge $e_i$ in $D_{\widetilde{T_0}}$ that is the dual of $i$.
\end{lemma}
\begin{proof}
Note that $r_1=s(1,2;c_1)$ and, for $2\leq i\leq n$, $r_i=s(i-1,i;c_i)$, where $c_1,c_2,\ldots ,c_n\in \mathbb{Z}$ and $c_1-c_2=1$ (see Figure~\ref{fig:braidgraphGinftyinftyn} for the braid graph corresponding to the tagged triangulation $\widetilde{T_0}$ in Figure~\ref{fig:triangulationshiGinftyinftyn}). Note that $r_i^2=e$. It remains to check that the $r_i$ satisfy the relations in Definition~\ref{defn_GQ_associated_group} (with $s_i$ replaced by $r_i$ for all $i$). We note that relations (3) and (5) do not apply in this case. Relation (1) is easy to verify. Suppose that $2\leq i\leq n-1$. By Lemma~\ref{lem:reflectionproductGinftyinftyn}, we have:

\begin{align*}
r_ir_{i+1}r_i &= s(i-1,i;c_i)s(i,i+1;c_{i+1})s(i-1,i;c_i)=s(i-1,i+1;c_i+c_{i+1}), \\
r_{i+1}r_ir_{i+1} &= s(i,i+1;c_{i+1})s(i-1,i;c_i)s(i,i+1;c_{i+1}) \\
&= s(i+1,i;-c_{i+1})s(i,i-1;-c_i)s(i+1,i;-c_{i+1}) \\
& =s(i+1,i-1;-c_i-c_{i+1})=s(i-1,i+1;c_i+c_{i+1}).
\end{align*}

Similarly, we have $r_1r_3r_1=r_3r_1r_3$, giving relation (2).
If $n=3$, then 
$$r_1r_2=\begin{pmatrix} 0 & x^{-c_1} & 0 \\ x^{c_1} & 0 & 0 \\ 0 & 0 & 1 \end{pmatrix}
\begin{pmatrix} 0 & x^{-c_2} & 0 \\ x^{c_2} & 0 & 0 \\
0 & 0 & 1 \end{pmatrix}
=
\begin{pmatrix} x^{-1} & 0 & 0 \\ 0 & x & 0 \\ 0 & 0 & 1 \end{pmatrix}
$$
Hence
$$r_1r_2r_3=\begin{pmatrix} x^{-1} & 0 & 0 \\ 0 & x & 0 \\ 0 & 0 & 1 \end{pmatrix}
\begin{pmatrix} 1 & 0 & 0 \\ 0 & 0 & x^{-c_3} \\ 0 & x^{c_3} & 0 \end{pmatrix}
=
\begin{pmatrix} x^{-1} & 0 & 0 \\ 0 & 0 & x^{-c_3+1} \\ 0 & x^{c_3} & 0 \end{pmatrix}$$
and
$$(r_1r_2r_3)^2=\begin{pmatrix} x^{-1} & 0 & 0 \\ 0 & 0 & x^{-c_3+1} \\ 0 & x^{c_3} & 0 \end{pmatrix}
\begin{pmatrix} x^{-1} & 0 & 0 \\ 0 & 0 & x^{-c_3+1} \\ 0 & x^{c_3} & 0 \end{pmatrix}=
\begin{pmatrix} x^{-2} & 0 & 0 \\ 0 & x & 0\\ 0 & 0 & x \end{pmatrix}.$$
We also have
$$r_3r_1r_2=
\begin{pmatrix} 1 & 0 & 0 \\ 0 & 0 & x^{-c_3} \\ 0 & x^{c_3} & 0 \end{pmatrix}
\begin{pmatrix} x^{-1} & 0 & 0 \\ 0 & x & 0 \\ 0 & 0 & 1 \end{pmatrix}
=
\begin{pmatrix} x^{-1} & 0 & 0 \\ 0 & 0 & x^{-c_3} \\ 0 & x^{c_3+1} & 0 \end{pmatrix}$$
and
$$(r_3r_1r_2)^2=
\begin{pmatrix} x^{-1} & 0 & 0 \\ 0 & 0 & x^{-c_3} \\ 0 & x^{c_3+1} & 0 \end{pmatrix}
\begin{pmatrix} x^{-1} & 0 & 0 \\ 0 & 0 & x^{-c_3} \\ 0 & x^{c_3+1} & 0 \end{pmatrix}
=
\begin{pmatrix} x^{-2} & 0 & 0 \\ 0 & 0 & x \\ 0 & x & 0 \end{pmatrix},$$
giving $(r_1r_2r_3)^2=(r_3r_1r_2)^2$ as required for relation (4). Relation (4) for arbitrary $n$ follows, since the corresponding matrices are the same outside the top $3\times 3$ submatrix.
We have checked all the relations, so the homomorphism $\nu$ exists as claimed.
\end{proof}

\begin{defn}
\label{def:STGinftyinftyn}
Let $S$ be the subgroup of $G'_{\widetilde{T_0}}$ generated by $s_2,s_3,\ldots ,s_{n-1}$ and $s_n$. For $2\leq i\leq n$, let $u_i=s_is_{i-1}\cdots s_2s_1s_3s_4\cdots s_i$. By direct calculation, we have that:
$$\nu(u_i)=d_i=[(x,1,\ldots ,1,x^{-1},1,\dots ,1)|\id],$$
where the $x^{-1}$ appears in the $i$th position. Let $T$ be the subgroup of $G'_{\widetilde{T_0}}$ generated by $u_2,u_3,\ldots ,u_{n-1}$ and $u_n$. 
\end{defn}

\begin{lemma}
\label{lem:congugatetiGinftyinftyn}
\begin{itemize}
\item[(a)] We have
$$s_ju_is_j=\begin{cases}
u_i^{-1} & j=i=2 \\
u_{i-1} & j=i>2 \\
u_{i+1} & j=i+1 \\
u_iu_2^{-1} & j=2, i>2 \\
u_i & \text{else.}
\end{cases}
$$
\item[(b)]
The subgroup $T$ of $G'_{\widetilde{T_0}}$ is a normal subgroup of $G'_{\widetilde{T_0}}$.
\end{itemize}
\end{lemma}
\begin{proof}
For the case $i=j=2$, we have
$$s_2u_2s_2=s_2^2s_1s_2=s_1s_2=u_2^{-1}.$$
For the case $i=j>2$, we have
$$s_3u_3s_3=s_3s_3s_2s_1s_3s_3=s_2s_1=u_2,$$
and
\begin{align*}
s_iu_is_i &= s_is_is_{i-1}\cdots s_2s_1s_3s_4\cdots s_{i-1}s_is_i \\
&= s_{i-1}\cdots s_2s_1s_3s_4\cdots s_{i-1}=u_{i-1}.
\end{align*}
Then we have
\begin{equation}
\label{eq:caseiplus1Ginftyinftyn}    
s_{i+1}u_is_{i+1}=s_{i+1}s_is_{i-1}\cdots s_2s_1s_3s_4\cdots s_{i-1}s_is_{i+1}=u_{i+1},
\end{equation}
giving the case $j=i+1$.
We next consider the case $j=2$, $i>2$.
For $i=3$ we have
\begin{equation}
\label{eq:case23Ginftyinftyn}
s_2u_3s_2=s_2s_3s_2s_1s_3s_2=s_3s_2s_3s_1s_3s_2=
s_3s_2s_1s_3s_1s_2=u_3u_2^{-1}.
\end{equation}
For $i>3$, we have
\begin{align*}
s_2u_is_2 &= s_2s_is_{i-1}\cdots s_2s_1s_3s_4\cdots s_is_2 \\
&= s_i\cdots s_4 s_2s_3s_2s_1s_3s_2 s_4 \cdots s_i \\
&= s_i\cdots s_4 s_2u_3s_2 s_4\cdots s_i \\
&= s_i\cdots s_4 u_3u_2^{-1} s_4\cdots s_i,
\end{align*}
by~\eqref{eq:case23Ginftyinftyn}.
Hence
\begin{align*}
s_2u_is_2 &= s_i\cdots s_4 u_3u_2^{-1} s_4\cdots s_i \\
&= s_i\cdots s_4 u_3 s_4\cdots s_i
s_i\cdots s_4 u_2^{-1} s_4\cdots s_i \\
&= u_iu_2^{-1},
\end{align*}
by repeated application of~\eqref{eq:caseiplus1Ginftyinftyn}, noting that $u_2^{-1}=s_1s_2$ commutes with $s_4,\ldots ,s_i$.

We next deal with the case $j<i$ with $j\geq 3$.
If $j=i-1$, we have
\begin{equation}
\label{eq:caseiminus1Ginftyinftyn}
\begin{aligned}
s_{i-1}u_is_{i-1} &=s_{i-1}s_is_{i-1}s_{i-2} \cdots s_2s_1s_3s_4\cdots s_{i-2}s_{i-1}s_is_{i-1} \\
&=s_is_{i-1}s_is_{i-2}\cdots s_2s_1s_3s_4 \cdots s_{i-2}s_is_{i-1}s_i \\
&= s_is_{i-1}s_{i-2}\cdots s_2s_1s_3s_4 \cdots s_{i-2}s_{i-1}s_i \\
&=u_i, 
\end{aligned}
\end{equation}
noting, for the last step, that $s_i$ commutes with $s_1,s_2,\ldots s_{i-3}$ and $s_{i-2}$.
If $j<i-1$ we have
\begin{align*}
s_ju_is_j &=s_js_is_{i-1}\cdots s_{j+2}s_{j+1}s_js_{j-1} \cdots s_2s_1s_3s_4\cdots s_{j-1}s_js_{j+1}s_{j+2}\cdots s_{i-1}s_is_j \\
&=s_is_{i-1}\cdots s_{j+2}s_js_{j+1}s_js_{j-1}\cdots s_2s_1s_3s_4\cdots s_{j-1}s_js_{j+1}s_js_{j+2} \cdots s_{i-1}s_i \\
&=s_is_{i-1}\cdots s_{j+2}s_ju_{j+1}s_js_{j+2}\cdots s_{i-1}s_i \\
&=s_is_{i-1}\cdots s_{j+2}u_{j+1}s_{j+2}\cdots s_i \text{\quad (by~\eqref{eq:caseiminus1Ginftyinftyn})}, \\
&= u_i,
\end{align*}
by repeated application of~\eqref{eq:caseiplus1Ginftyinftyn}.

Finally, if $j>i+1$, we have
$$s_ju_is_j=s_js_i\cdots s_2s_1s_3s_4\cdots s_is_j=u_i,$$
since $s_j$ commutes with $s_1,s_2,\ldots ,s_i$.
\end{proof}

\begin{defn}
\label{def:WDGinftyinftyn}
Let $W$ be the subgroup of $G(\infty,\infty,n)$ generated by $r_2,r_3,\ldots ,r_n$, and let $D$ be the subgroup of $G(\infty,\infty,n)$ consisting of the diagonal matrices.

Let $\Sigma_n$ denote the symmetric group of degree $n$. Recall that $\Sigma_n$ is generated by $\sigma_1=(12)$, $\sigma_2=(23),\ldots ,\sigma_n=(n-1\,n)$ subject to the relations $\sigma_i^2=e$, $\sigma_i\sigma_{i+1}\sigma_i=\sigma_{i+1}\sigma_i\sigma_{i+1}$ for $1\leq i\leq n-2$ and $\sigma_i\sigma_j=\sigma_j\sigma_i$ for $|i-j|>1$.
\end{defn}

\begin{lemma}
\label{lem:WdescriptionGinftyinftyn}
There is group isomorphism $\alpha:\Sigma_n\rightarrow W$ given by $\alpha(\sigma_i)=r_{i+1}$ for $i=1,\ldots ,n-1$. Furthermore, for each element $\sigma\in \Sigma_n$, $\alpha(\sigma)=[(x^{a_1},x^{a_2},\ldots ,x^{a_n});\sigma^{-1}]$ for some $a_1,a_2,\ldots ,a_n\in \mathbb{Z}$ satisfying $\sum_{i=1}^n a_i=0$.
\end{lemma}
\begin{proof}
The existence of a group homomorphism with the formula above follows from the fact that the $r_i$ satisfy the defining relations of $\Sigma_n$ by Lemma~\ref{lem:grouphomGinftyinftyn}.
If $\sigma\in \Sigma_n$ and $\alpha(\sigma)$ is of the form $[(x^{a_1},\ldots ,x^{a_n});\sigma]$ with $a_1,a_2,\ldots ,a_n\in\mathbb{Z}$ and $\sum_{i=1}^n a_i=0$, it is easily checked that $\alpha(\sigma\sigma_i)$ is of the form $[(x^{b_1},x^{b_2},\ldots x^{b_n});\sigma_i\sigma]$ where $b_1,b_2,\ldots ,b_n\in\mathbb{Z}$ and $\sum_{i=1}^n b_i=0$. Since every element of $\Sigma_n$ can be written as a product of the $\sigma_i$, it follows (by induction on the length of such a product) that $\alpha(\sigma)$ is of the form $[(x^{a_1},x_2^{a_2},\ldots ,x^{a_n});\sigma^{-1}]$ for all $\sigma\in \Sigma_n$, where the $a_i$ are integers and $\sum_{i=1}^n a_i=0$.
It follows that $\alpha$ is injective. By definition, the $r_i$ generate $W$, so $\alpha$ is also surjective and we are done.
\end{proof}

\begin{corollary}
There is a group homomorphism $\gamma:W\rightarrow S$ given by $\gamma(r_i)=s_i$, for $i=2,3,\ldots ,n$.
\end{corollary}
\begin{proof}
This follows from Lemma~\ref{lem:WdescriptionGinftyinftyn}, since the $s_i$, for $i=2,3,\ldots ,n$, satisfy the defining relations of $\Sigma_n$ (see Definition~\ref{defn_GQ_associated_group} parts (1) and (2), and Definition~\ref{def:presentedreflectionGinftyinftyn}).
\end{proof}

\begin{lemma}
The following hold.
\begin{itemize}
\item[(a)] We have $u_iu_j=u_ju_i$ for $2\leq i,j\leq n$.
\item[(b)] There is a group homomorphism $\beta:D\rightarrow T$ taking $d_i$ to $u_i$ for $i=2,\ldots ,n$.
\end{itemize}
\end{lemma}
\begin{proof}
We first prove part (a). We note that
\begin{equation}
\label{eq:commutebasecaseGinftyinftyn}
u_3u_2u_3^{-1}u_2^{-1}=
s_3s_2s_1s_3s_2s_1s_3s_1s_2s_3s_1s_2=e,
\end{equation}
since, by relation (4) in Definition~\ref{defn_GQ_associated_group} in the case of
the quiver $Q_{\widetilde{T_0}}$, $s_3s_1s_2s_3s_1s_2=s_1s_2s_3s_1s_2s_3$.
Suppose that $3\leq i\leq n-1$. Then
\begin{align*}
s_{i+1}s_iu_{i+1}u_is_is_{i+1} &=
s_{i+1}s_i
s_{i+1}s_is_{i-1}\cdots s_2s_1s_3\cdots s_{i-1}s_is_{i+1}
s_is_{i-1}\cdots s_2s_1s_3\cdots s_{i-1}s_i
s_is_{i+1} \\
&=
s_{i+1}s_{i+1}s_is_{i+1}s_{i-1}\cdots s_2s_1s_3\cdots s_{i-1}s_{i+1}s_i
s_{i+1}s_{i-1}\cdots s_2s_1s_3\cdots s_{i-1}s_{i+1} \\
&= s_is_{i-1}\cdots s_2s_1s_3\cdots s_{i-1}s_i
s_{i-1}\cdots s_2s_1s_3\cdots s_{i-1} \\
&= u_iu_{i-1},
\end{align*}
since $s_{i+1}$ commutes with $s_1,s_2,\ldots ,s_{i-1}$.
Similarly,
\begin{align*}
s_{i+1}s_iu^{-1}_{i+1}u^{-1}_is_is_{i+1} &=
s_{i+1}s_i
s_{i+1}s_is_{i-1}\cdots s_3s_1s_2\cdots s_{i-1}s_is_{i+1}
s_is_{i-1}\cdots s_2s_1s_3\cdots s_{i-1}s_i
s_is_{i+1} \\
&=
s_{i+1}s_{i+1}s_is_{i+1}s_{i-1}\cdots s_3s_1s_2\cdots s_{i-1}s_{i+1}s_i
s_{i+1}s_{i-1}\cdots s_3s_1s_2\cdots s_{i-1}s_{i+1} \\
&=s_is_{i-1}\cdots s_3s_1s_2\cdots s_{i-1}s_i
s_{i-1}\cdots s_3s_1s_2\cdots s_{i-1} \\
&= u^{-1}_iu^{-1}_{i-1}.
\end{align*}
Hence
$$s_{i+1}s_iu_{i+1}u_iu_{i+1}^{-1}u_i^{-1}s_is_{i+1}=u_iu_{i-1}u_i^{-1}u_{i-1}^{-1}.$$
It then follows, by induction on $i$ (with base case given by~\eqref{eq:commutebasecaseGinftyinftyn}), that
\begin{equation}
\label{eq:commuteplus1caseGinftyinftyn}
u_{i+1}u_iu_{i+1}^{-1}u_i^{-1}=e.
\end{equation}

If $j-2\geq i\geq 2$, then we have
\begin{align*}
(s_{i+2}\cdots s_j)u_ju_i(s_{i+2}\cdots s_j) &=
(s_j\cdots s_{i+2})
s_js_{j-1}\cdots s_{i+1}s_i\cdots s_2s_1s_3\cdots s_is_{i+1}s_{i+2}\cdots s_j
s_i\cdots s_2s_1s_3\cdots s_i
(s_j\cdots s_{i+2}) \\
&=
s_{i+1}s_i\cdots s_2s_1s_3 \cdots s_is_{i+1}
s_i\cdots s_2s_1s_3\cdots s_i \\
&=
u_{i+1}u_i,
\end{align*}
since $s_{i+2},\ldots ,s_j$ commute with $s_1,s_2,\ldots ,s_i$.
Similarly,
\begin{align*}
(s_{i+2}\cdots s_j)u_j^{-1}u_i^{-1}(s_{i+2}\cdots s_j) &=
(s_{i+2}\cdots s_j)
s_js_{j-1}\cdots s_{i+1}s_i\cdots s_3s_1s_2\cdots s_is_{i+1}s_{i+2}\cdots s_j
s_i\cdots s_3s_1s_2\cdots s_i
(s_j\cdots s_{i+2}) \\
&=
s_{i+1}s_i\cdots s_3s_1s_2 \cdots s_is_{i+1}
s_i\cdots s_3s_1s_2\cdots s_i \\
&=
u_{i+1}^{-1}u_i^{-1}.
\end{align*}
It follows that
$$(s_{i+2}\cdots s_j)u_ju_iu_j^{-1}u_i^{-1}(s_j\cdots s_{i+2})=
u_{i+1}u_iu_{i+1}^{-1}u_i^{-1}=e
$$
by~\eqref{eq:commuteplus1caseGinftyinftyn}, so $u_ju_iu_j^{-1}u_i^{-1}=e$ as required.

Part (b) follows from part (a) and the fact that $D$ is isomorphic to $\mathbb{Z}^{n-1}$.
\end{proof}

\begin{lemma}
\label{lem:diagonalconjugateGinftyinftyn}
We have, for $2\leq i,j\leq n$:
$$r_jd_ir_j=\begin{cases}
d_i^{-1}, & j=i=2; \\
d_{i-1}, & j=i>2; \\
d_{i+1}, & j=i+1; \\
d_id_2^{-1}, & j=2, i>2; \\
d_i, & \text{else.}
\end{cases}
$$
\end{lemma}
\begin{proof}
This can be verified by direct calculation, recalling that
$$d_i=[(x,1,\ldots ,1,x^{-1},1,\dots ,1)|\id],$$
where the $x^{-1}$ appears in the $i$th position (see Definition~\ref{def:STGinftyinftyn}).
\end{proof}

\begin{remark}
\label{rem:semidirectruleGinftyinftyn}
By Lemma~\ref{lem:diagonalconjugateGinftyinftyn}, $\alpha(\sigma_j)d_j\alpha(\sigma_j)=\sigma_j(d_j)$ for $2\leq i,j\leq n$, where the action on the right hand side is the natural action of $\Sigma_n$ by permutation of the diagonal entries. It follows from this that $\alpha(\sigma) d \alpha(\sigma^{-1})=\sigma(d)$ for all $\sigma\in \Sigma_n$ and $d\in D$.
\end{remark}

\begin{lemma}
\label{lem:semidirectGinftyinftyn}
$G(\infty,\infty,n)$ is the semidirect product $D \rtimes W$ of $D$ and $W$.
\end{lemma}
\begin{proof}
By Lemma~\ref{lem:WdescriptionGinftyinftyn}, $D\cap W=\{e\}$.
By Lemma~\ref{lem:diagonalconjugateGinftyinftyn}, $D$ is a normal subgroup of $G(\infty,\infty,n)$.
Let $g=[(x^{a_1},x^{a_2},\ldots ,x^{a_n});\sigma]$ be an arbitrary element of $G(\infty,\infty,n)$, where the $a_i$ are integers which sum to zero.
Then, by Lemma~\ref{lem:WdescriptionGinftyinftyn},
$$\alpha(\sigma^{-1})=[(x^{b_1},x^{b_2},\ldots ,x^{b_n});\sigma]\in W$$
for some $b_1,b_2,\ldots ,b_n\in \mathbb{Z}$ which sum to zero.
Then
$$g=[(x^{a_1-b_1},x^{a_2-b_2},\ldots ,x^{a_n-b_n});e]
[(x^{b_1},x^{b_2},\ldots ,x^{b_n});\sigma]\in DW.$$
Since the $a_i$ and $b_i$ sum to zero, so do the $a_i-b_i$. Hence
$[(x^{a_1-b_1},x^{a_2-b_2},\ldots ,x^{a_n-b_n});e]\in D$.
We see that $G(\infty,\infty,n)=DW$ and the result is shown.
\end{proof}

\begin{lemma}
\label{lem:betagammaGinftyinftyn}
For $2\leq i,j\leq n$, we have $\beta(r_jd_ir_j^{-1})=\gamma(r_j)\beta(r_j)\gamma(r_j^{-1})$.
\end{lemma}
\begin{proof}
We need to show that
$\beta(r_jd_ir_j)=\gamma(r_j)\beta(r_j)\gamma(r_j)$, i.e.\
that
$\beta(r_jd_ir_j)=s_ju_is_j$. This follows from Lemma~\ref{lem:diagonalconjugateGinftyinftyn} and Lemma~\ref{lem:congugatetiGinftyinftyn}.
\end{proof}

\begin{proposition}
\label{prop:T0isoGinftyinftyn}
In the situation of Setup~\ref{setup_reflectionsGinftyinftyn}, there is an isomorphism of groups $\nu: G'_{Q_{\widetilde{T_0}}}\rightarrow G(\infty,\infty,n)$ sending the generator $s_i$ of $G'_{Q_{\widetilde{T_0}}}$ associated to vertex $i$ of $Q_T$ to the reflection $r_i$ associated to the edge $e_i$ in $D_{\widetilde{T_0}}$ that is the dual of $i$.
\end{proposition}
\begin{proof}
By Lemma~\ref{lem:grouphomGinftyinftyn}, there is a group homomorphism
$\nu: G'_{Q_{\widetilde{T_0}}}\rightarrow G(\infty,\infty,n)$ sending the generator $s_i$ of $G'_{Q_{\widetilde{T_0}}}$ associated to vertex $i$ of $Q_T$ to $r_i$. By Lemmas~\ref{lem:semidirectGinftyinftyn} and~\ref{lem:betagammaGinftyinftyn}, there is a group homomorphism $\varphi:G(\infty,\infty,n)\rightarrow G'_{Q(T_0)}$ given by $\varphi(dw)=\beta(d)\gamma(w)$ for $d\in D$, $w\in W$.
Thus $\varphi(d_i)=u_i$ and $\varphi(r_i)=s_i$ for $2\leq i\leq n$. Since $c_1=c_2+1$, we have $r_1=d_2^{-1}r_2$ (by direct calculation), so $$\varphi(r_1)=\beta(d_2^{-1})\gamma(r_2)=u_2^{-1}s_2=s_1s_2s_2=s_1.$$
Hence $\varphi$ is an inverse for $\nu$, so $\nu$
is an isomorphism as required.
\end{proof}

\subsection{The general case}
\begin{theorem}\label{thm_reflection_interpretationGinftyinftyn}
    In the situation of Setup~\ref{setup_reflectionsGinftyinftyn}, there is an isomorphism of groups $\nu_T: G'_{Q_T}\rightarrow G(\infty,\infty,n)$ sending the generator $s_i$ of $G'_{Q_T}$ associated to vertex $i$ of $Q_T$ to the reflection $r_i$ associated to the edge $e_i$ in $D_T$ that is the dual of $i$.
\end{theorem}

\begin{proof}
The fact that this is true for $\widetilde{T_0}$ is Proposition~\ref{prop:T0isoGinftyinftyn}.
Assume that the result holds for a tagged 
triangulation $T$ of $(S,M)$ and that $T'$ is obtained 
from $T$ by a single mutation, flipping an arc $\alpha$. We consider the possible cases for this mutation, following~\cite[\S3]{fedelemarsh}. We label the generators of $G'_Q=G_{Q(T)}$ by $s_i$ and the generators of $G'_{Q'}=G_{Q(T')}$ by $t_i$ (although note that here we are working in the reflection group, rather than the braid group).

Case (a): We consider a mutation is as in Figure~\ref{fig:typeA_flip_braidGinftyinftyn} (type $A$ situation), with $Q$ the quiver on the left and $Q'$ the quiver on the right. Then we label each oriented edge $e_i$ in $\overline{D}_T$ with the corresponding integer $c_i=c(e_i)$ as shown.
By~\cite[Lem.\ 3.13, Thm.\ 3.11]{fedelemarsh}, there is an isomorphism $\varphi_5:G'_Q\rightarrow G'_{Q'}$ taking
$s_i$ to $t_5t_it_5$ if $i=1,3$ and to $t_i$ otherwise. Thus $\varphi_5^{-1}$ takes $t_i$ to $s_5s_is_5$ if $i=1,3$ and to $s_i$ otherwise. The composition $\nu_{T'}=\nu_T\circ \varphi_5:G'_{Q(T')}\rightarrow G(\infty,\infty,n)$ is an isomorphism. By Lemma~\ref{lem:reflectionproductGinftyinftyn}, it takes the generator $t_i$ of $G'_{Q_{T'}}$ to the reflection $r'_i$ associated to the dual edge $e'_i$ in $D_{T'}$, with respect to the edge labelling $c'_i=c(e'_j)$ on the right in Figure~\ref{fig:typeA_flip_braidGinftyinftyn}. We note that the function $\mathbf{c}\rightarrow \mathbf{c}'$ taking the edge labels of $D_T$ appearing on the left of Figure~\ref{fig:typeA_flip_braidGinftyinftyn} to those of $D_{T'}$ on the right is an invertible linear map from $\mathbb{Z}^5$ to $\mathbb{Z}^5$.

Suppose that $v_1,v_2,\ldots ,v_r$ is the unique cycle in $D_T$, taken in anticlockwise order (based on the planar embedding).
If this includes the path $DAC$, then this path contributes $c_1-c_4$ to $\delta(v_1,v_2,\ldots ,v_r)$. Then the unique cycle in $D_{T'}$ includes the path $DBAC$. We can see that the corresponding contribution after mutation will be $c'_1-c'_5-c'_4=(c_1+c_5)-c_5-c_4=c_1-c_4$.  The other possibilities in Figure~\ref{fig:typeA_flip_braidGinftyinftyn} for the contribution to $\delta(v_1,v_2,\ldots ,v_r)$ are $CABF$, $FBE$ and $EBAD$ before mutation, which correspond to $CAF$, $FABE$ and $EBD$ after mutation, giving the same contributions in each case, given by $c_3+c_4+c_5$, $c_2-c_3$ and $-c_1-c_2-c_5$ respectively. It follows that $\delta(R_T(\mathbf{c}))=\delta(R_{T'}(\mathbf{c}'))$ and thus that every choice of reflections as in Setup~\ref{setup_reflectionsGinftyinftyn} for $T'$ will arise from the above process, noting the restriction $\delta(R)=1$ in Setup~\ref{setup_reflectionsGinftyinftyn}.

A mutation as in Figure~\ref{fig:typeA_flip_braidGinftyinftyn} from right to left can be regarded as a instance of a mutation from left to right, so does not need to be considered separately. Note also that case (a) includes the situation where one of the boundary vertices (in the top left diagram of Figure~\ref{fig:typeA_flip_braidGinftyinftyn}) is the cone point (which had to be considered separately in~\cite[Lems.\ 3.20, 3.21, 3.26, 3.27]{fedelemarsh}).

Case (b): We consider a mutation as in the top row of diagrams in Figure~\ref{fig:flip_braid_case1Ginftyinftyn}, from left to right. Following the same argument as in case (a), we label the edges of $D_T$ and $D_{T'}$ accordingly using, in this case,
the isomorphism $\varphi_2^{-1}:G'_{Q'}\rightarrow G'_Q$
takes $t_1$ to $s_2s_1s_2$ and $t_i$ to $s_i$ for $i\not=1$ (see~\cite[Lem.\ 3.31, Thm.\ 3.11, Proof of Thm. 4.6]{fedelemarsh}) and Lemma~\ref{lem:reflectionproductGinftyinftyn}.
We can then read off $\delta(R_T(\mathbf{c}))=\delta(R_{T'}(\mathbf{c}'))=|c_0+c_2|$ directly from the diagrams and we see that the result holds for $T'$ in this case.

For a mutation as in the bottom row of Figure~\ref{fig:flip_braid_case1Ginftyinftyn}, from right to left, we follow the same argument. In this case, we use the isomorphism $\varphi_2^{-1}:G'_{Q'}\rightarrow G'_Q$ which takes $t_0$ to $s_2s_0s_2$, $t_3$ to $t_2t_3t_2$ and $t_i$ to $s_i$ otherwise
(see \cite[Lem.\ 3.32, Thm.\ 3.11, Proof of Thm. 4.6]{fedelemarsh}) and Lemma~\ref{lem:braidreflection2Ginftyinftyn}.
We obtain that
$\delta(R_T(\mathbf{c}))=|c_0+c_2|$ and
$\delta(R_{T'}(\mathbf{c}'))=|-c'_0+c'_2|=|-c_0-2c_2+c_2|=|c_0+c_2|$ and we see that the result holds for $T'$ in this case also.

Case (c): We consider a mutation as in the top row of diagrams in Figure~\ref{fig:flipbraid_case_2Ginftyinftyn}, from left to right. Following the same argument as in case (a), we label the edges of $D_T$ and $D_{T'}$ accordingly using, in this case,
the isomorphism $\varphi_2^{-1}:G'_{Q'}\rightarrow G'_Q$
takes $t_0$ to $s_2s_0s_2$, $t_1$ to $s_2s_1s_2$ and $t_i$ to $s_i$ for $i\not=0,1$ (see~\cite[Lem.\ 3.33, Thm.\ 3.11, Proof of Thm. 4.6]{fedelemarsh} and Lemma~\ref{lem:braidreflection2Ginftyinftyn}).
We can then read off $\delta(R_T(\mathbf{c}))=|-c_0-c_2|=|c_0+c_2|$ and $\delta(R_{T'}(\mathbf{c}'))=|c_2-c_0-2c_2|=|c_0+c_2|$ directly from the diagrams and we see that the result holds for $T'$ in this case.

For a mutation as in the bottom row of Figure~\ref{fig:flipbraid_case_2Ginftyinftyn}, from right to left, we follow the same argument. In this case, we use the isomorphism $\varphi_2^{-1}:G'_{Q'}\rightarrow G'_Q$ which takes $t_3$ to $s_2s_3s_2$ and $t_i$ to $s_i$ otherwise
(see \cite[Lem.\ 3.34, Thm.\ 3.11, Proof of Thm. 4.6]{fedelemarsh}).
We obtain that
$\delta(R_T(\mathbf{c}))=\delta(R_{T'}(\mathbf{c}'))=|c_0+c_2|$ and we see that the result holds for $T'$ in this case also.

Case (d): We consider a mutation as in the top row of diagrams in Figure~\ref{fig:mutationnearconeGinftyinftyn}, from left to right. Following the same argument as in case (a), we label the edges of $D_T$ and $D_{T'}$ accordingly using, in this case,
the isomorphism $\varphi_4^{-1}:G'_{Q'}\rightarrow G'_Q$
takes $t_0$ to $s_4s_0s_4$, $t_2$ to $s_4s_2s_4$, $t_5$ to $s_5s_2s_5$ and $t_i$ to $s_i$ for $i\not=0,2,5$ (see~\cite[Lem.\ 3.28, Thm.\ 3.11, Proof of Thm. 4.6]{fedelemarsh} and Lemma~\ref{lem:reflectionproductGinftyinftyn}).
We can then read off $\delta(R_T(\mathbf{c}))=|c_0-c_2|$ and $\delta(R_{T'}(\mathbf{c}'))=|c_0+c_4-(c_2+c_4)|=|c_0-c_2|$ directly from the diagrams and we see that the result holds for $T'$ in this case.

For a mutation as in the bottom row of Figure~\ref{fig:mutationnearconeGinftyinftyn}, from right to left, we follow the same argument. In this case, we use the isomorphism $\varphi_4^{-1}:G'_{Q'}\rightarrow G'_Q$ which takes $t_1$ to $s_4s_1s_4$, $t_3$ to $s_4s_3s_4$ and $t_i$ to $s_i$ otherwise
(see \cite[Lem.\ 3.29, Thm.\ 3.11, Proof of Thm. 4.6]{fedelemarsh}).
We obtain that
$\delta(R_T(\mathbf{c}))=\delta(R_{T'}(\mathbf{c}'))=|c_0+c_2|$ and we see that the result holds for $T'$ in this case also.

By~\cite[Lem.\ 3.11(a)]{fedelemarsh}, the flip of $\alpha$ is given locally by one of the mutations above, or by one of the mutations in cases (a), (b) or (c) with the tags flipped on arcs incident with puncture. Note that, in case (a), this will change the tagging if the puncture is one of the (gray) marked points on the boundary of diagram. The arguments above go through in exactly the same way if the tags are flipped.
Note that arcs appearing on the boundary in each figure could be on the actual boundary of $S$, in which case we would not need to consider the corresponding generators or reflections.
The result now follows from the above and
the fact that there is a sequence of flips connecting any two tagged triangulations of $(X,M)$ by~\cite[Prop.\ 7.10]{FST08}.
\end{proof}

\begin{figure}[H]
\begin{tikzpicture}[scale=1.3,
  quiverarrow/.style={black,-latex,shorten <=-4pt, shorten >=-4pt},
  mutationarc/.style={dashed, red, thick, shorten <=-4pt, shorten >=-4pt},
  mutationarccone/.style={dashed, red, thick, shorten >=-4pt},
  arc/.style={dashed, black, shorten <=-4pt, shorten >=-4pt},
  arccone/.style={dashed, black, shorten >=-4pt},
  line/.style={black, thick, shorten <=-8pt, shorten >=-8pt},
  point/.style={gray},
  vertex/.style={black},
  conepoint/.style={gray, circle, draw=gray!100, fill=white!100, thick, inner sep=1.5pt},
  db/.style={thick, double, double distance=1.3pt, shorten <=-6pt},
  middlearrow/.style={black, thick, shorten <=-8pt,shorten >=-8pt,
        postaction={decorate},
        decoration={markings, mark=at position 0.5 with {\arrow{Latex}}}
    }
  ]
   \begin{scope}
   \node[point] (p1) at (0,0) {$\bullet$};
   \node[point] (p2) at (2,0) {$\bullet$};
   \node[point] (p3) at (0,2) {$\bullet$};
   \node[point] (p4) at (2,2) {$\bullet$};
  \draw[arccone] (p1)--(p2);
  \draw[arccone] (p1)--(p3);
  \draw[arccone] (p2)--(p4);
  \draw[arccone] (p3)--(p4);
  \draw[mutationarccone] (p1)--(p4);
  \draw[gray] (0,0) node{$\bullet$};
  \draw[gray] (2,0) node{$\bullet$};
  \draw[gray] (0,2) node{$\bullet$};
  \draw[gray] (2,2) node{$\bullet$};
  \node[vertex, label=
{[label distance=-5pt]-90:{\tiny $A$}}] (A) at (0.6,1.2) {$\bullet$};
\node[vertex, label=
{[label distance=-5pt]90:{\tiny $B$}}] (B) at (1.3,0.6) {$\bullet$};
\node[vertex, label=
{[label distance=-10pt]60:{\tiny $C$}}] (C) at (0.8,2.2) {$\bullet$};
\node[vertex, label=
{[label distance=-5pt]90:{\tiny $D$}}] (D) at (-0.4,1) {$\bullet$};
\node[vertex, label=
{[label distance=-10pt]-60:{\tiny $E$}}] (E) at (1.1,-0.3) {$\bullet$};
\node[vertex, label=
{[label distance=-5pt]90:{\tiny $F$}}] (F) at (2.3,1) {$\bullet$};
\draw[middlearrow] (A)--(B);
\draw[middlearrow] (D)--(A);
\draw[middlearrow] (C)--(A);
\draw[middlearrow] (B)--(E);
\draw[middlearrow] (B)--(F);
 \node[below] at  ($(A)! 0.4!(D)$) {\small $c_1$};
 \node[left] at  ($(A)! 0.5!(C)$) {\small $c_4$};
 \node[above] at  ($(A)! 0.4!(B)$) {\small $c_5$};
 \node[below] at  ($(B)! 0.5!(F)$) {\small $c_3$};
 \node[left] at  ($(B)! 0.5!(E)$) {\small $c_2$};
  \begin{scope}[xshift=0.3cm, yshift=-2.3cm, scale=0.7]
  \node[vertex, label=
{[label distance=-5pt]180:{\tiny $1$}}] (v1) at (0,1) {$\bullet$};
\node[vertex, label=
{[label distance=-5pt]-90:{\tiny $2$}}] (v2) at (1,0) {$\bullet$};
\node[vertex, label=
{[label distance=-5pt]0:{\tiny $3$}}] (v3) at (2,1) {$\bullet$};
\node[vertex, label=
{[label distance=-5pt]90:{\tiny $4$}}] (v4) at (1,2) {$\bullet$};
\node[vertex, red, label=
{[label distance=-5pt]120:{\tiny $5$}}] (v5) at (1,1) {$\bullet$};
  \draw[quiverarrow] (v1)--(v5);
  \draw[quiverarrow] (v5)--(v4);
  \draw[quiverarrow] (v4)--(v1);
  \draw[quiverarrow] (v3)--(v5);
  \draw[quiverarrow] (v5)--(v2);
  \draw[quiverarrow] (v2)--(v3);
  \end{scope}
\draw [->] (2.8,1) to (3.3,1);
 \end{scope}
  \begin{scope}[xshift=4cm]
   \node[point] (p1) at (0,0) {$\bullet$};
   \node[point] (p2) at (2,0) {$\bullet$};
   \node[point] (p3) at (0,2) {$\bullet$};
   \node[point] (p4) at (2,2) {$\bullet$};
  \draw[arccone] (p1)--(p2);
  \draw[arccone] (p1)--(p3);
  \draw[arccone] (p2)--(p4);
  \draw[arccone] (p3)--(p4);
  \draw[mutationarccone] (p1)--(p4);
  \draw[gray] (0,0) node{$\bullet$};
  \draw[gray] (2,0) node{$\bullet$};
  \draw[gray] (0,2) node{$\bullet$};
  \draw[gray] (2,2) node{$\bullet$};
\draw [->] (2.8,1) to (3.3,1);
  \node[vertex, label=
{[label distance=-5pt]-90:{\tiny $A$}}] (A) at (0.6,1.2) {$\bullet$};
\node[vertex, label=
{[label distance=-5pt]90:{\tiny $B$}}] (B) at (1.5,0.6) {$\bullet$};
\node[vertex, label=
{[label distance=-10pt]60:{\tiny $C$}}] (C) at (0.8,2.2) {$\bullet$};
\node[vertex, label=
{[label distance=-5pt]90:{\tiny $D$}}] (D) at (-0.4,1) {$\bullet$};
\node[vertex, label=
{[label distance=-10pt]-60:{\tiny $E$}}] (E) at (1.1,-0.3) {$\bullet$};
\node[vertex, label=
{[label distance=-5pt]90:{\tiny $F$}}] (F) at (2.3,1) {$\bullet$};
\draw[black, thick, shorten <=-8pt,shorten >=-8pt,
        postaction={decorate},
        decoration={markings, mark=at position 0.45 with {\arrow{Latex}}}
    ] (A)--(B);
\draw[middlearrow] (D)--(B);
\draw[middlearrow] (C)--(A);
\draw[middlearrow] (B)--(E);
\draw[middlearrow] (A)--(F);
 \node[below] at  ($(B)! 0.5!(D)$) {\small $c_1+c_5$};
 \node[right] at  ($(A)! 0.5!(C)$) {\small $c_4$};
 \node[right] at  ($(A)! 0.45!(B)$) {\small $c_5$};
 \node[above right] at  ($(A)! 0.2!(F)$) {\small $c_3+c_5$};
 \node[left] at  ($(B)! 0.5!(E)$) {\small $c_2$};
 \end{scope}
  \begin{scope}[xshift=8cm]
  \node[point] (p1) at (0,0) {$\bullet$};
   \node[point] (p2) at (2,0) {$\bullet$};
   \node[point] (p3) at (0,2) {$\bullet$};
   \node[point] (p4) at (2,2) {$\bullet$};
  \draw[arccone] (p1)--(p2);
  \draw[arccone] (p1)--(p3);
  \draw[arccone] (p2)--(p4);
  \draw[arccone] (p3)--(p4);
  \draw[mutationarccone] (p2)--(p3);
  \draw[gray] (0,0) node{$\bullet$};
  \draw[gray] (2,0) node{$\bullet$};
  \draw[gray] (0,2) node{$\bullet$};
  \draw[gray] (2,2) node{$\bullet$};
     \node[vertex, label=
{[label distance=-5pt]90:{\tiny $A$}}] (A) at (1.2,1.2) {$\bullet$};
\node[vertex, label=
{[label distance=-5pt]90:{\tiny $B$}}] (B) at (0.6,0.6) {$\bullet$};
\node[vertex, label=
{[label distance=-10pt]60:{\tiny $C$}}] (C) at (0.8,2.2) {$\bullet$};
\node[vertex, label=
{[label distance=-5pt]90:{\tiny $D$}}] (D) at (-0.4,1) {$\bullet$};
\node[vertex, label=
{[label distance=-10pt]-60:{\tiny $E$}}] (E) at (1.1,-0.3) {$\bullet$};
\node[vertex, label=
{[label distance=-5pt]90:{\tiny $F$}}] (F) at (2.3,1) {$\bullet$};
\draw[{black, thick, shorten <=-8pt,shorten >=-8pt,
        postaction={decorate},
        decoration={markings, mark=at position 0.7 with {\arrow{Latex}}}
    }] (A)--(B);
\draw[middlearrow] (D)--(B);
\draw[middlearrow] (C)--(A);
\draw[middlearrow] (B)--(E);
\draw[middlearrow] (A)--(F);
 \node[below] at  ($(B)! 0.66!(D)$) {\small $c_1+c_5$};
 \node[right] at  ($(A)! 0.55!(C)$) {\small $c_4$};
 \node[right] at  ($(A)! 0.7!(B)$) {\small $c_5$};
 \node[above] at  ($(A)! 0.5!(F)$) {\small $c_3+c_5$};
 \node[right] at  ($(B)! 0.43!(E)$) {\small $c_2$};
  \begin{scope}[xshift=0.3cm, yshift=-2.3cm, scale=0.7]
  \node[vertex, label=
{[label distance=-5pt]180:{\tiny $1$}}] (v1) at (0,1) {$\bullet$};
\node[vertex, label=
{[label distance=-5pt]-90:{\tiny $2$}}] (v2) at (1,0) {$\bullet$};
\node[vertex, label=
{[label distance=-5pt]0:{\tiny $3$}}] (v3) at (2,1) {$\bullet$};
\node[vertex, label=
{[label distance=-5pt]90:{\tiny $4$}}] (v4) at (1,2) {$\bullet$};
\node[vertex, red, label=
{[label distance=-5pt]60:{\tiny $5$}}] (v5) at (1,1) {$\bullet$};
  \draw[quiverarrow] (v5)--(v1);
  \draw[quiverarrow] (v4)--(v5);
  \draw[quiverarrow] (v1)--(v2);
  \draw[quiverarrow] (v5)--(v3);
  \draw[quiverarrow] (v2)--(v5);
  \draw[quiverarrow] (v3)--(v4);
  \end{scope}
 \end{scope}
  \end{tikzpicture}
  \caption{Flip of an arc: type $A$ situation. }
    \label{fig:typeA_flip_braidGinftyinftyn}
  \end{figure}
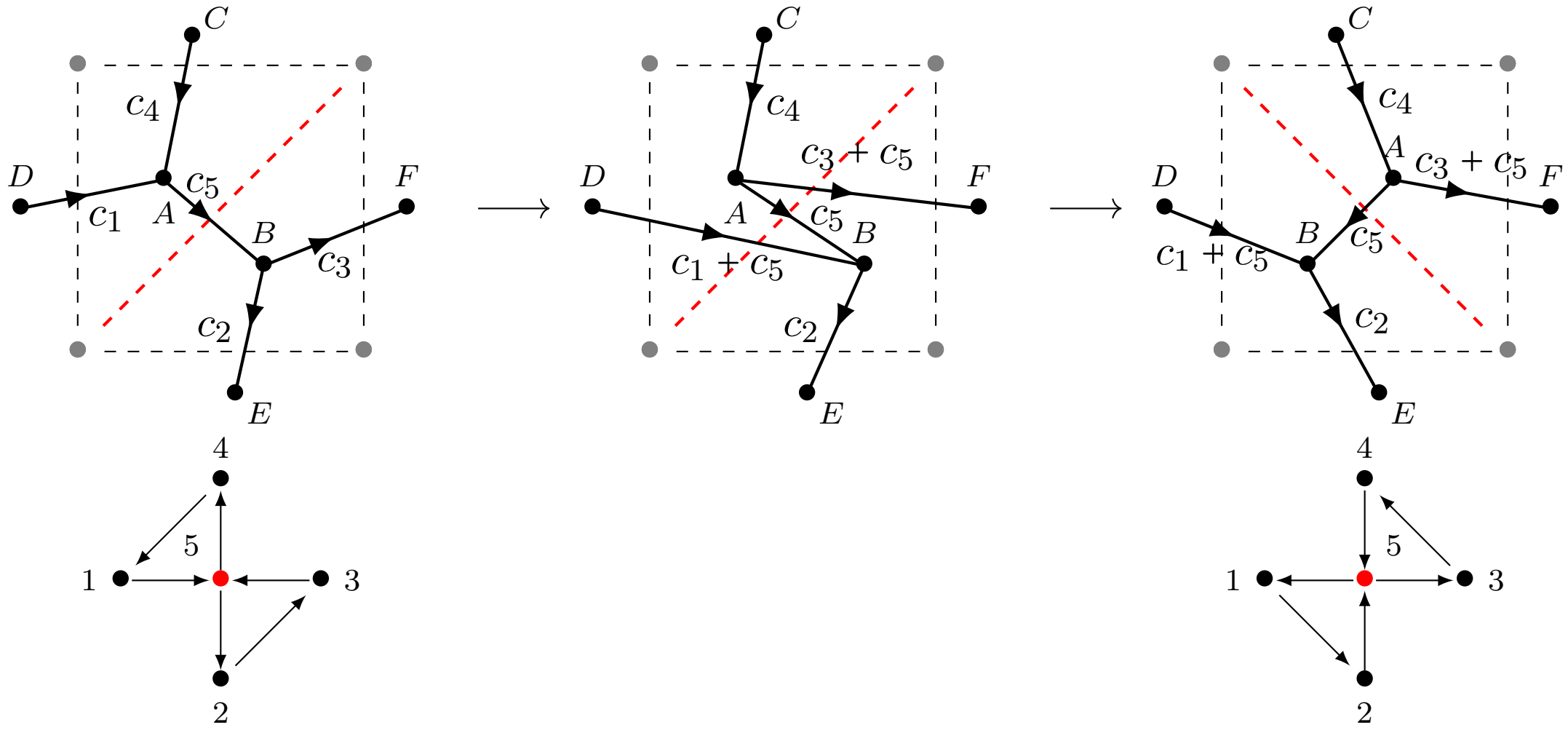

\begin{figure}[H]\scalebox{1}{
    \centering
 \begin{tikzpicture}[scale=2,
  quiverarrow/.style={black, -latex},
  mutationarc/.style={dashed, red, very thick},
  arc/.style={dashed, black},
  point/.style={gray},
  vertex/.style={black},
  line/.style={black, thick, shorten <=-8pt, shorten >=-8pt},
  conepoint/.style={gray, circle, draw=gray!100, fill=white!100, thick, inner sep=1.5pt},
  db/.style={thick, double, double distance=1.3pt, shorten <=-6pt},
  middlearrow/.style={black, thick, shorten <=-8pt,shorten >=-8pt,
        postaction={decorate},
        decoration={markings, mark=at position 0.5 with {\arrow{Latex}}}
    }
  ]
 \begin{scope}
 \draw[dashed] (2,2) arc
	[start angle=90,
		end angle=180,
		x radius=2cm,
		y radius =2cm
	] ;
    \draw[dashed] (0,0) arc
	[start angle=-90,
		end angle=0,
		x radius=2cm,
		y radius =2cm
	] ;
    \draw[dashed] (2,2) arc
	[start angle=100,
		end angle=150,
		x radius=1.45cm,
		y radius =2cm
	] ;
 \node[point] (p0) at (0,0) {$\bullet$};
 \node[point] (p1) at (2,2) {$\bullet$};
 \node[conepoint] (p3) at (1,1) {\scriptsize $d$};
  \draw [->] (2.2,1.2) to (2.7,1.2);
\draw[dashed,red, thick, shorten <=3pt, shorten >=-1pt] (p3) .. controls +(10:0.6) and +(250:0.6) .. coordinate[pos=0.12](t1) coordinate[midway](w2) (p1);
\node[vertex,rotate=-63, red](tt1) at (t1) {$\bowtie$};
\node[vertex, label=
{[label distance=-8pt]60:{\tiny $A$}}] (A) at (1.4,1.4) {$\bullet$};
\node[vertex, label=
{[label distance=-5pt]-90:{\tiny $B$}}] (B) at (0.6,0.6) {$\bullet$};
\node[vertex, label=
{[label distance=-5pt]90:{\tiny $C$}}] (C) at (-0.1,1.2) {$\bullet$};
\node[vertex, label=
{[label distance=-10pt]70:{\tiny $D$}}] (D) at (1.5,0.1) {$\bullet$};
\draw[black, thick, shorten <=-8pt,shorten >=-8pt,
        postaction={decorate},
        decoration={markings, mark=at position 0.7 with {\arrow{Latex}}}] (C)--(B);
\draw[black, thick, shorten <=-8pt,shorten >=-8pt,
        postaction={decorate},
        decoration={markings, mark=at position 0.77 with {\arrow{Latex}}}] (B)--(D);
\draw[thick, postaction={decorate},
        decoration={markings, mark=at position 0.5 with {\arrowreversed{Latex}}}] (1.4,1.4) arc
	[start angle=90,
		end angle=180,
		x radius=0.8cm,
		y radius =0.8cm
	] ;
\draw[thick, postaction={decorate},
        decoration={markings, mark=at position 0.5 with {\arrowreversed{Latex}}}] (0.6,0.6) arc
	[start angle=-90,
		end angle=0,
		x radius=0.8cm,
		y radius =0.8cm
	] ;
   \node at  (1.4,0.9) {\small $c_2$};
  \node[below] at  ($(B)! 0.3!(D)$) {\small $c_1$};
  \node[below] at  (0.62,1.22) {\small $c_0$};
  \node[left] at  ($(C)! 0.45!(B)$) {\small $c_3$};
\begin{scope}[yshift=-2cm]
 \node[vertex, label=
{[label distance=-22pt]-90:{\tiny $3$}}] (v3) at (0.55,1.35) {$\bullet$};
 \node[vertex, label=
{[label distance=-20pt]90:{\tiny $1$}}] (v1) at (1.25,0.45) {$\bullet$};
 \node[vertex, label=
{[label distance=-10pt]175:{\tiny $0$}}] (v0) at (1.38,1.63) {$\bullet$};
 \node[vertex, red, label=
{[label distance=-7pt]270:{\tiny $2$}}] (v2) at (1.64,1.32) {$\bullet$};
  \draw[quiverarrow] (v0)--(v3);
  \draw[quiverarrow] (v2)--(v3);
  \draw[quiverarrow] (v1)--(v0);
  \draw[quiverarrow] (v1)--(v2);
  \draw [-, shorten <=-2pt, shorten >=-2pt] (v2) to node[above right,xshift=-0.1cm] {\tiny $d$} (v0);
  \draw[quiverarrow] (0.5,1.25) arc
	[start angle=170,
		end angle=230,
		x radius=1.7cm,
		y radius =0.88cm
	] ;
 \draw[thick, double, double distance=1.3pt] (0.6,1.29)--(0.8,1.1);
 \draw[thick, double, double distance=1.3pt] (1.2,0.55)--(1.1,0.8);
\end{scope}
\end{scope}
 \begin{scope}[xshift=3cm]
 \draw[dashed] (2,2) arc
	[start angle=90,
		end angle=180,
		x radius=2cm,
		y radius =2cm
	] ;
    \draw[dashed] (0,0) arc
	[start angle=-90,
		end angle=0,
		x radius=2cm,
		y radius =2cm
	] ;
    \draw[dashed] (2,2) arc
	[start angle=100,
		end angle=150,
		x radius=1.45cm,
		y radius =2cm
	] ;
 \node[point] (p0) at (0,0) {$\bullet$};
 \node[point] (p1) at (2,2) {$\bullet$};
 \node[conepoint] (p3) at (1,1) {\scriptsize $d$};

\draw[dashed,red, thick, shorten <=3pt, shorten >=-1pt] (p3) .. controls +(10:0.6) and +(250:0.6) .. coordinate[pos=0.12](t1) coordinate[midway](w2) (p1);
\node[vertex,rotate=-63, red](tt1) at (t1) {$\bowtie$};
\node[vertex, label=
{[label distance=-8pt]60:{\tiny $A$}}] (A) at (1.4,1.4) {$\bullet$};
\node[vertex, label=
{[label distance=-5pt]-90:{\tiny $B$}}] (B) at (0.6,0.6) {$\bullet$};
\node[vertex, label=
{[label distance=-5pt]90:{\tiny $C$}}] (C) at (-0.1,1.2) {$\bullet$};
\node[vertex, label=
{[label distance=-10pt]70:{\tiny $D$}}] (D) at (1.5,0.1) {$\bullet$};
\draw[black, thick, shorten <=-8pt,shorten >=-8pt,
        postaction={decorate},
        decoration={markings, mark=at position 0.7 with {\arrow{Latex}}}] (C)--(B);
\draw[middlearrow] (A)--(D);
\draw[thick, postaction={decorate},
        decoration={markings, mark=at position 0.4 with {\arrowreversed{Latex}}}] (1.4,1.4) arc
	[start angle=90,
		end angle=180,
		x radius=0.8cm,
		y radius =0.8cm
	] ;
\draw[thick, postaction={decorate},
        decoration={markings, mark=at position 0.4 with {\arrowreversed{Latex}}}] (0.6,0.6) arc
	[start angle=-90,
		end angle=0,
		x radius=0.8cm,
		y radius =0.8cm
	] ;
   \node at (1,0.56) {\small $c_2$};
  \node[right] at  ($(A)! 0.6!(D)$) {\small $c_1+c_2$};
  \node at  (0.62,1.15) {\small $c_0$};
  \node[left] at  ($(C)! 0.45!(B)$) {\small $c_3$};
  \draw [->] (2.2,1.2) to (2.7,1.2);
 \end{scope}
  \begin{scope}[xshift=6cm]
  \draw[dashed] (2,2) arc
	[start angle=90,
		end angle=180,
		x radius=2cm,
		y radius =2cm
	] ;
    \draw[dashed] (0,0) arc
	[start angle=-90,
		end angle=0,
		x radius=2cm,
		y radius =2cm
	] ;
    \draw[dashed] (2,2) arc
	[start angle=100,
		end angle=150,
		x radius=1.45cm,
		y radius =2cm
	] ;
 \draw[dashed, red, thick] (0,0) arc
	[start angle=-80,
		end angle=-30,
		x radius=1.45cm,
		y radius =2cm
	] ;
  \node[point] (p0) at (0,0) {$\bullet$};
 \node[point] (p1) at (2,2) {$\bullet$};
 \node[conepoint] (p3) at (1,1) {\scriptsize $d$};
\node[vertex, label=
{[label distance=-5pt]90:{\tiny $C$}}] (C) at (-0.1,1.2) {$\bullet$};
\node[vertex, label=
{[label distance=-10pt]70:{\tiny $D$}}] (D) at (1.5,0.1) {$\bullet$};
\node[vertex, label=
{[label distance=-10pt]80:{\tiny $A$}}] (A) at (1.3,0.7) {$\bullet$};
\node[vertex, label=
{[label distance=-5pt]90:{\tiny $B$}}] (B) at (0.8,1.2) {$\bullet$};
\draw[black, thick, shorten <=-8pt,shorten >=-8pt,
        postaction={decorate},
        decoration={markings, mark=at position 0.6 with {\arrow{Latex}}}] (C)--(B);
\draw[black, thick, shorten <=-8pt,shorten >=-8pt,
        postaction={decorate},
        decoration={markings, mark=at position 0.7 with {\arrow{Latex}}}] (A)--(D);
\draw[thick, postaction={decorate},
        decoration={markings, mark=at position 0.6 with {\arrow{Latex}}}] (0.8,1.2) arc
	[start angle=110,
		end angle=-22,
		x radius=0.4cm,
		y radius =0.4cm
	] ;
  \draw[thick, postaction={decorate},
        decoration={markings, mark=at position 0.6 with {\arrow{Latex}}}] (1.3,0.7) arc
	[start angle=-30,
		end angle=-240,
		x radius=0.38cm,
		y radius =0.38cm
	] ;
     \node[above] at  ($(C)! 0.35!(B)$) {\small $c_3$};
  \node[right] at  ($(A)! 0.4!(D)$) {\small $c_1+c_2$};
  \node[below] at  (1.37,1.3) {\small $c_0$};
  \node[left] at  (1.05,0.4) {\small $c_2$};
 \begin{scope}[yshift=-2cm]
 \node[vertex, label=
{[label distance=-22pt]-90:{\tiny $3$}}] (v3) at (0.55,1.35) {$\bullet$};
 \node[vertex, label=
{[label distance=-20pt]90:{\tiny $1$}}] (v1) at (1.25,0.45) {$\bullet$};
 \node[vertex, label=
{[label distance=-10pt]330:{\tiny $0$}}] (v0) at (1.38,1.63) {$\bullet$};
 \node[vertex, red, label=
{[label distance=-5pt]180:{\tiny $2$}}] (v2) at (0.6,0.35) {$\bullet$};
  \draw[quiverarrow] (v0)--(v3);
  \draw[quiverarrow] (v1)--(v0);
  \draw[quiverarrow] (0.7,0.35)--(1.15,0.45);
  \draw[quiverarrow] (v0)--(v3);
  \draw (0.9,1.1) node{$\scriptstyle d$};
  \draw (v0)--(v2);
 \draw[quiverarrow] (0.5,1.25) arc
	[start angle=170,
		end angle=198,
		x radius=1.4cm,
		y radius =1.7cm
	] ;
 \draw[thick, double, double distance=1.3pt] (0.6,1.29)--(0.8,1.1);
 \draw[thick, double, double distance=1.3pt] (1.2,0.55)--(1.1,0.8);
 \end{scope}
 \end{scope}
 \begin{scope}[yshift=-4cm]
 \draw[dashed] (2,2) arc
	[start angle=90,
		end angle=180,
		x radius=2cm,
		y radius =2cm
	] ;
    \draw[dashed] (0,0) arc
	[start angle=-90,
		end angle=0,
		x radius=2cm,
		y radius =2cm
	] ;
    \draw[dashed] (2,2) arc
	[start angle=100,
		end angle=150,
		x radius=1.45cm,
		y radius =2cm
	] ;
 \node[point] (p0) at (0,0) {$\bullet$};
 \node[point] (p1) at (2,2) {$\bullet$};
 \node[conepoint] (p3) at (1,1) {\scriptsize $d$};
  \draw [<-] (2.2,1.2) to (2.7,1.2);
\draw[dashed,red, thick, shorten <=3pt, shorten >=-1pt] (p3) .. controls +(10:0.6) and +(250:0.6) .. coordinate[pos=0.12](t1) coordinate[midway](w2) (p1);
\node[vertex,rotate=-63, red](tt1) at (t1) {$\bowtie$};
\node[vertex, label=
{[label distance=-8pt]60:{\tiny $B$}}] (A) at (1.4,1.4) {$\bullet$};
\node[vertex, label=
{[label distance=-5pt]-90:{\tiny $A$}}] (B) at (0.6,0.6) {$\bullet$};
\node[vertex, label=
{[label distance=-5pt]90:{\tiny $C$}}] (C) at (-0.1,1.2) {$\bullet$};
\node[vertex, label=
{[label distance=-10pt]70:{\tiny $D$}}] (D) at (1.5,0.1) {$\bullet$};
\draw[thick, shorten <=-8pt,shorten >=-8pt, postaction={decorate},
        decoration={markings, mark=at position 0.15 with {\arrowreversed{Latex}}}] (C)--(B);
\draw[black, thick, shorten <=-8pt,shorten >=-8pt,
        postaction={decorate},
        decoration={markings, mark=at position 0.8 with {\arrow{Latex}}}] (B)--(D);
\draw[thick, postaction={decorate},
        decoration={markings, mark=at position 0.5 with {\arrowreversed{Latex}}}] (1.4,1.4) arc
	[start angle=90,
		end angle=180,
		x radius=0.8cm,
		y radius =0.8cm
	] ;
\draw[thick, postaction={decorate},
        decoration={markings, mark=at position 0.5 with {\arrow{Latex}}}] (0.6,0.6) arc
	[start angle=-90,
		end angle=0,
		x radius=0.8cm,
		y radius =0.8cm
	] ;
  \node[left] at  ($(A)! 0.5!(D)$) {\small $c_2$};
  \node[below] at  ($(B)! 0.3!(D)$) {\small $c_1$};
  \node[above] at  (0.65,1.23) {\small $c_0+2c_2$};
  \node[left] at  ($(C)! 0.77!(B)$) {\small $c_2+c_3$};
  \end{scope}
   \begin{scope}[xshift=3cm, yshift=-4cm]
  \draw[dashed] (2,2) arc
	[start angle=90,
		end angle=180,
		x radius=2cm,
		y radius =2cm
	] ;
    \draw[dashed] (0,0) arc
	[start angle=-90,
		end angle=0,
		x radius=2cm,
		y radius =2cm
	] ;
    \draw[dashed] (2,2) arc
	[start angle=100,
		end angle=150,
		x radius=1.45cm,
		y radius =2cm
	] ;
 \draw[dashed, red, thick] (0,0) arc
	[start angle=-80,
		end angle=-30,
		x radius=1.45cm,
		y radius =2cm
	] ;
  \draw [<-] (2.2,1.2) to (2.7,1.2);
  \node[point] (p0) at (0,0) {$\bullet$};
 \node[point] (p1) at (2,2) {$\bullet$};
 \node[conepoint] (p3) at (1,1) {\scriptsize $d$};
\node[vertex, label=
{[label distance=-5pt]90:{\tiny $C$}}] (C) at (-0.1,1.2) {$\bullet$};
\node[vertex, label=
{[label distance=-10pt]70:{\tiny $D$}}] (D) at (1.5,0.1) {$\bullet$};
\node[vertex, label=
{[label distance=-10pt]80:{\tiny $A$}}] (A) at (1.3,0.7) {$\bullet$};
\node[vertex, label=
{[label distance=-5pt]90:{\tiny $B$}}] (B) at (0.8,1.2) {$\bullet$};
\draw[middlearrow] (A)--(D);
  \draw[thick, 
        postaction={decorate},
        decoration={markings, mark=at position 0.6 with {\arrow{Latex}}}] (1.3,0.7) arc
	[start angle=-30,
		end angle=-245,
		x radius=0.38cm,
		y radius =0.38cm
	] ;
    \draw[black, thick, 
        postaction={decorate},
        decoration={markings, mark=at position 0.3 with {\arrow{Latex}}}] (1.3,0.7) arc
	[start angle=-70,
		end angle=-285,
		x radius=0.35cm,
		y radius =0.28cm
	] ;
       \draw[thick] (0.8,1.2) arc
	[start angle=180,
		end angle=365,
		x radius=0.24cm,
		y radius =0.38cm
	] ;
 \draw[black, thick, 
        postaction={decorate},
        decoration={markings, mark=at position 0.3 with {\arrowreversed{Latex}}}] (-0.1,1.2) arc
	[start angle=180,
		end angle=320,
		x radius=0.8cm,
		y radius =0.8cm
	] ;
     \node[above] at  (-0.3,0.6) {\small $c_2+c_3$};
  \node[right] at  ($(A)! 0.45!(D)$) {\small $c_1$};
  \node[right] at  (1.25,1.05) {\small $c_0+2c_2$};
  \node[left] at  (0.6,0.8) {\small $c_2$};
  \end{scope}
    \begin{scope}[xshift=6cm, yshift=-4cm]
  \draw[dashed] (2,2) arc
	[start angle=90,
		end angle=180,
		x radius=2cm,
		y radius =2cm
	] ;
    \draw[dashed] (0,0) arc
	[start angle=-90,
		end angle=0,
		x radius=2cm,
		y radius =2cm
	] ;
    \draw[dashed] (2,2) arc
	[start angle=100,
		end angle=150,
		x radius=1.45cm,
		y radius =2cm
	] ;
 \draw[dashed, red, thick] (0,0) arc
	[start angle=-80,
		end angle=-30,
		x radius=1.45cm,
		y radius =2cm
	] ;
  \node[point] (p0) at (0,0) {$\bullet$};
 \node[point] (p1) at (2,2) {$\bullet$};
 \node[conepoint] (p3) at (1,1) {\scriptsize $d$};
\node[vertex, label=
{[label distance=-5pt]90:{\tiny $C$}}] (C) at (-0.1,1.2) {$\bullet$};
\node[vertex, label=
{[label distance=-10pt]70:{\tiny $D$}}] (D) at (1.5,0.1) {$\bullet$};
\node[vertex, label=
{[label distance=-10pt]80:{\tiny $A$}}] (A) at (1.3,0.7) {$\bullet$};
\node[vertex, label=
{[label distance=-5pt]90:{\tiny $B$}}] (B) at (0.8,1.2) {$\bullet$};
\draw[black, thick, shorten <=-8pt,shorten >=-8pt,
        postaction={decorate},
        decoration={markings, mark=at position 0.3 with {\arrowreversed{Latex}}}] (C)--(B);
\draw[black, thick, shorten <=-8pt,shorten >=-8pt,
        postaction={decorate},
        decoration={markings, mark=at position 0.65 with {\arrow{Latex}}}] (A)--(D);
\draw[black, thick,
        postaction={decorate},
        decoration={markings, mark=at position 0.65 with {\arrow{Latex}}}] (0.8,1.2) arc
	[start angle=110,
		end angle=-22,
		x radius=0.4cm,
		y radius =0.4cm
	] ;
 \draw[black, thick, 
        postaction={decorate},
        decoration={markings, mark=at position 0.7 with {\arrow{Latex}}}] (1.3,0.7) arc
	[start angle=-30,
		end angle=-240,
		x radius=0.38cm,
		y radius =0.38cm
	] ;
     \node[above] at  ($(C)! 0.4!(B)$) {\small $c_3$};
  \node[right] at  ($(A)! 0.4!(D)$) {\small $c_1$};
  \node[below] at  (1.27,1.33) {\small $c_0$};
  \node[left] at  (0.7,0.6) {\small $c_2$};
  \end{scope}
 \end{tikzpicture}}
 \caption{Mutation of a tagged to an untagged arc or vice versa, case $1$.}
\label{fig:flip_braid_case1Ginftyinftyn}
\end{figure}
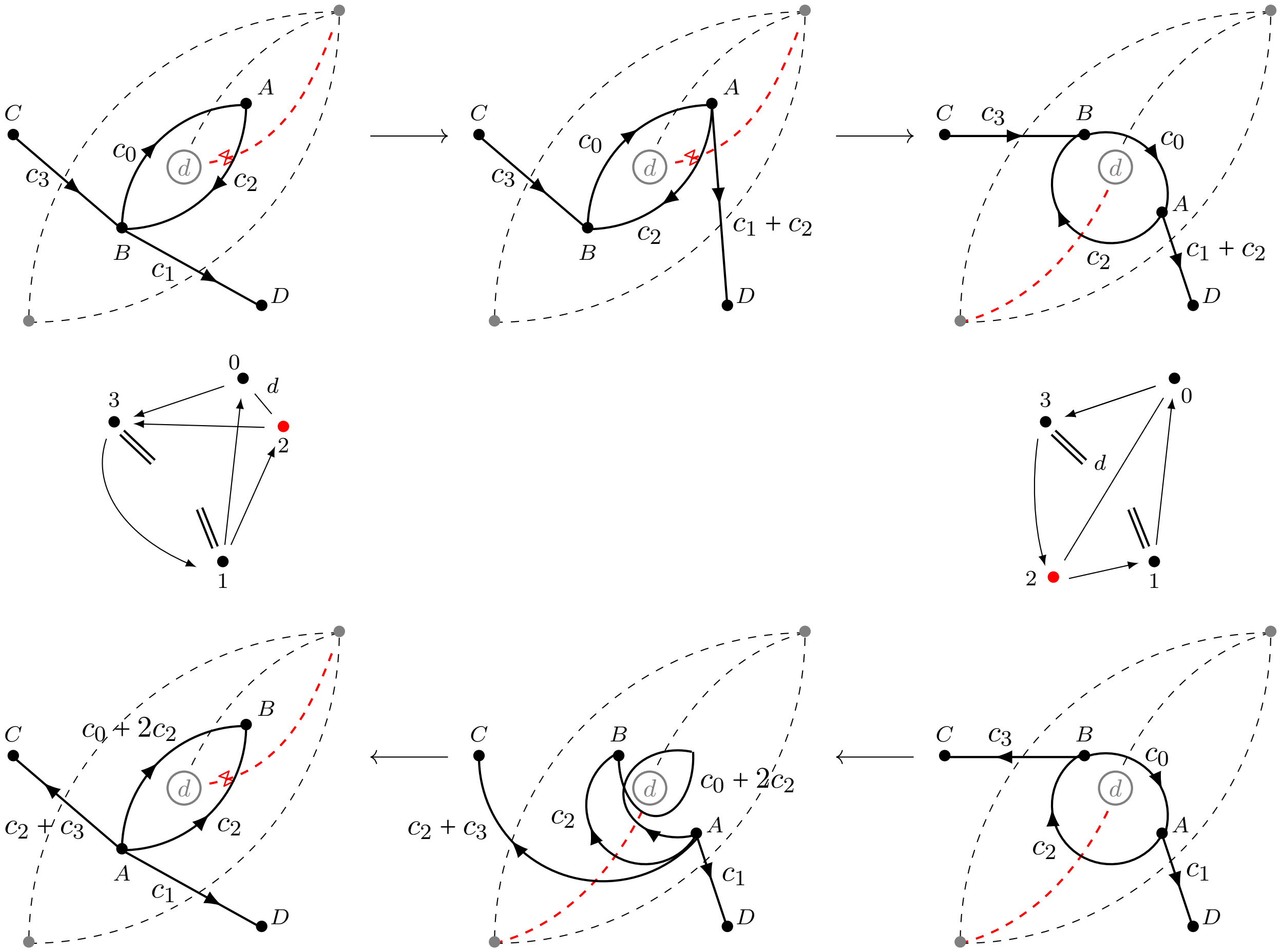

\begin{figure}[H]\scalebox{1}{
    \centering
 \begin{tikzpicture}[scale=2,
  quiverarrow/.style={black, -latex},
  iquiverarrow/.style={black, -latex, <-},
  mutationarc/.style={dashed, red, very thick},
  arc/.style={dashed, black},
  point/.style={gray},
  vertex/.style={black},
  line/.style={black, thick, shorten <=-8pt, shorten >=-8pt},
  conepoint/.style={gray, circle, draw=gray!100, fill=white!100, thick, inner sep=1.5pt},
  db/.style={thick, double, double distance=1.3pt, shorten <=-6pt},
  middlearrow/.style={black, thick, shorten <=-8pt,shorten >=-8pt,
        postaction={decorate},
        decoration={markings, mark=at position 0.5 with {\arrow{Latex}}}
    }
  ]
 \begin{scope}
 \draw[dashed] (2,2) arc
	[start angle=90,
		end angle=180,
		x radius=2cm,
		y radius =2cm
	] ;
    \draw[dashed] (0,0) arc
	[start angle=-90,
		end angle=0,
		x radius=2cm,
		y radius =2cm
	] ;
    \draw[dashed] (2,2) arc
	[start angle=-10,
		end angle=-60,
		x radius=2cm,
		y radius =1.45cm
	] ;
 \node[point] (p0) at (0,0) {$\bullet$};
 \node[point] (p1) at (2,2) {$\bullet$};
 \node[conepoint] (p3) at (1,1) {\scriptsize $d$};
\draw[dashed,red, thick, shorten <=3pt, shorten >=-2pt] (p3) .. controls +(80:0.45) and +(200:0.45) .. coordinate[pos=0.11](t1) coordinate[midway](w2) (p1);
\node[vertex,rotate=-23, red](tt1) at (t1) {$\bowtie$};
\node[vertex, label=
{[label distance=-8pt]60:{\tiny $B$}}] (A) at (1.4,1.4) {$\bullet$};
\node[vertex, label=
{[label distance=-5pt]-90:{\tiny $A$}}] (B) at (0.6,0.6) {$\bullet$};
\node[vertex, label=
{[label distance=-5pt]90:{\tiny $C$}}] (C) at (-0.1,1.2) {$\bullet$};
\node[vertex, label=
{[label distance=-10pt]70:{\tiny $D$}}] (D) at (1.5,0.1) {$\bullet$};
\draw[black, thick, shorten <=-8pt,shorten >=-8pt,
        postaction={decorate},
        decoration={markings, mark=at position 0.3 with {\arrowreversed{Latex}}}] (B)--(C);
\draw[black, thick, shorten <=-8pt,shorten >=-8pt,
        postaction={decorate},
        decoration={markings, mark=at position 0.5 with {\arrowreversed{Latex}}}] (B)--(D);
\draw[black, thick,
        postaction={decorate},
        decoration={markings, mark=at position 0.5 with {\arrowreversed{Latex}}}] (1.4,1.4) arc
	[start angle=90,
		end angle=180,
		x radius=0.8cm,
		y radius =0.8cm
	] ;
\draw[black, thick,
        postaction={decorate},
        decoration={markings, mark=at position 0.5 with {\arrowreversed{Latex}}}] (0.6,0.6) arc
	[start angle=-90,
		end angle=0,
		x radius=0.8cm,
		y radius =0.8cm
	] ;
   \node at (1.4,0.9) {\small $c_0$};
  \node[below] at  ($(B)! 0.6!(D)$) {\small $c_1$};
  \node at (0.6,1.1) {\small $c_2$};
  \node[left] at  ($(C)! 0.5!(B)$) {\small $c_3$};
 \begin{scope}[yshift=-2cm]
 \node[vertex, label=
{[label distance=-22pt]-90:{\tiny $3$}}] (v3) at (0.55,1.35) {$\bullet$};
 \node[vertex, label=
{[label distance=-20pt]90:{\tiny $1$}}] (v1) at (1.25,0.45) {$\bullet$};
 \node[vertex, red, label=
{[label distance=-21pt]-90:{\tiny $2$}}] (v0) at (1.38,1.63) {$\bullet$};
 \node[vertex, label=
{[label distance=-7pt]270:{\tiny $0$}}] (v2) at (1.64,1.32) {$\bullet$};
  \draw[quiverarrow] (v0)--(v3);
  \draw[quiverarrow] (v2)--(v3);
  \draw[quiverarrow] (v1)--(v0);
  \draw[quiverarrow] (v1)--(v2);
  \draw [-, shorten <=-2pt, shorten >=-2pt] (v2) to node[above right,xshift=-0.1cm] {\tiny $d$} (v0);
  \draw[quiverarrow] (0.5,1.25) arc
	[start angle=170,
		end angle=230,
		x radius=1.7cm,
		y radius =0.88cm
	] ;
 \draw[thick, double, double distance=1.3pt] (0.6,1.29)--(0.8,1.1);
 \draw[thick, double, double distance=1.3pt] (1.2,0.55)--(1.1,0.8);
 \end{scope}
\draw [->] (2,1.2) to (2.5,1.2);
 \end{scope}
 \begin{scope}[xshift=3cm]
  \draw[dashed] (2,2) arc
	[start angle=90,
		end angle=180,
		x radius=2cm,
		y radius =2cm
	] ;
    \draw[dashed] (0,0) arc
	[start angle=-90,
		end angle=0,
		x radius=2cm,
		y radius =2cm
	] ;
    \draw[dashed] (2,2) arc
	[start angle=-10,
		end angle=-60,
		x radius=2cm,
		y radius =1.45cm
	] ;
 \node[point] (p0) at (0,0) {$\bullet$};
 \node[point] (p1) at (2,2) {$\bullet$};
 \node[conepoint] (p3) at (1,1) {\scriptsize $d$};
\draw[dashed,red, thick, shorten <=3pt, shorten >=-2pt] (p3) .. controls +(80:0.45) and +(200:0.45) .. coordinate[pos=0.11](t1) coordinate[midway](w2) (p1);
\node[vertex,rotate=-23, red](tt1) at (t1) {$\bowtie$};
\node[vertex, label=
{[label distance=-8pt]60:{\tiny $B$}}] (A) at (1.4,1.4) {$\bullet$};
\node[vertex, label=
{[label distance=-5pt]-90:{\tiny $A$}}] (B) at (0.6,0.6) {$\bullet$};
\node[vertex, label=
{[label distance=-5pt]90:{\tiny $C$}}] (C) at (-0.1,1.2) {$\bullet$};
\node[vertex, label=
{[label distance=-10pt]70:{\tiny $D$}}] (D) at (1.5,0.1) {$\bullet$};
\draw[black, thick, shorten <=-8pt,shorten >=-8pt,
        postaction={decorate},
        decoration={markings, mark=at position 0.75 with {\arrow{Latex}}}] (C)--(B);
\draw[black, thick, shorten <=-8pt,shorten >=-8pt] (B)--(0.77,0.92);
\draw[black, thick, 
        postaction={decorate},
        decoration={markings, mark=at position 0.5 with {\arrowreversed{Latex}}}] (1.4,1.4) arc
	[start angle=50,
		end angle=175,
		x radius=0.48cm,
		y radius =1.2cm
	] ;
\draw[black, thick, 
        postaction={decorate},
        decoration={markings, mark=at position 0.5 with {\arrowreversed{Latex}}}] (1.4,1.4) arc
	[start angle=60,
		end angle=160,
		x radius=0.48cm,
		y radius =1cm
	] ;
\draw[thick] (1.5,0.1) arc
	[start angle=-110,
		end angle=-185,
		x radius=1.2cm,
		y radius =0.8cm
	] ;
\draw[black, thick, 
        postaction={decorate},
        decoration={markings, mark=at position 0.5 with {\arrowreversed{Latex}}}] (1.4,1.4) arc
	[start angle=70,
		end angle=150,
		x radius=0.48cm,
		y radius =1cm
	] ;
    \draw[thick] (0.82,0.97) arc
	[start angle=180,
		end angle=520,
		x radius=0.2cm,
		y radius =0.2cm
	] ;
   \node at (1.62,0.97) {\small $c_0+2c_2$};
  \node[below] at  (0.9,0.3) {\small $c_1+c_2$};
  \node[below] at  (0.55,1.2) {\small $c_2$};
  \node[left] at  ($(C)! 0.5!(B)$) {\small $c_3$};
  \draw [->] (2,1.2) to (2.5,1.2);
 \end{scope}
  \begin{scope}[xshift=6cm]
  \draw[dashed] (2,2) arc
	[start angle=90,
		end angle=180,
		x radius=2cm,
		y radius =2cm
	] ;
    \draw[dashed] (0,0) arc
	[start angle=-90,
		end angle=0,
		x radius=2cm,
		y radius =2cm
	] ;
    \draw[dashed] (2,2) arc
	[start angle=100,
		end angle=150,
		x radius=1.45cm,
		y radius =2cm
	] ;
 \draw[dashed, red, thick] (0,0) arc
	[start angle=-80,
		end angle=-30,
		x radius=1.45cm,
		y radius =2cm
	] ;
  \node[point] (p0) at (0,0) {$\bullet$};
 \node[point] (p1) at (2,2) {$\bullet$};
 \node[conepoint] (p3) at (1,1) {\scriptsize $d$};
\node[vertex, label=
{[label distance=-5pt]90:{\tiny $C$}}] (C) at (-0.1,1.2) {$\bullet$};
\node[vertex, label=
{[label distance=-10pt]70:{\tiny $D$}}] (D) at (1.5,0.1) {$\bullet$};
\node[vertex, label=
{[label distance=-10pt]80:{\tiny $B$}}] (A) at (1.3,0.7) {$\bullet$};
\node[vertex, label=
{[label distance=-5pt]90:{\tiny $A$}}] (B) at (0.8,1.2) {$\bullet$};
\draw[black, thick, shorten <=-8pt,shorten >=-8pt,
        postaction={decorate},
        decoration={markings, mark=at position 0.75 with {\arrow{Latex}}}] (C)--(B);
\draw[black, thick, shorten <=-8pt,shorten >=-8pt,
        postaction={decorate},
        decoration={markings, mark=at position 0.75 with {\arrow{Latex}}}] (D)--(A);
\draw[black, thick, 
        postaction={decorate},
        decoration={markings, mark=at position 0.6 with {\arrow{Latex}}}] (0.8,1.2) arc
	[start angle=110,
		end angle=-22,
		x radius=0.4cm,
		y radius =0.4cm
	] ;
  \draw[black, thick, 
        postaction={decorate},
        decoration={markings, mark=at position 0.45 with {\arrowreversed{Latex}}}] (1.3,0.7) arc
	[start angle=-30,
		end angle=-240,
		x radius=0.38cm,
		y radius =0.38cm
	] ;
     \node[above] at  ($(C)! 0.4!(B)$) {\small $c_3$};
  \node[right] at  ($(A)! 0.55!(D)$) {\small $c_1+c_2$};
  \node[right] at  (1,1.34) {\small $c_0+2c_2$};
  \node[left] at  (0.62,0.8) {\small $c_2$};
 \begin{scope}[yshift=-2cm]
 \node[vertex, label=
{[label distance=-22pt]-90:{\tiny $3$}}] (v3) at (0.55,1.35) {$\bullet$};
 \node[vertex, label=
{[label distance=-20pt]90:{\tiny $1$}}] (v1) at (1.25,0.45) {$\bullet$};
 \node[vertex, label=
{[label distance=-21pt]-90:{\tiny $0$}}] (v2) at (1.64,1.32) {$\bullet$};
 \node[vertex, red, label=
{[label distance=-19pt]90:{\tiny $2$}}] (v0) at (0.4,0.65) {$\bullet$};
  \draw[quiverarrow] (0.5,1.24)--(0.38,0.8);
  \draw[quiverarrow] (v0)--(v1);
  \draw[quiverarrow] (v1)--(v2);
  \draw[quiverarrow] (1.52,1.38)--(0.68,1.41);
  \draw (0.75,0.95) node{$\scriptstyle d$};
   \draw (v0)--(v2);
    \draw[thick, double, double distance=1.3pt] (0.6,1.29)--(0.8,1.1);
    \draw[thick, double, double distance=1.3pt] (1.2,0.55)--(1.1,0.8);
 \end{scope}
 \end{scope}
 \begin{scope}[yshift=-4cm]
 \draw[dashed] (2,2) arc
	[start angle=90,
		end angle=180,
		x radius=2cm,
		y radius =2cm
	] ;
    \draw[dashed] (0,0) arc
	[start angle=-90,
		end angle=0,
		x radius=2cm,
		y radius =2cm
	] ;
    \draw[dashed] (2,2) arc
	[start angle=-10,
		end angle=-60,
		x radius=2cm,
		y radius =1.45cm
	] ;
 \node[point] (p0) at (0,0) {$\bullet$};
 \node[point] (p1) at (2,2) {$\bullet$};
 \node[conepoint] (p3) at (1,1) {\scriptsize $d$};
\draw[dashed,red, thick, shorten <=3pt, shorten >=-2pt] (p3) .. controls +(80:0.45) and +(200:0.45) .. coordinate[pos=0.11](t1) coordinate[midway](w2) (p1);
\node[vertex,rotate=-23, red](tt1) at (t1) {$\bowtie$};
\node[vertex, label=
{[label distance=-8pt]60:{\tiny $A$}}] (A) at (1.4,1.4) {$\bullet$};
\node[vertex, label=
{[label distance=-5pt]-90:{\tiny $B$}}] (B) at (0.6,0.6) {$\bullet$};
\node[vertex, label=
{[label distance=-5pt]90:{\tiny $C$}}] (C) at (-0.1,1.2) {$\bullet$};
\node[vertex, label=
{[label distance=-10pt]70:{\tiny $D$}}] (D) at (1.5,0.1) {$\bullet$};
\draw[black, thick, shorten <=-8pt,shorten >=-8pt,
        postaction={decorate},
        decoration={markings, mark=at position 0.75 with {\arrow{Latex}}}] (C)--(B);
\draw[black, thick, shorten <=-8pt,shorten >=-8pt,
        postaction={decorate},
        decoration={markings, mark=at position 0.75 with {\arrow{Latex}}}] (B)--(D);
\draw[black, thick, 
        postaction={decorate},
        decoration={markings, mark=at position 0.75 with {\arrowreversed{Latex}}}] (1.4,1.4) arc
	[start angle=90,
		end angle=180,
		x radius=0.8cm,
		y radius =0.8cm
	] ;
\draw[black, thick, 
        postaction={decorate},
        decoration={markings, mark=at position 0.75 with {\arrowreversed{Latex}}}] (0.6,0.6) arc
	[start angle=-90,
		end angle=0,
		x radius=0.8cm,
		y radius =0.8cm
	] ;
   \node[left] at  ($(A)! 0.5!(D)$) {\small $c_0$};
  \node[below] at  ($(B)! 0.33!(D)$) {\small $c_1$};
  \node[below] at  ($(A)! 0.5!(C)$) {\small $c_2$};
  \node[left] at  ($(C)! 0.5!(B)$) {\small $c_3-c_2$};
  \draw [<-] (2.2,1.2) to (2.7,1.2);
  \end{scope}
 \begin{scope}[xshift=3cm, yshift=-4cm]
 \draw[dashed] (2,2) arc
	[start angle=90,
		end angle=180,
		x radius=2cm,
		y radius =2cm
	] ;
    \draw[dashed] (0,0) arc
	[start angle=-90,
		end angle=0,
		x radius=2cm,
		y radius =2cm
	] ;
    \draw[dashed] (2,2) arc
	[start angle=100,
		end angle=150,
		x radius=1.45cm,
		y radius =2cm
	] ;
 \draw[dashed, red, thick] (0,0) arc
	[start angle=-80,
		end angle=-30,
		x radius=1.45cm,
		y radius =2cm
	] ;
  \node[point] (p0) at (0,0) {$\bullet$};
 \node[point] (p1) at (2,2) {$\bullet$};
 \node[conepoint] (p3) at (1,1) {\scriptsize $d$};
\node[vertex, label=
{[label distance=-5pt]90:{\tiny $C$}}] (C) at (-0.1,1.2) {$\bullet$};
\node[vertex, label=
{[label distance=-10pt]70:{\tiny $D$}}] (D) at (1.5,0.1) {$\bullet$};
\node[vertex, label=
{[label distance=-10pt]80:{\tiny $B$}}] (A) at (1.3,0.7) {$\bullet$};
\node[vertex, label=
{[label distance=-5pt]90:{\tiny $A$}}] (B) at (0.8,1.2) {$\bullet$};
\draw[black, thick, shorten <=-8pt,shorten >=-8pt,
        postaction={decorate},
        decoration={markings, mark=at position 0.75 with {\arrow{Latex}}}] (A)--(D);
\draw[black, thick, 
        postaction={decorate},
        decoration={markings, mark=at position 0.35 with {\arrow{Latex}}}] (0.8,1.2) arc
	[start angle=110,
		end angle=-22,
		x radius=0.4cm,
		y radius =0.4cm
	] ;
  \draw[black, thick,
        postaction={decorate},
        decoration={markings, mark=at position 0.45 with {\arrow{Latex}}}] (1.3,0.7) arc
	[start angle=-30,
		end angle=-240,
		x radius=0.38cm,
		y radius =0.38cm
	] ;
    \draw[black, thick, 
        postaction={decorate},
        decoration={markings, mark=at position 0.5 with {\arrow{Latex}}}] (-0.1,1.2) arc
	[start angle=-180,
		end angle=-30,
		x radius=0.77cm,
		y radius =0.9cm
	] ;
     \node[above] at  (-0.36, 0.7) {\small $c_3-c_2$};
  \node[right] at  ($(A)! 0.35!(D)$) {\small $c_1$};
  \node[below] at  (1.42,1.2) {\small $c_0$};
  \node[left] at  (0.6,0.8) {\small $c_2$};
  \draw [<-] (2.2,1.2) to (2.7,1.2);
 \end{scope}
 \begin{scope}[xshift=6cm, yshift=-4cm]
 \draw[dashed] (2,2) arc
	[start angle=90,
		end angle=180,
		x radius=2cm,
		y radius =2cm
	] ;
    \draw[dashed] (0,0) arc
	[start angle=-90,
		end angle=0,
		x radius=2cm,
		y radius =2cm
	] ;
    \draw[dashed] (2,2) arc
	[start angle=100,
		end angle=150,
		x radius=1.45cm,
		y radius =2cm
	] ;
 \draw[dashed, red, thick] (0,0) arc
	[start angle=-80,
		end angle=-30,
		x radius=1.45cm,
		y radius =2cm
	] ;
  \node[point] (p0) at (0,0) {$\bullet$};
 \node[point] (p1) at (2,2) {$\bullet$};
 \node[conepoint] (p3) at (1,1) {\scriptsize $d$};
\node[vertex, label=
{[label distance=-5pt]90:{\tiny $C$}}] (C) at (-0.1,1.2) {$\bullet$};
\node[vertex, label=
{[label distance=-10pt]70:{\tiny $D$}}] (D) at (1.5,0.1) {$\bullet$};
\node[vertex, label=
{[label distance=-10pt]80:{\tiny $B$}}] (A) at (1.3,0.7) {$\bullet$};
\node[vertex, label=
{[label distance=-5pt]90:{\tiny $A$}}] (B) at (0.8,1.2) {$\bullet$};
\draw[black, thick, shorten <=-8pt,shorten >=-8pt,
        postaction={decorate},
        decoration={markings, mark=at position 0.75 with {\arrow{Latex}}}] (C)--(B);
\draw[black, thick, shorten <=-8pt,shorten >=-8pt,
        postaction={decorate},
        decoration={markings, mark=at position 0.75 with {\arrow{Latex}}}] (A)--(D);
\draw[black, thick, 
        postaction={decorate},
        decoration={markings, mark=at position 0.75 with {\arrow{Latex}}}] (0.8,1.2) arc
	[start angle=110,
		end angle=-22,
		x radius=0.4cm,
		y radius =0.4cm
	] ;
  \draw[black, thick, 
        postaction={decorate},
        decoration={markings, mark=at position 0.75 with {\arrow{Latex}}}] (1.3,0.7) arc
	[start angle=-30,
		end angle=-240,
		x radius=0.38cm,
		y radius =0.38cm
	] ;
     \node[above] at  ($(C)! 0.39!(B)$) {\small $c_3$};
  \node[right] at  ($(A)! 0.35!(D)$) {\small $c_1$};
  \node[below] at  (1.32,1.32) {\small $c_0$};
  \node[left] at  (0.66,0.66) {\small $c_2$};
 \end{scope}
 \end{tikzpicture}}
 \caption{Mutation of a tagged to an untagged arc or viceversa, case $2$.}
\label{fig:flipbraid_case_2Ginftyinftyn}
\end{figure}
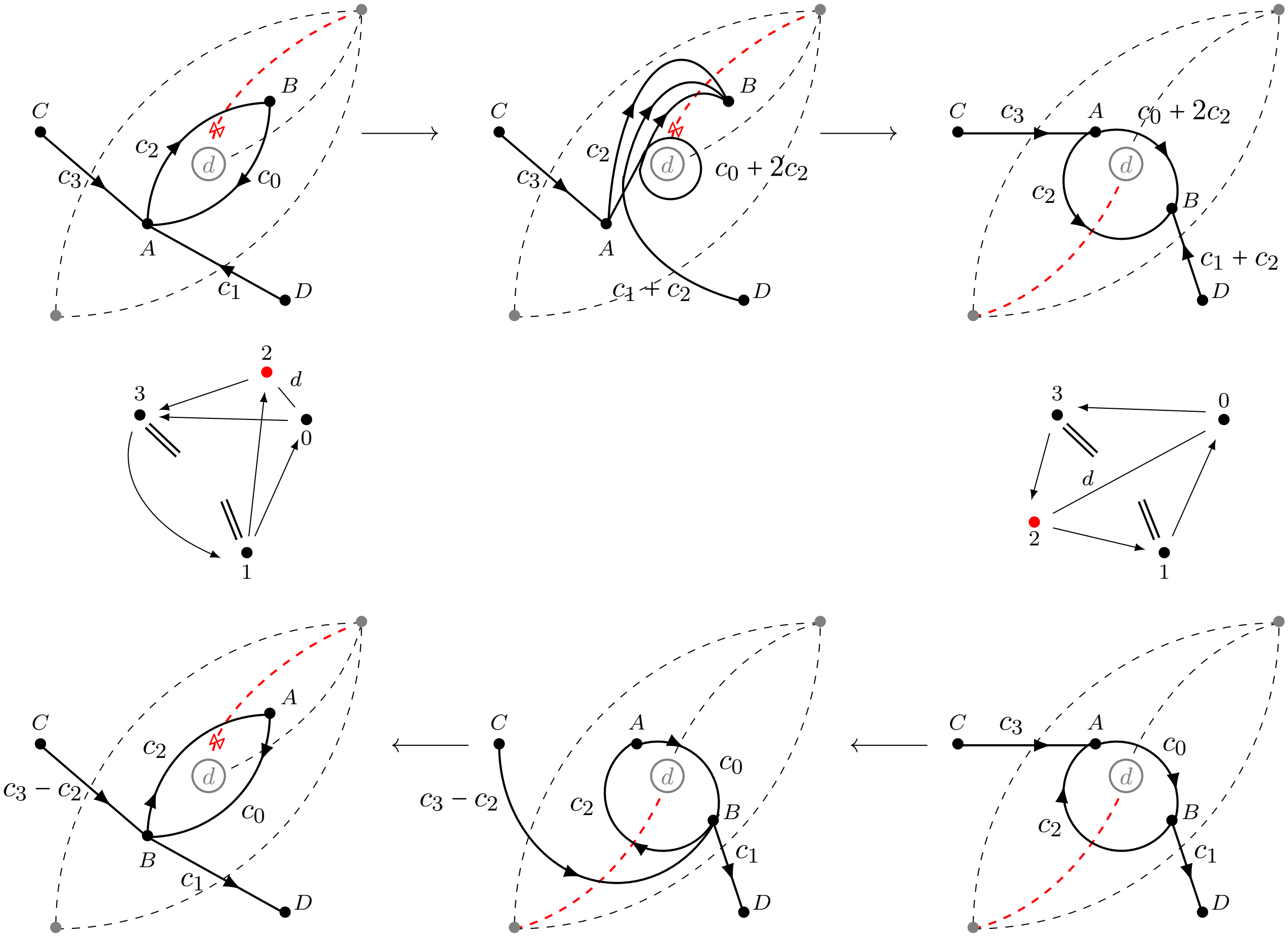


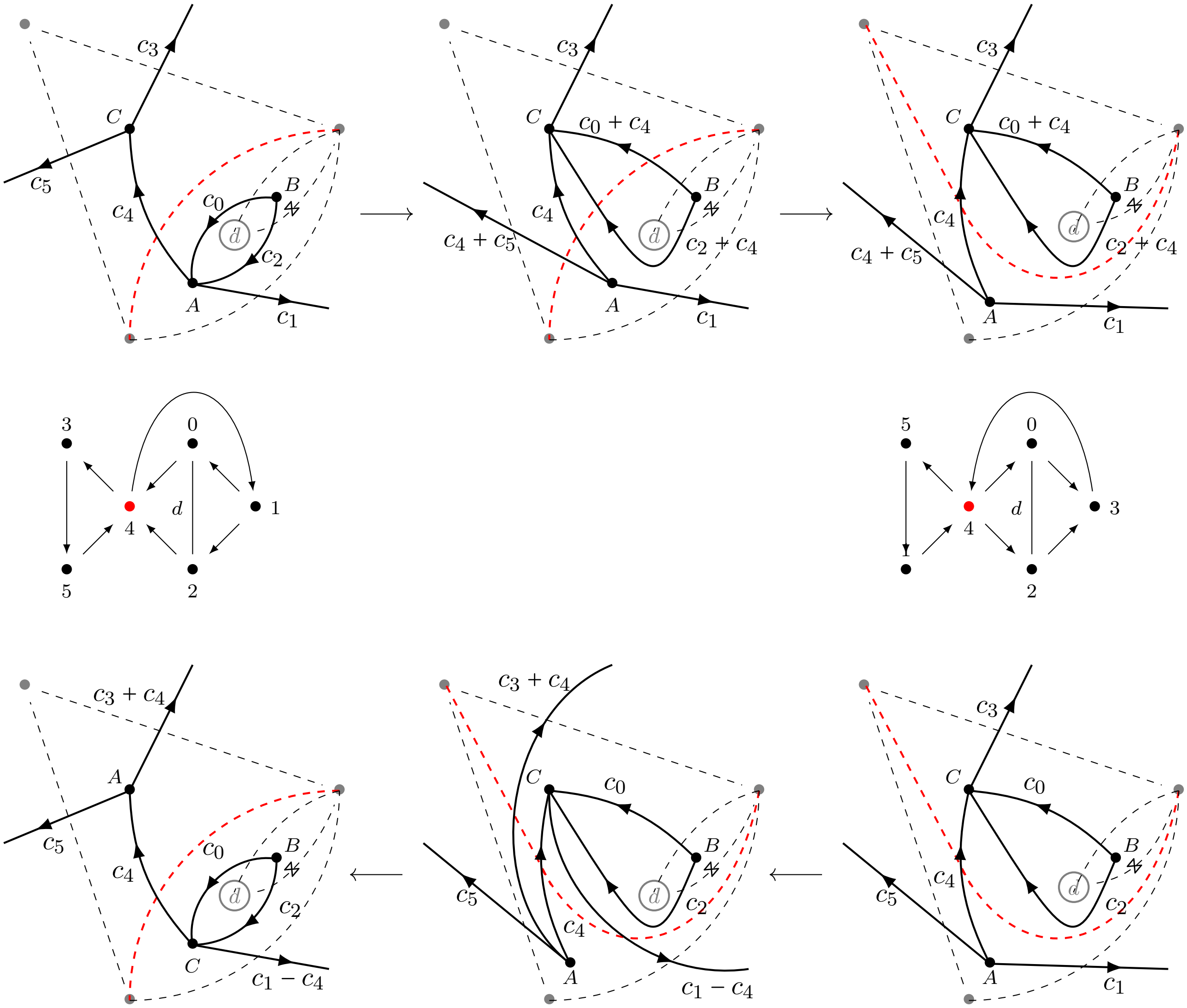
\begin{figure}[H]\scalebox{1}{
    \centering
 \begin{tikzpicture}[scale=1.5,
  quiverarrow/.style={black, -latex},
  mutationarc/.style={dashed, red, very thick},
  arc/.style={dashed, black},
  point/.style={gray},
  vertex/.style={black},
  conepoint/.style={gray, circle, draw=gray!100, fill=white!100, thick, inner sep=1.5pt},
  db/.style={thick, double, double distance=1.3pt, shorten <=-6pt}
  ]
\begin{scope}
\node[point] (p0) at (0,0) {$\bullet$};
\node[point] (p1) at (-1,3) {$\bullet$};
\node[point] (p2) at (2,2) {$\bullet$};
\node[conepoint] (p3) at (1,1) {\scriptsize $d$};
\draw[dashed, red, thick] (2,2) arc [start angle=90, end angle=180, x radius=2cm, y radius =2cm];
\draw[dashed] (0,0) arc [start angle=-90, end angle=0, x radius=2cm, y radius =2cm];
\draw[dashed] (2,2) arc [start angle=100, end angle=150, x radius=1.45cm, y radius =2cm];
\draw[arc] (p0)--(p1);
\draw[arc] (p1)--(p2);
  \draw[dashed,shorten <=3pt, shorten >=-1pt] (p3) .. controls +(10:0.5) and +(250:0.5) .. coordinate[pos=0.4](t1) coordinate[midway](w2) (p2);
  \node[vertex,rotate=-40](tt1) at (t1) {$\bowtie$};
\node[vertex, label={[label distance=-5pt]270:{\tiny $A$}}] (A) at (0.6,0.53) {$\bullet$};
\node[vertex, label={[label distance=-11pt]45:{\tiny $B$}}] (B) at (1.4,1.35) {$\bullet$};
\node[vertex, label={[label distance=-11pt]135:{\tiny $C$}}] (C) at (0,2) {$\bullet$};
\node[vertex] (X) at (1.9,0.3) {};
\node[vertex] (Y) at (-1.2,1.5) {};
\node[vertex] (Z) at (0.6,3.2) {};
\draw[black, thick, postaction={decorate}, decoration={markings, mark=at position 0.75 with {\arrow{Latex}}}] (A.center) to node[pos=0.7, below]{\small $c_1$}(X.center);
\draw[black, thick, postaction={decorate}, decoration={markings, mark=at position 0.75 with {\arrow{Latex}}}] (C.center) to node[pos=0.65, left]{\small $c_3$}(Z.center);
\draw[black, thick, postaction={decorate}, decoration={markings, mark=at position 0.75 with {\arrow{Latex}}}] (C.center) to node [pos=0.7, below]{\small $c_5$}(Y.center);
\draw[black, thick, postaction={decorate}, decoration={markings, mark=at position 0.6 with {\arrow{Latex}}}] (B.center) to[bend left=45] node[pos=0.2, below=6pt]{\small $c_2$} (A.center);
\draw[black, thick, postaction={decorate}, decoration={markings, mark=at position 0.6 with {\arrow{Latex}}}] (B.center) to[bend right=55] node[pos=0.5, above]{\small $c_0$} (A.center);
\draw[black, thick, postaction={decorate}, decoration={markings, mark=at position 0.7 with {\arrow{Latex}}}] (A.center) to[bend left=20] node[pos=0.5, left] {\small $c_4$} (C.center);
\draw [->] (2.2,1.2) to (2.7,1.2);
\end{scope}
\begin{scope}[yshift=-1.6cm]
\node[vertex, red, label={[label distance=-5pt]-90:{\tiny $4$}}] (v4) at (0,0) {$\bullet$};
\node[vertex, label={[label distance=-5pt]90:{\tiny $3$}}] (v3) at (-0.6,0.6) {$\bullet$};
\node[vertex, label={[label distance=-5pt]-90:{\tiny $5$}}] (v5) at (-0.6,-0.6) {$\bullet$};
\node[vertex, label={[label distance=-5pt]90:{\tiny $0$}}] (v0) at (0.6,0.6) {$\bullet$};
\node[vertex, label={[label distance=-5pt]-90:{\tiny $2$}}] (v2) at (0.6,-0.6) {$\bullet$};
\node[vertex, label={[label distance=-5pt]0:{\tiny $1$}}] (v1) at (1.2,0) {$\bullet$};
\node[vertex] (vplus1) at (0.2,1.4) {};
\node[vertex] (vplus2) at (1,1.4) {};
\draw[quiverarrow] (v3) to (v5);
\draw[quiverarrow] (v5) to (v4);
\draw[quiverarrow] (v4) to (v3);
\draw[quiverarrow] (v0) to (v4);
\draw[quiverarrow] (v2) to (v4);
\draw[quiverarrow] (v1) to (v2);
\draw[quiverarrow] (v1) to (v0);
\draw[quiverarrow] (v4) .. controls (vplus1) and (vplus2) .. (v1);
\draw (v0) to node[pos=0.5, left]{\tiny $d$} (v2);
\end{scope}

\begin{scope}[xshift=4cm]
\node[point] (p0) at (0,0) {$\bullet$};
\node[point] (p1) at (-1,3) {$\bullet$};
\node[point] (p2) at (2,2) {$\bullet$};
\node[conepoint] (p3) at (1,1) {\scriptsize $d$};
\draw[dashed, red, thick] (2,2) arc [start angle=90, end angle=180, x radius=2cm, y radius =2cm];
\draw[dashed] (0,0) arc [start angle=-90, end angle=0, x radius=2cm, y radius =2cm];
\draw[dashed] (2,2) arc [start angle=100, end angle=150, x radius=1.45cm, y radius =2cm];
\draw[arc] (p0)--(p1);
\draw[arc] (p1)--(p2);
  \draw[dashed,shorten <=3pt, shorten >=-1pt] (p3) .. controls +(10:0.5) and +(250:0.5) .. coordinate[pos=0.4](t1) coordinate[midway](w2) (p2);
  \node[vertex,rotate=-40](tt1) at (t1) {$\bowtie$};
\node[vertex, label={[label distance=-5pt]270:{\tiny $A$}}] (A) at (0.6,0.53) {$\bullet$};
\node[vertex, label={[label distance=-11pt]45:{\tiny $B$}}] (B) at (1.4,1.35) {$\bullet$};
\node[vertex, label={[label distance=-11pt]135:{\tiny $C$}}] (C) at (0,2) {$\bullet$};
\node[vertex] (X) at (1.9,0.3) {};
\node[vertex] (Y) at (-1.2,1.5) {};
\node[vertex] (Z) at (0.6,3.2) {};
\node[vertex] (D) at (1,0.4) {};
\draw[black, thick, postaction={decorate}, decoration={markings, mark=at position 0.75 with {\arrow{Latex}}}] (C.center) to node[pos=0.65, left]{\small $c_3$}(Z.center);
\draw[black, thick, postaction={decorate}, decoration={markings, mark=at position 0.7 with {\arrow{Latex}}}] (A.center) to[bend left=20] node[pos=0.5, left] {\small $c_4$} (C.center);
\draw[black, thick, postaction={decorate}, decoration={markings, mark=at position 0.75 with {\arrow{Latex}}}] (A.center) to node[pos=0.7, below]{\small $c_1$}(X.center);
\draw[black, thick, postaction={decorate}, decoration={markings, mark=at position 0.75 with {\arrow{Latex}}}] (A.center) to node [pos=0.7, below=4pt]{\small $c_4+c_5$}(Y.center);
\draw[black, thick, postaction={decorate}, decoration={markings, mark=at position 0.6 with {\arrow{Latex}}}] (B.center) to[bend right=20] node[pos=0.6, above]{\small $c_0+c_4$} (C.center);
\draw[black, thick, postaction={decorate}, decoration={markings, mark=at position 0.6 with {\arrow{Latex}}}] (B.center) .. controls (D) .. node[pos=0.2, right]{\small $c_2+c_4$} (C.center);
\draw [->] (2.2,1.2) to (2.7,1.2);
\end{scope}
\begin{scope}[xshift=8cm]
\node[point] (p0) at (0,0) {$\bullet$};
\node[point] (p1) at (-1,3) {$\bullet$};
\node[point] (p2) at (2,2) {$\bullet$};
\node[conepoint] (p3) at (1,1.08) {\scriptsize $d$};
\draw[dashed,red,thick](-0.98,3)--(0.018,1.1);
\draw[dashed, red, thick] (2,2) arc [start angle=-15, end angle=-140, x radius=1.2cm, y radius =1.9cm];
\draw[dashed] (0,0) arc [start angle=-90, end angle=0, x radius=2cm, y radius =2cm];
\draw[dashed] (2,2) arc [start angle=100, end angle=150, x radius=1.45cm, y radius =2cm];
\draw[arc] (p0)--(p1);
\draw[arc] (p1)--(p2);
\draw[dashed,shorten <=3pt, shorten >=-1pt] (p3) .. controls +(10:0.6) and +(250:0.6) .. coordinate[pos=0.4](t1) coordinate[midway](w2) (p2);
\node[vertex,rotate=-40](tt1) at (t1) {$\bowtie$};
\node[vertex, label={[label distance=-8pt]270:{\tiny $A$}}] (A) at (0.2,0.35) {$\bullet$};
\node[vertex, label={[label distance=-11pt]45:{\tiny $B$}}] (B) at (1.4,1.35) {$\bullet$};
\node[vertex, label={[label distance=-11pt]135:{\tiny $C$}}] (C) at (0,2) {$\bullet$};
\node[vertex] (X) at (1.9,0.3) {};
\node[vertex] (Y) at (-1.2,1.5) {};
\node[vertex] (Z) at (0.6,3.2) {};
\node[vertex] (D) at (1,0.4) {};
\draw[black, thick, postaction={decorate}, decoration={markings, mark=at position 0.75 with {\arrow{Latex}}}] (C.center) to node[pos=0.65, left]{\small $c_3$}(Z.center);
\draw[black, thick, postaction={decorate}, decoration={markings, mark=at position 0.7 with {\arrow{Latex}}}] (A.center) to[bend left=20] node[pos=0.5, left=-2pt]{\small $c_4$} (C.center);
\draw[black, thick, postaction={decorate}, decoration={markings, mark=at position 0.75 with {\arrow{Latex}}}] (A.center) to node[pos=0.7, below]{\small $c_1$}(X.center);
\draw[black, thick, postaction={decorate}, decoration={markings, mark=at position 0.75 with {\arrow{Latex}}}] (A.center) to node [pos=0.7, below=7pt]{\small $c_4+c_5$}(Y.center);
\draw[black, thick, postaction={decorate}, decoration={markings, mark=at position 0.6 with {\arrow{Latex}}}] (B.center) to[bend right=20] node[pos=0.6, above]{\small $c_0+c_4$} (C.center);
\draw[black, thick, postaction={decorate}, decoration={markings, mark=at position 0.6 with {\arrow{Latex}}}] (B.center) .. controls (D) .. node[pos=0.2, right]{\small $c_2+c_4$} (C.center);
\end{scope}

\begin{scope}[xshift=8cm, yshift=-1.6cm]
\node[vertex, red, label={[label distance=-5pt]-90:{\tiny $4$}}] (v4) at (0,0) {$\bullet$};
\node[vertex, label={[label distance=-5pt]90:{\tiny $5$}}] (v5) at (-0.6,0.6) {$\bullet$};
\node[vertex, label={[label distance=-5pt]90:{\tiny $1$}}] (v1) at (-0.6,-0.6) {$\bullet$};
\node[vertex, label={[label distance=-5pt]90:{\tiny $0$}}] (v0) at (0.6,0.6) {$\bullet$};
\node[vertex, label={[label distance=-5pt]-90:{\tiny $2$}}] (v2) at (0.6,-0.6) {$\bullet$};
\node[vertex, label={[label distance=-5pt]0:{\tiny $3$}}] (v3) at (1.2,0) {$\bullet$};
\node[vertex] (vplus1) at (1,1.4) {};
\node[vertex] (vplus2) at (0.2,1.4) {};
\draw[quiverarrow] (v4) to (v5);
\draw[quiverarrow] (v5) to (v1);
\draw[quiverarrow] (v1) to (v4);
\draw[quiverarrow] (v4) to (v0);
\draw[quiverarrow] (v4) to (v2);
\draw[quiverarrow] (v2) to (v3);
\draw[quiverarrow] (v0) to (v3);
\draw[quiverarrow] (v3) .. controls (vplus1) and (vplus2) .. (v4);
\draw (v0) to node[pos=0.5, left]{\tiny $d$} (v2);
\end{scope}

\begin{scope}[yshift=-6.3cm]
\node[point] (p0) at (0,0) {$\bullet$};
\node[point] (p1) at (-1,3) {$\bullet$};
\node[point] (p2) at (2,2) {$\bullet$};
\node[conepoint] (p3) at (1,1) {\scriptsize $d$};
\draw[dashed, red, thick] (2,2) arc [start angle=90, end angle=180, x radius=2cm, y radius =2cm];
\draw[dashed] (0,0) arc [start angle=-90, end angle=0, x radius=2cm, y radius =2cm];
\draw[dashed] (2,2) arc [start angle=100, end angle=150, x radius=1.45cm, y radius =2cm];
\draw[arc] (p0)--(p1);
\draw[arc] (p1)--(p2);
  \draw[dashed,shorten <=3pt, shorten >=-1pt] (p3) .. controls +(10:0.5) and +(250:0.5) .. coordinate[pos=0.4](t1) coordinate[midway](w2) (p2);
  \node[vertex,rotate=-40](tt1) at (t1) {$\bowtie$};
\node[vertex, label={[label distance=-5pt]270:{\tiny $C$}}] (A) at (0.6,0.53) {$\bullet$};
\node[vertex, label={[label distance=-11pt]45:{\tiny $B$}}] (B) at (1.4,1.35) {$\bullet$};
\node[vertex, label={[label distance=-11pt]135:{\tiny $A$}}] (C) at (0,2) {$\bullet$};
\node[vertex] (X) at (1.9,0.3) {};
\node[vertex] (Y) at (-1.2,1.5) {};
\node[vertex] (Z) at (0.6,3.2) {};
\draw[black, thick, postaction={decorate}, decoration={markings, mark=at position 0.75 with {\arrow{Latex}}}] (A.center) to node[pos=0.7, below]{\small $c_1-c_4$}(X.center);
\draw[black, thick, postaction={decorate}, decoration={markings, mark=at position 0.75 with {\arrow{Latex}}}] (C.center) to node[pos=0.75, left]{\small $c_3+c_4$}(Z.center);
\draw[black, thick, postaction={decorate}, decoration={markings, mark=at position 0.75 with {\arrow{Latex}}}] (C.center) to node [pos=0.6, below=2pt]{\small $c_5$}(Y.center);
\draw[black, thick, postaction={decorate}, decoration={markings, mark=at position 0.6 with {\arrow{Latex}}}] (B.center) to[bend left=45] node[pos=0.4, right=3pt]{\small $c_2$} (A.center);
\draw[black, thick, postaction={decorate}, decoration={markings, mark=at position 0.6 with {\arrow{Latex}}}] (B.center) to[bend right=55] node[pos=0.5, above=5pt]{\small $c_0$} (A.center);
\draw[black, thick, postaction={decorate}, decoration={markings, mark=at position 0.7 with {\arrow{Latex}}}] (A.center) to[bend left=20] node[pos=0.5, left] {\small $c_4$} (C.center);
\end{scope}

\begin{scope}[xshift=4cm, yshift=-6.3cm]
\node[point] (p0) at (0,0) {$\bullet$};
\node[point] (p1) at (-1,3) {$\bullet$};
\node[point] (p2) at (2,2) {$\bullet$};
\node[conepoint] (p3) at (1,1) {\scriptsize $d$};
\draw[dashed,red,thick](-0.98,3)--(0.018,1.1);
\draw[dashed, red, thick] (2,2) arc [start angle=-15, end angle=-140, x radius=1.2cm, y radius =1.9cm];
\draw[dashed] (0,0) arc [start angle=-90, end angle=0, x radius=2cm, y radius =2cm];
\draw[dashed] (2,2) arc [start angle=100, end angle=150, x radius=1.45cm, y radius =2cm];
\draw[arc] (p0)--(p1);
\draw[arc] (p1)--(p2);
  \draw[dashed,shorten <=3pt, shorten >=-1pt] (p3) .. controls +(10:0.5) and +(250:0.5) .. coordinate[pos=0.4](t1) coordinate[midway](w2) (p2);
  \node[vertex,rotate=-40](tt1) at (t1) {$\bowtie$};
\node[vertex, label={[label distance=-8pt]270:{\tiny $A$}}] (A) at (0.2,0.35) {$\bullet$};
\node[vertex, label={[label distance=-11pt]45:{\tiny $B$}}] (B) at (1.4,1.35) {$\bullet$};
\node[vertex, label={[label distance=-11pt]135:{\tiny $C$}}] (C) at (0,2) {$\bullet$};
\node[vertex] (X) at (1.9,0.3) {};
\node[vertex] (Y) at (-1.2,1.5) {};
\node[vertex] (Z) at (0.6,3.2) {};
\node[vertex] (D) at (1,0.4) {};
\node[vertex] (X) at (1.9,0.3) {};
\node[vertex] (Y) at (-1.2,1.5) {};
\node[vertex] (Z) at (0.6,3.2) {};
\node[vertex] (D) at (1,0.4) {};
\draw[black, thick, postaction={decorate}, decoration={markings, mark=at position 0.75 with {\arrow{Latex}}}] (C.center) to[bend right=50] node[pos=0.9, below]{\small $c_1-c_4$}(X.center);
\draw[black, thick, postaction={decorate}, decoration={markings, mark=at position 0.75 with {\arrow{Latex}}}] (A.center) to[bend left=60] node[pos=0.9, left]{\small $c_3+c_4$}(Z.center);
\draw[black, thick, postaction={decorate}, decoration={markings, mark=at position 0.75 with {\arrow{Latex}}}] (A.center) to node [pos=0.7, below]{\small $c_5$}(Y.center);
\draw[black, thick, postaction={decorate}, decoration={markings, mark=at position 0.6 with {\arrow{Latex}}}] (B.center) to[bend right=20] node[pos=0.6, above]{\small $c_0$} (C.center);
\draw[black, thick, postaction={decorate}, decoration={markings, mark=at position 0.6 with {\arrow{Latex}}}] (B.center) .. controls (D) .. node[pos=0.2, right]{\small $c_2$} (C.center);
\draw[black, thick, postaction={decorate}, decoration={markings, mark=at position 0.7 with {\arrow{Latex}}}] (A.center) to[bend left=20] node[pos=0.2, right=-1pt] {\small $c_4$} (C.center);
\draw [->] (-1.4,1.2) to (-1.9,1.2);
\end{scope}
\begin{scope}[xshift=8cm, yshift=-6.3cm]
\node[point] (p0) at (0,0) {$\bullet$};
\node[point] (p1) at (-1,3) {$\bullet$};
\node[point] (p2) at (2,2) {$\bullet$};
\node[conepoint] (p3) at (1,1.08) {\scriptsize $d$};
\draw[dashed,red,thick](-0.98,3)--(0.018,1.1);
\draw[dashed, red, thick] (2,2) arc [start angle=-15, end angle=-140, x radius=1.2cm, y radius =1.9cm];
\draw[dashed] (0,0) arc [start angle=-90, end angle=0, x radius=2cm, y radius =2cm];
\draw[dashed] (2,2) arc [start angle=100, end angle=150, x radius=1.45cm, y radius =2cm];
\draw[arc] (p0)--(p1);
\draw[arc] (p1)--(p2);
\draw[dashed,shorten <=3pt, shorten >=-1pt] (p3) .. controls +(10:0.6) and +(250:0.6) .. coordinate[pos=0.4](t1) coordinate[midway](w2) (p2);
\node[vertex,rotate=-40](tt1) at (t1) {$\bowtie$};
\node[vertex, label={[label distance=-8pt]270:{\tiny $A$}}] (A) at (0.2,0.35) {$\bullet$};
\node[vertex, label={[label distance=-11pt]45:{\tiny $B$}}] (B) at (1.4,1.35) {$\bullet$};
\node[vertex, label={[label distance=-11pt]135:{\tiny $C$}}] (C) at (0,2) {$\bullet$};
\node[vertex] (X) at (1.9,0.3) {};
\node[vertex] (Y) at (-1.2,1.5) {};
\node[vertex] (Z) at (0.6,3.2) {};
\node[vertex] (D) at (1,0.4) {};
\draw[black, thick, postaction={decorate}, decoration={markings, mark=at position 0.75 with {\arrow{Latex}}}] (C.center) to node[pos=0.65, left]{\small $c_3$}(Z.center);
\draw[black, thick, postaction={decorate}, decoration={markings, mark=at position 0.7 with {\arrow{Latex}}}] (A.center) to[bend left=20] node[pos=0.5, left=-2pt]{\small $c_4$} (C.center);
\draw[black, thick, postaction={decorate}, decoration={markings, mark=at position 0.75 with {\arrow{Latex}}}] (A.center) to node[pos=0.7, below]{\small $c_1$}(X.center);
\draw[black, thick, postaction={decorate}, decoration={markings, mark=at position 0.75 with {\arrow{Latex}}}] (A.center) to node [pos=0.7, below]{\small $c_5$}(Y.center);
\draw[black, thick, postaction={decorate}, decoration={markings, mark=at position 0.6 with {\arrow{Latex}}}] (B.center) to[bend right=20] node[pos=0.6, above]{\small $c_0$} (C.center);
\draw[black, thick, postaction={decorate}, decoration={markings, mark=at position 0.6 with {\arrow{Latex}}}] (B.center) .. controls (D) .. node[pos=0.2, right]{\small $c_2$} (C.center);
\draw [->] (-1.4,1.2) to (-1.9,1.2);
\end{scope}
\end{tikzpicture}}
\caption{A mutation near the cone point.}
\label{fig:mutationnearconeGinftyinftyn}
\end{figure}

\section{Interpretation of the generators in the presentation of \texorpdfstring{$G(\infty,1,n)$}{G(infinity,1,n)} as reflections}
\label{sec:Ginfty1n}
In this section, we give presentations of $G(\infty,1,n)$ and interpret the generators as generalised reflections.

\begin{defn}
For a triangulation $T$ of $(X,M)$, we take $Q_T$ to be the associated quiver, as given in Definition~\ref{defn_quiver_QT}.
Then we set $G'_{Q_T}$ to be the group defined in the same way as $G_{Q_T}$ (see Definition~\ref{defn_GQ_ass_group}) with the additional relations that $s_j^2=e$ for all unmarked vertices $j$ in $Q_T$.
\end{defn}

We also make the following definition, analogous to~\cite[\S1.6]{shi2005}:

\begin{defn} \label{def:reflectiongraphGinfty1n}
Let $R$ be a set of reflections in $G(\infty,1,n)$ containing exactly one reflection of type II, say $s(i;k_i)$, where $1\leq i\leq n$ and $k_i=\pm 1$.
Then $\overline{\Gamma}_R$ is the edge-labelled directed (multi-)graph with vertex set $\{1,2,\ldots ,n\}$.
We take $R$ as the set of directed edges. An element $r=s(a,b;c)$ in $R$ has start vertex $a$, end vertex $b$ and is labelled $c(r)=c$. Such a directed edge is regarded as equivalent to a directed edge from $b$ to $a$ labelled $-c$ (note that $s(a,b;c)=s(b,a;-c)$).
The reflection $s(i;k_i)$ of type II that lies in $R$ gives an oriented loop in $\Gamma_R$ at vertex $i$, labelled $k_i$.

The above convention ensures that $\Gamma_R$ is well-defined, noting that $s(a,b;c)=s(b,a;-c)$.
We define $\Gamma_R$ to be the underlying unoriented graph of $\overline{\Gamma}_R$ with the labels removed. Note that this graph is also well-defined.
\end{defn}
                            
\begin{theorem}
\label{thm_shi_generating2Ginfty1n}
    Let $R$ be a set of reflections in $G(\infty,1,n)$ consisting of $n-1$ reflections of type $I$ and one reflection of type II of the form $s(i;k_i)$, with $k_i=\pm 1$ such that the graph $\Gamma_R$ is a tree with a single loop at one of its vertices. Then $R$ generates $G(\infty,1,n)$.
\end{theorem}
\begin{proof}
The proof goes through in the same way as the proof of~\cite[Thm.\ 2.8]{shi2005}.
\end{proof}

For the rest of this section, we will work in the following setup.

\begin{setup}\label{setup_reflections2Ginfty1n}
Let $T$ be a triangulation of $(X,M)$, and let $D_T$ be the corresponding braid graph. Fix a numbering $1,2,\dots, n$ of the $n$ vertices of $D_T$. Let $\overline{D}_T$ be a directed graph with underlying unoriented graph $D_T$.

We then associate a reflection $s(e)=s(a,b;c(e))$ to each non-loop edge $e$ of $D_T$, where the corresponding directed edge in $\overline{D}_T$ has initial vertex $a$ and end vertex $b$ and $c(e)$ is an integer.
We also associate a reflection $s(l)=s(i;c(l))$ to the unique loop $l$ in $\overline{D}_T$ at vertex $i$, where $c(l)=\pm 1$.

We define $R'_T(\mathbf{c})$ to be the set of all reflections $s(e)$ for $e$ a non-loop edge of $D_T$ and $R_T=R'_T\cup \{s(l)\}$.
Note that, by construction, $\Gamma_{R_T(\mathbf{c})}$ can be identified with $D_T$.
\end{setup}

\begin{proposition}\label{prop:reflections_gen_relns2Ginfty1n}
Let $T$ be a triangulation of $(X,M)$. Then the set $R_T(\mathbf{c})$ of reflections in $G(\infty,1,n)$ satisfies the defining relations of $G'_{Q_T}$, where each $s(e)$ is identified with the generator $s_i$ associated to the vertex $i$ of $Q_T$ corresponding to the edge $e$ of $D_T$. In particular, $s(l)$ is identified with the marked vertex of $Q_T$.
\end{proposition}
\begin{proof}
The proof is as for the proof of Proposition~\ref{prop:reflections_gen_relns_Gd1n}, using the arguments of~\cite{shi2005} and noting that we do not have to check the relation $s(l)^d=e$.
\end{proof}

As a consequence of Theorem~\ref{thm_shi_generating2Ginfty1n} and Proposition~\ref{prop:reflections_gen_relns2Ginfty1n}, we have:

\begin{corollary}
\label{cor:grouphomGinfty1n}
In the situation of Setup~\ref{setup_reflections2Ginfty1n}, there is a well-defined group epimorphism $\nu_T: G'_{Q_T}\rightarrow G(\infty,1,n)$ sending the generator $s_i$ of $G'_{Q_{T_0}}$ associated to vertex $i$ of $Q_T$ to the reflection $r_i$ associated to the edge $e_i$ in $D_{T_0}$ that is the dual of $i$.
\end{corollary}

\subsection{The initial triangulation case}
\label{sect:initialcaseGinfty1n}
Let $T_0$ denote the triangulation in Figure~\ref{fig:presentation_Bn}.

\begin{remark}
\label{rem:T0relationsGinfty1n}
The group $G'_{T_0}$ is generated by elements $s_1,s_2,\ldots ,s_n$, subject to the relations:
\begin{itemize}
\item[(a)] $s_i^2=e$ for $2\leq i\leq n$;
\item[(b)] $s_is_j=s_js_i$ for $|i-j|>1$;
\item[(c)] $s_is_{i+1}s_i=s_{i+1}s_is_{i+1}$ for $2\leq i\leq n$;
\item[(d)] $s_1s_2s_1s_2=s_2s_1s_2s_1$.
\end{itemize}
\end{remark}

\begin{figure}[ht]\scalebox{1}{
\centering
 \begin{tikzpicture}[scale=1,
  quiverarrow/.style={black, -latex},
  mutationarc/.style={dashed, red, very thick},
  arc/.style={dashed, black},
  point/.style={gray},
  line/.style={black, thick, shorten <=-8pt, shorten >=-8pt},
  vertex/.style={black},
  conepoint/.style={gray, circle, draw=gray!100, fill=white!100, thick, inner sep=1.5pt},
   circledvertex/.style={circle, draw=black!100, fill=white!100, thick, inner sep=1.5pt}
  ]
\begin{scope}
\node[vertex, label=
{[label distance=-5pt]270:{\tiny $1$}}] (v1) at (255:1cm) {$\bullet$};
\node[vertex, label=
{[label distance=-5pt]270:{\tiny $2$}}] (v2) at (315:1cm) {$\bullet$};
\node[vertex, label=
{[label distance=-5pt]0:{\tiny $3$}}] (v3) at (348:1.15cm) {$\bullet$};
\node[vertex, label=
{[label distance=-8pt]45:{\tiny $4$}}] (v4) at (33:1.55cm) {$\bullet$};
\node[vertex, label=
{[label distance=-5pt]90:{\tiny $n-2$}}] (vn2) at (85:1.8cm) {$\bullet$};
\node[vertex, label=
{[label distance=-5pt]90:{\tiny $n-1$}}] (vn1) at (120:2cm) {$\bullet$};
\node[vertex, label=
{[label distance=-5pt]180:{\tiny $n$}}] (vn) at (150:2.34cm) {$\bullet$};
\draw[line] (v1) to[bend right=15] (v2);
\draw[line] (v2) to[bend right=15] (v3);
\draw[line] (v3) to[bend right=15] (v4);
\draw[line] (vn2) to[bend right=15] (vn1);
\draw[line] (vn1) to[bend right=15] (vn);
\draw[line, thick, loosely dotted] (v4) to[bend right=15] (vn2);
\coordinate (tip) at ($(v1)+(-12mm,-5mm)$);
\draw[line]
(v1)
.. controls +(-7mm,7mm) and +(0,5mm) ..
(tip)
.. controls +(0,-5mm) and +(-5mm,-5mm) ..
(v1);
\draw[dashed](0,0) circle (2.5cm);
\draw[very thick, white] ([shift=(45:2.5cm)]0,0) arc (45:-30:2.5cm);
\draw[thick, loosely dotted] ([shift=(45:2.5cm)]0,0) arc (45:-30:2.5cm);
\node[point] (p0) at (170:2.5cm) {$\bullet$};
\node[point] (p1) at (140:2.5cm) {$\bullet$};
\node[point] (p2) at (110:2.5cm) {$\bullet$};
\node[point] (p3) at (80:2.5cm) {$\bullet$};
\node[point] (p4) at (50:2.5cm) {$\bullet$};
\node[point] (p5) at (-40:2.5cm) {$\bullet$};
\node[point] (p6) at (-70:2.5cm) {$\bullet$};
\node[point] (p7) at (-100:2.5cm) {$\bullet$};
\node[point] at (-100:2.5cm) {$\bullet$};
\node[point] at (170:2.5cm) {$\bullet$};
\node[conepoint] (c) at (-130:1.5cm) {$\bullet$};
\draw[arc](p0)--(p2);
\draw[arc](p0)--(p3);
\draw[arc](p0)--(p4);
\draw[arc](p7)--(c);  
  \draw[dashed] (p0) arc
	[start angle=90,
		end angle=-45,
		x radius=3cm,
		y radius =1.7cm
	] ;
 \draw[dashed] (p0) arc
	[start angle=110,
		end angle=-30,
		x radius=2.8cm,
		y radius =1.9cm
	] ;
  \draw[dashed] (p0) arc
	[start angle=120,
		end angle=-10,
		x radius=3cm,
		y radius =1.8cm
	] ;
\node[vertex, label=
{[label distance=-5pt]180:{\tiny $c_n$}}] (cn) at  (130:1.8cm) {};
\node[vertex, label=
{[label distance=-5pt]180:{\tiny $c_{n-1}$}}] (cn1) at  (90:1.6cm) {};
\node[vertex, label=
{[label distance=-5pt]90:{\tiny $c_4$}}] (c4) at  (5:1.5cm) {};
\node[vertex, label=
{[label distance=-5pt]10:{\tiny $c_3$}}] (c3) at  (-46:1.22cm)
{};
\node[vertex, label=
{[label distance=-7pt]110:{\tiny $c_2$}}] (c2) at  (-70:1.33cm) {};
\node[vertex, label=
{[label distance=-1pt]180:{\tiny $c_1$}}] (c1) at  (-110:1.9cm) {};
\end{scope}
\end{tikzpicture}}
\caption{Braid graph for the triangulation of a punctured disk with $n+1$ marked points on its boundary shown in Figure~\ref{fig:presentation_Bn}.}
\label{fig:braidgraphGinfty1n}
\end{figure}
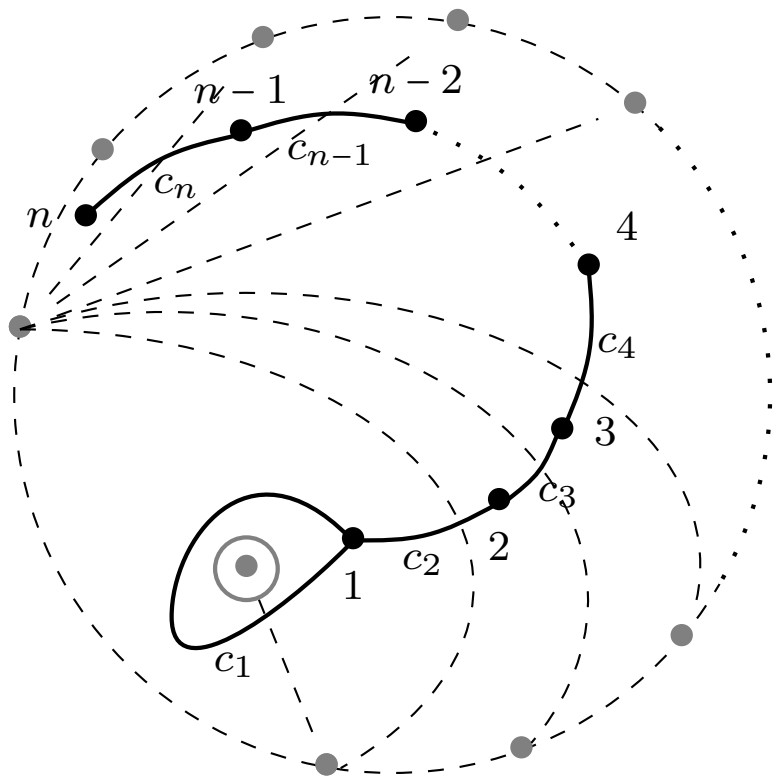

In this section, we will show that $\nu_{T_0}$ is an isomorphism.
We number the vertices in $D_{T_0}$ in the way shown in Figure~\ref{fig:braidgraphGinfty1n}.
Then we see that $r_1=s(1;c_1)$ and $r_i=s(i-1,i;c_i)$ for $2\leq i\leq n$, where the $c_i$ are integers and $c_1=\pm 1$.

\begin{defn}
\label{def:STGinfty1n}
Let $S$ be the subgroup of $G'_{T_0}$ generated by $s_2,s_3,\ldots ,s_{n-1}$ and $s_n$. For $1\leq i\leq n$, let $u_i=s_is_{i-1}\cdots s_2s_1s_2\cdots s_{i-1}s_i$.
By direct calculation, we have that:
$$\nu(u_i)=d_i=[(1,1,\ldots ,1,x^{c_1},1,\dots ,1)|\id],$$
where the $x^{c_1}$ appears in the $i$th position.
Let $T$ be the subgroup of $G'_{T_0}$ generated by $u_1,u_2,\ldots ,u_n$.
\end{defn}

\begin{lemma}
\label{lem:conjugatesjGinfty1n}
\begin{itemize}
\item[(a)] We have, for $1\leq i,j\leq n$:
$$s_ju_is_j^{-1}=\begin{cases}
u_{i-1}, & j=i; \\
u_{i+1}, & j=i+1; \\
u_i, & \text{else}.
\end{cases}
$$
\item[(b)]
The subgroup $T$ of $G'_{T_0}$ is a normal subgroup of $G'_{T_0}$.
\end{itemize}
\end{lemma}
\begin{proof}
Firstly, we note that
$$s_iu_is_i^{-1}=s_is_is_{i-1}\cdots s_2s_1s_2\cdots s_{i-1}s_is_i^{i-1}=u_{i-1},$$
giving the case $j=i$.
The case $j=i+1$ follows from the definition of $u_i$, noting that $s_j=s_j^{-1}$. The case $j\geq i+2$ follows from the fact that $s_j$ commutes with $s_r$ for $1\leq r\leq s_i$ in this case.

For $j<i$ we consider first the case $j=1$. We have:
\begin{equation}
\label{eq:case12Ginfty1n}
s_1u_2s_1^{-1}=s_1s_2s_1s_2s_1^{-1}=s_2s_1s_2s_1s_1^{-1}=s_2s_1s_2=u_2.
\end{equation}
Applying commutation relations and~\eqref{eq:case12Ginfty1n}, we have, for $i\geq 3$,
\begin{align*}
    s_1u_is_1 &=s_1s_is_{i-1}\cdots s_2s_1s_2\cdots s_{i-1}s_is_1^{-1} \\
&= s_is_{i-1}\cdots s_3s_1s_2s_1s_2s_1^{-1}s_3\cdots s_{i-1}s_i \\
&= s_is_{i-1}\cdots s_3s_1u_2s_1^{-1}s_3\cdots s_{i-1}s_i \\
&= s_is_{i-1}\cdots s_3u_2s_3\cdots s_{i-1}s_i=u_i,
\end{align*}
giving the result for $j=1$, $j<i$.

For $j=i-1$ with $i\geq 3$, we have, applying a braid relation and noting that $s_i$ commutes with $s_r$ for $1\leq r\leq i-2$,
\begin{align*}
s_{i-1}u_is_{i-1}^{-1} &=
s_{i-1}s_is_{i-1}s_{i-2}\cdots s_2s_1s_2\cdots s_{i-2}s_{i-1}s_is_{i-1} \\
&=
s_is_{i-1}s_is_{i-2}\cdots s_2s_1s_2\cdots s_{i-2}s_is_{i-1}s_i \\
&=
s_is_{i-1}s_{i-2}\cdots s_2s_1s_2\cdots s_{i-2}s_{i-1}s_i=u_i.
\end{align*}
For $j\leq i-2$ with $i\geq 3$ we have:
\begin{align*}
s_ju_is_j^{-1}
&=s_js_is_{i-1}\cdots s_2s_1s_2\cdots s_{i-1}s_i \\
&=s_is_{i-1}\cdots s_{j+2}s_js_{j+1}\cdots s_1\cdots s_{j+1}s_js_{j+2}\cdots s_i \\
&=s_i\cdots s_{j+2}u_{j+1}s_{j+2}\cdots s_i \\
&=u_i,
\end{align*}
completing this case and the proof of (a). Part (b) follows from part (a), since the $s_j$ generate $G'_{T_0}$ and the $u_i$ generate $T$.
\end{proof}

\begin{defn}
\label{def:WDGinfty1n}
Let $W$ be the subgroup of $G(\infty,1,n)$ generated by $r_2,r_3,\ldots ,r_n$, and let $D$ be the subgroup of $G(\infty,1,n)$ consisting of the diagonal matrices.
\end{defn}

\begin{remark}
\label{rem:WdescriptionGinfty1n}
Recall that, by Lemma~\ref{lem:WdescriptionGinftyinftyn}, there is a group isomorphism $\alpha: \Sigma_n\rightarrow W$ given by $\alpha(\sigma_i)=r_{i+1}$ with the property that for each element $\sigma\in \Sigma_n$, $\alpha(\sigma)=[(x^{a_1},x^{a_2},\ldots ,x^{a_n});\sigma^{-1}]$ for some $a_1,a_2,\ldots ,a_n\in \mathbb{Z}$.
As in the $G(\infty,\infty,n)$ case, this implies that there is a group homomorphism $\gamma:W\rightarrow S$ given by $\gamma(r_i)=s_i$, for $i=2,3,\ldots ,n$, noting the relations (a)-(c) in Remark~\ref{rem:T0relationsGinfty1n}.
\end{remark}

\begin{lemma}
The following hold.
\begin{itemize}
\item[(a)] We have $u_iu_j=u_ju_i$ for $1\leq i,j\leq n$.
\item[(b)] There is a group homomorphism $\beta:D\rightarrow T$ taking $d_i$ to $u_i$ for $i=1,\ldots ,n$.
\end{itemize}
\end{lemma}
\begin{proof}
Suppose, without loss of generality, that $j<i$.
Then
$$
u_ju_iu_j^{-1} =
s_js_{j-1}\cdots s_2s_1s_2\cdots s_{j-1}s_ju_i
s_j^{-1}s_{j-1}^{-1}\cdots s_2^{-1}s_1^{-1}s_2^{-1}\cdots s_{j-1}^{-1}s_j^{-1}.
$$
By Lemma~\ref{lem:conjugatesjGinfty1n}, $s_j$ and $u_i$ commute for $j<i$,
so $u_ju_iu_j^{-1}=u_i$, giving part (a).
Part (b) follows from part (a) and the fact that $D$ is isomorphic to $\mathbb{Z}^n$.
\end{proof}

\begin{lemma}
\label{lem:diagonalconjugateGinfty1n}
We have, for $1\leq i,j\leq n$:
$$r_jd_ir_j^{-1}=\begin{cases}
d_{i-1}, & j=i; \\
d_{i+1}, & j=i+1; \\
d_i, & \text{else}.
\end{cases}
$$
\end{lemma}
\begin{proof}
This can be verified by direct calculation, recalling that
$$d_i=[(1,1,\ldots ,1,x^{c_i},1,\dots ,1)|\id],$$
where the $x^{c_i}$ appears in the $i$th position (see Definition~\ref{def:STGinfty1n}).
\end{proof}

\begin{remark}
\label{rem:semidirectruleGinfty1n}
By Lemma~\ref{lem:diagonalconjugateGinfty1n}, $\alpha(\sigma_j)d_j\alpha(\sigma_j)=\sigma_j(d_j)$ for $2\leq i,j\leq n$, where the action on the right hand side is the natural action of $\Sigma_n$ by permutation of the diagonal entries. It follows from this that $\alpha(\sigma) d \alpha(\sigma^{-1})=\sigma(d)$ for all $\sigma\in \Sigma_n$ and $d\in D$.
\end{remark}

\begin{lemma}
\label{lem:semidirectGinfty1n}
$G(\infty,1,n)$ is the semidirect product $D \rtimes W$ of $D$ and $W$.
\end{lemma}
\begin{proof}
By Remark~\ref{rem:WdescriptionGinfty1n}, we have $D\cap W=\{e\}$.
By Lemma~\ref{lem:diagonalconjugateGinfty1n}, $D$ is a normal subgroup of $G(\infty,1,n)$.
Let $g=[(x^{a_1},x^{a_2},\ldots ,x^{a_n});\sigma]$ be an arbitrary element of $G(\infty,1,n)$.
Then, by Remark~\ref{rem:WdescriptionGinfty1n}, we have
$$\alpha(\sigma^{-1})=[(x^{b_1},x^{b_2},\ldots ,x^{b_n});\sigma]\in W$$
for some $b_1,b_2,\ldots ,b_n\in \mathbb{Z}$.
Then
$$g=[(x^{a_1-b_1},x^{a_2-b_2},\ldots ,x^{a_n-b_n});e]
[(x^{b_1},x^{b_2},\ldots ,x^{b_n});\sigma]\in DW,$$
so $G(\infty,1,n)=DW$ and the result is shown.
\end{proof}

\begin{remark}
\label{rem:framedsymmetricgroupGinfty1n}
This shows that $G(\infty,1,n)$ is isomorphic to $\mathbb{Z}^n\rtimes \Sigma_n$, where the semidirect product arises from the permutation action of $\Sigma_n$ on $\mathbb{Z}^n$. This can also be written as the wreath product $\mathbb{Z} \wr \Sigma_n$.
Thus $G(\infty,1,n)$ is isomorphic to the framed symmetric group (see~\cite[Sect.\ 3.1]{AJP25}).

Note also that the group $G(d,1,n)$ is isomorphic to the semidirect product $\mathbb{Z}_d^n\rtimes \Sigma_n$,
where $\mathbb{Z}_d$ denotes the integers modulo $d$.
Here $\mathbb{Z}_d^n$ corresponds to the diagonal matrices in $G(d,1,n)$ and $\Sigma_n$ corresponds to the permutation matrices which act on the diagonal matrices by permutation of their diagonal entries. Thus we see that $G(d,1,n)$ is isomorphic to the $d$-modular framed symmetric group $\mathbb{Z}_d \wr S_n$.
\end{remark}

\begin{lemma}
\label{lem:betagammaGinfty1n}
For $1\leq i,j\leq n$, we have $\beta(r_jd_ir_j^{-1})=\gamma(r_j)\beta(r_j)\gamma(r_j^{-1})$.
\end{lemma}
\begin{proof}
We need to show that
$\beta(r_jd_ir_j)=\gamma(r_j)\beta(r_j)\gamma(r_j)$, i.e.\
that
$\beta(r_jd_ir_j)=s_ju_is_j$. This follows from Lemmas~\ref{lem:conjugatesjGinfty1n} and~\ref{lem:diagonalconjugateGinfty1n}.
\end{proof}

\begin{proposition}
\label{prop:T0isoGinfty1n}
In Setup~\ref{setup_reflections2Ginfty1n} with $T=T_0$, there is an isomorphism of groups $\nu: G'_{Q_{T_0}}\rightarrow G(\infty,1,n)$ sending the generator $s_i$ of $G'_{Q_{T_0}}$ associated to vertex $i$ of $Q_{T_0}$ to the reflection $r_i$ associated to the edge $e_i$ in $D_{T_0}$ that is the dual of $i$.
\end{proposition}
\begin{proof}
By Corollary~\ref{cor:grouphomGinfty1n}, there is a group homomorphism
$\nu: G'_{Q_{T_0}}\rightarrow G(\infty,1,n)$ sending the generator $s_i$ of $G'_{Q_{T_0}}$ associated to vertex $i$ of $Q_T$ to $r_i$. By Lemmas~\ref{lem:semidirectGinfty1n} and~\ref{lem:betagammaGinfty1n}, there is a group homomorphism $\varphi:G(\infty,1,n)\rightarrow G'_{Q(T_0)}$ given by $\varphi(dw)=\beta(d)\gamma(w)$ for $d\in D$, $w\in W$.
Thus $\varphi(d_i)=u_i$ for $1\leq i\leq n$ and $\varphi(r_i)=s_i$ for $2\leq i\leq n$. Thus $\varphi(r_1)=\varphi(d_1)=u_1=s_1$.
Hence $\varphi$ is an inverse for $\nu$, so $\nu$
is an isomorphism as required.
\end{proof}

Considering Definition~\ref{def:Binfty} and Proposition~\ref{prop:T0isoGinfty1n}, it is natural to make the following definition of $B(\infty,1,n)$:

\begin{defn}
\label{def:Binfty1n}
The braid group $B(\infty,1,n)$ associated to $G(\infty,1,n)$ is defined in the same way as $G'_{T_0}$ (see Remark~\ref{rem:T0relationsGinfty1n}), with generators $s_1,s_2,\ldots ,s_n$, but subject to the relations (b) to (d) only.
\end{defn}

Note that we have
\begin{equation}
\label{eq:Binfty1n}
B(\infty,1,n)\cong B(d,1,n)\cong \mathcal{A}(B_n),
\end{equation}

(where $\mathcal{A}(B_n)$ denotes the Artin braid group of type $B_n$) for any integers $d,n\geq 2$, noting Definition~\ref{def:Binfty} for the first isomorphism and~\cite[Thm. 3.6 and pp.156]{BMR98} for the second isomorphism. In fact, the presentation in Definition~\ref{def:Binfty1n} is exactly the Artin presentation of $\mathcal{A}(B_n)$.

\begin{remark}
\label{rem:goesthroughGinfty1n}
Let $T$ be any triangulation of $(X,M)$, where $(X,M)$ is the marked punctured disk considered in Section~\ref{section:quiverGd1n}. By Theorem~\ref{thm:Bd1npresentation}, the group $G_{Q_T}$ defined in Definition~\ref{defn_GQ_ass_group} is isomorphic to $B(\infty,1,n)$.
Note that Theorem~\ref{thm_braid_interpretation_Bn} gives an interpretation of the generators of $G_{Q_T}$.
\end{remark}

Note that Theorem~\ref{thm:mutation_invariance}, Lemma~\ref{lemma_mutation_at_puncture},~\ref{lemma_mutation_nearcone} and~\ref{lemma_mutation_nearcone_direction2} all go through for $G'_{Q_T}$: it is easy to check that the relations from
the presentations considered go through when adding the extra relations.

We have the following (compare with Theorem~\ref{thm:Gd1npresentation}).

\begin{theorem}
\label{thm:Ginftyd1npresentation}
Let $T$ be a triangulation of $(X,M)$. Then $G'_{Q_T}$ is isomorphic to $G(\infty,1,n)$, thus giving a presentation of $G(\infty,1,n)$.   
\end{theorem}
\begin{proof}
This is true for the triangulation $T_0$ in Figure~\ref{fig:presentation_Bn} by Proposition~\ref{prop:T0isoGinfty1n}.
Consider now an arbitrary triangulation $T$.
By Remark~\ref{rem:goesthroughGinfty1n}, Theorem~\ref{thm:mutation_invariance} goes through for $G'_{Q_T}$.
Moreover, if there is an arrow $i\to k$ in $Q_T$ then, using the finite order relation of $t_i$ in $G'_{\mu_k(Q_{T})}$, we have that
\begin{equation*}
(t_kt_it_k^{-1})^2=t_kt_i^2t_k^{-1}=t_kt_k^{-1}=e \text{ if $i$ is not the marked vertex in $Q_T$,}
\end{equation*}
proving that the morphism defined in Theorem~\ref{thm:mutation_invariance} is a well-defined group homomorphism $G'_{Q_T}\to G'_{Q_{\mu_k(Q_{T})}}$ and an isomorphism. 

The result follows from iteratively applying the above isomorphism and using the connectedness of the mutation graph; see Lemma~\ref{lemma_connected_mutgraph}.
\end{proof}

In the next subsection, we shall show that the generators in a presentation as in Theorem~\ref{thm:Ginftyd1npresentation} can be chosen to be generalised reflections in $G(\infty,1,n)$ in a certain way.

\subsection{The general case}
\begin{lemma}
\label{lem:braidreflectionGinfty1n}
Let $a_1,a_2$ be vertices of $D_T$, and suppose that there are arrows $a_1\rightarrow a_1$ and $a_1\rightarrow a_2$ in $\overline{D}_T$.
Let $c_{ij}=c(e_{ij})$, where $e_{ij}$ is the edge between $a_i$ and $a_j$ in $D_T$. Then we have:
$$s(a_1;c_{11})^{-1}s(a_1,a_2;c_{12})s(a_1;c_{11})=s(a_1,a_2;c_{11}+c_{12}).$$
\end{lemma}
\begin{proof}
By relabelling if necessary, we may assume that $a_1=1$ and $a_2=2$. Both sides are of the block diagonal form $(A,I_{n-2})$, where $A$ is a $2\times 2$ matrix and $I_{n-2}$ is the $(n-2)\times (n-2)$ identity matrix, so we may assume that $n=2$. We have
\begin{align*}
s(a_1;c_{11})^{-1}s(a_1,a_2;c_{12})s(a_1;c_{11})&=
\begin{pmatrix} x^{-c_{11}} & 0 \\ 0 & 1 \end{pmatrix}
\begin{pmatrix} 0 & x^{-c_{12}} \\ x^{c_{12}} & 0 \end{pmatrix}
\begin{pmatrix} x^{c_{11}} & 0 \\ 0 & 1 \end{pmatrix} \\
&=\begin{pmatrix} 0 & x^{-c_{11}-c_{12}} \\ x^{c_{12}} & 0 \end{pmatrix}
\begin{pmatrix} x^{c_{11}} & 0 \\ 0 & 1 \end{pmatrix}
=\begin{pmatrix} 0 & x^{-c_{11}-c_{12}} \\ x^{c_{11}+c_{12}} & 0 \end{pmatrix}.
\end{align*}
\end{proof}

\begin{lemma}
\label{lem:braidreflectionGinfty1n2}
Let $a_1,a_2$ be vertices of $D_T$, and suppose that there are arrows $a_1\rightarrow a_2$ and $a_2\rightarrow a_2$ in $\overline{D}_T$.
Let $c_{ij}=c(e_{ij})$, where $e_{ij}$ is the edge between $a_i$ and $a_j$ in $D_T$. Then we have:
$$s(a_1,a_2;c_{12})^{-1}s(a_2;c_{22})s(a_1,a_2;c_{12})=s(a_1;c_{22}).$$
\end{lemma}
\begin{proof}
By relabelling if necessary, we may assume that $a_1=1$ and $a_2=2$. Both sides are of the block diagonal form $(A,I_{n-2})$, where $A$ is a $2\times 2$ matrix and $I_{n-2}$ is the $(n-2)\times (n-2)$ identity matrix, so we may assume that $n=2$. We have
\begin{align*}
s(1,2;c_{12})^{-1}s(2;c_{22})s(1,2;c_{12})&=
\begin{pmatrix} 0 & x^{-c_{12}} \\ x^{c_{12}} & 0 \end{pmatrix}
\begin{pmatrix} 1 & 0 \\ 0 & x^{c_{22}} \end{pmatrix}
\begin{pmatrix} 0 & x^{-c_{12}} \\ x^{c_{12}} & 0 \end{pmatrix} \\
&=\begin{pmatrix} 0 & x^{c_{22}-c_{12}} \\ x^{c_{12}} & 0 \end{pmatrix}
\begin{pmatrix} 0 & x^{-c_{12}} \\ x^{c_{12}} & 0 \end{pmatrix} \\
&=\begin{pmatrix} x^{c_{22}} & 0 \\ 0 & 1
\end{pmatrix} = s(1;c_{22}).
\end{align*}
\end{proof}

\begin{theorem}\label{thm_reflection_interpretationGinfty1n}
    In Setup~\ref{setup_reflections2Ginfty1n}, there is an isomorphism of groups $\nu_T: G'_{Q_T}\rightarrow G(\infty,1,n)$ sending the generator $s_i$ of $G'_{Q_T}$ associated to vertex $i$ of $Q_T$ to the generalised reflection $r_i$ associated to the edge $e_i$ in $D_T$ that is the dual of $i$.
\end{theorem}

\begin{figure}
\begin{tikzpicture}[scale=1.3,
  quiverarrow/.style={black,-latex,shorten <=-4pt, shorten >=-4pt},
  mutationarc/.style={dashed, red, thick, shorten <=-4pt, shorten >=-4pt},
  mutationarccone/.style={dashed, red, thick, shorten >=-4pt},
  arc/.style={dashed, black, shorten <=-4pt, shorten >=-4pt},
  arccone/.style={dashed, black, shorten >=-4pt},
  line/.style={black, thick, shorten <=-8pt, shorten >=-8pt},
  point/.style={gray},
  vertex/.style={black},
  conepoint/.style={gray, circle, draw=gray!100, fill=white!100, thick, inner sep=1.5pt},
  db/.style={thick, double, double distance=1.3pt, shorten <=-6pt},
  middlearrow/.style={black, thick, shorten <=-8pt,shorten >=-8pt,
        postaction={decorate},
        decoration={markings, mark=at position 0.5 with {\arrow{Latex}}}
    }
  ]
   \begin{scope}
   \node[point] (p1) at (0,0) {$\bullet$};
   \node[point] (p2) at (2,0) {$\bullet$};
   \node[point] (p3) at (0,2) {$\bullet$};
   \node[point] (p4) at (2,2) {$\bullet$};
  \draw[arccone] (p1)--(p2);
  \draw[arccone] (p1)--(p3);
  \draw[arccone] (p2)--(p4);
  \draw[arccone] (p3)--(p4);
  \draw[mutationarccone] (p1)--(p4);
  \draw[gray] (0,0) node{$\bullet$};
  \draw[gray] (2,0) node{$\bullet$};
  \draw[gray] (0,2) node{$\bullet$};
  \draw[gray] (2,2) node{$\bullet$};
  \node[vertex, label=
{[label distance=-5pt]-90:{\tiny $A$}}] (A) at (0.6,1.2) {$\bullet$};
\node[vertex, label=
{[label distance=-5pt]90:{\tiny $B$}}] (B) at (1.3,0.6) {$\bullet$};
\node[vertex, label=
{[label distance=-10pt]60:{\tiny $C$}}] (C) at (0.8,2.2) {$\bullet$};
\node[vertex, label=
{[label distance=-5pt]90:{\tiny $D$}}] (D) at (-0.4,1) {$\bullet$};
\node[vertex, label=
{[label distance=-10pt]-60:{\tiny $E$}}] (E) at (1.1,-0.3) {$\bullet$};
\node[vertex, label=
{[label distance=-5pt]90:{\tiny $F$}}] (F) at (2.3,1) {$\bullet$};
\draw[middlearrow] (A)--(B);
\draw[middlearrow] (D)--(A);
\draw[middlearrow] (C)--(A);
\draw[middlearrow] (B)--(E);
\draw[middlearrow] (B)--(F);
 \node[below] at  ($(A)! 0.4!(D)$) {\small $c_1$};
 \node[left] at  ($(A)! 0.5!(C)$) {\small $c_4$};
 \node[above] at  ($(A)! 0.4!(B)$) {\small $c_5$};
 \node[below] at  ($(B)! 0.5!(F)$) {\small $c_3$};
 \node[left] at  ($(B)! 0.5!(E)$) {\small $c_2$};
  \begin{scope}[xshift=0.3cm, yshift=-2.3cm, scale=0.7]
  \node[vertex, label=
{[label distance=-5pt]180:{\tiny $1$}}] (v1) at (0,1) {$\bullet$};
\node[vertex, label=
{[label distance=-5pt]-90:{\tiny $2$}}] (v2) at (1,0) {$\bullet$};
\node[vertex, label=
{[label distance=-5pt]0:{\tiny $3$}}] (v3) at (2,1) {$\bullet$};
\node[vertex, label=
{[label distance=-5pt]90:{\tiny $4$}}] (v4) at (1,2) {$\bullet$};
\node[vertex, red, label=
{[label distance=-5pt]120:{\tiny $5$}}] (v5) at (1,1) {$\bullet$};
  \draw[quiverarrow] (v1)--(v5);
  \draw[quiverarrow] (v5)--(v4);
  \draw[quiverarrow] (v4)--(v1);
  \draw[quiverarrow] (v3)--(v5);
  \draw[quiverarrow] (v5)--(v2);
  \draw[quiverarrow] (v2)--(v3);
  \end{scope}
\draw [->] (2.8,1) to (3.3,1);
 \end{scope}
  \begin{scope}[xshift=4cm]
   \node[point] (p1) at (0,0) {$\bullet$};
   \node[point] (p2) at (2,0) {$\bullet$};
   \node[point] (p3) at (0,2) {$\bullet$};
   \node[point] (p4) at (2,2) {$\bullet$};
  \draw[arccone] (p1)--(p2);
  \draw[arccone] (p1)--(p3);
  \draw[arccone] (p2)--(p4);
  \draw[arccone] (p3)--(p4);
  \draw[mutationarccone] (p1)--(p4);
  \draw[gray] (0,0) node{$\bullet$};
  \draw[gray] (2,0) node{$\bullet$};
  \draw[gray] (0,2) node{$\bullet$};
  \draw[gray] (2,2) node{$\bullet$};
\draw [->] (2.8,1) to (3.3,1);
  \node[vertex, label=
{[label distance=-5pt]-90:{\tiny $A$}}] (A) at (0.6,1.2) {$\bullet$};
\node[vertex, label=
{[label distance=-5pt]90:{\tiny $B$}}] (B) at (1.5,0.6) {$\bullet$};
\node[vertex, label=
{[label distance=-10pt]60:{\tiny $C$}}] (C) at (0.8,2.2) {$\bullet$};
\node[vertex, label=
{[label distance=-5pt]90:{\tiny $D$}}] (D) at (-0.4,1) {$\bullet$};
\node[vertex, label=
{[label distance=-10pt]-60:{\tiny $E$}}] (E) at (1.1,-0.3) {$\bullet$};
\node[vertex, label=
{[label distance=-5pt]90:{\tiny $F$}}] (F) at (2.3,1) {$\bullet$};
\draw[black, thick, shorten <=-8pt,shorten >=-8pt,
        postaction={decorate},
        decoration={markings, mark=at position 0.45 with {\arrow{Latex}}}
    ] (A)--(B);
\draw[middlearrow] (D)--(B);
\draw[middlearrow] (C)--(A);
\draw[middlearrow] (B)--(E);
\draw[middlearrow] (A)--(F);
 \node[below] at  ($(B)! 0.5!(D)$) {\small $c_1+c_5$};
 \node[right] at  ($(A)! 0.5!(C)$) {\small $c_4$};
 \node[right] at  ($(A)! 0.45!(B)$) {\small $c_5$};
 \node[above right] at  ($(A)! 0.2!(F)$) {\small $c_3+c_5$};
 \node[left] at  ($(B)! 0.5!(E)$) {\small $c_2$};
 \end{scope}
  \begin{scope}[xshift=8cm]
  \node[point] (p1) at (0,0) {$\bullet$};
   \node[point] (p2) at (2,0) {$\bullet$};
   \node[point] (p3) at (0,2) {$\bullet$};
   \node[point] (p4) at (2,2) {$\bullet$};
  \draw[arccone] (p1)--(p2);
  \draw[arccone] (p1)--(p3);
  \draw[arccone] (p2)--(p4);
  \draw[arccone] (p3)--(p4);
  \draw[mutationarccone] (p2)--(p3);
  \draw[gray] (0,0) node{$\bullet$};
  \draw[gray] (2,0) node{$\bullet$};
  \draw[gray] (0,2) node{$\bullet$};
  \draw[gray] (2,2) node{$\bullet$};
     \node[vertex, label=
{[label distance=-5pt]90:{\tiny $A$}}] (A) at (1.2,1.2) {$\bullet$};
\node[vertex, label=
{[label distance=-5pt]90:{\tiny $B$}}] (B) at (0.6,0.6) {$\bullet$};
\node[vertex, label=
{[label distance=-10pt]60:{\tiny $C$}}] (C) at (0.8,2.2) {$\bullet$};
\node[vertex, label=
{[label distance=-5pt]90:{\tiny $D$}}] (D) at (-0.4,1) {$\bullet$};
\node[vertex, label=
{[label distance=-10pt]-60:{\tiny $E$}}] (E) at (1.1,-0.3) {$\bullet$};
\node[vertex, label=
{[label distance=-5pt]90:{\tiny $F$}}] (F) at (2.3,1) {$\bullet$};
\draw[{black, thick, shorten <=-8pt,shorten >=-8pt,
        postaction={decorate},
        decoration={markings, mark=at position 0.7 with {\arrow{Latex}}}
    }] (A)--(B);
\draw[middlearrow] (D)--(B);
\draw[middlearrow] (C)--(A);
\draw[middlearrow] (B)--(E);
\draw[middlearrow] (A)--(F);
 \node[below] at  ($(B)! 0.66!(D)$) {\small $c_1+c_5$};
 \node[right] at  ($(A)! 0.55!(C)$) {\small $c_4$};
 \node[right] at  ($(A)! 0.7!(B)$) {\small $c_5$};
 \node[above] at  ($(A)! 0.5!(F)$) {\small $c_3+c_5$};
 \node[right] at  ($(B)! 0.43!(E)$) {\small $c_2$};
  \begin{scope}[xshift=0.3cm, yshift=-2.3cm, scale=0.7]
  \node[vertex, label=
{[label distance=-5pt]180:{\tiny $1$}}] (v1) at (0,1) {$\bullet$};
\node[vertex, label=
{[label distance=-5pt]-90:{\tiny $2$}}] (v2) at (1,0) {$\bullet$};
\node[vertex, label=
{[label distance=-5pt]0:{\tiny $3$}}] (v3) at (2,1) {$\bullet$};
\node[vertex, label=
{[label distance=-5pt]90:{\tiny $4$}}] (v4) at (1,2) {$\bullet$};
\node[vertex, red, label=
{[label distance=-5pt]60:{\tiny $5$}}] (v5) at (1,1) {$\bullet$};
  \draw[quiverarrow] (v5)--(v1);
  \draw[quiverarrow] (v4)--(v5);
  \draw[quiverarrow] (v1)--(v2);
  \draw[quiverarrow] (v5)--(v3);
  \draw[quiverarrow] (v2)--(v5);
  \draw[quiverarrow] (v3)--(v4);
  \end{scope}
 \end{scope}
  \end{tikzpicture}
  \caption{Flip of an arc: type $A$ situation. }
    \label{fig:typeA_flip_braidGinfty1n}
  \end{figure}
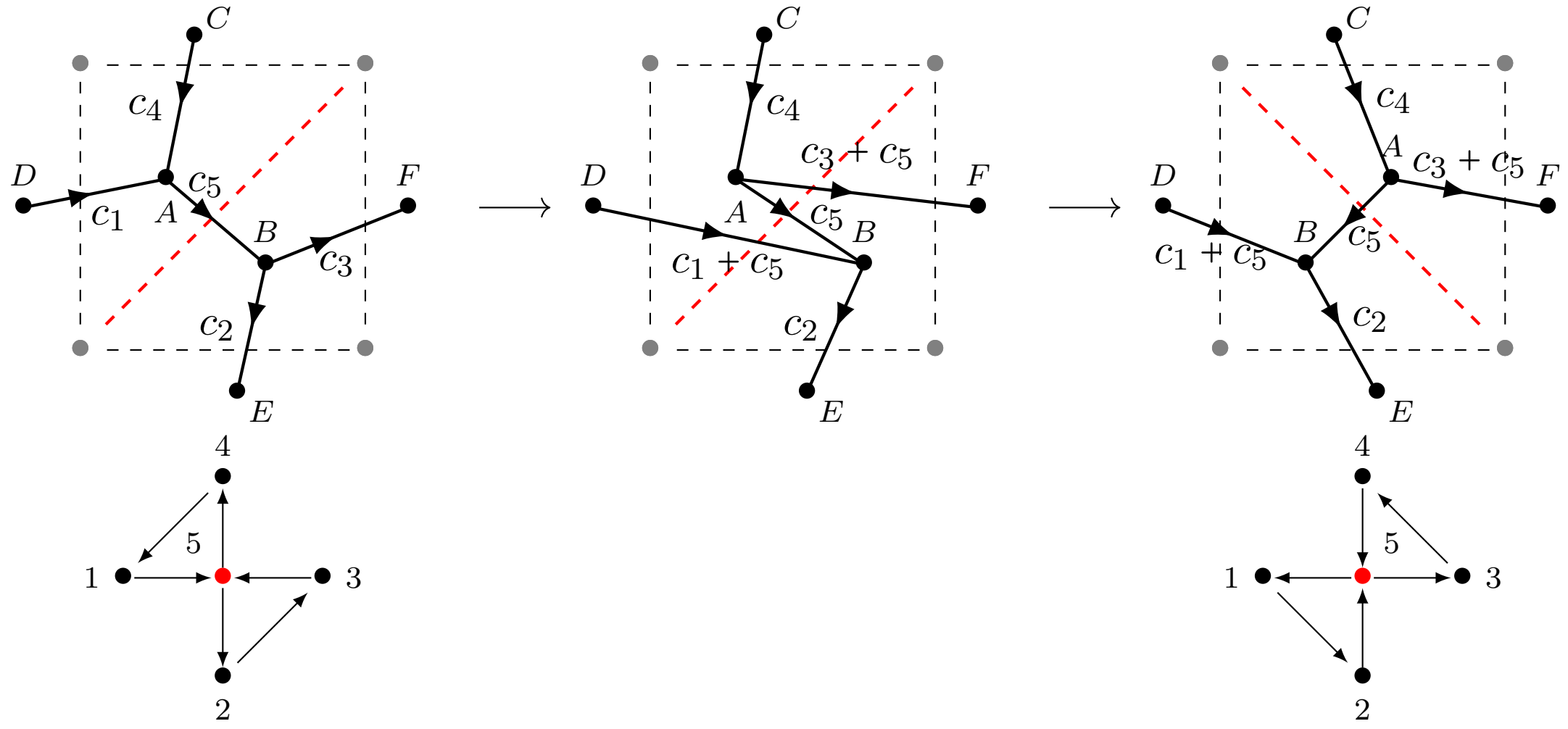

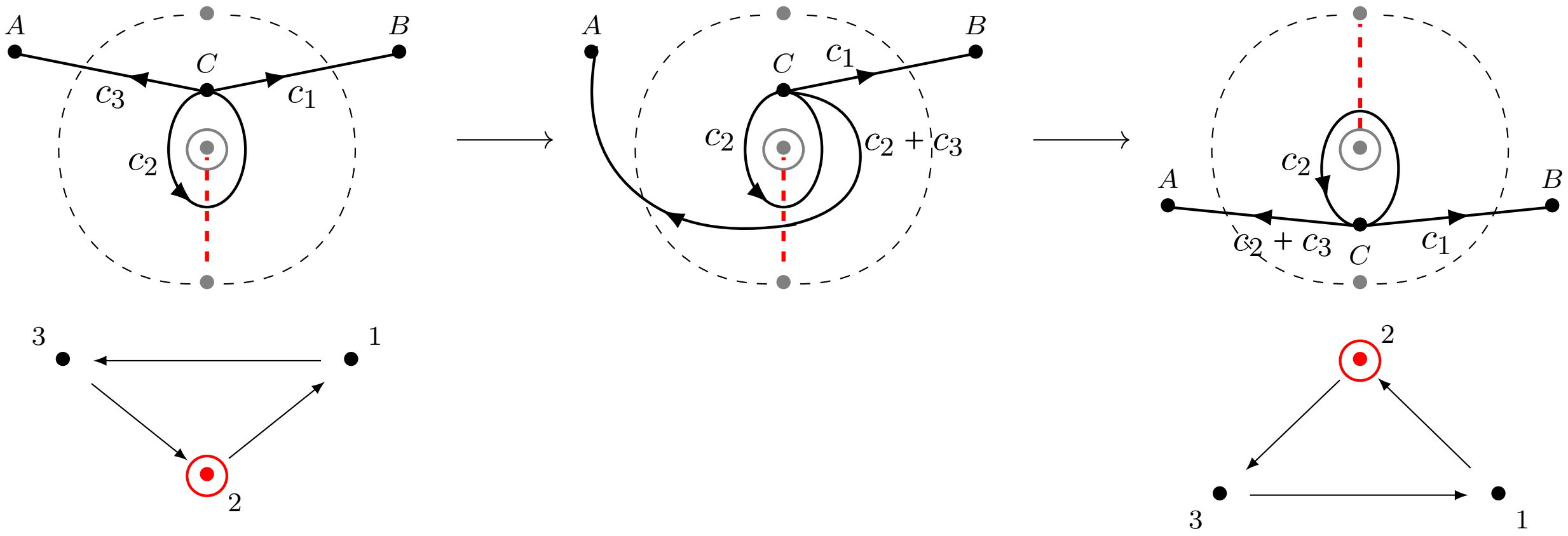
\begin{figure}
\begin{tikzpicture}[scale=2,
  quiverarrow/.style={black,-latex,shorten <=-4pt, shorten >=-4pt},
  mutationarc/.style={dashed, red, very thick, shorten <=-4pt, shorten >=-4pt},
  mutationarccone/.style={dashed, red, very thick, shorten >=-4pt},
  arc/.style={dashed, black, shorten <=-4pt, shorten >=-4pt},
  arccone/.style={dashed, black, shorten >=-4pt},
  line/.style={black, thick, shorten <=-8pt, shorten >=-8pt},
  point/.style={gray},
  vertex/.style={black},
  conepoint/.style={gray, circle, draw=gray!100, fill=white!100, thick, inner sep=1.5pt},
  db/.style={thick, double, double distance=1.3pt, shorten <=-6pt},
  circledvertex/.style={circle, draw=red!100, fill=white!100, thick, inner sep=1.5pt}
  ]
    \begin{scope}
  \node[point] (p0) at (0,0) {$\bullet$};
  \node[conepoint] (p1) at (0,0.7) {$\bullet$};
  \node[point] (p2) at (0,1.4) {$\bullet$};
 \draw[mutationarccone] (p0) -- (p1);
   \draw[arc,shorten <=-2pt, shorten >=-2pt] (p0) .. controls +(0:1) and +(360:1) .. (p2);
  \draw[arc, shorten <=-2pt, shorten >=-2pt] (p0) .. controls +(180:1) and +(180:1) .. (p2);
\node[vertex, label=
{[label distance=-5pt]90:{\tiny $A$}}] (A) at (-1,1.2) {$\bullet$};
\node[vertex, label=
{[label distance=-5pt]90:{\tiny $B$}}] (B) at (1,1.2) {$\bullet$};
\node[vertex, label=
{[label distance=-5pt]90:{\tiny $C$}}] (C) at (0,1) {$\bullet$};
\draw[black, thick, shorten <=-8pt,shorten >=-8pt,
        postaction={decorate},
        decoration={markings, mark=at position 0.4 with {\arrow{Latex}}}] (C)--(A);
\draw[black, thick, shorten <=-8pt,shorten >=-8pt,
        postaction={decorate},
        decoration={markings, mark=at position 0.4 with {\arrow{Latex}}}] (C)--(B);
\draw[line, black, thick, shorten <=-8pt,shorten >=-8pt,
        postaction={decorate},
        decoration={markings, mark=at position 0.7 with {\arrow[rotate=-10]{Latex}}}] (0,0.7) ellipse (0.2cm and 0.3cm);
\node[below] at  ($(A)! 0.5!(C)$) {\small $c_3$};
\node[below] at  (-0.33,0.75) {\small $c_2$};
\node[below] at  ($(C)! 0.5!(B)$) {\small $c_1$};
  \begin{scope}[yshift=-1.3cm]
  \node[vertex, label=
{[label distance=-7pt]150:{\tiny $3$}}] (v0) at (-0.75,0.9) {$\bullet$};
  \node[vertex, label=
{[label distance=-7pt]30:{\tiny $1$}}] (v1) at (0.75,0.9) {$\bullet$};
  \node[circledvertex, label=
{[label distance=-4pt]-30:{\tiny $2$}}] (v2) at (0,0.3) {\color{red}{$\bullet$}};
  \draw[quiverarrow, shorten <=2pt, shorten >=1pt](v0) -- (v2);
  \draw[quiverarrow, shorten <=2pt, shorten >=1pt](v2) -- (v1);
  \draw[quiverarrow, shorten <=2pt, shorten >=2pt](v1) -- (v0);
  \end{scope}
  \draw [->] (1.3,0.75) to (1.8,0.75);
\end{scope}
  \begin{scope}[xshift=3cm]
  \node[point] (p0) at (0,0) {$\bullet$};
  \node[conepoint] (p1) at (0,0.7) {$\bullet$};
  \node[point] (p2) at (0,1.4) {$\bullet$};
 \draw[mutationarccone] (p0) -- (p1);
   \draw[arc,shorten <=-2pt, shorten >=-2pt] (p0) .. controls +(0:1) and +(360:1) .. (p2);
  \draw[arc, shorten <=-2pt, shorten >=-2pt] (p0) .. controls +(180:1) and +(180:1) .. (p2);
  \draw [->] (1.3,0.75) to  (1.8,0.75);
\node[vertex, label=
{[label distance=-5pt]90:{\tiny $A$}}] (A) at (-1,1.2) {$\bullet$};
\node[vertex, label=
{[label distance=-5pt]90:{\tiny $B$}}] (B) at (1,1.2) {$\bullet$};
\node[vertex, label=
{[label distance=-5pt]90:{\tiny $C$}}] (C) at (0,1) {$\bullet$};
\draw[black, thick, shorten <=-8pt,shorten >=-8pt,
        postaction={decorate},
        decoration={markings, mark=at position 0.5 with {\arrow{Latex}}}] (C)--(B);
\draw[line, black, thick, shorten <=-8pt,shorten >=-8pt,
        postaction={decorate},
        decoration={markings, mark=at position 0.7 with {\arrow[rotate=-10]{Latex}}}] (0,0.7) ellipse (0.2cm and 0.3cm);
\draw[line,black, thick, shorten <=-8pt,shorten >=-8pt,
        postaction={decorate},
        decoration={markings, mark=at position 0.6 with {\arrowreversed{Latex}}}] (-1,1.1) arc
	[start angle=170,
		end angle=280,
		x radius=0.8cm,
		y radius =0.7cm
	] ;
\draw[line] (0.1,1) arc
	[start angle=90,
		end angle=-80,
		x radius=0.3cm,
		y radius =0.337cm
	] ;
\node at  (0.68,0.73) {\small $c_2+c_3$};
\node at  (-0.33,0.75) {\small $c_2$};
\node[above] at  ($(C)! 0.3!(B)$) {\small $c_1$};
\end{scope}
\begin{scope}[xshift=6cm]
  \node[point] (p0) at (0,0) {$\bullet$};
  \node[conepoint] (p1) at (0,0.7) {$\bullet$};
  \node[point] (p2) at (0,1.4) {$\bullet$};
 \draw[mutationarccone] (p1) -- (p2);
   \draw[arc,shorten <=-2pt, shorten >=-2pt] (p0) .. controls +(0:1) and +(360:1) .. (p2);
  \draw[arc, shorten <=-2pt, shorten >=-2pt] (p0) .. controls +(180:1) and +(180:1) .. (p2);
\node[vertex, label=
{[label distance=-5pt]90:{\tiny $A$}}] (A) at (-1,0.4) {$\bullet$};
\node[vertex, label=
{[label distance=-5pt]90:{\tiny $B$}}] (B) at (1,0.4) {$\bullet$};
\node[vertex, label=
{[label distance=-5pt]-90:{\tiny $C$}}] (C) at (0,0.3) {$\bullet$};
\draw[line,black, thick, shorten <=-8pt,shorten >=-8pt,
        postaction={decorate},
        decoration={markings, mark=at position 0.6 with {\arrow{Latex}}}] (C)--(A);
\draw[line,black, thick, shorten <=-8pt,shorten >=-8pt,
        postaction={decorate},
        decoration={markings, mark=at position 0.6 with {\arrow{Latex}}}] (C)--(B);
\draw[line, black, thick, shorten <=-8pt,shorten >=-8pt,
        postaction={decorate},
        decoration={markings, mark=at position 0.6 with {\arrow[rotate=-10]{Latex}}}] (0,0.6) ellipse (0.2cm and 0.3cm);
\node[below] at  ($(A)! 0.6!(C)$) {\small $c_2+c_3$};
\node[below] at  (-0.33,0.75) {\small $c_2$};
\node[below] at  ($(C)! 0.4!(B)$) {\small $c_1$};
  \begin{scope}[yshift=-1.5cm]
    \node[vertex, label=
{[label distance=-7pt]-150:{\tiny $3$}}] (v0) at (-0.73,0.4) {$\bullet$};
  \node[vertex, label=
{[label distance=-7pt]-30:{\tiny $1$}}] (v1) at (0.72,0.4) {$\bullet$};
  \node[circledvertex, label=
{[label distance=-4pt]30:{\tiny $2$}}] (v2) at (0,1.1) {\color{red}{$\bullet$}};
  \draw[quiverarrow, shorten <=2pt, shorten >=1pt](v2) -- (v0);
  \draw[quiverarrow, shorten <=2pt, shorten >=1pt](v1) -- (v2);
  \draw[quiverarrow, shorten <=2pt, shorten >=2pt](v0) -- (v1);
  \end{scope}
\end{scope}
\end{tikzpicture}
    \caption{A mutation of the arc at the puncture. }
    \label{fig:mutation_at_puncture_reflectionGinfty1n}
\end{figure}

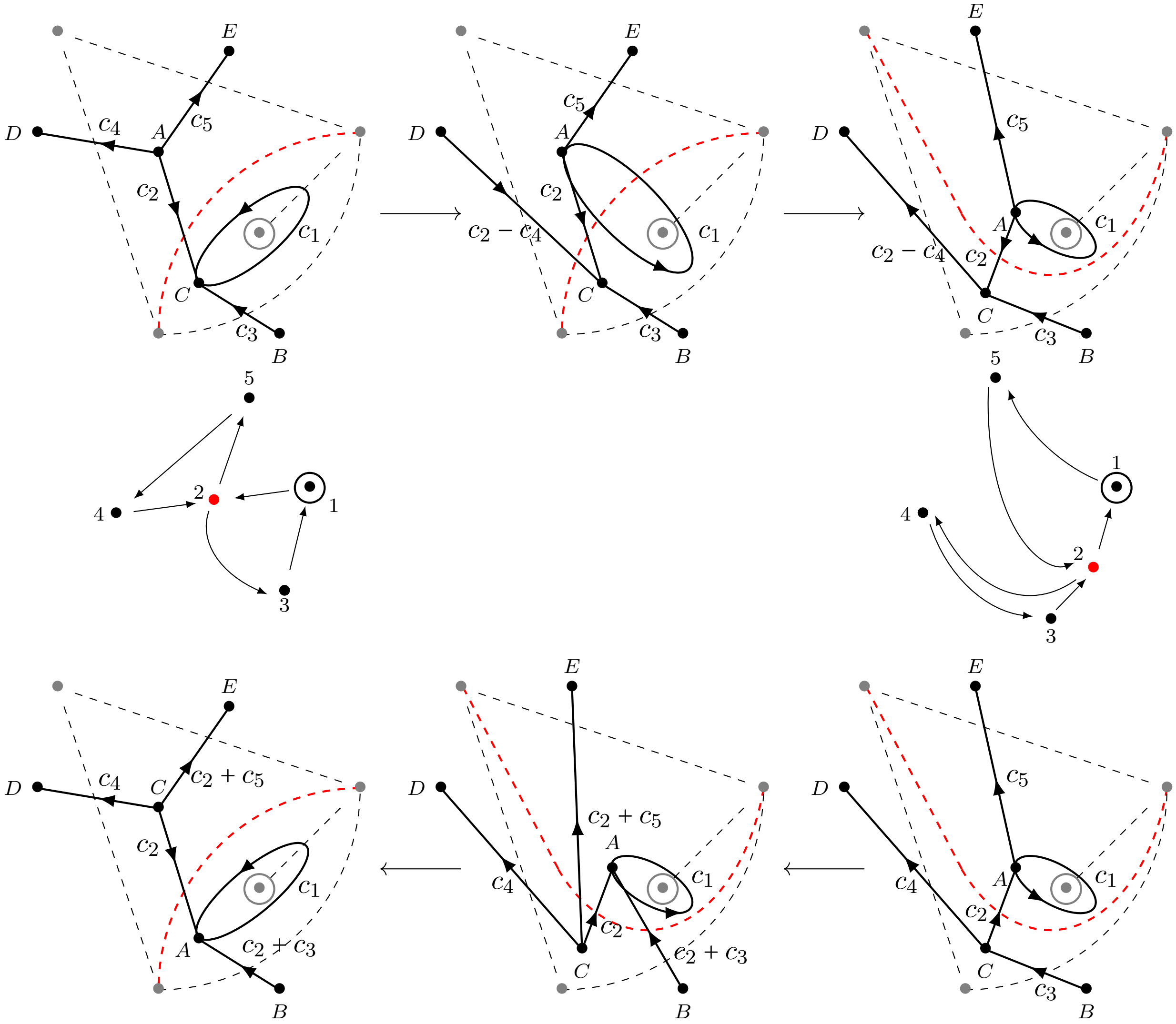
\begin{figure}[ht]\scalebox{1}{
    \centering
 \begin{tikzpicture}[scale=1.4,
  quiverarrow/.style={black, -latex},
  mutationarc/.style={dashed, red, very thick},
  arc/.style={dashed, black},
  point/.style={gray},
  vertex/.style={black},
  line/.style={black, thick, shorten <=-8pt, shorten >=-8pt},
  conepoint/.style={gray, circle, draw=gray!100, fill=white!100, thick, inner sep=1.5pt},
  db/.style={thick, double, double distance=1.3pt, shorten <=-6pt},
  circledvertex/.style={circle, draw=black!100, fill=white!100, thick, inner sep=1.5pt}
  ]
 \begin{scope}
 \draw[dashed, red, thick] (2,2) arc
	[start angle=90,
		end angle=180,
		x radius=2cm,
		y radius =2cm
	] ;
    \draw[dashed] (0,0) arc
	[start angle=-90,
		end angle=0,
		x radius=2cm,
		y radius =2cm
	] ;

  \node[point] (p0) at (0,0) {$\bullet$};
  \node[point] (p1) at (-1,3) {$\bullet$};
  \node[point] (p2) at (2,2) {$\bullet$};
   \node[conepoint] (p3) at (1,1) {$\bullet$};
  \draw[arc] (p0)--(p1);
  \draw[arc] (p1)--(p2);
  \draw[arc] (p3)--(p2);
\node[vertex, label=
{[label distance=-5pt]90:{\tiny $A$}}] (A) at (0,1.8) {$\bullet$};
\node[vertex, label=
{[label distance=-5pt]-90:{\tiny $B$}}] (B) at (1.2,0) {$\bullet$};
\node[vertex, label=
{[label distance=-10pt]-110:{\tiny $C$}}] (C) at (0.4,0.5) {$\bullet$};
\node[vertex, label=
{[label distance=-5pt]-180:{\tiny $D$}}] (D) at (-1.2,2) {$\bullet$};
\node[vertex, label=
{[label distance=-5pt]90:{\tiny $E$}}] (E) at (0.7,2.8) {$\bullet$};
\draw[line, black, thick, shorten <=-8pt,shorten >=-8pt,
        postaction={decorate},
        decoration={markings, mark=at position 0.5 with {\arrow{Latex}}}] (A)--(C);
\draw[line, black, thick, shorten <=-8pt,shorten >=-8pt,
        postaction={decorate},
        decoration={markings, mark=at position 0.7 with {\arrow{Latex}}}] (B)--(C);
\draw[line, rotate=-50, black, thick, shorten <=-8pt,shorten >=-8pt, postaction={decorate}, decoration={markings, mark=at position 0.5 with {\arrow{Latex}}}] (-0.15,1.34) ellipse (0.25cm and 0.7cm);
\draw[line, black, thick, shorten <=-8pt,shorten >=-8pt,
        postaction={decorate},
        decoration={markings, mark=at position 0.5 with {\arrow{Latex}}}] (A)--(D);
\draw[line, black, thick, shorten <=-8pt,shorten >=-8pt,
        postaction={decorate},
        decoration={markings, mark=at position 0.7 with {\arrow{Latex}}}] (A)--(E);
\node[left] at  ($(A)! 0.3!(C)$) {\small $c_2$};
\node at  (1.5,1) {\small $c_1$};
\node[below] at  ($(C)! 0.6!(B)$) {\small $c_3$};
\node[above] at  ($(D)! 0.6!(A)$) {\small $c_4$};
\node[right] at  ($(A)! 0.3!(E)$) {\small $c_5$};
  \begin{scope}[yshift=-3cm]
  \node[vertex, label=
{[label distance=-20pt]0:{\tiny $4$}}] (v5) at (-0.42,1.22) {$\bullet$};
\node[vertex, label=
{[label distance=-5pt]90:{\tiny $5$}}] (v3) at (0.9,2.36) {$\bullet$};
\node[vertex, label=
{[label distance=-10pt]95:{\tiny $2$}}] (v4) at (0.55,1.35) {\color{red}{$\bullet$}};
\node[vertex, label=
{[label distance=-8pt]-90:{\tiny $3$}}] (v1) at (1.25,0.45) {$\bullet$};
\node[circledvertex, label=
{[label distance=-3pt]-5:{\tiny $1$}}] (v2) at (1.5,1.48) {$\bullet$};
  \draw[quiverarrow] (v3)--(v5);
  \draw[quiverarrow] (v4)--(v3);
  \draw[quiverarrow] (v5)--(v4);
  \draw[quiverarrow, shorten <=2pt, shorten >=1pt] (v2)--(v4);
  \draw[quiverarrow, shorten <=2pt, shorten >=1pt] (v1)--(v2);
  \draw[quiverarrow] (0.5,1.25) arc
	[start angle=170,
		end angle=230,
		x radius=1.7cm,
		y radius =0.88cm
	] ;
  \end{scope}
 \node[vertex] at (v1) {$\bullet$};
\draw [->] (2.2,1.2) to (3,1.2);
\end{scope}
\begin{scope}[xshift=4cm]
 \draw[dashed, red, thick] (2,2) arc
	[start angle=90,
		end angle=180,
		x radius=2cm,
		y radius =2cm
	] ;
    \draw[dashed] (0,0) arc
	[start angle=-90,
		end angle=0,
		x radius=2cm,
		y radius =2cm
	] ;

  \node[point] (p0) at (0,0) {$\bullet$};
  \node[point] (p1) at (-1,3) {$\bullet$};
  \node[point] (p2) at (2,2) {$\bullet$};
   \node[conepoint] (p3) at (1,1) {$\bullet$};
  \draw[arc] (p0)--(p1);
  \draw[arc] (p1)--(p2);
  \draw[arc] (p3)--(p2);
\node[vertex, label=
{[label distance=-5pt]90:{\tiny $A$}}] (A) at (0,1.8) {$\bullet$};
\node[vertex, label=
{[label distance=-5pt]-90:{\tiny $B$}}] (B) at (1.2,0) {$\bullet$};
\node[vertex, label=
{[label distance=-10pt]-110:{\tiny $C$}}] (C) at (0.4,0.5) {$\bullet$};
\node[vertex, label=
{[label distance=-5pt]-180:{\tiny $D$}}] (D) at (-1.2,2) {$\bullet$};
\node[vertex, label=
{[label distance=-5pt]90:{\tiny $E$}}] (E) at (0.7,2.8) {$\bullet$};
\draw[line, black, thick, shorten <=-8pt,shorten >=-8pt,
        postaction={decorate},
        decoration={markings, mark=at position 0.6 with {\arrow{Latex}}}] (A)--(C);
\draw[line, black, thick, shorten <=-8pt,shorten >=-8pt,
        postaction={decorate},
        decoration={markings, mark=at position 0.65 with {\arrow{Latex}}}] (B)--(C);
\draw[line, black, thick, shorten <=-8pt,shorten >=-8pt,
        postaction={decorate},
        decoration={markings, mark=at position 0.7 with {\arrow[rotate=-10]{Latex}}}, rotate=45] (1.35,0.42) ellipse (0.3cm and 0.85cm);
\draw[line, black, thick, shorten <=-8pt,shorten >=-8pt,
        postaction={decorate},
        decoration={markings, mark=at position 0.4 with {\arrow{Latex}}}] (D)--(C);
\draw[line, black, thick, shorten <=-8pt,shorten >=-8pt,
        postaction={decorate},
        decoration={markings, mark=at position 0.5 with {\arrow{Latex}}}] (A)--(E);
\node[left] at  ($(A)! 0.3!(C)$) {\small $c_2$};
\node at  (1.47,1) {\small $c_1$};
\node[below] at  ($(C)! 0.6!(B)$) {\small $c_3$};
\node[below] at  (-0.56,1.2) {\small $c_2-c_4$};
\node[left] at  ($(A)! 0.5!(E)$) {\small $c_5$};
\draw [->] (2.2,1.2) to (3,1.2);
 \end{scope}
  \begin{scope}[xshift=8cm]
  \draw[dashed,red,thick](-0.98,3)--(-0.01,1.15);
  \draw[dashed, red, thick] (2,2) arc
	[start angle=-15,
		end angle=-140,
		x radius=1.2cm,
		y radius =1.9cm
	] ;
     \draw[dashed] (0,0) arc
	[start angle=-90,
		end angle=0,
		x radius=2cm,
		y radius =2cm
	] ;

  \node[point] (p0) at (0,0) {$\bullet$};
  \node[point] (p1) at (-1,3) {$\bullet$};
  \node[point] (p2) at (2,2) {$\bullet$};
   \node[conepoint] (p3) at (1,1) {$\bullet$};
  \draw[arc] (p0)--(p1);
  \draw[arc] (p1)--(p2);
  \draw[arc] (p3)--(p2);
\node[vertex, label=
{[label distance=-5pt]-90:{\tiny $C$}}] (C) at (0.2,0.4) {$\bullet$};
\node[vertex, label=
{[label distance=-5pt]-90:{\tiny $B$}}] (B) at (1.2,0) {$\bullet$};
\node[vertex, label=
{[label distance=-10pt]-110:{\tiny $A$}}] (A) at (0.5,1.2) {$\bullet$};
\node[vertex, label=
{[label distance=-5pt]-180:{\tiny $D$}}] (D) at (-1.2,2) {$\bullet$};
\node[vertex, label=
{[label distance=-5pt]90:{\tiny $E$}}] (E) at (0.1,3) {$\bullet$};
\draw[line, black, thick, shorten <=-8pt,shorten >=-8pt,
        postaction={decorate},
        decoration={markings, mark=at position 0.5 with {\arrow{Latex}}}] (A)--(C);
\draw[line, black, thick, shorten <=-8pt,shorten >=-8pt,
        postaction={decorate},
        decoration={markings, mark=at position 0.6 with {\arrow{Latex}}}] (B)--(C);
\draw[line, black, thick, shorten <=-8pt,shorten >=-8pt,
        postaction={decorate},
        decoration={markings, mark=at position 0.5 with {\arrow{Latex}}}, rotate=60] (1.35,-0.25) ellipse (0.2cm and 0.45cm);
\draw[line, black, thick, shorten <=-8pt,shorten >=-8pt,
        postaction={decorate},
        decoration={markings, mark=at position 0.6 with {\arrow{Latex}}}] (C)--(D);
\draw[line, black, thick, shorten <=-8pt,shorten >=-8pt,
        postaction={decorate},
        decoration={markings, mark=at position 0.5 with {\arrow{Latex}}}] (A)--(E);
\node[left] at  ($(A)! 0.55!(C)$) {\small $c_2$};
\node at  (1.4,1.1) {\small $c_1$};
\node[below] at  ($(C)! 0.6!(B)$) {\small $c_3$};
\node[below] at  (-0.56,1) {\small $c_2-c_4$};
\node[right] at  ($(A)! 0.5!(E)$) {\small $c_5$};
\begin{scope}[yshift=-3cm]
  \node[vertex, label=
{[label distance=-20pt]0:{\tiny $4$}}] (v5) at (-0.42,1.22) {$\bullet$};
\node[vertex, label=
{[label distance=-5pt]90:{\tiny $5$}}] (v3) at (0.3,2.56) {$\bullet$};
\node[vertex, label=
{[label distance=-8pt]110:{\tiny $2$}}] (v4) at (1.27,0.68) {\color{red}{$\bullet$}};
\node[vertex, label=
{[label distance=-7pt]-90:{\tiny $3$}}] (v1) at (0.85,0.17) {$\bullet$};
\node[circledvertex, label=
{[label distance=-3pt]90:{\tiny $1$}}] (v2) at (1.5,1.48) {$\bullet$};
  \draw[quiverarrow, shorten <=1pt, shorten >=2pt] (v4)--(v2);
  \draw[quiverarrow] (0.9,0.27)--(1.2,0.58);
   \draw[quiverarrow, shorten <=8pt, shorten >=1pt] (v2) arc
	[start angle=-120,
		end angle=-166,
		x radius=2.3cm,
		y radius =1.6cm
	] ;
 \draw[quiverarrow] (-0.35,1.12) arc
	[start angle=200,
		end angle=265,
		x radius=1.2cm,
		y radius =1.4cm
	] ;
 \draw[quiverarrow] (0.23,2.48) arc
	[start angle=174,
		end angle=280,
		x radius=0.73cm,
		y radius =1.6cm
	] ;
 \draw[quiverarrow] (1.1,0.57) arc
	[start angle=-70,
		end angle=-136,
		x radius=1.32cm,
		y radius =2.6cm
	] ;
    \end{scope}
 \end{scope}
 \begin{scope}[yshift=-6.5cm]
   \draw[dashed, red, thick] (2,2) arc
	[start angle=90,
		end angle=180,
		x radius=2cm,
		y radius =2cm
	] ;
    \draw[dashed] (0,0) arc
	[start angle=-90,
		end angle=0,
		x radius=2cm,
		y radius =2cm
	] ;

  \node[point] (p0) at (0,0) {$\bullet$};
  \node[point] (p1) at (-1,3) {$\bullet$};
  \node[point] (p2) at (2,2) {$\bullet$};
   \node[conepoint] (p3) at (1,1) {$\bullet$};
  \draw[arc] (p0)--(p1);
  \draw[arc] (p1)--(p2);
  \draw[arc] (p3)--(p2);
\node[vertex, label=
{[label distance=-5pt]90:{\tiny $C$}}] (A) at (0,1.8) {$\bullet$};
\node[vertex, label=
{[label distance=-5pt]-90:{\tiny $B$}}] (B) at (1.2,0) {$\bullet$};
\node[vertex, label=
{[label distance=-10pt]-110:{\tiny $A$}}] (C) at (0.4,0.5) {$\bullet$};
\node[vertex, label=
{[label distance=-5pt]-180:{\tiny $D$}}] (D) at (-1.2,2) {$\bullet$};
\node[vertex, label=
{[label distance=-5pt]90:{\tiny $E$}}] (E) at (0.7,2.8) {$\bullet$};
\draw[line, black, thick, shorten <=-8pt,shorten >=-8pt,
        postaction={decorate},
        decoration={markings, mark=at position 0.4 with {\arrow{Latex}}}] (A)--(C);
\draw[line, black, thick, shorten <=-8pt,shorten >=-8pt,
        postaction={decorate},
        decoration={markings, mark=at position 0.5 with {\arrow{Latex}}}] (B)--(C);
\draw[line, black, thick, shorten <=-8pt,shorten >=-8pt,
        postaction={decorate},
        decoration={markings, mark=at position 0.5 with {\arrow{Latex}}}, rotate=-50] (-0.15,1.34) ellipse (0.22cm and 0.7cm);
\draw[line, black, thick, shorten <=-8pt,shorten >=-8pt,
        postaction={decorate},
        decoration={markings, mark=at position 0.5 with {\arrow{Latex}}}] (A)--(D);
\draw[line, black, thick, shorten <=-8pt,shorten >=-8pt,
        postaction={decorate},
        decoration={markings, mark=at position 0.5 with {\arrow{Latex}}}] (A)--(E);
\node[left] at  ($(A)! 0.3!(C)$) {\small $c_2$};
\node at  (1.5,1) {\small $c_1$};
\node at  (1.2,0.42) {\small $c_2+c_3$};
\node[above] at  ($(D)! 0.6!(A)$) {\small $c_4$};
\node[right] at  ($(A)! 0.3!(E)$) {\small $c_2+c_5$};
\draw [<-] (2.2,1.2) to (3,1.2);
\begin{scope}[xshift=4cm]
 \draw[dashed,red,thick](-0.98,3)--(-0.01,1.15);
  \draw[dashed, red, thick] (2,2) arc
	[start angle=-15,
		end angle=-140,
		x radius=1.2cm,
		y radius =1.9cm
	] ;
     \draw[dashed] (0,0) arc
	[start angle=-90,
		end angle=0,
		x radius=2cm,
		y radius =2cm
	] ;

  \node[point] (p0) at (0,0) {$\bullet$};
  \node[point] (p1) at (-1,3) {$\bullet$};
  \node[point] (p2) at (2,2) {$\bullet$};
   \node[conepoint] (p3) at (1,1) {$\bullet$};
  \draw[arc] (p0)--(p1);
  \draw[arc] (p1)--(p2);
  \draw[arc] (p3)--(p2);
\node[vertex, label=
{[label distance=-5pt]-90:{\tiny $C$}}] (C) at (0.2,0.4) {$\bullet$};
\node[vertex, label=
{[label distance=-5pt]-90:{\tiny $B$}}] (B) at (1.2,0) {$\bullet$};
\node[vertex, label=
{[label distance=-3pt]90:{\tiny $A$}}] (A) at (0.5,1.2) {$\bullet$};
\node[vertex, label=
{[label distance=-5pt]-180:{\tiny $D$}}] (D) at (-1.2,2) {$\bullet$};
\node[vertex, label=
{[label distance=-5pt]90:{\tiny $E$}}] (E) at (0.1,3) {$\bullet$};
\draw[line, black, thick, shorten <=-8pt,shorten >=-8pt,
        postaction={decorate},
        decoration={markings, mark=at position 0.5 with {\arrowreversed{Latex}}}] (A)--(C);
\draw[line, black, thick, shorten <=-8pt,shorten >=-8pt,
        postaction={decorate},
        decoration={markings, mark=at position 0.5 with {\arrow{Latex}}}] (B)--(A);
\draw[line, black, thick, shorten <=-8pt,shorten >=-8pt,
        postaction={decorate},
        decoration={markings, mark=at position 0.7 with {\arrow[rotate=-10]{Latex}}}, rotate=60] (1.35,-0.25) ellipse (0.2cm and 0.45cm);
\draw[line, black, thick, shorten <=-8pt,shorten >=-8pt,
        postaction={decorate},
        decoration={markings, mark=at position 0.6 with {\arrow{Latex}}}] (C)--(D);
\draw[line, black, thick, shorten <=-8pt,shorten >=-8pt,
        postaction={decorate},
        decoration={markings, mark=at position 0.5 with {\arrow{Latex}}}] (C)--(E);
\node[right] at  ($(A)! 0.75!(C)$) {\small $c_2$};
\node at  (1.4,1.1) {\small $c_1$};
\node at  (1.48,0.35) {\small $c_2+c_3$};
\node[left] at  ($(D)! 0.6!(C)$) {\small $c_4$};
\node[right] at  ($(C)! 0.5!(E)$) {\small $c_2+c_5$};
\draw [<-] (2.2,1.2) to (3,1.2);
 \end{scope}
  \begin{scope}[xshift=8cm]
  \draw[dashed,red,thick](-0.98,3)--(-0.01,1.15);
  \draw[dashed, red, thick] (2,2) arc
	[start angle=-15,
		end angle=-140,
		x radius=1.2cm,
		y radius =1.9cm
	] ;
     \draw[dashed] (0,0) arc
	[start angle=-90,
		end angle=0,
		x radius=2cm,
		y radius =2cm
	] ;

  \node[point] (p0) at (0,0) {$\bullet$};
  \node[point] (p1) at (-1,3) {$\bullet$};
  \node[point] (p2) at (2,2) {$\bullet$};
   \node[conepoint] (p3) at (1,1) {$\bullet$};
  \draw[arc] (p0)--(p1);
  \draw[arc] (p1)--(p2);
  \draw[arc] (p3)--(p2);
\node[vertex, label=
{[label distance=-5pt]-90:{\tiny $C$}}] (C) at (0.2,0.4) {$\bullet$};
\node[vertex, label=
{[label distance=-5pt]-90:{\tiny $B$}}] (B) at (1.2,0) {$\bullet$};
\node[vertex, label=
{[label distance=-10pt]-110:{\tiny $A$}}] (A) at (0.5,1.2) {$\bullet$};
\node[vertex, label=
{[label distance=-5pt]-180:{\tiny $D$}}] (D) at (-1.2,2) {$\bullet$};
\node[vertex, label=
{[label distance=-5pt]90:{\tiny $E$}}] (E) at (0.1,3) {$\bullet$};
\draw[line, black, thick, shorten <=-8pt,shorten >=-8pt,
        postaction={decorate},
        decoration={markings, mark=at position 0.5 with {\arrowreversed{Latex}}}] (A)--(C);
\draw[line, black, thick, shorten <=-8pt,shorten >=-8pt,
        postaction={decorate},
        decoration={markings, mark=at position 0.6 with {\arrow{Latex}}}] (B)--(C);
\draw[line, black, thick, shorten <=-8pt,shorten >=-8pt,
        postaction={decorate},
        decoration={markings, mark=at position 0.5 with {\arrow{Latex}}}, rotate=60] (1.35,-0.25) ellipse (0.2cm and 0.45cm);
\draw[line, black, thick, shorten <=-8pt,shorten >=-8pt,
        postaction={decorate},
        decoration={markings, mark=at position 0.6 with {\arrow{Latex}}}] (C)--(D);
\draw[line, black, thick, shorten <=-8pt,shorten >=-8pt,
        postaction={decorate},
        decoration={markings, mark=at position 0.5 with {\arrow{Latex}}}] (A)--(E);
\node[left] at  ($(A)! 0.55!(C)$) {\small $c_2$};
\node at  (1.4,1.1) {\small $c_1$};
\node[below] at  ($(C)! 0.6!(B)$) {\small $c_3$};
\node[left] at  ($(D)! 0.6!(C)$) {\small $c_4$};
\node[right] at  ($(A)! 0.5!(E)$) {\small $c_5$};
    \end{scope}
    \end{scope}
 \end{tikzpicture}}
\caption{A mutation near the cone point.}
\label{fig:mutation_nearcone_reflectionGinfty1n}
\end{figure}

\begin{proof}
The fact that this is true for $T_0$ is Proposition~\ref{prop:T0isoGinfty1n}.
Assume that the result holds for a tagged 
triangulation $T$ of $(X,M)$ and that $T'$ is obtained 
from $T$ by a single mutation, flipping an arc $\alpha$. We consider the possible cases for this mutation, following Lemma~\ref{lemma_flip_mutation} and Section~\ref{sec:mutationofgroupsBd1n}.
We label the generators of $G'_Q=G_{Q(T)}$ by $s_i$ and the generators of $G'_{Q'}=G_{Q(T')}$ by $t_i$ (although note that here we are working in the reflection group, rather than the braid group).

Case (a): We consider a mutation is as in Figure~\ref{fig:typeA_flip_braidGinfty1n} (type $A$ situation), with $Q$ the quiver on the left and $Q'$ the quiver on the right. Then we label each oriented edge $e_i$ in $\overline{D}_T$ with the corresponding integer $c_i=c(e_i)$ as shown.
By~\cite[Lem.\ 3.14]{fedelemarsh} (see also the proof of Theorem~\ref{thm:mutation_invariance}, just before Theorem~\ref{thm:Bd1npresentation}, and Remark~\ref{rem:goesthroughGinfty1n}), there is an isomorphism $\varphi_5:G'_Q\rightarrow G'_{Q'}$ taking
$s_i$ to $t_5t_it_5$ if $i=1,3$ and to $t_i$ otherwise. Thus $\varphi_5^{-1}$ takes $t_i$ to $s_5s_is_5$ if $i=1,3$ and to $s_i$ otherwise. The composition $\nu_{T'}=\nu_T\circ \varphi^{-1}_5:G'_{Q(T')}\rightarrow G(\infty,1,n)$ is an isomorphism. By Lemma~\ref{lem:braidreflectionGinfty1n}, it takes the generator $t_i$ of $G'_{Q_{T'}}$ to the reflection $r'_i$ associated to the dual edge $e'_i$ in $D_{T'}$, with respect to the edge labelling $c'_i=c(e'_j)$ on the right in Figure~\ref{fig:typeA_flip_braidGinfty1n}.

We note that the function $\mathbf{c}\rightarrow \mathbf{c}'$ taking the edge labels of $D_T$ appearing on the left of Figure~\ref{fig:typeA_flip_braidGinfty1n} to those of $D_{T'}$ on the right is an invertible linear map from $\mathbb{Z}^5$ to $\mathbb{Z}^5$. 

By assumption, $\nu_{T}$ takes $t_i$ to $s(l)=s(i;c(l))$, where $l$ is the unique loop in $\overline{D}_T$ at vertex $i$, where $c(l)=\pm 1$. Hence $\nu_{T'}$ does the same, since $i\not=1$ or $3$.
Hence, every choice of reflections as in Setup~\ref{setup_reflections2Ginfty1n} for $T'$ will arise from the above process.
Note also this case includes the situation where one of the boundary vertices (in the top left diagram of Figure~\ref{fig:typeA_flip_braidGinfty1n}) is the puncture.

A mutation as in Figure~\ref{fig:typeA_flip_braidGinfty1n} from right to left can be regarded as a instance of a mutation from left to right, so does not need to be considered separately. 

Case (b): We consider a mutation as in     Figure~\ref{fig:mutation_at_puncture_reflectionGinfty1n}, from left to right. Following the same argument as in case (a) and using Lemma~\ref{lem:braidreflectionGinfty1n}, we label the edges of $D_T$ and $D_{T'}$ accordingly using, in this case,
the isomorphism $\varphi_2^{-1}:G'_{Q'}\rightarrow G'_Q$
taking $t_3$ to $s_2s_3s_2$ and $t_i$ to $s_i$ for $i\not=3$ 
by Lemma~\ref{lemma_mutation_at_puncture} (and noting Remark~\ref{rem:goesthroughGinfty1n}).
Note that the new label on the loop is the same, $c_2=\pm 1$.
We see that the result holds for $T'$ in this case.
A mutation as in Figure~\ref{fig:mutation_at_puncture_reflectionGinfty1n}
from right to left can be regarded as a instance of a mutation from left to right, so does not need to be considered separately. 

Case (c): We consider a mutation as in the top row of diagrams in Figure~\ref{fig:mutation_nearcone_reflectionGinfty1n}, from left to right. Following the same argument as in case (a), we label the edges of $D_T$ and $D_{T'}$ accordingly using, in this case,
the isomorphism $\varphi_2^{-1}:G'_{Q'}\rightarrow G'_Q$
taking $t_1$ to $s_2^{-1}s_1s_2$, $t_4$ to $s_2^{-1}s_4s_2$ and $t_i$ to $s_i$ for $i\not=1,4$ (see Lemma~\ref{lemma_mutation_nearcone} and note Remark~\ref{rem:goesthroughGinfty1n}).
Note that by Lemma~\ref{lem:braidreflectionGinfty1n2} the new label on the loop is the same, given by $c_1=\pm 1$.
We see that the result holds for $T'$ in this case.

For a mutation as in the bottom row of diagrams of Figure~\ref{fig:mutation_nearcone_reflectionGinfty1n}, from right to left, we follow the same argument. In this case, we use the isomorphism $\varphi_2^{-1}:G'_{Q'}\rightarrow G'_Q$ which takes $t_3$ to $s_2^{-1}s_3s_2$, $t_5$ to $s_2^{-1}s_5s_2$ and $t_i$ to $s_i$ otherwise (see Lemma~\ref{lemma_mutation_nearcone_direction2} and note Remark~\ref{rem:goesthroughGinfty1n}).
Note that the new label on the loop is the same, given by $c_1=\pm 1$. We see that the result holds for $T'$ in this case also.

By Remark~\ref{rem:generalised_flips}, the flip of $\alpha$ is given locally by one of the mutations above.
Note that arcs appearing on the boundary in each figure could be on the actual boundary of $S$, in which case we would not need to consider the corresponding generators or reflections.
The result now follows from the above and
the fact that there is a sequence of flips connecting any two tagged triangulations of $(X,M)$ by~\cite[Prop.\ 7.10]{FST08}.
\end{proof}

\clearpage

\section{Other descriptions}
\label{sec:affine}
In this section, we show how some of the results here can be used to give an alternative proof of a result of J.-Y. Shi~\cite[Thm.\ 2.3]{shi02} stating that $G(\infty,\infty,n)$ is isomorphic to the affine Weyl group of type $A_{n-1}$, and further show that $G(\infty,1,n)$ is isomorphic to the extended Weyl group of $GL_n(\mathbb{C})$.

Let $W_{\aff}$ denote the affine Weyl group of type $A_{n-1}$. Note that $W_{\aff}$ can also be regarded as the affine Weyl group of $GL_n(\mathbb{C})$.

\begin{remark}
\label{rem:affineWeyl}
By~\cite[Sect.\ 11]{kane}, $W_{\aff}$ can be expressed as the semidirect product of the group
$$A=\left\{(a_1,a_2,\ldots ,a_n)\in \mathbb{Z}^n\,:\,\sum_{i=1}^m a_i=0\right\}$$
and $\Sigma_n$, where $\Sigma_n$ acts via permutations on $A$
(noting that in this case, the coroot lattice and root lattice coincide, and can be identified with $A$).
\end{remark}

We obtain an alternative proof of the following result of J.-Y.\ Shi.

\begin{proposition} \cite[Thm.\ 2.3]{shi02}
\label{prop:affine}
Let $n\in\mathbb{Z}$, $n\geq 2$. Then $G(\infty,\infty,n)$ is isomorphic to the affine Weyl group $W_{\aff}$ of type $A_{n-1}$.
\end{proposition}
\begin{proof}
Recall the elements $r_1=s(1,2;c_1)$ and $r_i=s(i-1,i;c_i)$ in $G(\infty,\infty,n)$, where the $c_i$ are integers are $c_1-c_2=1$, associated to the triangulation $T_0$ given in Figure~\ref{fig:triangulationshiGinftyinftyn}. These elements were
considered in Section~\ref{sect:initialcaseGinftyinftyn} (see Lemma~\ref{lem:grouphomGinftyinftyn}).
We know
(Lemma~\ref{lem:WdescriptionGinftyinftyn}) that the subgroup $W$ of $G(\infty,\infty,n)$ generated by $r_2,\ldots ,r_n$
is isomorphic to $\Sigma_n$ via an isomorphism $\alpha$. Furthermore, the map from the subgroup $D$ of $G(\infty,\infty,n)$ consisting of the diagonal matrices taking a matrix to its diagonal entries is an isomorphism from $D$ to the additive group
$$A=\left\{(a_1,a_2,\ldots ,a_n)\in \mathbb{Z}^n\,:\,\sum_{i=1}^m a_i=0\right\}$$

By Remark~\ref{rem:semidirectruleGinftyinftyn} and Lemma~\ref{lem:semidirectGinftyinftyn}, we have that 
$G(\infty,\infty,n)$ is the semidirect product of $\Sigma_n$ and $A$ where $W$ is identified with $\Sigma_n$ and $D$ is identified with $A$. The result now follows from Remark~\ref{rem:affineWeyl}.
\end{proof}

Let $\widetilde{W}_{\aff}$ denote the extended affine Weyl group of $GL_n(\mathbb{C})$.

\begin{remark}
\label{rem:extendedaffineWeyl}
By~\cite[Sect.\ 2.1]{xi02}, $\widetilde{W}_{\aff}$ can be expressed as the semidirect product $\mathbb{Z}^n$ and $\Sigma_n$, where $\Sigma_n$ acts via permutations on $\mathbb{Z}^n$.
\end{remark}

\begin{proposition}
\label{prop:extendedaffine}
Let $n\in\mathbb{Z}$, $n\geq 2$. Then $G(\infty,1,n)$ is isomorphic to the extended affine Weyl group $\widetilde{W}_{\aff}$ of $GL_n(\mathbb{C})$.
\end{proposition}
\begin{proof}
Recall the elements $r_1=s(1;c_1)$ and $r_i=s(i-1,i;c_i)$ in $G(\infty,1,n)$, where the $c_i$ are integers and $c_1=\pm 1$, associated to the triangulation $T_0$ given in Figure~\ref{fig:presentation_Bn}, considered in Section~\ref{sect:initialcaseGinfty1n} (see the comments after Remark~\ref{rem:T0relationsGinfty1n}).

We know, by Lemma~\ref{lem:WdescriptionGinftyinftyn} (see Remark~\ref{rem:WdescriptionGinfty1n}) that the subgroup $W$ of $G(\infty,1,n)$ generated by $r_2,\ldots ,r_n$
is isomorphic to $\Sigma_n$ via an isomorphism $\alpha$. 
Furthermore, the map from the subgroup $D$ of $G(\infty,1,n)$ consisting of the diagonal matrices taking a matrix to its diagonal entries is an isomorphism from $D$ to $\mathbb{Z}^n$.

By Remark~\ref{rem:semidirectruleGinfty1n} and Lemma~\ref{lem:semidirectGinfty1n}, we have that 
$G(\infty,1,n)$ is the semidirect product of $\Sigma_n$ and $\mathbb{Z}^n$ where $W$ is identified with $\Sigma_n$ and $D$ is identified with $\mathbb{Z}^n$.
The result now follows from Remark~\ref{rem:extendedaffineWeyl}.
\end{proof}

\begin{remark}
\label{rem:Zquotientbraid}
By~\cite[Rmks.\ 1.1]{GTW17}, we have that $\mathcal{A}(B_n)=\mathcal{A}(\widetilde{A}_{n-1})\rtimes \mathbb{Z}$.
Note that $B(\infty,1,n)\cong \mathcal{A}(B_n)$  by equation~\eqref{eq:Binfty1n} (just after Definition~\ref{def:Binfty1n}), and that
$B(\infty,\infty,n)$ is isomorphic to $\mathcal{A}(\widetilde{A}_{n-1})$~\cite[Cor.\ 4.4]{corranleelee} (see Corollary~\ref{cor:artin}).
It follows that
$$B(\infty,1,n)=B(\infty,\infty,n)\rtimes \mathbb{Z},$$
which compares nicely with Lemma~\ref{lem:Zquotientreflection}.
\end{remark}

\begin{remark}
    In \cite{QiuZhou}, the authors give presentations of braid twist groups associated to decorated surfaces.
    In the case $b=2$, $g=0$ (that is an annulus) and $n:=\aleph\geq 4$ in \cite[Thm.~4.1]{QiuZhou}, the corresponding braid twist group is isomorphic to $B(\infty,\infty,n)\cong \mathcal{A}(\widetilde{A}_{n-1})$. In fact, the given presentation is equivalent to the presentation of $B(\infty, \infty, n)$ from Figure~\ref{fig:triangulationshiGinftyinftyn}.
    The generators $\tau_1=\nu_1,\sigma_1,\sigma_2,\sigma_3, \dots,\sigma_{n-1}$ from \cite[Thm.~4.1]{QiuZhou} (see also~\cite[Fig.\ 8]{QiuZhou}) correspond respectively to $s_2,s_1,s_3,s_4,\dots, s_n$ in Figure ~\ref{fig:triangulationshiGinftyinftyn}, and it is easy to check that in the presence of the other relations, relations (4.6) and (4.5) from \cite[Thm.~4.1]{QiuZhou} are respectively equivalent to  $s_2s_3s_2=s_3s_2s_3$ and $s_3s_1s_2s_3s_1s_2=s_1s_2s_3s_1s_2s_3$.  
\end{remark}

\section{Relationships between these groups}\label{sec:relns}
In this section, we underline the connections between some of these complex reflection and braid groups, as well as with their generic and their real counterparts.

We first note the existence of epimorphisms and monomorphisms between some complex reflection and braid groups and their generic versions.

\begin{proposition}
For fixed integers $d,n\geq 2$, there is a commutative diagram of group homomorphisms  of the following form \\
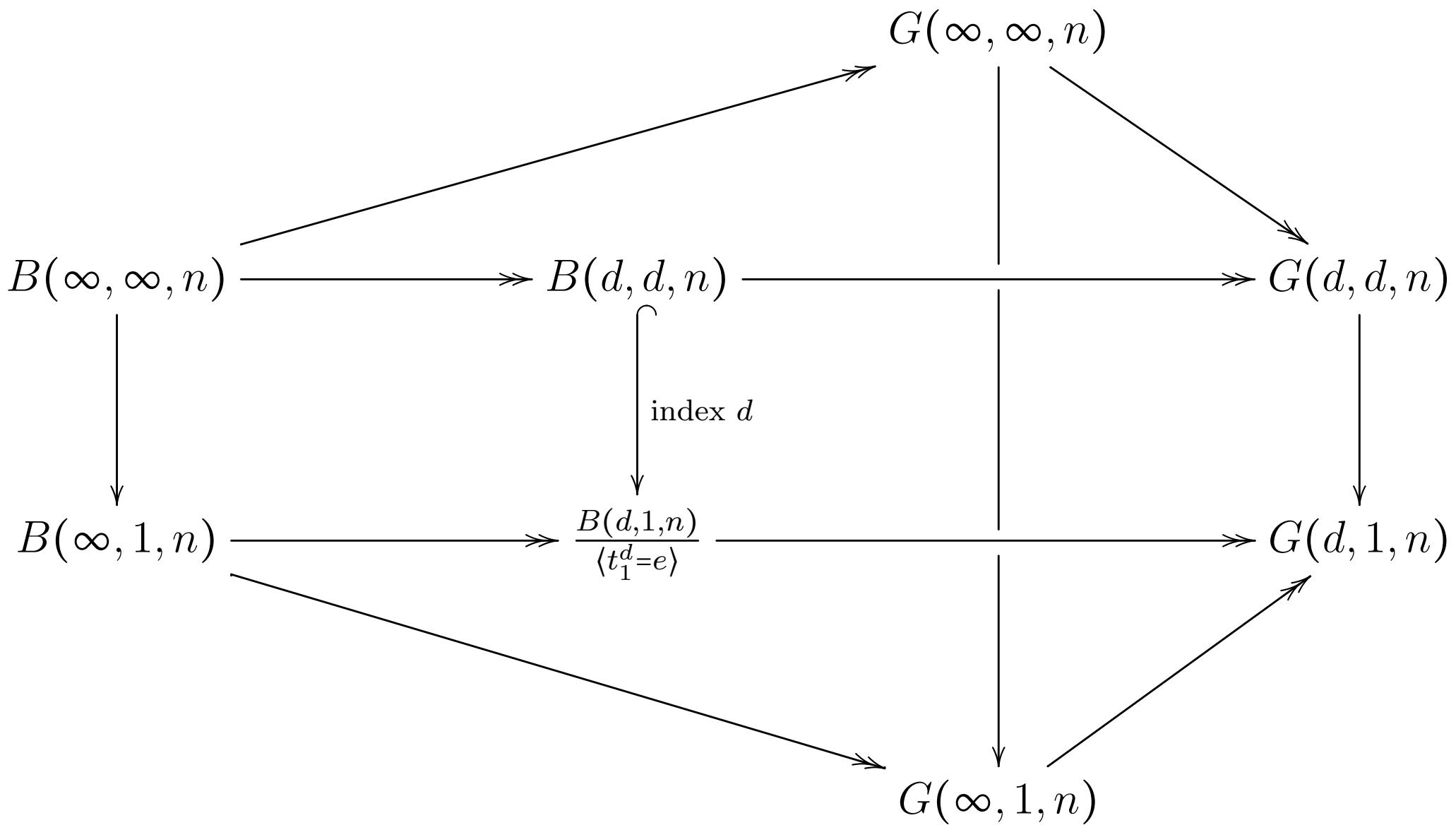
\[
\xymatrix@R=4em@C=3em{
&&&G(\infty,\infty,n)\ar[ddd]|<>(.3)\hole|<>(.68)\hole\ar@{->>}[rd]\\
B(\infty,\infty,n)\ar@{->>}[rr]
\ar[d]
\ar@{->>}[rrru]&& B(d,d,n) \ar@{->>}[rr]\ar@{^{(}->}[d]^{\text{index }d}
&& G(d,d,n)\ar[d]\\
B(\infty,1,n)\ar@{->>}[rr]\ar@{->>}[rrrd]&& \frac{B(d,1,n)}{\langle t_1^d=e\rangle} \ar@{->>}[rr]&& G(d,1,n)\\
&&&G(\infty,1,n)\ar@{->>}[ru]
}
\]
\end{proposition}
\begin{proof}
We take $B(\infty, \infty, n)$  with standard presentation from~\cite[(3.6.4)]{shi02}(see
Figure~\ref{fig:triangulationshiGinftyinftyn}), with generators $s_i$ for $i$ running through the vertices in $Q_{\widetilde{T_0}}$ and relations as described in Definition~\ref{defn_GQ_associated_group}.
\\
Then, the standard presentations of the remaining groups in the first two rows are 
\begin{align*}
    &B(d,d,n)=\frac{B(\infty, \infty, n)}{\langle \underbrace{s_1s_2\cdots }_{\text{$d$ terms}} =\underbrace{s_2s_1\cdots }_{\text{$d$ terms}}\rangle},\\
    &G(\infty, \infty, n)=\frac{B(\infty, \infty, n)}{\langle s_i^2=e, \text{ for } 1\leq i\leq n\rangle},\\
    &G(d,d,n)= \frac{B(\infty, \infty, n)}{\langle s_i^2=e, \text{ for } 1\leq i\leq n, \underbrace{s_1s_2\cdots }_{\text{$d$ terms}} =\underbrace{s_2s_1\cdots }_{\text{$d$ terms}}\rangle},
\end{align*}
where the presentation of $G(\infty,\infty,n)$ is from~\cite[\S3.4]{shi02} (see Theorem~\ref{thm:Ginftyinftynpresentation} and Figure~\ref{fig:triangulationshiGinftyinftyn}) and the presentations of $B(d,d,n)$ and $G(d,d,n)$ are from~\cite[Tables 2 and 5]{BMR98} (see also~\cite[Rk. 3.8 and Thm. B]{fedelemarsh}).
\\
We take $B(\infty,1,n)=B(d,1,n)$ with standard presentation from Figure~\ref{fig:presentation_Bn} with generators $t_i$ for $i$ running through the vertices in $Q_{T_0}$ and relations as described in Definition~\ref{defn_GQ_ass_group} (see Theorem~\ref{thm:Bd1npresentation}).
The standard presentations of the remaining groups in the bottom two rows are 
\begin{align*}
    G(\infty, 1, n)=\frac{B(\infty, 1, n)}{\langle t_i^2=e \text{ for } 2\leq i\leq n\rangle}, \quad
    G(d,1,n)= \frac{B(\infty, 1, n)}{\langle t_1^d=e, t_i^2=e \text{ for } 2\leq i\leq n\rangle}
\end{align*}
(see Theorems~\ref{thm:Ginftyd1npresentation} and~\ref{thm:Gd1npresentation}).

For the second vertical map, we take the group monomorphism given by $\alpha\varphi^{-1}$ in \cite[Fig.1]{fedelemarsh}, and it is easy to check that this induces the remaining required vertical group homomorphisms. 
These vertical morphisms send $s_1\mapsto t_2$, $s_2\mapsto t_1t_2t_1^{-1}$, $s_i\mapsto t_i$ for $3\leq i\leq n$.
The diagram is then clearly commutative.
Finally, we note that, by~\cite[\S 2.2]{fedelemarsh}, the image of the vertical map from 
$B(d,d,n)$ to $B(d,1,n)/{\langle t_1^d=e\rangle}$ has index $d$
in its target.
\end{proof}

We also have the following result.

\begin{lemma}
Let $B(\infty,\infty,n)$ and $B(\infty,1,n)$ be the presented groups described above. The morphism $\varphi: B(\infty,\infty,n)\to B(\infty,1,n): s_1\mapsto t_2, s_2\mapsto t_1t_2t_1^{-1}, s_i\mapsto t_i$ for $3\leq i\leq n$ is a monomorphism and the quotient of $B(\infty,1,n)$ by the image of $\varphi$ is isomorphic to $\mathbb{Z}$.
\end{lemma}
\begin{proof}
By \cite[Sect.~1]{BELL2006275}, the group $ \mathcal{A}(A_{n})$ is finitely generated and residually finite and hence it is \textit{Hopfian}, that is every surjective endomorphism of $ \mathcal{A}(A_{n})$ is an isomorphism. Since every subgroup of a residually finite group is residually finite, and $B(\infty,\infty,n)\cong \mathcal{A}(\widetilde{A}_{n-1})\subseteq \mathcal{A}(B_n)\subseteq \mathcal{A}(A_{n})$ is finitely generated, then it is also Hopfian.

In order to show that $\varphi$ is a monomorphism, we show that the image of $\varphi$ is isomorphic to $B(\infty,\infty,n)$, so that the morphism induced by $\varphi$ on 
its image is an isomorphism as $B(\infty, \infty, n)$ is Hopfian, and hence $\varphi$ is injective.
Consider the isomorphism from Proposition~\ref{prop_initial_triang} $\psi: B(\infty,1,n)\to Z_n(\mathbb{C}^*):t_1\to l^{-1}, t_i\to h_i^{-1}$ for $2\leq i\leq n$, where $l,h_2,\dots, h_n$ are as in Figure~\ref{fig:braids_l_hi}. Then the image of $\psi\varphi$ is generated by the braids $l^{-1}h_2^{-1}l, h_2^{-1},\dots,h_n^{-1}$. After an isomorphism of the kind~\cite[Remark~3.2]{GM}, it is easy to see that these generators coincide with the braid graph associated to the initial triangulation $\widetilde{T_0}$, illustrated in Figure~\ref{fig:braidgraphGinftyinftyn}. By Theorems~\ref{thm:Binftypresentation} and~\ref{thm_braid_interpretation}, these braids generate a subgroup of $Z_n(\mathbb{C}^*)$ isomorphic to $B(\infty,\infty,n)$. Hence $\text{Im}\,\varphi\cong \text{Im}\,\psi\varphi\cong B(\infty,\infty,n)$, as claimed.

Let $\gamma: B(\infty,1,n)\to \mathbb{Z}$ be the epimorphism defined by $\gamma(t_1)=1$ and $\gamma(t_i)=0$ for $i\geq 2$.
It only remains to show that 
$\ker\gamma=\text{Im}\,\varphi$, so that by the first isomorphism theorem
\begin{align*}
B(\infty,1,n)/\text{Im}\,\varphi=
B(\infty,1,n)/\ker\gamma
\cong \text{Im}\,\gamma=\mathbb{Z}.
\end{align*}

The inclusion $\text{Im}\,\varphi\subseteq \ker\gamma$ is clear. In fact, $\gamma(t_1t_2t_1^{-1})=1+0-1=0$, $\gamma(t_i)=0$ for $i\geq 2$, and $\text{Im}\,\varphi=\langle t_1t_2t_1^{-1}, t_2, \dots,t_n\rangle$.

Note that $t_1t_2t_1t_2=t_2t_1t_2t_1$ implies that
\begin{align*}
    t_1^{-1}t_2t_1= t_2t_1t_2t_1^{-1}t_2^{-1},
\end{align*}

so that $t_1^{-1}t_2t_1\in  \text{Im}\,\varphi$. Moreover, by closure under inverses, we have $t_1t_2^{-1}t_1^{-1}$ and $t_1^{-1}t_2^{-1}t_1$ are in  $\text{Im}\,\varphi$.
We now show that $t_1^rt_2t_1^{-r}$ and $t_1^rt_2^{-1}t_1^{-r}$ are in $\text{Im}\,\varphi$ for every integer $r$. Clearly this is true for $r=0$, and we showed above it is true for $r=-1,1$.
We proceed by induction for the remaining cases.
\\
Let $r\geq 1$ be an integer.
Note that $t_1t_2t_1t_2=t_2t_1t_2t_1$ implies that
\begin{align*}
    t_1^{-r}t_2t_1t_2= t_2t_1t_2t_1^{-r}.
\end{align*}
Then, we have that
\begin{align*}
    (t_1^rt_2^{-1}t_1^{-r}) \cdot (t_2) \cdot (t_1t_2t_1^{-1})
    =t_1^r\cancel{t_2^{-1} t_2} t_1t_2t_1^{-r}t_1^{-1}
    =t_1^{r+1}t_2t_1^{-(r+1)},
\end{align*}
so that by induction $t_1^rt_2t_1^{-r}$ and $t_1^rt_2^{-1}t_1^{-r}$ are in $\text{Im}\,\varphi$ for every integer $r\geq 1$.
\\
Moreover,  $t_1t_2t_1t_2=t_2t_1t_2t_1$ implies that
\begin{align*}
    t_1^{r+1}t_2^{-1}t_1^{-1}t_2^{-1}= t_2^{-1}t_1^{-1}t_2^{-1}t_1^{r+1}.
\end{align*}
Hence, for $r\geq 1$, we also have that
\begin{align*}
    (t_1^{-r}t_2t_1^r)\cdot (t_1 t_2^{-1}t_1^{-1})\cdot (t_2^{-1})
    = t_1^{-r}t_2t_1^{r+1} t_2^{-1}t_1^{-1}t_2^{-1}
    = t_1^{-r}\cancel{t_2 t_2^{-1}}t_1^{-1}t_2^{-1}t_1^{r+1}
    = t_1^{-(r+1)}t_2^{-1}t_1^{r+1},
\end{align*}
so that by induction $t_1^{-r}t_2t_1^{r}$ and $t_1^{-r}t_2^{-1}t_1^{r}$ are in $\text{Im}\,\varphi$ for every integer $r\geq 1$.

Hence, we have that
\begin{align}\label{eqn_image_elements}
    t_1^rt_2t_1^{-r}, \,\,
t_1^rt_2^{-1}t_1^{-r}
\in \text{Im}\,\varphi
\text{ for any }
r\in \mathbb{Z}.
\end{align}
Let $w\in\ker\gamma$. We show that $w\in \text{Im}\,\varphi$.
Note that by construction of $\gamma$, when expressed as a product of the generators $t_i$, $w$ has the same number of instances of $t_1$ and $t_1^{-1}$. Since $t_1,t_1^{-1}$ commute with $t_i$ for $i\geq 3$, we can express $w$ in the form:
\begin{align*}
    w=
    W_1 t_1^{a_1}t_2^{i_1}t_1^{b_1}
    W_2 t_1^{a_2}t_2^{i_2}t_1^{b_2}
    W_3 t_1^{a_3}t_2^{i_3}t_1^{b_3}
    \dots
    W_m t_1^{a_m}t_2^{i_m}t_1^{b_m},
\end{align*}

where $W_i\in\langle t_3,\dots,t_n\rangle$, $i_1,\dots,i_m\in\{-1,1\}$, and $a_1,\dots,a_m$, $b_1,\dots, b_m$ are integers such that
\begin{align*}
    \sum_{j=1}^m (a_j+b_j)=0.
\end{align*}
Letting $x_l:=\sum_{j=1}^l (a_j+b_j)$ for $1\leq l\leq m$ and using the fact that $t_1^{x_l}W_{l+1}=W_{l+1}t_1^{x_l}$, we have that
\begin{align*}
    w=
    W_1 t_1^{a_1}t_2^{i_1}t_1^{-a_1}
    W_2 t_1^{a_2+x_1}t_2^{i_2}t_1^{-(a_2+x_1)}
    W_3 t_1^{a_3+x_2}t_2^{i_3}t_1^{-(a_3+x_2)}
    \dots
    W_m t_1^{a_m+x_{m-1}}t_2^{i_m}t_1^{-(a_m+x_{m-1})+x_m}.
\end{align*}
Noting that $x_m=0$, by (\ref{eqn_image_elements}) we conclude that $w\in \text{Im}\,\varphi$, completing the argument.
\end{proof}

Finally, we summarise incidental and structural isomorphisms for various complex reflection groups.
For $n\geq 2$ we have the following isomorphisms:

\begin{align}
&G(1,1,n)\cong W_{A_{n-1}}, \quad
G(2,2,n)\cong W_{D_n}, \quad
G(2,1,n)\cong W_{B_n};
\label{iso1}
\\
&B(1,1,n)\cong \mathcal{A}(A_{n-1}), \quad
B(2,2,n)\cong \mathcal{A}(D_n),\quad 
B(2,1,n)\cong \mathcal{A}(B_n);
\label{iso2}
\\
&B(d,1,n)\cong B(\infty,1,n)\cong \mathcal{A}(B_n)\cong Z_n(\mathbb{C}^*) \text{ for } d\geq 2;
\label{iso3}
\\
&G(\infty,\infty,n)\cong W_{\aff}(A_{n-1}), \quad G(\infty,1,n)\cong \widetilde{W}_{\aff}(GL_n(\mathbb{C}));
\label{iso4}
\\
&B(\infty,\infty,n)\cong\mathcal{A}(\widetilde{A}_{n-1}).
\label{iso5}
\end{align}

The isomorphisms~\eqref{iso1} are given
in~\cite[\S 1.6]{BMR98}. For the isomorphisms~\eqref{iso2}, see ~\cite{D72,BS72} and the discussion before~\cite[Thm.\ 2.24]{BMR98}, noting the isomorphisms~\eqref{iso1}. For the first  two isomorphisms in~\eqref{iso3}, see equation~\eqref{eq:Binfty1n} after Definition~\ref{def:Binfty1n}, and for the last isomorphism see~\cite[\S 4]{allcock02} and~\cite{Brieskorn1971-1972} (and
the discussion at the start of Section~\ref{sec:Gd1n}). For the first isomorphism in~\eqref{iso4}, see~\cite[Thm.\ 2.3]{shi02} and Proposition~\ref{prop:affine}.
For the second isomorphism in~\eqref{iso4}, see Proposition~\ref{prop:extendedaffine}.
For the isomorphism~\eqref{iso5}, see~\cite[Cor.\ 4.4]{corranleelee} and Corollary~\ref{cor:artin}.

\noindent \textbf{Acknowledgements}:
All authors contributed to the conceptualisation, methodology, project administration, development and writing of this paper.

\noindent \textbf{Data access statement}:
No data are associated with this paper.

\noindent \textbf{Rights retention statement}:
For the purpose of open access, the author has applied a Creative Commons Attribution (CC BY) licence to any Author Accepted Manuscript version arising from this submission.

\noindent \textbf{AI declaration}:
No AI was used neither for the formulation of the statements, nor for the proofs of the results. No AI was used for the writing, proof reading or creation of figures in this paper. Gemini was used whenever a Google search was performed.

\bibliographystyle{alphaurl}
\bibliography{local.bib}
\end{document}